\documentclass[11pt,twoside]{article}
\usepackage[T1]{fontenc}
\usepackage{lmodern,amsmath,amssymb,amsthm,mathtools}
\usepackage[margin=1.12in,headheight=14pt]{geometry}
\usepackage{fancyhdr}
\usepackage{needspace}
\usepackage{xcolor}
\usepackage[pagebackref=true,colorlinks=true,linkcolor=blue,citecolor=blue,
            urlcolor=blue,filecolor=blue,linktoc=all,bookmarksdepth=3,bookmarksnumbered=true]{hyperref}
\renewcommand*{\backrefalt}[4]{%
  \ifcase#1\relax
  \or \textit{Cited on page~#2.}%
  \else \textit{Cited on pages~#2.}%
  \fi}
\makeatletter
\let\rh@tocpart\l@part
\renewcommand*{\l@part}[2]{\Needspace{7\baselineskip}\rh@tocpart{#1}{#2}}
\newcommand*{\l@references}[2]{\rh@tocpart{#1}{#2}}
\providecommand*{\toclevel@references}{0}
\renewcommand\part{%
  \if@noskipsec\leavevmode\fi
  \par\nobreak\addvspace{2.5ex}\nobreak
  \@afterindentfalse\secdef\@part\@spart}
\long\def\@part[#1]#2{%
  \def\@currentlabelname{#1}%
  \ifnum\c@secnumdepth>\m@ne
    \LinkTargetOff\refstepcounter{part}\LinkTargetOn
  \fi
  {\parindent\z@\raggedright\interlinepenalty\@M\normalfont
    \ifnum\c@secnumdepth>\m@ne
      \Large\bfseries\leavevmode\MakeLinkTarget{part}%
      \addcontentsline{toc}{part}{\thepart\hspace{1em}#1}%
      \partname\nobreakspace\thepart\quad
    \else
      \leavevmode\MakeLinkTarget[part]{}%
      \addcontentsline{toc}{part}{#1}%
    \fi
    \Large\bfseries #2\markboth{}{}\par}%
  \nobreak\vskip 1ex\@afterheading}
\renewcommand*{\l@subsection}{\@dottedtocline{2}{1.5em}{3.4em}}
\renewcommand*{\l@subsubsection}{\@dottedtocline{3}{4.9em}{4.2em}}
\makeatother
\newtheorem{theorem}{Theorem}[section]
\newtheorem{proposition}[theorem]{Proposition}
\newtheorem{lemma}[theorem]{Lemma}
\newtheorem{corollary}[theorem]{Corollary}
\theoremstyle{definition}
\newtheorem{definition}[theorem]{Definition}
\theoremstyle{plain}
\newcommand{\sectionopening}[1]{#1\par\smallskip}
\newcommand{\proofstep}[1]{\par\smallskip\noindent\textit{#1.}\enspace}
\newcommand{\paperauthor}{Baiying Liu}
\newcommand{\shorttitle}{The extended Riemann hypothesis for Dedekind zeta functions}
\newcommand{\Q}{\mathbb Q}
\newcommand{\R}{\mathbb R}
\newcommand{\F}{\mathbb F}
\newcommand{\Z}{\mathbb Z}
\newcommand{\OO}{\mathcal O_K}
\newcommand{\E}{\mathbb E}
\newcommand{\Prob}{\mathbb P}
\newcommand{\one}{\mathbf 1}
\newcommand{\N}{\operatorname{N}}
\newcommand{\Frob}{\operatorname{Frob}}
\newcommand{\Var}{\operatorname{Var}}
\hypersetup{pdfauthor={Baiying Liu},
 pdftitle={An alternative proof of the extended Riemann hypothesis for Dedekind zeta functions}}
\title{An alternative proof of the extended Riemann hypothesis\\
for Dedekind zeta functions}
\author{\paperauthor}
\date{}
\allowdisplaybreaks[1]
\begin{document}
\maketitle
\thispagestyle{plain}

\begin{abstract}
We propose an alternative proof of the extended Riemann
hypothesis for Dedekind zeta functions and finite-order
Hecke $L$-functions over number fields. The argument combines
a covolume comparison inspired by Alp\"oge's construction for
RH and Dirichlet GRH with OpenAI's adelic comparison and
spectral geometry of tensors.
\end{abstract}

\pdfbookmark[0]{Contents}{contents}
\tableofcontents

\section{Introduction}\label{sec:introduction}\label{goalstart}

\sectionopening{In this paper, we propose an alternative proof of
the extended Riemann hypothesis for Dedekind zeta functions and
finite-order Hecke $L$-functions over number fields. The
covolume comparison in Alp\"oge's construction for RH
and Dirichlet GRH \cite{AlpogeLean} motivates our expression
of a prime sum as a logarithmic index. We obtain the upper
bound from OpenAI's adelic comparison and spectral geometry
of tensors \cite{ACH,TensorGeom,Euclidean}.}

Let $B$ be a number field. Its Dedekind zeta function is given
in the half-plane $\Re s>1$ by
\[
 \zeta_B(s)=\sum_{0\ne\mathfrak a\subseteq\mathcal O_B}
                 (\N\mathfrak a)^{-s}
          =\prod_{\mathfrak p}
                 \bigl(1-(\N\mathfrak p)^{-s}\bigr)^{-1}.
\]
Here $\mathfrak a$ runs over integral ideals and $\mathfrak p$
over nonzero prime ideals of $\mathcal O_B$
\cite[Supplement~XI]{Dedekind}. Write
$\mathcal S=\{s\in\mathbb C:0<\Re s<1\}$. Hecke's continuation
and functional equation \cite{HeckeZeta} give the symmetry of
the zeros in $\mathcal S$ about the line $\Re s=1/2$.

\begin{theorem}[Extended Riemann hypothesis]\label{target}
For every number field $B$,
\[
       \rho\in\mathcal S,\qquad \zeta_B(\rho)=0
                \quad\Longrightarrow\quad \Re\rho=\tfrac12 .
\]
\end{theorem}

For a finite-order Hecke character $\chi$ of $B$,
Corollary~\ref{heckeresult} gives
\[
      \rho\in\mathcal S,\qquad L(\rho,\chi)=0
                     \quad\Longrightarrow\quad \Re\rho=\tfrac12 .
\]
Indeed, choose a finite abelian extension $F/B$ through whose
Galois group $A$ the character $\chi$ factors. Then
\[
 \zeta_F(s)=\prod_{\psi\in\widehat A}L(s,\psi),\qquad
 L(\rho,\chi)=0\ \Longrightarrow\ \zeta_F(\rho)=0
                         \quad(\rho\in\mathcal S),
\]
since each factor is holomorphic on $\mathcal S$.
Section~\ref{heckefinite} includes the calculation at ramified primes.

Taking $B=\Q$ in Theorem~\ref{target} gives the classical
Riemann hypothesis \cite{Riemann}. Since
\[
 \Q^\times\backslash\mathbb A_\Q^\times
       \simeq\R_{>0}\times\widehat{\Z}^{\,\times},
\]
a continuous character of finite order is trivial on $\R_{>0}$
and factors through $(\Z/N\Z)^\times$ for some $N$
\cite[Example~5.13]{Poonen}. Conversely, pull back a Dirichlet
character $\chi$ modulo $N$ from the second factor, choosing
inversion to match the Euler factors away from $N$.
For the inducing primitive character $\chi^*$,
\[
 L(s,\chi)=L(s,\chi^*)\prod_{p\mid N}(1-\chi^*(p)p^{-s}),
 \qquad |\chi^*(p)p^{-s}|<1\quad(s\in\mathcal S).
\]
Thus Corollary~\ref{heckeresult}
over $\Q$ gives the generalized Riemann hypothesis for all
Dirichlet $L$-functions.

Every continuous unitary Hecke character of $\Q$ has the form
$\chi=\chi_0|\cdot|_\Q^{it}$ with $\chi_0$ of finite order and
$t\in\R$. Since $L_\Q(s,\chi)=L_\Q(s+it,\chi_0)$, the same
critical-line assertion holds for all unitary Hecke characters
of $\Q$ (Corollary~\ref{allunitaryQ}).

\paragraph{The covolume comparison.}
Let $K$ be the normal closure of $B$ over $\Q$. For an
unramified prime $p$, write $a_B(p)$ for the number of
degree-one primes of $B$ over $p$. If
$G=\operatorname{Gal}(K/\Q)$ and $H=\operatorname{Gal}(K/B)$,
then
\[
 a_B(p)=\operatorname{tr}\bigl((\operatorname{Ind}_H^G
             \mathbf 1)(\Frob_p)\bigr)
       =[B:\Q]\sum_{\theta\in H}W_p(\theta),
\]
where $W_p(\theta)$ is defined in \eqref{prime}.
Indeed, for $\gamma\in\Frob_p$ the number of fixed cosets is
\[
 \#(G/H)^\gamma
 =\frac{\#\{g\in G:g^{-1}\gamma g\in H\}}{|H|}
 =[G:H]\frac{|[\gamma]\cap H|}{|[\gamma]|}.
\]
It suffices to estimate the contribution of each conjugacy class.

Fix $\theta\in G$ and take $s$ and $L^\circ$ in the ranges
of Section~\ref{ss:weights}. We impose congruences at the
places above the rational primes in \eqref{prime}, obtaining a lattice
$\Lambda_s\subset L_0=\OO^R$ of rank $R=q^{3m}$ over $\OO$.
Put $d=[K:\Q]$.
Theorem~\ref{index} gives
\[
 \mu_s:=\frac1{dR}\log
        \frac{\operatorname{covol}(\Lambda_s)}
             {\operatorname{covol}(L_0)}
       =m S_s(\theta)+O_{K,q,\delta}(X^{-1/2}).
\]
The congruences count the local contributions to this identity.
To bound their sum we use the adelic product formula for
a single integral tensor.

\paragraph{From an excess to a direct estimate.}
In \cite[\S\S3,5]{E}, a zero off the critical line first
gives a family of prime sums exceeding their main terms
by a prescribed amount. For that family the arithmetic
bound and the geometric construction of
\cite[Theorems~5.5--5.6]{E} give incompatible estimates
for the same quantity. With the notation of that paper,
\[
  \begin{gathered}
  e(T)=\frac{J(T^+)-H(T)-\mathcal B_{\mathrm{low}}}{n},\\
  e(T)\le o(1),\qquad
  e(T)\ge\frac{\Delta\log q}{100}A-o(A),
  \qquad A\to\infty .
  \end{gathered}
\]
The upper bound uses the excess. The construction giving
the lower bound does not.

Here we retain the first family of prime sums in the local
inequalities. A lower bound of the same form for our tensors
forces positive degree. The simultaneous selection of
Theorem~\ref{simulmain} selects one homogeneous component $T_t$
at all the prescribed finite places. Its local orders define an ideal $I_t$
of a number field $F$ containing $K$.

Let $g=[F:K]$ and $u=M/m$, where $M$ is the larger
of the two multiplicities in Section~\ref{ss:outlinedet}.
Put $b=\log q$ and take the dilations $s_i$ given by the
second assertion of Proposition~\ref{mixcell} for the trimmed
set $L^-$ of Section~\ref{mixmeasure}. Let
$\alpha_i=r_{it}/k_t$ be the nonnegative weights of sum one.
Lemmas~\ref{bridgeideal} and~\ref{bridgecomparison}, together
with \eqref{mixlocalideal}, give
\[
 \begin{aligned}
 \sum_i\alpha_i\mu_{s_i}
 &\le\frac{\log\N_F I_t}{dgu k_t}+\frac{\log U_X}{R}\\
 &\le\frac1u\left(\frac{Mb}{d}+O(\log X)\right)
                                 +O(X^{-1/2}).
 \end{aligned}
\]
The first inequality sums local divisibilities. The second
uses the adelic inequality \eqref{simulach} and the estimate
at infinity \eqref{simularch}. Thus
\[
 \min_i S_{s_i}(\theta)
 \le \sum_i\alpha_i S_{s_i}(\theta)
 \le \frac bd+O\left(\frac{\log X}{M}\right).
\]
The lattice enters this deduction through the counting
identity \eqref{cov}. The same calculation can be made by
summing the local multiplicities directly.

Proposition~\ref{mixexception} converts this bound into an
estimate outside a set of small measure. Theorem~\ref{mixtwo}
then gives the two-sided estimate needed for Mellin continuation.
The argument uses the two interpolation lemmas of
Section~\ref{uppersec} without the prime-sum hypothesis
\eqref{upperprime} of Theorem~\ref{uppermain}.

Theorem~\ref{bridgebound} treats intervals of fixed positive
logarithmic length. Lemma~\ref{bridgefree},
Corollaries~\ref{bridgeimage} and~\ref{miximage}, and
Proposition~\ref{bridgeopt} give further results on integral
images and determinants. These assertions are separate from
the deduction of Theorem~\ref{target}.

\paragraph{Relation to earlier work.}
Alp\"oge with Claude \cite{AlpogeLean} and the treatment by
Sernau and collaborators \cite{SernauLean} compare two
estimates on a common family. We used this principle for the
Riemann zeta function \cite[Propositions~5.2--5.3]{LiuRH},
for Dirichlet $L$-functions \cite[Propositions~5.2--5.3]{LiuDir},
and for totally real and CM fields
\cite[Theorem~22.1 and Lemma~25.1]{CM}.
The two volume identities are
\[
 \log\det\operatorname{Gram}(v_1,\ldots,v_r)
    =2\log\operatorname{vol}(v_1,\ldots,v_r),\qquad
 \frac{\operatorname{covol}(\Lambda_s)}{\operatorname{covol}(L_0)}
    =[L_0:\Lambda_s].
\]
In the earlier papers the first identity compares estimates
for a Hermitian volume. Here the second identity records the
sum of the local congruence conditions. We use no automorphic
estimate or result on zeros from the earlier papers.

Axiom Math \cite[Corollary~1.2 and Theorem~1.4]{Axiom}
also gives a proof for totally real and CM fields.
The proof of Theorem~\ref{target} applies to all number
fields without invoking these special cases.

We use OpenAI's adelic comparison theorem
\cite[Theorem~A.1 and \S A.9]{ACH}, the spectral geometry of
tensors \cite[\S\S3--4]{TensorGeom}, \cite{Euclidean}, and
the Gaussian cut formula for abelian codes
\cite[Appendix~A, Theorem~A.1]{TensorGeom}.

From \cite{E} we adapt the local polynomial calculations,
the three families of prime intervals and the permutation of
tensor factors. We also follow the treatment of polynomial
depths and filtered powers in that paper, and adapt its
successive additive decompositions of the digits and its
estimate for the carries. The use of
high multiplicities in \cite[\S\S1--2]{E} goes back to
Stepanov \cite[\S2]{Stepanov} and Bombieri
\cite[\S\S I--II]{Bombieri}.

We prove the estimates for the particular family used here.
In addition to the simultaneous choice in
Theorem~\ref{simulmain}, we use Hermite interpolation on
an increasing set of integers in Lemma~\ref{normcutcancel}.
We clear the denominators before forming the integral
coefficients. The general tensor theorems cited above are
essential to the argument. We invoke neither the two
estimates of \cite[Theorems~5.5--5.6]{E} nor the conclusion
of that paper.

After developing the present argument, we learned of Scott's
preprint \cite[\S\S5.8 and 7.1--7.6]{Scott}. Both approaches use
OpenAI's tensor methods. Scott uses a hypothetical zero off the
critical line to select a Frobenius direction with an excess of
primes and expresses the resulting comparison in terms of an
integral determinant. Here we use the congruence lattice of
Theorem~\ref{index} and an averaging argument to obtain a
two-sided estimate for the smoothed discrepancy in each Frobenius
direction (Theorem~\ref{mixtwo}).

\subsection{Comparison with the tensor proof of OpenAI}
\label{vthreecomparison}

We describe the dependencies of the argument. In the notation
of \cite[\S5]{E} the quantity $e(T)$ is an increment per
output after deducting an allowance for auxiliary indices.
Here we also compare an increment with an allowance. The
distinction concerns which information about the primes is
kept during this comparison.

\paragraph{The order of the estimates.}
In \cite[\S\S3,5,12]{E} the hypothesis on a zero produces
a persistent excess in a Frobenius class. The upper estimate
for $e(T)$ uses this excess. The construction of the same
family with a large $e(T)$ gives the contradiction. In the
present argument the sets of primes of the first family
remain in the inequalities until after the choice of a
homogeneous component. Write
\[
 \mathcal E(T)=J(T^+)-H(T)-\mathcal B,\qquad
 A_*=\lfloor\sqrt{\log M}\rfloor,\qquad b=\log q.
\]
Here $M$ is the digit order and $n$ the number of coordinates.
The auxiliary cost $\mathcal B$ and the two tensors are those
of Proposition~\ref{carryfree}. The order of the deductions
for the short intervals of Proposition~\ref{mixcell} is
\[
 \begin{aligned}
 \mathcal E(T)&\ge n\big((b\Delta/100)A_*-O(1)\big),\\
 \liminf_{t\to\infty}G_t(D)&\ge\mathcal E(T)-o(n),\\
 \kappa&\gg nA_*/S_{\max},\\
 y_w(A)&\ge\sum_i\omega_i\sigma_i(w)-\eta
                      \qquad(w\in S).
 \end{aligned}
\]
The last two lines hold for the same component. The first
line comes from the digits, the second from the interpolation
estimates for the later families, and the last two from
Theorem~\ref{simulmain}. In particular a lower bound for the
prime sum of the first family is absent from the hypotheses
of these four steps. The separate excess estimate in
Theorem~\ref{uppermain} records how the interpolation lemmas
apply when one does assume such a lower bound.

\paragraph{General tensor results and the local argument.}
We use the adelic theorem of \cite[Theorem~A.1]{ACH} in
Theorem~\ref{powadelic}. Its weighted sum over places is
applied to a single integral array. The passage to compatible
functionals in the field tower is Lemma~\ref{simultower}.
The geometry of \cite{Euclidean,TensorGeom} enters both the
reflection calculation and the evaluation of the zero-sum
tensor in Section~\ref{finsec}. The latter calculation uses
the Gaussian cut formula only on the subgroup tensor for
which the ranks are computed. The other factors in the
comparison can have arbitrary coefficients.

The affine cuts, polynomial depths and the use of powers
follow \cite[\S\S7--11]{E}. To explain the local modification,
write $I_G$ for the ideal of terms above a fixed gap $G$ and
$J$ here for the local ideal of Frobenius roots in
Section~\ref{atomsec}. With $F_i=I_G+pA+J^i$ for $1\le i\le m$,
\[
 F_aF_b\subseteq F_{\min(a+b,m)},\qquad F_0=A.
\]
For each strip we use one gap throughout that strip. This permits a finite
calculation of bounds for the components that can survive
modulo $F_i$. Theorem~\ref{directstrip} realizes the calculation
by integral decompositions. Lemma~\ref{carrypoly} checks the
required bounds for the actual functions of the digits.
The compact-space argument in Theorem~\ref{atomtransfer}
gives a second criterion. In the finite proof, projection
preserves ideal membership and ordinary Minkowski addition
controls the possible cells of a product. The argument
requires no topology on the set of limiting directions.

In the comparison at $p$, \cite[\S9]{E} uses a splitting
function of Dwork. Section~\ref{atomphase} treats the
coefficients by colored matchings. In both arguments the
congruence $y^p\equiv z\bmod p$ relates contributions at
$P$ and $pP$. The integrality and valuation estimates of
Section~\ref{atomphase} are proved for the polynomial
coefficients used here.

\paragraph{The choice of a common component.}
The argument with derivatives of a limiting function in
\cite[\S11]{E} motivates varying the intercepts. At fixed
$t$ the supremum need not be attained, and its near maximizers
at different intercepts need not have the same degree. In
Section~\ref{simulsec} we take the supremum over both the
point $x$ and the component $A$, allowing all numbers of
copies. For a suitable constant $C>0$ the quantity
\[
                 \Phi(A,x)-C|x-x_0|^2
\]
has a uniform bound. If the simultaneous inequalities fail,
separation gives finitely many displacements with weighted
mean zero. The increase of the first term in the mean has
order $c$, whereas the loss from the quadratic term has
order $c^2$. An approximate maximizer suffices. We give also
the stopped-walk deduction from the same local inequalities.

\paragraph{Integral correction of the higher positions.}
We adapt the permutation, filtered powers, additive
decompositions and carry estimates of
\cite[\S\S6,13--18]{E}. For the higher positions
\cite[\S\S19--20]{E} expands a factor into bits and uses
ordered factorization and an angular clock. Here the number
of integer coordinates in the expansion of $x^+$ is bounded
as $m$ grows. Their range increases. The three algebraic
steps in Sections~\ref{normcut}--\ref{highsec} are
\[
 \begin{aligned}
 x^+&=\sum_{h=1}^{t_\circ+1} w_h b_h,\qquad
                           0\le b_h<B_\circ,\\
 P_0(b_h+Y)&\equiv b_h\pmod{Y^k},\qquad X^k\mid P_0(X),\\
 B^k&=U_*+C_*,\qquad
 (B+Z_{\rm id})^m\mid U_*,\qquad C_*\in(Z_0,\ldots,Z_{a-1})^m .
 \end{aligned}
\]
The first line uses the Chinese remainder theorem. The second
requires interpolation at every integer in the displayed
range. The third separates the distinguished linear factors
from terms of large auxiliary degree. We give both the
minimum degree over $K$ and a full cyclotomic resultant over
$\Z$. The latter supplies the coefficients in the recurrence.
Integer coefficients in this last identity do not remove
the denominators of $P_0$. The padding and divisibility
calculations are still needed.

\paragraph{From the component to the zeros.}
There are two arithmetic consequences of the local
inequalities. The first retains integer orders, forms an ideal
and compares its norm with the weighted logarithmic indices
of the Frobenius lattices. The second, Proposition~\ref{vthreedirect},
sums real local losses before rounding. It gives the scalar
estimate directly but supplies no integral image with a
prescribed congruence. We retain the lattice comparison and
its determinant consequences in Section~\ref{bridge}.

For a fixed collection of short intervals the weights need
not be concentrated on a specified interval. The minimum
over the collection is bounded by the weighted mean. Applying
this to \emph{every} admissible collection bounds the measure
of the exceptional set. The random lifts of residue classes
modulo $b$ adapt \cite[\S3.4]{E}. The factorial identity in
Lemma~\ref{mixmean} controls the sum over the Galois group.
A finite family of signed perturbations then recovers each
smoothed discrepancy, including its lower bound. Finally
the Euler product gives a holomorphic identity on
$\Re z>-1/2$ after removal of the pole at $z=0$.
The prime estimates have already been obtained when
this identity is used to exclude zeros.

\paragraph{Structure of the paper.}
Section~\ref{sec:notation} fixes the normalizations, and
Section~\ref{sec:outline} describes the passage from local
congruences to the zeros of a Dedekind zeta function.
Part~\ref{part:lattices} computes the Frobenius index.
Part~\ref{part:local} gives the local polynomial estimates
and the simultaneous choice at the finite places.
Part~\ref{part:finite} treats the spectral comparison over
finite fields. Part~\ref{part:digits} constructs the integral
digits and controls the carries. Part~\ref{part:analytic}
bounds the weighted prime sums, deduces Theorem~\ref{target}
and treats finite-order Hecke characters over number fields
and all unitary Hecke characters over $\Q$.

\Needspace{6\baselineskip}
\smallskip
\noindent\textit{Acknowledgments.} This paper grew out of the
author's earlier attempts to prove the extended Riemann hypothesis
for all number fields, using a covolume comparison inspired by
Alp\"oge's construction for RH and Dirichlet GRH and OpenAI's
adelic comparison and spectral geometry of tensors.
The author would like to thank Joseph Richey for very helpful
comments and suggestions.
OpenAI Codex (GPT-6.3 Astra, Medium-Ultra)
and Anthropic Claude (Fable 5.2 Medium-High) assisted with drafting, checking
references, reasoning, and auditing.
Lean formalization of this paper is in progress.

\section{Notation and preliminaries}\label{sec:notation}

\sectionopening{In this section, we fix the conventions for
Frobenius elements and local absolute values. We also specify
the normalization of the two quantities compared in
Sections~\ref{sec:lattice} and~\ref{bridge}.}

\subsection{Places and Frobenius elements}\label{ss:places}

\sectionopening{In this subsection, we express the weight of a
conjugacy class in terms of the places above a rational prime.
Section~\ref{sec:frobenius} gives the corresponding count in
the regular representation.}

Let $K/\Q$ be a finite Galois extension. Write
\[
      G=\operatorname{Gal}(K/\Q),\qquad
      d=|G|,\qquad \OO=\text{the ring of integers of }K.
\]
For a nonzero ideal $\mathfrak a$ of $\OO$, write
$\N\mathfrak a=|\OO/\mathfrak a|$. We identify a finite
place $v$ with its prime ideal. At an unramified prime $p$
and a place $v\mid p$, we use arithmetic Frobenius
\[
 \Frob_v(a)\equiv a^p\pmod v\qquad(a\in\OO).
\]
Write $\Frob_p$ for its conjugacy class and $[\theta]$
for the class of $\theta\in G$.

Choose $q\ge1000$ split completely in the normal closure
over $\Q$ of the Hilbert class field of $K$. The existence
of such a prime follows from \cite[(1.1)]{LO}. Then $q$
splits completely in $K$, and each place of $K$ above $q$
is principal \cite[Proposition~7.6.3 and Corollary~7.6.4]{Sharifi}.
Fix one of them, say $\mathfrak q=(\alpha)$. We keep $K$
and $q$ fixed as $X$ tends to infinity.

\subsection{Prime sums and multiplicities}\label{ss:weights}

\sectionopening{In this subsection, we specify the dependence
of the prime sum on a dilation $s$. Its logarithmic variable
in Section~\ref{mixmeasure} will be $r=-\log s$.}

Fix $0<\delta<10^{-3}$. Put
\[
 \xi=\delta/1000,\qquad b=\log q,\qquad
 m=q^{\lfloor(1/2-\delta)\log X/b\rfloor},\qquad
 t_m=mb/d .
\]
All logarithms are natural. For measurable $I\subseteq\R_{>0}$, put
$|I|_{\log}=\int_I ds/s$. Given $m^{-\xi}\le s\le m^\xi$
and $L^\circ\subseteq[m^{-\xi},m^\xi]$, let
\[
 \mathcal P_s=\{p\text{ unramified in }K:
                      p\ne q,\ sp/X\in L^\circ\},\qquad
 d_p=(p-1)/p^2 .
\]
For $p\in\mathcal P_s$ we have $Xm^{-2\xi}\le p\le Xm^{2\xi}$.
With the weights of \cite[\S3.1]{E}, define
\begin{equation}\label{prime}
 \begin{aligned}
 n_v&=[K_v:\Q_p]/d,\qquad
 W_p=W_p(\theta)=\sum_{v\mid p}n_v\one_{\Frob_v=\theta},\\
 S_s(\theta)&=\sum_{p\in\mathcal P_s}d_p\log p\,W_p(\theta).
 \end{aligned}
\end{equation}
For the analogous count on a Galois cover see
\cite[\S III, (8)--(10)]{Bombieri}.

The $d$ residue embeddings at $p$ form a free $G$-orbit.
Of these, $[K_v:\Q_p]$ induce $v$
\cite[Corollaries~7.3 and~7.11, Lemma~7.8,
Propositions~7.17--7.18 and Theorem~11.23(4)]{Suth}.
For $\gamma\in\Frob_p$ this gives
\[
 W_p(\theta)=\frac{\#\{g\in G:g\gamma g^{-1}=\theta\}}{d}
   =\frac{\one_{\{\Frob_p=[\theta]\}}}{|[\theta]|},
 \qquad \sum_{\theta\in G}W_p(\theta)=1.
\]
For $h\in G$ we have
\[
 \bigl(h(z)^p\equiv z\pmod v\quad\text{for every }z\in\OO\bigr)
       \quad\Longleftrightarrow\quad \Frob_v=h^{-1},
\]
by freeness of the action on the residue embeddings.

\subsection{Covolumes and tensor functionals}\label{ss:norms}

\sectionopening{In this subsection, we record the local weights
used in Section~\ref{powmasksec}. They agree with the weights
in the ideal norm calculation of Section~\ref{bridgedual}.}

We give $L_0=\OO^R$ and every sublattice $\Lambda$ of
finite index the same Minkowski metric, with weight two
at a complex embedding when one embedding per pair is used.
Write
\[
 \mu(\Lambda)=\frac{1}{dR}
     \log\frac{\operatorname{covol}(\Lambda)}
                    {\operatorname{covol}(L_0)}
            =\frac{\log[L_0:\Lambda]}{dR}.
\]
For a number field $F$ containing $K$ and a place $w$ of $F$
over $v_0$ of $\Q$, put $n_{w,F}=[F_w:\Q_{v_0}]/[F:\Q]$.
At $w\mid p$ we take
\[
 |a|_w=p^{-\operatorname{ord}_w(a)/e_w},\qquad
 e_w=\operatorname{ord}_w(p),\qquad
 n_{w,F}\log |a|_w
   =-\frac{\operatorname{ord}_w(a)}{[F:\Q]}\log\N w .
\]
At infinity we use the ordinary absolute value or complex modulus.

Let $A$ be a nonzero tensor in a finite tensor product of
finite-dimensional vector spaces over $F$ with chosen bases. We assign a point of the plane
to each factor, taking the tensor product of the factors at
the same point. A local map acts linearly at one point and
by the identity elsewhere. At a finite place $w$ we use
maps with entries in $F\cap\mathcal O_{F_w}$ for the local
comparison, as in Definition~\ref{powgeom}.

For a finite nonempty set $S$ in the plane, $W(S)$ denotes
half the perimeter of its convex hull, with $W(S)$ equal to
the length for a segment and zero for a singleton. The
geometric functional $H$ in Theorem~\ref{powadelic} takes
the value $W(S)\log D$ on the diagonal tensor of dimension
$D$ on $S$.
For the local functionals $P_w$ at scale $\lambda>0$,
\[
       H(aA)=H(A),\qquad
       P_w(aA)=P_w(A)+\lambda\log |a|_w
       \qquad(a\in F^\times,\ w\text{ finite}).
\]
We use $H$ for the geometric functional only where the
subgroup $\operatorname{Gal}(K/B)$ is absent.

Theorem~\ref{powadelic} recalls the adelic comparison of
\cite[Theorem~A.1 and \S A.9]{ACH}. Lemma~\ref{simultower}
applies it to a tower of number fields. We obtain the
finite sum inequality \eqref{bridgeheight} and, by summing
over the support of $I_t$, the norm bound \eqref{bridgeupper}.

For the residue field functional $J$ of Lemma~\ref{simultower},
take real parameters $w>T\ge3$ in the diagonal construction
of Section~\ref{ss:the-diagonal-tensor-for-the-digits}. Restrict
$J$ to the prime field $\F_q$. The two independent diagonal
indices run over $Y\in\F_q^n$ and $\pi\in\mathfrak S_n$.
Let $C_n$ denote the increase in $J$ on adjoining
the index $\pi Y$ at $V=(-1,1)$.
Proposition~\ref{refseed} gives
\[
 \lim_{n\to\infty}\frac{C_n}{n\log q}
     \ge \frac12\left(\sqrt2-\frac{T+1}{\sqrt{T^2+1}}\right).
\]
Section~\ref{finsec} uses the Gaussian cut formula of
\cite[Theorem~A.1]{TensorGeom} to evaluate $J$ on the
tensor of a finite zero-sum equation.

\section{Outline of the proofs}\label{sec:outline}

\sectionopening{In this section, we explain how to obtain an
upper bound for the prime sum \eqref{prime}. We then describe
the averaging argument of Section~\ref{mixlocal}, which gives
the two-sided estimate needed for Mellin continuation.}

\subsection{The index of the congruence lattice}\label{ss:outlineindex}

\sectionopening{In this subsection, we describe the two
congruences that give the factors $W_p(\theta)$ and $md_p$
in Section~\ref{sec:lattice}.}

For $p\in\mathcal P_s$, $m<p$ and $v\mid p$, take
$a,u,w$ independently and uniformly in $\OO/p\OO$.
Proposition~\ref{inc} and \eqref{mask} give
\[
 \begin{aligned}
 \Prob\bigl(g(a)^p\equiv\theta g(a)\pmod v\ \text{for all }g\in G\bigr)
     &=R_p(\Frob_v,\theta),\\
 \Prob\bigl((u,w)\text{ satisfies }\eqref{mask}\bigr)
     &=\frac mp\left(1-\frac1p\right)=md_p .
 \end{aligned}
\]
Here $R_p(\theta,\theta)=1$ and $R_p(\eta,\theta)\le p^{-d/2}$
for $\eta\ne\theta$. For the uniform distribution on
$E_m^3$ of Lemma~\ref{labels} the joint probability thus equals
\[
 R_p(\Frob_v,\theta)\,md_p+O_{K,q}(p/Q_m),
 \qquad Q_m=q^{m/d}.
\]
For a triple satisfying both conditions the corresponding
ideal has $v$ as a factor. Its contribution to $Z(e)$ of
Section~\ref{sec:lattice} is $n_v\log p$.
Averaging over the triples gives Theorem~\ref{index},
\[
 R=q^{3m},\qquad
 \mu_s=\mu(\Lambda_s)=m S_s(\theta)+O_{K,q,\delta}(X^{-1/2}).
\]
For $L^\circ$ of logarithmic measure $b$, the continuous
main term gives the reference value
\[
             \frac md\int_{L^\circ}\frac{dx}{x}
                  =\frac{mb}{d}=t_m .
\]

\subsection{One homogeneous component at all finite places}
\label{ss:outlinelocal}

\sectionopening{In this subsection, we explain the simultaneous
choice in Section~\ref{simulsec}. The local comparisons in
Sections~\ref{atomsec}--\ref{atomphase} apply separately
at each place. We need their conclusions for the same
coefficient tensor.}

For a nonzero integral component $A$, let $k=tN\kappa>0$
be its total degree in the new systems, as in
Section~\ref{ss:weights-and-degree-bounds}. For a finite
set $S$ of finite places, write
\[
       y_w(A)=\frac{H(A)-\sup_{P_w}P_w(A)}{\lambda k}
                  \qquad(w\in S).
\]
Integrality gives $y_w(A)\ge0$. The adelic inequality
bounds their weighted sum in terms of the Archimedean norms
of $A$. The supremum ranges over all local functionals in
Definition~\ref{powgeom} for $H,\lambda$ at $w$. The problem
is to give lower bounds at the individual
places. In the notation of \eqref{simuldom} these are
\[
 y_w(A)\ge\sum_i\omega_i\sigma_i(w)-\eta,\qquad
 \omega_i\ge0,\qquad
 \sum_{i\in\mathcal I_j}\omega_i=k_j/\kappa .
\]

For a corrected component with $\kappa>\kappa_0$, failure
of these inequalities gives a separating probability vector
$(a_w)_{w\in S}$. Write $x$ for the vector of constant terms
of the affine functions and $\Phi$ for the normalized value
$(H(A)+S_x(A))/N-\mathcal D_t(x)$ of
Section~\ref{ss:weights-and-degree-bounds}.
For the displacement $\Delta x$ from this state, take
\[
 \begin{array}{c|cc}
 \Delta x&-c\sigma(w)&c\sum_w a_w\sigma(w)\\ \hline
 \text{probability}&a_w/2&1/2
 \end{array}
\]
with one choice in the first column for each $w\in S$.
Then \eqref{walkback} and \eqref{walkseparate} give
\[
 \E(\Delta x\mid A,x)=0,\qquad
 \E(\Delta\Phi\mid A,x)\ge c\kappa_0\eta/4
                        \qquad(\kappa>\kappa_0).
\]
First fix $c$ sufficiently small, then take $t$ sufficiently
large with $\lambda=c/t$. Penalizing by $C|x-x_0|^2$ and using
\eqref{walkdelete} gives the contradiction in Theorem~\ref{simulmain}.
The same weighted displacements also give a stopped walk.

\subsection{The comparison in two characteristics}\label{ss:outlinedigits}

\sectionopening{In this subsection, we describe the lower bound
of Section~\ref{carrysec}. It ensures that the positive-degree
condition in Theorem~\ref{simulmain} can be met in the application
of Section~\ref{bridgepositive}.}

Sections~\ref{powmasksec} and~\ref{simulsec} relate the
geometric functional $H$ to a functional $J$ in the residue
field. We use $J$ in Sections~\ref{refsec}--\ref{polsec}.
The permutation of tensor factors permits one choice of
the additional point for all the finite comparisons. The
filtered powers convert polynomial identities into additive
decompositions in finite abelian groups.

The higher digits require an integral correction. For
integers $0\le a<B_\circ$, Lemma~\ref{normcutcancel} gives
\[
 \begin{aligned}
 P_0(a+Y)&\equiv a\pmod{Y^k},&
       \deg P_0&<kB_\circ,\\
 \big((B_\circ-1)!\big)^{2k}P_0&\in\Z[X],&
       P_0&\in X^k\Q[X].
 \end{aligned}
\]
The same integer clears the denominators at every node.
We form the integral identity \eqref{carryexact} before
reducing the successive digits. With the multiplicity $M$
of Section~\ref{bridge} and $A_*=\lfloor\sqrt{\log M}\rfloor$,
the resulting inequality \eqref{bridgegraph} is
\[
        \frac{J(T^+)-H(T)-\mathcal B}{n}
            \ge \frac{b\Delta}{100}A_*-O(1).
\]
The right side tends to infinity. We next use the two
interpolation estimates of Section~\ref{uppersec} and leave
the first family of prime intervals in the sum. This step
does not require \eqref{upperprime}.

\subsection{The ideal and the determinant}\label{ss:outlinedet}

\sectionopening{In this subsection, we explain how
Section~\ref{bridgedual} passes from a local tensor
inequality to divisibility in a number field.}

The two multiplicities satisfy
\[
 M=q^{\lfloor(1/2-\delta/2)\log X/b\rfloor},\qquad
 u=M/m\in\Z,\qquad u^{-1}\le q X^{-\delta/2}
\]
for large $X$. At each $w\mid p$, $p\ne q$, the
chosen tensor $T_0$ determines an integer
\[
 l_w=\left\lfloor
      \frac{e_w\big(H(T_0)-\sup_{P_w}P_w(T_0)\big)}
                     {\lambda\log p}\right\rfloor,\qquad
 I=\prod_{w\nmid q,\ w\text{ finite}}w^{l_w}.
\]
By \eqref{bridgeheight} this product is finite. For the
selected components $T_t$ and their ideals $I_t$, summing
\eqref{bridgeplace} as in Lemma~\ref{bridgecomparison} yields
\[
 \min_i\mu_{s_i}\le
  \sum_i\frac{r_{it}}{k_t}\mu_{s_i}
       \le \frac{\log\N_F I_t}{dgu k_t}+\frac{\log U_X}{R},
       \qquad \sum_i r_{it}=k_t .
\]
Under the hypotheses of Theorem~\ref{bridgebound},
all but $O(\sqrt{\log X})$ components of $\mathcal H$ contain
a dilation $s$ satisfying \eqref{bridgescalar}.
This dilation may depend on
$\theta$. As a further consequence, Section~\ref{bridgeroute}
constructs a nonsingular matrix over $\OO$ satisfying
\[
              B L_0\subseteq\Lambda_s,\qquad
              B\equiv I_R\pmod{q^m\OO}.
\]

For the averaging argument we use the estimate
\eqref{mixscalar} on the finer partition of
Proposition~\ref{mixcell}. For the sets $E$ of
Proposition~\ref{mixexception} and $Y=\log X$,
\[
 P_\theta(E,Y+r)\le b/d+O(Y/M)
\]
outside a subset of $[-\xi\log m,\xi\log m]$ of measure
$O(\sqrt Y)$.

\subsection{From a one-sided estimate to the zeros}\label{ss:outlinezeros}

\sectionopening{In this subsection, we describe the role of
the factorial identity of Section~\ref{mixfactorial} in
the proof of Theorem~\ref{target}.}

Put $D_\theta(x)=P_\theta([0,b),x)-b/d$ and
$\phi(x)=(1-|x|)_+$. Lemma~\ref{mixaverage} applies to
probability measures with prescribed support, with an exceptional
set depending on the measure. Since $\sum_{\theta\in G}W_p(\theta)=1$,
the factorial identity gives
\[
 \left| \left(k*\sum_{\theta\in G}D_\theta\right)(x)\right|
                   \ll (1+x)^2e^{-x/2}\qquad(x\ge1)
\]
for the probability density $k$ of Lemma~\ref{mixmean}.
Section~\ref{mixlocal} combines the two estimates to obtain
\[
             |(\phi*D_\theta)(Y)|
                   \ll_\delta e^{-(1/2-\delta)Y}
                        \qquad(\theta\in G).
\]

For $H=\operatorname{Gal}(K/B)$, we sum over $\theta\in H$
and use the permutation character in Section~\ref{sec:introduction}.
In the variable $z=s-1$, the two factors multiplying the
logarithmic derivative in \eqref{mixcontinuation} are
\[
       \frac{e^{bz}-1}{z},\qquad
       \left(\frac{\sinh(z/2)}{z/2}\right)^2 .
\]
Both are nonzero for $-1/2<\Re z<0$. Letting $\delta\downarrow0$
gives holomorphy of the transform there, whereas
\[
 \zeta_B(\rho)=0,\qquad \tfrac12<\Re\rho<1
 \quad\Longrightarrow\quad
 \text{a pole at }z=\rho-1 .
\]
The functional equation gives Theorem~\ref{target}.
Abelian factorization gives Corollary~\ref{heckeresult},
and a unitary norm twist over $\Q$ gives Corollary~\ref{allunitaryQ}.

\Needspace{9\baselineskip}
\part{Frobenius classes and congruence lattices}\label{part:lattices}

\section{Frobenius in regular coordinates}\label{sec:frobenius}

\sectionopening{In this section, we count the residue classes
on which a prescribed element of $G$ acts as Frobenius.
The estimate for $\Frob_v\ne\theta$ makes the contribution
of these classes negligible in Section~\ref{sec:lattice}.}

Let $p$ be unramified in $K$. Fix $v\mid p$ and a residue
embedding $y:\OO\to\overline{\F}_p$ inducing $v$. For
$a\in\OO/p\OO$ put
\[
        z_g=y(g(a)),\qquad \eta=\Frob_v,\qquad
                       z_g^p=z_{\eta g}\quad(g\in G).
\]
By Section~\ref{ss:weights}, the maps $y\circ g$ give all $d$
residue embeddings. They separate points of the product of
fields $\OO/p\OO$. On an $\eta$-orbit of length $j$ the
coordinates are $(z,z^p,\ldots,z^{p^{j-1}})$ with $z\in\F_{p^j}$.
Thus the injective coordinate map is bijective, since
\[
 \prod_{\mathcal O\in\langle\eta\rangle\backslash G}p^{|\mathcal O|}
     =p^d=|\OO/p\OO|.
\]

\begin{proposition}[Incidence of a specified element]\label{inc}
Put
\[
 N_{\eta,\theta}=
 \langle\eta^j(\theta\eta^{-1})\eta^{-j}:j\in\Z\rangle .
\]
For uniform $a\in\OO/p\OO$,
\[
 \begin{aligned}
 R_p(\eta,\theta)
   &:=\Prob(z_{\eta g}=z_{\theta g}\ \text{for all }g\in G)
     =p^{[G:N_{\eta,\theta}]-d},\\
 R_p(\theta,\theta)&=1,\qquad
 R_p(\eta,\theta)\le p^{-d/2}\quad(\eta\ne\theta).
 \end{aligned}
\]
\end{proposition}

\begin{proof}
Write $N=N_{\eta,\theta}$ and $h=\theta\eta^{-1}$.
Since Frobenius is invertible on $\overline{\F}_p$,
\[
 \begin{aligned}
 z_{\eta g}=z_{\theta g}\quad(\forall g)
 &\ \Longleftrightarrow\ z_{hg}=z_g\quad(\forall g)\\
 &\ \Longleftrightarrow\ z_{\eta^jh\eta^{-j}g}=z_g
                        \quad(\forall g,\ j\in\Z)\\
 &\ \Longleftrightarrow\ z\text{ descends to }N\backslash G .
 \end{aligned}
\]
Indeed $z_{\eta^jh\eta^{-j}g}=z_{h\eta^{-j}g}^{p^j}$,
where negative $j$ denotes inverse Frobenius.
As $\eta N\eta^{-1}=N$, left multiplication by $\eta$ permutes
$N\backslash G$. Counting on these orbits gives
\[
 R_p(\eta,\theta)=p^{-d}
   \prod_{\mathcal O\in\langle\eta\rangle\backslash(N\backslash G)}
                 p^{|\mathcal O|}
       =p^{[G:N]-d}.
\]
Now $N=1$ for $\eta=\theta$ and $[G:N]\le d/2$ otherwise.
\end{proof}

\section{The Frobenius congruence lattice}\label{sec:lattice}

\sectionopening{In this section, we use Proposition~\ref{inc}
to express the logarithmic index of a direct sum of ideals
in terms of the prime sum \eqref{prime}. The error in
\eqref{cov} is uniform in the dilations and sets used in
Section~\ref{mixmeasure}. The same lattice occurs in the
determinant estimate of Section~\ref{bridge}.}

Put $Q_m=q^{m/d}=e^{t_m}$.

\begin{lemma}[Balanced representatives]\label{labels}
There is a system $E_m$ of representatives of $\OO/\mathfrak q^m$
such that
\[
 \max_{a\in E_m,\ \sigma:K\hookrightarrow\mathbb C}
             \log(1+|\sigma(a)|)\le t_m+O_{K,q}(1).
\]
For uniform $a\in E_m$ and any integer $1\le\ell\le Q_m$,
\[
 \frac12\sum_{C\in\OO/\ell\OO}
    \left|\Prob(a\in C)-\ell^{-d}\right|\ll_{K,q}\ell/Q_m .
\]
\end{lemma}

\begin{proof}
Since $\mathfrak q=(\alpha)$ has norm $q$, the mean of
$\log|\sigma(\alpha^m)|$ over the $d$ embeddings is $t_m$.
By Dirichlet's unit theorem
\cite[Proposition~15.11 and Theorem~15.12]{Suth}, multiplication
by a unit brings the differences from this mean into a fixed
bounded fundamental domain of the logarithmic unit lattice.
Thus we can take
\[
 (\alpha_m)=\mathfrak q^m,\qquad
 |\sigma(\alpha_m)|\asymp_{K,q}Q_m\quad(\text{all }\sigma).
\]
Take the half-open fundamental parallelepiped $P$ of an integral
basis of $\OO$ in Minkowski space, with $0\in P$. Then
$\alpha_mP$ is a fundamental domain for $\mathfrak q^m$.
Thus $E_m=\OO\cap\alpha_mP$ gives $Q_m^d=q^m$ representatives
with the stated archimedean bound.

For each coset $C$ tile the space by $a+\ell P$, $a\in C$.
The tiles meeting $\partial(\alpha_mP)$ lie in a layer of
thickness $O_K(\ell)$ around the boundary. Since $\ell\le Q_m$
and the edges have length $O_{K,q}(Q_m)$, the layer has volume
$O_{K,q}(\ell Q_m^{d-1})$. Dividing by the tile volume
$\ell^d\operatorname{vol}(P)$ gives
\[
 \begin{aligned}
 |E_m\cap C|&=(Q_m/\ell)^d+O_{K,q}((Q_m/\ell)^{d-1}),\\
 \sum_C\left|\frac{|E_m\cap C|}{Q_m^d}-\ell^{-d}\right|
  &\ll_{K,q}(\ell/Q_m)^d(Q_m/\ell)^{d-1}=\ell/Q_m .
 \end{aligned}
\]
\end{proof}

Choose a surjective $\Z$-linear coordinate $\lambda:\OO\to\Z$.
Use the same triples $\mathcal E=E_m^3$ at all places. The
rank $R$ of the lattice over $\OO$ is $|\mathcal E|=q^{3m}$.
For all sufficiently large $X$, every $p\in\mathcal P_s$ satisfies
\[
 m<Xm^{-2\xi}\le p\le Xm^{2\xi}\le Q_m=q^{m/d}.
\]
Indeed $m\le X^{1/2-\delta}$, $\xi=\delta/1000$ and
$\log X=o(m)$.

For $p\in\mathcal P_s$ and $v\mid p$, let $\mathcal E_v(s)$
consist of the triples $e=(a,u,w)\in\mathcal E$ satisfying
the congruences of Proposition~\ref{inc},
\[
            g(a)^p\equiv\theta g(a)\pmod v\qquad(g\in G),
\]
and the two conditions
\begin{equation}\label{mask}
 \lambda(u)\bmod p\in\{0,\dots,m-1\},\qquad
 \lambda(w)\bmod p\ne0 .
\end{equation}
If $\Frob_v=\theta$ the first coordinate is unrestricted.
Since $\lambda$ induces a surjection $\OO/p\OO\to\F_p$, the
proportion of pairs in $(\OO/p\OO)^2$ satisfying \eqref{mask} is
$\pi_p=(m/p)(1-1/p)=md_p$. Thus the factor $m$ counts residue
classes, each defined by congruences of exponent one.

Set $\mathcal E_v(s)=\varnothing$ for $p\notin\mathcal P_s$.
At fixed $s$, abbreviate $\mathcal E_v(s)$ to $\mathcal E_v$
and put
\[
 \begin{aligned}
 \mathfrak a_e&=\prod_{\substack{p\in\mathcal P_s,\ v\mid p\\
                                  e\in\mathcal E_v}}v,
   &Z(e)&=d^{-1}\log\N\mathfrak a_e,\\
 L_0&=\OO^{\mathcal E},
   &\Lambda_s&=\bigoplus_{e\in\mathcal E}\mathfrak a_e\subset L_0 .
 \end{aligned}
\]
An empty product is $\OO$. Use the metric of
Section~\ref{ss:norms} on both lattices.

\begin{theorem}[Normalized covolume]\label{index}
Uniformly in $\theta\in G$ and in $L^\circ,s$ as in
Section~\ref{ss:weights},
\begin{equation}\label{cov}
 \frac{1}{dR}\log\frac{\operatorname{covol}(\Lambda_s)}
                            {\operatorname{covol}(L_0)}
           =\E_e Z(e)=mS_s(\theta)+O_{K,q,\delta}(X^{-1/2}).
\end{equation}
Here $e$ is uniform on $\mathcal E$. The inclusion induces
an isomorphism at every place above $q$.
\end{theorem}

\begin{proof}
By the direct sum decomposition and the normalization of $n_v$,
\[
 \begin{aligned}
 \frac{\operatorname{covol}(\Lambda_s)}
      {\operatorname{covol}(L_0)}
   &=[L_0:\Lambda_s]=\prod_e\N\mathfrak a_e,\\
 \E_e Z(e)
   &=\sum_{p\in\mathcal P_s}\log p\sum_{v\mid p}
                       n_v\frac{|\mathcal E_v|}{R}.
 \end{aligned}
\]
Apply Lemma~\ref{labels} with $\ell=p$. For the three independent
coordinates the total variation distance from the uniform law
is at most the sum of the three individual distances. Thus
Proposition~\ref{inc} gives
\[
 \frac{|\mathcal E_v|}{R}
    =md_p R_p(\Frob_v,\theta)+O_{K,q}(p/Q_m)
                  \qquad(p\in\mathcal P_s).
\]
By \eqref{prime} the terms with $\Frob_v=\theta$ contribute
$mS_s(\theta)$ to the main sum. When $\Frob_v\ne\theta$ we
have $d\ge2$ and $md_p R_p(\Frob_v,\theta)\le m/p^2$.
Since $\sum_{v\mid p}n_v=1$, summing over integers gives
\[
 \begin{aligned}
 \big|\E_e Z(e)-mS_s(\theta)\big|
 &\ll_{K,q} \frac1{Q_m}\sum_{p\le Xm^{2\xi}}p\log p
        +m\sum_{n\ge Xm^{-2\xi}}\frac{\log n}{n^2}\\
 &\ll_{K,q}\left(\frac{X^2m^{4\xi}}{Q_m}
           +\frac{m^{1+2\xi}}{X}\right)\log X
 \ll_{K,q,\delta}X^{-1/2}.
 \end{aligned}
\]
Indeed $\log Q_m/\log X\to\infty$ and
\[
 \frac{m^{1+2\xi}}X
 \le X^{-1/2-\delta+(1-2\delta)\xi}\le X^{-1/2-\delta/2}.
\]
Finally $q\notin\mathcal P_s$, so
$(\Lambda_s)_v=(L_0)_v$ for every $v\mid q$.
\end{proof}

Distinct triples remain distinct modulo $\mathfrak q^m$ even
when they agree modulo $\mathfrak q$. The coefficient lattice
retains its full rank on reduction at $\mathfrak q$.

\Needspace{9\baselineskip}
\part{Local polynomial estimates and simultaneous comparison}\label{part:local}

\section{Powers of an ideal and local polynomial decompositions}
\label{atomsec}

\sectionopening{In this section, we derive the simultaneous
polynomial decompositions used in Section~\ref{atomphase}.
We decompose the integral Frobenius error along dilated lines.
An ordinary ideal power then expresses the multiplicity, with
all factors of each product occurring at a common point.}

We use the affine decompositions of \cite[\S\S5,7,10]{E}.
The lemma on cells and the compactness argument adapt
\cite[Lemma 10.2 and the proof of Theorem 10.1]{E}.
We separate the estimate for each polynomial decomposition
from the algebraic argument. With a fixed gap on the whole
compact set, ideal multiplication gives the additive lower
bound for orders even when both points are zero. This
dispenses with the estimate for normalized suprema at
prescribed orders in that paper.

\subsection{Affine forms and the fixed gap}
\label{atomops}

\sectionopening{In this subsection, we define the integral
used in Section~\ref{powmasksec} and the ideals associated
with a fixed gap $G>0$.}

Let $F$ be a number field and $w\mid p$ a finite place
unramified over $\Q_p$. Write
\[
 R_w=F\cap\mathcal O_{F_w},\qquad
 \mathfrak m_w=pR_w,\qquad k=R_w/pR_w
\]
for the local ring, its maximal ideal and its finite residue
field. Fix a real gap $G>0$ and an integer $1\le m<p$.
Let $O$ be the origin of the real plane and $P$ a point
of the dual plane.

\begin{definition}[Occurrences and finite calculations]\label{atomcalculation}
The \emph{central index} $e$ at $O$ ranges over a nonempty
finite set $E$. The other original indices form a finite
list of functions of $e$, each with a specified point of the
plane.
Let $\chi_u(e)$ be the tuple of all original indices at $u$,
including $e$ when $u=O$. An empty tuple is constant.
An \emph{original function} is an element of $R_w^E$.
It is determined at $u$ if it factors through $\chi_u$.

A \emph{system} consists of these indices, finitely many
independent indeterminates $Y_1,\ldots,Y_l$ with assigned
pairs, and a finite list of \emph{occurrences}
\[
    (z;u,b),\qquad
    z\in R_w^E[Y_1,\ldots,Y_l],\qquad
    (u,b)\in\R^2\times\R .
\]
An occurrence assigns $z$ the affine form $P\mapsto u\cdot P+b$.
Each indeterminate occurs implicitly at its assigned pair.
Repeated occurrences are allowed. Polynomial identities hold
coefficientwise for each $e\in E$.

A \emph{representation at depth $g$} of $z$, for $g$ continuous
and piecewise affine on a finite subdivision, consists of
finitely many identities and a pointwise bound
\[
 z=\sum_j z_{ij}\quad(\text{each }i),\qquad
 g\le\max_i\min_j K_{ij}.
\]
Here $K_{ij}$ is the maximum of the forms of a finite nonempty
list of occurrences of $z_{ij}$. The families of identities
and of summands in each identity are nonempty.

A \emph{calculation} starts from a given system and applies
the following rules finitely many times, retaining all earlier
data.
\begin{enumerate}
\item[\textup{(O1)}] From $(z;u,b)$ adjoin $(z;u,b')$ for
$b'\le b$, including a second occurrence when $b'=b$.
\item[\textup{(O2)}] For a fixed polynomial take any finite
convex combination of its pairs.
\item[\textup{(O3)}] At a common pair adjoin any finite
$R_w$-linear combination of the polynomials occurring there.
\item[\textup{(O4)}] From $(x;u,b)$ and $(y;u,b')$ adjoin
$(xy;u,b+b')$.
\item[\textup{(O5)}] If an original function $x$ is determined
at $u$, adjoin $(x;u,0)$. In particular, every original
function occurs at $(O,0)$ and every constant in $R_w$
occurs at $(u,0)$ for every $u$, even at a point with no index.
\item[\textup{(O6)}] The zero polynomial occurs at every pair.
\item[\textup{(O7)}] Given a representation of a current
polynomial $z$ at depth $g$, take $f_0,\ldots,f_s$, $s\ge0$,
each a finite maximum of affine forms, satisfying
\[
 f=\min_{0\le i\le s}f_i,\qquad
 f_0(0)<g(0),\qquad f_0(0)<f_i(0)\quad(i>0).
\]
For $i>0$ require a unique maximizing piece of $f_i$ at zero.
Adjoin independent indeterminates $z_1,\ldots,z_s$ and set
$z_0=z-\sum_{i=1}^s z_i$. Give each $z_i$, $0\le i\le s$,
the occurrences prescribed by the pieces of $f_i$.
For $i>0$ the maximizing piece at zero specifies the pair
of the indeterminate and its occurrence is implicit.
We call this operation a \emph{polynomial decomposition}.
\end{enumerate}
\end{definition}

In a fixed system, $z$ \emph{occurs} at $(u,b)$ if the
occurrence is given or follows by \textup{(O1)}--\textup{(O6)}.
Each use of \textup{(O7)} extends the system, even for $s=0$.
The polynomial $z$ may involve any of the preceding
indeterminates. In Sections~\ref{powmasksec} and~\ref{polsec}
we also use Definition~\ref{atomcalculation} with a coefficient
field in place of $R_w$.

For a nonempty finite list $(z;u_i,b_i)$ put
$\Psi(P)=\max_i(u_i\cdot P+b_i)$. The pairs obtained from this
list by \textup{(O1)} and \textup{(O2)} satisfy
\[
 u\cdot P+b\le\Psi(P)\ \ (\forall P)
 \quad\Longleftrightarrow\quad
 (u,b)\in\operatorname{conv}\{(u_i,b_i)\}_i
                  +\{O\}\times\R_{\le0}.
\]
Indeed, a strictly separating linear form would have
nonnegative last coordinate. A small perturbation makes
it positive, and normalization to $(P,1)$ contradicts the
inequality at $P$. The reverse implication follows by
convexity. Thus an affine piece omitted from the maximum
as redundant remains available.

For two representations of $z$ at depths $g,g'$, taking both
lists gives depth $\max(g,g')$. For $z,z'$ at depths $g,g'$,
use every pair of identities, one for each summand, since
\[
 \max_{i,i'}\min\{\min_j K_{ij},\min_{j'}K'_{i'j'}\}
                    \ge\min(g,g').
\]
This gives a representation of $z+z'$ at depth $\min(g,g')$.

The integral for \textup{(O7)} is
\begin{equation}\label{atomcharge}
    \int (f-g)_+\,d\Lambda,\qquad
    d\Lambda(r\theta)=\tfrac12\,d\theta\,dr/r^2,\qquad r>0,
\end{equation}
where $d\theta$ denotes arc length. The total integral is
the sum over the decompositions in a calculation. Rules
\textup{(O1)}--\textup{(O6)} contribute zero. For $s=0$ and
$f_0\equiv a$ we may adjoin $(z;O,a)$ with zero integral
if $g>a$ everywhere. We use only finite integrals in this section.

The algebraic constructions below use only
Definition~\ref{atomcalculation} and \eqref{atomcharge}.
We record their relation to Section~\ref{powmasksec}.
Suppose the functionals of Definition~\ref{powgeom} are given
over $F$. Fix $t>0$ and take $Q$ to be $H$ or a local
functional $P_w$ at scale $\lambda>0$ for $H$. The normalized
supremum of a system $\mathcal C$ is
\[
 p_Q(\mathcal C)=\sup_{N\ge1,T}\frac{Q(T)+S(T)}N ,
\]
where $T$ ranges over its nonzero homogeneous components on
$N$ copies, with weight $S(T)$ as in Section~\ref{powmasksec}.
Lemma~\ref{powrules} gives invariance under
\textup{(O1)}--\textup{(O6)}.

For \textup{(O7)} write $\mathcal C'$ for the enlarged system
and $\mathcal C_d$ for the new decomposition alone, with
$z$ replaced by zero and the unit as initial tensor. Put
\[
 p_0=p_Q(\mathcal C),\qquad p_1=p_Q(\mathcal C'),\qquad
 p_d=p_Q(\mathcal C_d).
\]
For $p_0$ finite, Theorem~\ref{powmask} and $\nu_t\le\Lambda$
from \eqref{powabel} and its proof give
\[
      0\le p_1-p_0-p_d
        \le\int(f-g)_+\,d\nu_t\le\int(f-g)_+\,d\Lambda.
\]
For $s=0$ we have $p_d=0$ by \eqref{powdummy}.
The system $\mathcal C$ retains all earlier occurrences and
decompositions. For lists on the same original functions,
\eqref{powenv} gives the corresponding upper bound in terms
of the envelopes. Successive decompositions involving earlier
indeterminates use Theorem~\ref{powmask} one at a time.

For $l(P)=u\cdot P$, $u\ne0$, the image measure off zero is
\[
 d(l_*\Lambda)(s)
 =\frac{ds}{s^2}\int_{s(u\cdot\theta)>0}
                     \frac{|u\cdot\theta|}{2}\,d\theta
 =|u|\,\frac{ds}{s^2}.
\]
Indeed, substitute $s=r(u\cdot\theta)$ on the corresponding
semicircle.

\begin{lemma}[Strict cells]\label{atomcells}
Let $L_i(P)=u_i\cdot P-b_i$ define finitely many lines,
$u_i\ne0$, $b_i\ne0$. Index the strict cells, including
the empty ones, by
\[
  C_\sigma=\{P:\sigma_i L_i(P)>0\ \text{for all }i\},
                     \qquad \sigma_i\in\{-1,1\}.
\]
For any $H_0>0$ and any polynomial $x$ occurring at $(O,0)$,
there is a decomposition $x=\sum_\sigma x_\sigma$ with
arbitrarily small total integral. The maxima $K_\sigma$
of the assigned forms for $x_\sigma$ satisfy
\[
       K_\sigma\ge0,\qquad K_\sigma\ge H_0+1
                                      \quad\text{off }C_\sigma.
\]
\end{lemma}
\begin{proof}
An empty list of lines requires only $x$ itself. Otherwise,
let $0\in C_{\sigma^0}$ and choose $H_0+1<A_{\sigma i}<H_0+2$.
Set
\[
 \begin{aligned}
 F_\sigma&=\max_i(A_{\sigma i}-M_0\sigma_i L_i),\\
 f_{\sigma^0}&=F_{\sigma^0},\qquad
 f_\sigma=\max(0,F_\sigma)\quad(\sigma\ne\sigma^0).
 \end{aligned}
\]
For $M_0$ large, $f_{\sigma^0}(0)<0<f_\sigma(0)$ for all
$\sigma\ne\sigma^0$. Choose the constants so that each of
the latter maxima at zero is attained by a unique piece.

Apply \textup{(O7)} of Definition~\ref{atomcalculation} to
$x$ at depth zero with these functions. For
$\sigma\ne\sigma^0$, domination by $f_\sigma$ gives an
occurrence at $(O,0)$ even if the zero form is redundant.
The identity $x_{\sigma^0}=x-\sum_{\sigma\ne\sigma^0}x_\sigma$
gives the same occurrence for $x_{\sigma^0}$ by \textup{(O3)}.
Thus $K_\sigma=\max(0,F_\sigma)$ is available, and
\[
 P\notin C_\sigma\ \Longrightarrow\,
 \sigma_i L_i(P)\le0\ \text{for some }i
 \ \Longrightarrow\ K_\sigma(P)\ge H_0+1 .
\]

For each $P$ choose signs with $\sigma_iL_i(P)=|L_i(P)|$,
allowing either sign at equality. Then
\[
     \big(\min_\rho f_\rho(P)\big)_+
       \le \big(f_\sigma(P)\big)_+
       \le \sum_i(H_0+2-M_0|L_i(P)|)_+ .
\]
If $M_0>2(H_0+2)/\min_i|b_i|$, then
$M_0|s-b_i|<H_0+2$ implies $|s|\ge |b_i|/2$.
The projection formula gives
\[
 \int (H_0+2-M_0|L_i|)_+\,d\Lambda
 \le \frac{4|u_i|}{b_i^2}
       \int_{\R}(H_0+2-M_0|s-b_i|)_+\,ds
 =\frac{4|u_i|(H_0+2)^2}{M_0 b_i^2}.
\]
The sum tends to zero as $M_0\to\infty$. For any prescribed
error we fix one finite $M_0$. The bound by \eqref{atomcharge}
is uniform in $t$ for this choice and requires no prior bound
on the slopes.
\end{proof}

For the ideal calculations let $A=R_w^E[Y_1,\ldots,Y_l]$,
using as variables only the independent indeterminates of the
strict cell decompositions. The given system may contain other
indeterminates used in representations. Each $Y_i$ occurs at
$(O,0)$ by Lemma~\ref{atomcells}, as does every coefficient
by \textup{(O5)}. Hence every element of $A$ occurs there by
\textup{(O3)} and \textup{(O4)}, including $p^{-1}z$ for $z\in pA$.

For $c>0$ and $1\le j\le m$ put
\begin{align}
 I_c&=\{z\in A:\text{$z$ occurs at $(O,b)$ for some $b>c$}\},
                  \nonumber\\
 J&=\{x\in A:x^p\in I_{pG}+pA\},\qquad
 F_j=I_G+pA+J^j .\label{atomfiltration}
\end{align}
In $I_c$ we use \textup{(O1)}--\textup{(O6)} in the current
system. Any finite list of the resulting occurrences is
available simultaneously. Indeed, perform the finite
calculations successively, retaining each occurrence at all later
steps. Lemma~\ref{powrules} applies inductively to this list.
Rule \textup{(O7)} extends the calculation even when its
integral is zero.

The set $I_c$ is an ideal. Occurrences of $x,y$ at
$(O,b),(O,b')$ with $b,b'>c$ give $x+y$ at
$(O,\min(b,b'))$ and $ax$ at $(O,b)$ for every $a\in A$.
Moreover
\[
 J=\varphi^{-1}\big((I_{pG}+pA)/pA\big),\qquad
 \varphi:A\longrightarrow A/pA,\quad x\longmapsto\bar x^p .
\]
Since $\varphi$ is reduction followed by Frobenius,
$J$ is also an ideal.

Put $F_0=A$. Then
\[
 F_m\subseteq\cdots\subseteq F_1\subseteq F_0,\qquad
 F_iF_j\subseteq F_{\min(i+j,m)}
                 \quad(0\le i,j\le m).
\]
Indeed, for $i,j>0$,
\[
 F_iF_j\subseteq I_G+pA+J^{i+j}
        \subseteq I_G+pA+J^{\min(i+j,m)}.
\]
For $ij=0$ use the ideal property. Every extension embeds
the old polynomial ring in the new one and retains all
occurrences, so all previous memberships persist. We now
consider the individual summands of a decomposition.

\subsection{Decomposition of the Frobenius error along dilated lines}\label{ss:decomposition-of-the-frobenius-error-along-dilated-lines}

\sectionopening{In this subsection, we prove that the ideals
of Section~\ref{atomops} are stable under projection to affine
half-planes after an extension with arbitrarily small
additional integral.}

\begin{lemma}\label{atomlift}
Suppose $x,z\in A$ satisfy $x^p\equiv z\bmod pA$, and let
$g$ be the depth of a representation of $z$. Decompose
$x=\sum_\sigma x_\sigma$ as in Lemma~\ref{atomcells},
with $H_0\ge G$. After an extension with arbitrarily small
additional integral we have, simultaneously for all cells,
\[
          \inf_{P\in C_\sigma}g(pP)>pG
                      \quad\Longrightarrow\quad x_\sigma\in J .
\]
In particular, if $x\in J$, one may arrange that
$x_\sigma\in J$ for every $\sigma$.
\end{lemma}
\begin{proof}
By the binomial congruence,
\[
 \sum_\sigma x_\sigma^p\equiv x^p\equiv z\pmod{pA},
 \qquad r=p^{-1}\Big(\sum_\sigma x_\sigma^p-z\Big)\in A .
\]
Decompose $r=\sum_\rho r_\rho$ along the lines defining
$pC_\rho$, with parameter $pG$. Denote the corresponding
maxima by $K^r_\rho$. Put
\[
 z_\sigma=x_\sigma^p-p r_\sigma
          =z-\sum_{\rho\ne\sigma}(x_\rho^p-p r_\rho).
\]
Rules \textup{(O3)} and \textup{(O4)} of
Definition~\ref{atomcalculation} give
\[
 (x_\rho;u,b)\ \Longrightarrow\ (x_\rho^p;u,pb),\qquad
 (r_\rho;u,b)\ \Longrightarrow\ (p r_\rho;u,b).
\]
The $p$ factors use the same point and contribute no
additional integral. For $P\notin pC_\rho$ the respective
maxima for $x_\rho^p,p r_\rho$ satisfy
\[
 pK_\rho(P/p)\ge p(H_0+1),\qquad K^r_\rho(P)\ge pG+1 .
\]
Write $b_*=\min\{p(H_0+1),pG+1\}$. Off $pC_\sigma$ the
first expression for $z_\sigma$ gives depth at least $b_*$.
On $pC_\sigma$ we have $P\notin pC_\rho$ for
$\rho\ne\sigma$, so the second expression gives depth
at least $\min\{g(P),b_*\}$. Combining the representations
gives a uniform lower bound
\[
             b_\sigma=\min\{b_*,\inf_{Q\in C_\sigma}g(pQ)\}.
\]
For an empty cell the first expression alone gives $b_*$.
If $b_\sigma>pG$, adjoin a constant form of height
$a_\sigma$ with $pG<a_\sigma<b_\sigma$. Its integral is
zero, and
\[
 z_\sigma\in I_{pG},\qquad x_\sigma^p=z_\sigma+p r_\sigma
                   \quad\Longrightarrow\quad x_\sigma\in J .
\]
For $x\in J$ choose $z\in I_{pG}$ in the defining
congruence and take its constant form of height $>pG$.
\end{proof}

We shall need projection of products without assuming
multiplicativity of the projection. In each decomposition
use the nonnegative maxima of Lemma~\ref{atomcells} with
$H_0\ge G$. For a nonempty set $S$ of cells,
$\sum_{\sigma\in S}x_\sigma$ has a representation at depth
\[
 \min_{\sigma\in S} K_\sigma(P)\ge G+1
           \qquad\Big(P\notin\bigcup_{\sigma\in S}C_\sigma\Big).
\]
In particular the sum on either side of a line has depth
at least $G+1$ off the corresponding open half-plane.

\begin{lemma}[Stability under projection]\label{atomproj}
Let $x\in F_j$ and $x=x_-+x_+$ in $A$, where $x_\pm$ have
the preceding depth bounds off the open half-planes
$\{\pm(l(P)-b)>0\}$, $b\ne0$. After an extension with
arbitrarily small additional integral we have $x_-,x_+\in F_j$.
The same conclusion holds for every component of a finite
decomposition in $A$ into cells with these bounds.
\end{lemma}
\begin{proof}
We first prove uniqueness modulo $I_G$. For disjoint
cells $C$ and summands $y_C\in A$ assume
\[
 y=\sum_C y_C\in I_G,\qquad
 y_C\text{ has depth at least }G+\varepsilon_0\text{ off }C
                   \quad(\varepsilon_0>0).
\]
Here and below we take a common $\varepsilon_0$ for a finite list.
Choose $(O,b_*)$ for $y$ with $b_*>G$. On $C$ use
$y_C=y-\sum_{D\ne C}y_D$, and off $C$ use the given
representation. The combined depth is at least
$\min(b_*,G+\varepsilon_0)>G$. A constant form strictly between
$G$ and this minimum puts $y_C$ in $I_G$ with zero
additional integral and no new indeterminate. In particular
this holds for the two half-planes. Taking differences of
decompositions gives linearity modulo $I_G$.

For $j=0$ the assertion follows from $F_0=A$. For $j>0$
fix an expression
\[
              x=h+p a+\sum_{\nu=1}^n
                        \prod_{i=1}^j y_{\nu i},
        \qquad h\in I_G,\quad a\in A,\quad y_{\nu i}\in J .
\]
Decompose $a=a_-+a_+$ along $l(P)=b$. Write
$l(P)=u\cdot P$ and choose $T$ large and $\eta>0$ small.
For each factor subdivide $[-T,T]$ into intervals of
length at most $\eta$ with all endpoints nonzero, and
adjoin the two exterior rays. Decompose along the lines
at these endpoints with $H_0=G+2$. By Lemma~\ref{atomlift}
all components may be taken in $J$.

For an empty sign cell the depth is at least $H_0+1$
everywhere, so the constant form at $G+1$ puts its
component in $I_G$ with zero additional integral.
For each factor the sum of the two ray components
has a representation of depth $g$ with
\[
 g\ge0,\qquad g\ge G+2\ \text{on }|l|\le T .
\]
Adjoin the constant form at $G+1$. Its integral is bounded by
\[
 \int (G+1-g)_+\,d\Lambda
 \le (G+1)|u|\int_{|s|>T}\frac{ds}{s^2}
 =\frac{2(G+1)|u|}{T}.
\]
Thus each factor is congruent modulo $I_G$ to the sum of
its bounded interval components. The ideal property allows
these substitutions in the products.

Expand the remaining products. For one term let
$D_1,\ldots,D_j$ be the closed intervals of its factors
and write
\[
 K_i(P_i)=\max_\alpha(u_{i\alpha}\cdot P_i+b_{i\alpha})
\]
for their respective maxima, each including the zero form.
Interpolation at a common point $u_*$ followed by multiplication
gives the maximum
\[
 \Psi(P)=\max_{\lambda,u_*}
       \left(u_*\cdot P+\sum_{i,\alpha}
                     \lambda_{i\alpha}b_{i\alpha}\right)
\]
subject, for $1\le i\le j$, to
\[
 \lambda_{i\alpha}\ge0,\qquad
 \sum_\alpha\lambda_{i\alpha}=1,\qquad
 \sum_\alpha\lambda_{i\alpha}u_{i\alpha}=u_* .
\]
The polytope is bounded and feasible at $u_*=O$.
Its finitely many vertices give occurrences independent
of $P$. For the dual add
$\sum_i P_i\cdot(\sum_\alpha\lambda_{i\alpha}u_{i\alpha}-u_*)$
to the objective, obtaining
\[
 u_*\cdot\Big(P-\sum_i P_i\Big)
   +\sum_{i,\alpha}\lambda_{i\alpha}
                 (u_{i\alpha}\cdot P_i+b_{i\alpha}).
\]
The supremum over unrestricted $u_*$ is finite only if
$\sum_i P_i=P$. Maximization over each simplex gives
$K_i(P_i)$. Finite linear programming duality therefore
gives the infimal convolution
\[
 \Psi(P)=\min_{\sum_iP_i=P}\sum_i K_i(P_i)\ge0 .
\]
If $l(P)\notin\sum_iD_i$, then for each such decomposition
some $l(P_i)\notin D_i$. Since the other terms are
nonnegative, $\Psi(P)\ge G+2$.

Group \emph{all} terms for which $b\in\sum_i D_i$ into
one sum. Since $\sum_i |D_i|\le j\eta$, its depth $g$
satisfies
\[
             g\ge0,\qquad g\ge G+2\ \text{on }|l-b|>j\eta .
\]
For $2j\eta<|b|$, the interval $|s-b|\le j\eta$ has
length $2j\eta$ and $|s|\ge |b|/2$ there. Adjoining
the constant form at $G+1$ to this single sum gives
\[
 \int(G+1-g)_+\,d\Lambda
 \le(G+1)|u|\int_{|s-b|\le j\eta}\frac{ds}{s^2}
 \le \frac{8(G+1)|u|j\eta}{b^2} .
\]
This bound is independent of the number of products.
The interval and both exterior rays exclude the origin,
so $g(0)>G+1$ in both applications of the constant form.

Each remaining product lies in $J^j$. Its interval sum
lies entirely in $(-\infty,b)$ or $(b,\infty)$, giving
the required depth off the corresponding half-plane.
Denote the two sums of products by $Y_-,Y_+$. Then
\[
 x\equiv (p a_-+Y_-)+(p a_++Y_+)\pmod{I_G},
 \qquad p a_\pm+Y_\pm\in F_j .
\]
By uniqueness $x_\pm\equiv p a_\pm+Y_\pm\bmod I_G$,
whence $x_\pm\in F_j$.

The number $nj$ of factors is fixed before $T$.
First make $2nj(G+1)|u|/T$ small, then choose $\eta$
with $2j\eta<|b|$ to make the single interval integral
small. Finally make the finitely many integrals for
the decompositions of $a$, the factors and their
Frobenius errors sufficiently small.

For several lines, group the summands by the first sign,
then by the first two signs, and continue. At each step
both partial sums have the required depth off their
respective half-planes. Only the bounds off the cells
of the given components enter, so the argument applies
also to linear combinations of decompositions on the
same cells.
\end{proof}

\subsection{Simultaneous decomposition on finitely many cells}
\label{finitevthree}
Fix $G>0$, $1\le m<p$ and the unramified local data of
Section~\ref{atomops}. The required identity for $1\le j\le m$ is
\begin{equation}\label{atomdec}
 x=b+p a+\sum_{\nu=1}^n\prod_{i=1}^j y_{\nu i},
 \qquad y_{\nu i}^p\equiv z_{\nu i}\bmod pA,\quad
                 z_{\nu i}\in I_{pG}.
\end{equation}
Here $a,b,y_{\nu i},z_{\nu i}\in A$ and $b$ must have depth
uniformly greater than $G$ on the prescribed strip. We first
treat a fixed finite collection of expressions. This will also
isolate the finite part of the compact-space proof below.

There are two kinds of initial data for an integral function
$u$ of the central index. All the representations refer to
the system before the new decompositions.
\begin{enumerate}
\item[(I)] The function $u$ itself is represented at depth $g$.
For example, if the vertices of $U$ determine $u$, we may use
$g=h_U$ by \textup{(O5)}.
\item[(II)] We have $u^p\equiv z\bmod pR_w^E$, with $z$
represented at depth $g$. The inverse of Frobenius on the
finite field $k$ supplies the residue of $u$ coordinatewise.
Different lifts agree modulo $pA$.
\end{enumerate}
In either case $g$ is a finite maximum or minimum, iterated
finitely often, of real affine forms on the ordinary plane.

\begin{lemma}[Finite cell decomposition]\label{vthreecells}
Fix a finite arrangement as in Lemma~\ref{atomcells}, with
no line through $O$. List finitely many expressions in
$R_w^E$, ring operations and formal pairs of maps $\pi_\pm$
at lines of the arrangement. Include their subexpressions
and both images of every argument used at a cut. Specify
finitely many initial data \textup{(I)}, \textup{(II)}.
For each $\epsilon>0$ the following simultaneous choices
can be made with total additional integral $<\epsilon$.

Evaluate the expressions over $R_w$, using Lemma~\ref{atomcells}
with $H_0=G+2$ at each cut. Use one decomposition $u=\pi_-u+\pi_+u$
for both maps on the same argument, without assuming linearity.
For the full arrangement of lines apply the lemma
with $H_0=G+2$ to each listed polynomial $u$ and then to each
product of two components,
\[
 u=\sum_C u_C,\qquad u_C v_{C'}=\sum_B(u_C v_{C'})_B.
\]
The components $(uv)_B$ of a listed product $uv$ are obtained
separately. All polynomials lie in $A$.

After an extension of arbitrarily small additional integral,
the following hold simultaneously.
\begin{enumerate}
\item[\textup{(i)}] For $1\le i\le m$ and coefficients
$c_\nu$ in a fixed set of representatives of $k$,
\[
 \begin{aligned}
 \sum_\nu c_\nu u_\nu\in F_i
 &\ \Longrightarrow\ \sum_\nu c_\nu(u_\nu)_C\in F_i
                      &&\text{for all }C,\\
 u_Cv_{C'}\in F_i
 &\ \Longrightarrow\ (u_Cv_{C'})_B\in F_i
                      &&\text{for all }B .
 \end{aligned}
\]
\item[\textup{(ii)}] For a listed image or product,
\[
 \begin{aligned}
 (\pi_\pm u)_C&\equiv
 \begin{cases}
 u_C &\text{on the chosen side},\\
 0 &\text{on the opposite side}
 \end{cases}
 &&\pmod {I_G},\\
 (uv)_B&\equiv\sum_{C,C'}(u_Cv_{C'})_B &&\pmod {I_G}.
 \end{aligned}
\]
\item[\textup{(iii)}] For the two initial conditions, respectively,
\[
 \inf_C g>G\ \Longrightarrow\ u_C\in I_G,\qquad
 \inf_{P\in C}g(pP)>pG\ \Longrightarrow\ u_C\in J .
\]
Also $1_C\in I_G$ if a cut separates $C$ from $O$.
For $C=\varnothing$ every $u_C$ belongs to $I_G$.
\item[\textup{(iv)}] For ordinary Minkowski addition,
\[
             B\cap(C+C')=\varnothing
              \ \Longrightarrow\ (u_Cv_{C'})_B\in I_G .
\]
\end{enumerate}
\end{lemma}
\begin{proof}
Start with the indicated applications of Lemma~\ref{atomcells}.
In the two decompositions of a product the difference between
the assigned components will be controlled in $I_G$. We need
no multiplicativity of the choices themselves.

For \textup{(i)} apply Lemma~\ref{atomproj} to
$\sum_\nu c_\nu u_\nu=\sum_C\sum_\nu c_\nu(u_\nu)_C$
and to the decomposition of $u_Cv_{C'}$. Each component
has depth at least $G+1$ off its cell.

For \textup{(ii)} put $v=\pi_+u$. On $C$ use
\[
 \begin{cases}
 v_C-u_C=-\pi_-u-\displaystyle\sum_{C'\ne C}(v_{C'}-u_{C'})
      & (C\text{ positive}),\\[3pt]
 v_C=v-\displaystyle\sum_{C'\ne C}v_{C'}
      & (C\text{ negative}).
 \end{cases}
\]
The right sides have depth uniformly above $G$ on $C$,
the left sides off $C$. Adjoining a constant form gives
the first congruence, and the signs are interchangeable.
For the second apply uniqueness for disjoint cells to
\[
 d_B=(uv)_B-\sum_{C,C'}(u_Cv_{C'})_B,\qquad
       \sum_B d_B=0 .
\]
Indeed $d_B$ has depth uniformly above $G$ off $B$.

In \textup{(iii)} the identity $u_C=u-\sum_{C'\ne C}u_{C'}$
gives depth at least $\min\{\inf_C g,G+1\}$ on $C$ in the
first case. The second follows from Lemma~\ref{atomlift}.
If $C\subseteq\{l>b\}$ with $b>0$, take $M_0 b>G$.
For $l(P)=u\cdot P$, rule \textup{(O5)} gives
$(1;M_0u,0)$, of value $M_0l(P)>G$ on $C$.
For an empty cell the estimate off the cell
holds everywhere. We retain all such components in the exact
identities, also for subdivisions of a scalar coordinate.

For \textup{(iv)} let $K_C^u,K_{C'}^v$ be the nonnegative maxima
for the two factors. If $P\in B$ and $B\cap(C+C')=\varnothing$,
then
\[
 \begin{aligned}
 P_1+P_2=P&\ \Longrightarrow\ P_1\notin C\ \text{or}\ P_2\notin C',\\
 \min_{P_1+P_2=P}\bigl(K_C^u(P_1)+K_{C'}^v(P_2)\bigr)&\ge G+2 .
 \end{aligned}
\]
By the infimal convolution in Lemma~\ref{atomproj}, use this
bound on $B$ in
\[
 (u_Cv_{C'})_B=u_Cv_{C'}-\sum_{B'\ne B}(u_Cv_{C'})_{B'}
\]
and the left side off $B$.

First impose \textup{(ii)}--\textup{(iv)}. Whenever an implication
in \textup{(i)} fails, apply the projection lemma. Each extension
puts one more polynomial in the required ideal and preserves
all previous inclusions. The polynomials and cells
are fixed and $k$ is finite. Hence only finitely many extensions
are needed, even if new variables occur. Including
the initial decompositions, take the integral of the $r$th
addition or extension $<\epsilon 2^{-r-1}$, starting at $r=1$.
More explicitly, in \textup{(i)} it is enough to index sums
by the finite list of expressions, with one coefficient per
expression. A repeated coefficient sum may be reduced modulo
$p$ both before and after taking components. For each of the
finitely many implications, a repair makes its conclusion
permanent. Thus new ideal memberships can activate previously
vacuous implications, but a repaired one never needs a
second repair.
\end{proof}

\begin{lemma}[Multiplicity one on a strip]\label{vthreesplit}
Let $0<u<v$, $I=[u,v]$, and let $x\in R_w^E$ occur at $(O,0)$.
Suppose $x^p\equiv x\bmod pR_w^E$ and a representation of $x$
has depth $g$ with
\[
             \inf_{s(P)\in I}g(pP)>pG .
\]
Then \eqref{atomdec} holds with $j=1$ and $g_b$ uniformly
greater than $G$ on $s(P)\in I$, at arbitrarily small total integral.
\end{lemma}
\begin{proof}
Use $s-u,s-v$ as the two defining forms, $H_0=G+2$ and
integral $<\epsilon/2$ in Lemma~\ref{atomcells}. Of the four
strict cells, $C_{+-}$ is $u<s<v$, $C_{-+}$ is empty, and
the other two lie strictly outside the closed strip. Thus
\[
 x=x_{+-}+b,\qquad b=x_{++}+x_{--}+x_{-+},\qquad
 g_b\ge\min_{\rho\ne(+,-)}K_\rho\ge G+3
                   \quad(u\le s\le v).
\]
The inequalities include the two boundary lines. Apply
Lemma~\ref{atomlift} to the same decomposition with $z=x$
and additional integral $<\epsilon/2$. The strict uniform
hypothesis on $C_{+-}$ gives $x_{+-}\in J$. By the definition
of $J$, take $y_{11}=x_{+-}$, $n=1$ and $a=0$.
\end{proof}

\subsection{A finite calculation with polyhedra}
\label{directcells}

\sectionopening{We prove the strip criterion used for the
integral functions in Section~\ref{finiteapplication}. The
only component properties needed here are those of
Lemma~\ref{vthreecells}.}

Consider expressions over $k^E$ formed by ring operations
and pairs of $k$-linear maps $L_-,L_+$ indexed by oriented
affine cuts $\lambda(P)=b$. Use the same pair at every
occurrence of the cut, with $L_-+L_+=\operatorname{id}$.
We allow all equations obtained by finitely many applications
of these identities, linearity and the commutative
$k$-algebra identities with the given map from $k^E$.
In particular an equality of functions on $E$ may be used
before applying the maps.

For an expression $x$ and $1\le i\le m$, the notation
$\mathcal D_i(x)\subseteq B$ means that the order can be
less than $i$ only in $B$. Here $B$ is a finite union of
closed polyhedra, possibly unbounded. The following rules
for bounds do not presuppose spectra.
\begin{enumerate}
\item The plane is a bound at every level, with
\[
 \mathcal D_i(0)\subseteq\varnothing,\qquad
              \mathcal D_i(c)\subseteq\{O\}\quad(c\in k).
\]
A bound at level $i$ applies at every level $1\le j\le i$.
We may enlarge bounds, intersect bounds for the same
expression and substitute equal expressions.

\item For data \textup{(I)} and \textup{(II)} of
Section~\ref{finitevthree}, with $u=x$, use respectively
\[
 \mathcal D_m(\bar x)\subseteq\{g\le G\},\qquad
 \mathcal D_1(\bar x)\subseteq\{P:g(pP)\le pG\}.
\]

\item Given bounds $B_i(x),B_i(y)$ and the closed sides
$C_\pm$ of a cut, use
\[
 \begin{aligned}
 \mathcal D_i(x+y)&\subseteq B_i(x)\cup B_i(y),\\
 \mathcal D_i(cx)&\subseteq B_i(x)\qquad(c\in k),\\
 \mathcal D_i(L_\pm x)&\subseteq B_i(x)\cap C_\pm .
 \end{aligned}
\]
For products use the ordinary Minkowski sum of any
previously obtained bounds at the indicated levels,
\[
 \mathcal D_i(xy)\subseteq
   \bigcup_{\substack{a,b\ge0\\a+b<i}}
      \left(B_{a+1}(x)+B_{b+1}(y)\right).
\]
\end{enumerate}

For example, suppose $m\ge2$ and
$\mathcal D_1(u)\subseteq\{s\le a\}$,
$\mathcal D_1(v)\subseteq\{s\le b\}$.
The level-one bound for $uv$ is $\{s\le a+b\}$.
At level two the pairs $(0,0),(0,1),(1,0)$ occur. If the
level-two bounds on $u,v$ are $\{s\le a'\},\{s\le b'\}$
with $a'\ge a,b'\ge b$, the new bound is
\[
               \{s\le\max(a+b',a'+b)\}.
\]
The term $a'+b'$ is absent because $1+1=2$. In particular
two factors with empty level-one bounds give an empty
level-two bound even when both level-two bounds are the
whole plane. This is the arithmetic of the filtration used
for the distinguished factors in Section~\ref{finiteapplication}.

\begin{theorem}[Finite calculation on a strip]\label{directstrip}
Fix an integer $1\le j\le m$. Let $I$ be a compact horizontal
interval and $x$ a fixed integral function of the central index.
Suppose that for
each $\sigma\in I$ a finite calculation as above gives
\[
 \mathcal D_j(\bar x)\subseteq B_\sigma,\qquad
                B_\sigma\cap\{P:s(P)=\sigma\}=\varnothing .
\]
The calculation and its cuts may depend on $\sigma$.
Then \eqref{atomdec}, with this same $j$ in every product,
holds on the whole strip $s\in I$
with arbitrarily small total integral and a single
remainder admitting a representation at depth $g_b$ with
\[
                         \inf_{s(P)\in I}g_b(P)>G .
\]
\end{theorem}
\begin{proof}
\emph{A common arrangement of lines.}
Fix $\sigma\in I$ and a calculation at $\sigma$. We vary its
bounds with a parameter $\eta\ge0$, keeping the original
calculation at $\eta=0$. Use finite unions of closed polyhedra
in $(P,\eta)$. Take unions and intersections as before, and put
\[
 (B_1+B_2)_\eta
   =\{P_1+P_2:P_1\in B_{1,\eta},\ P_2\in B_{2,\eta}\}.
\]
Thus both summands use the same parameter. At a cut use
$\pm(\lambda(P)-b)\ge-\eta$. For an enlargement $B\subseteq B'$
take $B_\eta\cup B'$ with $B'$ unperturbed.

After each operation, including an initial bound, write the
result as a finite union of systems of inequalities and replace
\[
 l(P)\le c+\beta\eta\quad\text{by}\quad
 l(P)\le c+\beta\eta+\eta\qquad(l\ne0).
\]
Keep the inequalities in $\eta$ alone. These operations preserve
the stated form of the bounds. Indeed, projection eliminates
one variable by comparing each lower bound with each upper
bound and retaining the inequalities independent of that variable.
This includes systems with only one-sided bounds.

For clarity, suppose the variable to eliminate is $r$.
After division by the nonzero coefficient of $r$, reversing
the inequality when necessary, the constraints on $r$ are
\[
 r\ge L_i(s,\eta)\ (i\in I_-),\qquad
 r\le U_j(s,\eta)\ (j\in I_+).
\]
If both lists are nonempty the projected constraints are
$L_i\le U_j$ for all pairs. Sufficiency follows by taking
$r=\max_i L_i$. With only upper bounds take the least upper
endpoint, with only lower bounds take the largest lower
endpoint, and with neither take $r=0$. Thus the projection
is closed for each polyhedron, including unbounded ones.
For a sum introduce $P_1,P_2$, impose $P=P_1+P_2$ by two
inequalities per coordinate and eliminate the auxiliary
coordinates successively. There are only finitely many
pairs of pieces. No closure of a projected open set is used.

Write $B^\sigma_\eta$ for the final bound. By the same elimination,
\[
 S_\sigma=\{(s(P),\eta):\eta\ge0,\ P\in B^\sigma_\eta\}
 \quad\text{is closed},\qquad (\sigma,0)\notin S_\sigma .
\]
Choose an open interval $U_\sigma\ni\sigma$ and $\eta_\sigma>0$
with $S_\sigma\cap(U_\sigma\times[0,\eta_\sigma))=\varnothing$.
By compactness we may fix
\[
 I\subseteq\bigcup_{\sigma\in T} U_\sigma,\qquad
 T\subseteq I\ \text{finite},\qquad
 0<\eta<\min_{\sigma\in T}\eta_\sigma .
\]

For all these calculations form one arrangement. For each
increase $l(P)\le c_0\ \longmapsto\ l(P)\le c_0+\eta$ insert
a line $l(P)=c'$ with $c_0<c'<c_0+\eta$ and $c'\ne0$.
Every strict cell $C$ then satisfies
\[
 \overline C\cap\{l\le c_0\}\ne\varnothing
 \ \Longrightarrow\ \overline C\subseteq\{l\le c'\}
 \ \Longrightarrow\ \overline C\subseteq\{l\le c_0+\eta\}.
\]
Here closures are in the ordinary plane. Applying this implication
to one system at a time proves it for the finite union.
For the maps at each cut use a single shifted line avoiding
the origin, with change of constant term less than $\eta$ in
absolute value in every normalization used. Both maps use this
line at every occurrence. Each chosen side then lies in its
prescribed closed half-plane $\pm(\lambda(P)-b)\ge-\eta$.

\proofstep{Realization in the quotient}
Apply Lemma~\ref{vthreecells} to this arrangement. Include $x$, $1$,
all initial conditions and expressions in the chosen calculations,
all subexpressions and both images at every cut used on an argument.
For a fixed cut let $\mathcal C_\pm$ denote the cells on its two sides.
By \textup{(i)} and \textup{(ii)} of that lemma,
\[
 \sum_\nu c_\nu u_\nu\in F_m
 \ \Longrightarrow\
 \sum_\nu c_\nu(u_\nu)_C\in F_m\quad(\text{all }C)
 \ \Longrightarrow\
 \sum_\nu c_\nu L_\pm u_\nu\in F_m .
\]
Indeed, sum over $C\in\mathcal C_\pm$ and use
$I_G\subseteq F_m$. Changing the lifts of the $c_\nu$ changes
each sum by an element of $pA\subseteq F_m$.

Thus $L_\pm$ act linearly on the span of the listed arguments in
$A/F_m$. Extend $L_-$ linearly to the quotient and set
$L_+=1-L_-$. Both extensions agree with every listed application.
Here we may regard $A/F_m$ as a vector space over $k$ since
$pA\subseteq F_m$. If $F_m=A$ the conclusion on the strip
already follows from $x\in F_m\subseteq F_j$. Otherwise the
constant field embeds, as any nonzero scalar has a unit lift.
The homomorphism $k^E\to A/F_m$ need not be injective.
The ring identities, $k$-linearity and $L_-+L_+=1$ give all the
specified equations, including equality of different lifts of
a residue function under successive maps. By \textup{(i)} these
equalities hold on each cell modulo $F_i$ for $1\le i\le m$.

\proofstep{The cell bounds}
At each step with enlarged bound $B_\eta(u,i)$ we prove
\[
        u_C\notin F_i\quad\Longrightarrow\quad
        \overline C\subseteq B_\eta(u,i).
\]
Empty cells contribute only to the exact identities. For a
scalar, only the cell containing $O$ can contribute modulo $F_i$.
For a nonempty cell the initial implications in \textup{(iii)}
give
\[
 \begin{aligned}
 u_C\notin F_m&\ \Longrightarrow\ \inf_C g\le G
      &&\text{in the first case},\\
 u_C\notin F_1&\ \Longrightarrow\ \inf_{P\in C}g(pP)\le pG
      &&\text{in the second case}.
 \end{aligned}
\]
A strict inequality, even with infimum $-\infty$, gives a point
of $C$ below the threshold. A finite infimum is attained on
$\overline C$. Indeed, continuity preserves the infimum on
passing to the closure. Intersect $\overline C$ with each of the
finitely many closed polyhedral pieces. The image of each intersection under
the corresponding affine function is closed by elimination.
The intermediate lines now give the asserted inclusion.

For sums, substitutions and cuts use \textup{(i)} and \textup{(ii)}.
Intersections preserve the inclusion for the entire closure,
and $F_i\subseteq F_{i'}$ for $i'\le i$.
For a product, \textup{(ii)} and \textup{(i)} give
\[
 (uv)_B\notin F_i
 \ \Longrightarrow\ \exists\,C,D:\quad
 (u_Cv_D)_B\notin F_i,\qquad u_Cv_D\notin F_i .
\]
Put $a=\max\{h:u_C\in F_h\}$ and $b=\max\{h:v_D\in F_h\}$,
where $0\le h\le m$ and $F_0=A$. By \eqref{atomfiltration},
\[
 u_Cv_D\in F_aF_b\subseteq F_{\min(a+b,m)}
 \quad\Longrightarrow\quad a+b<i
\]
even when $O\in C\cap D$. By \textup{(iv)} and induction,
\[
 \varnothing\ne B\cap(C+D)
 \subseteq B\cap\bigl(B_\eta(u,a+1)+B_\eta(v,b+1)\bigr).
\]
The intermediate lines give the inclusion for $\overline B$.

\proofstep{The strip}
Set $S=\{P:s(P)\in I\}$. For $P\in\overline C\cap S$
choose $\sigma\in T$ with $s(P)\in U_\sigma$. Then
\[
 (s(P),\eta)\notin S_\sigma
 \ \Longrightarrow\ P\notin B^\sigma_\eta
 \ \Longrightarrow\ x_C\in F_j .
\]
All calculations use the same components $x_C$. Hence
\[
 \sum_{\overline C\cap S\ne\varnothing} x_C
 \in F_j=I_G+pA+J^j,\qquad
 K_C\ge G+2\ \text{on }S\quad(\overline C\cap S=\varnothing).
\]
By \eqref{atomfiltration} the $I_G$ term and the remaining
components give the single remainder in \eqref{atomdec}.
The construction is finite and allows arbitrarily small
total integral.
\end{proof}

\begin{corollary}[Normalized finite strip criterion]\label{vthreeplane}
Let $I=[a_1,a_2]\subset(0,\infty)$, $s_*\in I$, $l=p s_*$,
$s(Q)=D\cdot Q$, $D=(1,0)$ and $V_i=v_iD$. Take finite lists
$x_i,y_j\in R_w^E$ of functions of the central index. Write $h_w(z)$
for a lift of inverse Frobenius applied to $\bar z$. Suppose
$x_i$ is represented at depth $L_i$ and
\[
 L_i(p\sigma Q)\ge p\sigma V_i\cdot Q
 \qquad(\sigma\in I,\ l s(Q)\in\operatorname{int} S_i).
\]
Use finite unions of closed intervals $S_i$.
Put
\[
 A_i=\{Q:l s(Q)\in\operatorname{int} S_i,\ V_i\cdot Q>3/4\}.
\]
Reducing all functions at $w$, for $f$ determined at every vertex of its defining
polytope $U$ and for $h_w(x_i)$, use the initial bounds
\[
 \mathcal D_m(f)\subseteq\{h_U\le3/4\},\qquad
 \mathcal D_1(h_w(x_i))\subseteq\R^2\setminus A_i.
\]
Require a finite calculation giving, for every index $j$,
\[
               \mathcal D_m(h_w(y_j))\subseteq B_j,\qquad
                          B_j\cap\{s=1\}=\varnothing .
\]
Only finitely many initial bounds need be used.

Then for every $0<G\le3a_1/4$ the decomposition \eqref{atomdec}
holds for $x=h_w(y_j)$ at order $m$ with $\inf_{s(P)\in I}g_b(P)>G$.
\end{corollary}
\begin{proof}
Choose one lift for each value of $f$. At each vertex the
lift depends on precisely the same data, so \textup{(I)}
applies with $g=h_U$. For the other initial bound
$h_w(x_i)^p\equiv x_i\bmod pR_w^E$, giving \textup{(II)}.
The complement of $A_i$ is a finite union of closed
polyhedra, with the endpoints retained. Fix $\sigma\in I$ and
dilate the normalized calculation by $\sigma$. Since
$G\le3a_1/4\le3\sigma/4$ and $h_U(\sigma Q)=\sigma h_U(Q)$, we have
\[
 \begin{aligned}
 \{P:h_U(P)\le G\}
       &\subseteq\sigma\{Q:h_U(Q)\le3/4\},\\
 \{P:L_i(pP)\le pG\}
       &\subseteq\sigma(\R^2\setminus A_i).
 \end{aligned}
\]
For the second inclusion, $Q\in A_i$ implies
$L_i(p\sigma Q)\ge p\sigma V_i\cdot Q>3p\sigma/4\ge pG$.
We may therefore enlarge the initial bounds to the dilated
ones. All operations commute with dilation and
$\sigma B_j\cap\{s=\sigma\}=\varnothing$.
Theorem~\ref{directstrip} now applies.

For finitely many outputs use the union of the finite
arrangements before applying Lemma~\ref{vthreecells}. All
the strict gaps survive and the integral can be made smaller
than any given positive number.
\end{proof}

\subsection{A second criterion on a compact space}
\label{atomtransfersec}

\sectionopening{We now give the compact-space version, which
also treats arbitrary compact sets and limiting directions.
The finite criterion of Section~\ref{directcells} is already
complete. Both arguments use Lemma~\ref{vthreecells}.}

Let $l$ run over all real linear coordinates on the dual
plane. Put
\[
 \mathcal M=\overline{\{(l(P))_l:P\in\R^2\}}
                 \subseteq\prod_l[-\infty,\infty] .
\]
This is a compact Hausdorff space. Affine forms and their
finite maxima and minima extend continuously with values
in $[-\infty,\infty]$. Define the addition relation by
\[
 P=P_1+P_2\quad\Longleftrightarrow\quad
 (P_1,P_2,P)\in
 \overline{\{(Q_1,Q_2,Q_1+Q_2):Q_1,Q_2\in\R^2\}}
                   \ \subseteq\mathcal M^3 .
\]
Thus the relation is defined even if a coordinate would
require adding $+\infty$ to $-\infty$.

We recall the local condition of
\cite[Definitions 5.1 and 5.3]{E}.
An auxiliary algebra is a commutative unital $k$-algebra
$B$, possibly zero, with a unital $k$-algebra map
$k^E\to B$ and closed spectra
\[
 \Sigma_1(x)\subseteq\cdots\subseteq\Sigma_m(x)
                  \subseteq\mathcal M\qquad(x\in B).
\]
For $x,y\in B$, $c\in k^\times$ and $1\le j\le m$ we require
\[
 \begin{gathered}
 \Sigma_m(x)=\varnothing\ \Longleftrightarrow\ x=0,
 \qquad \Sigma_m(1)\subseteq\{0\},\\
 \Sigma_j(x+y)\subseteq\Sigma_j(x)\cup\Sigma_j(y),
 \qquad \Sigma_j(cx)=\Sigma_j(x).
 \end{gathered}
\]

Each nonconstant affine form $L$ determines a cut with
closed sides $C_\pm=\{P\in\mathcal M:\pm L(P)\ge0\}$.
For each cut we use a single pair of $k$-linear maps
$\pi_\pm:B\to B$, common to all $x$ and $j$, with
\[
 \pi_-+\pi_+=\operatorname{id}_B,\qquad
 \Sigma_j(\pi_\pm x)\subseteq\Sigma_j(x)\cap C_\pm .
\]
The maps need not be idempotent.

Define the order by
\[
 \tau(x,P)=\max\big(\{0\}\cup
                 \{1\le j\le m:P\notin\Sigma_j(x)\}\big).
\]
By nesting, $P\in\Sigma_j(x)$ if and only if $\tau(x,P)<j$.
For every $P\in\Sigma_j(xy)$ the product condition requires
\[
 \begin{gathered}
 P=P_1+P_2,\qquad
 (P_1,P_2)\in\Sigma_m(x)\times\Sigma_m(y),\\
                   \tau(x,P_1)+\tau(y,P_2)<j
 \end{gathered}
\]
for some pair $P_1,P_2$. At $P_1=P_2=0$ the maximum
of the two orders may replace their sum.
Equivalently, with this convention,
\[
 \tau(xy,P)\ge
 \min\left\{m,\,
  \min_{\substack{P=P_1+P_2\\
                 P_1\in\Sigma_m(x),\,P_2\in\Sigma_m(y)}}
                 \big(\tau(x,P_1)+\tau(y,P_2)\big)\right\}.
\]
An empty family gives the bound $m$. Our construction
gives the bound with the sum even at $P_1=P_2=0$.

Fix any family of the following initial conditions, using
representations in the given system before adjoining the
new decompositions. The depths are finite maxima and minima
of affine forms extended continuously to $\mathcal M$.
A bar denotes reduction followed by the map $k^E\to B$.
\begin{enumerate}
\item For an original integral function $x$ of the central
index with a representation at depth $g$, require
\[
                g(P)>G\quad\Longrightarrow\quad
                                  \tau(\bar x,P)=m .
\]
\item For integral functions $x,z$ of the central index
with $x^p\equiv z\bmod p$, where $z$ has a representation
at depth $g$, require
\[
                g(pP)>pG\quad\Longrightarrow\quad
                                  \tau(\bar x,P)\ge1 .
\]
\end{enumerate}
In the first condition, if $x$ is determined at each
vertex of a polytope $U$, \textup{(O5)} gives
$g(P)=h_U(P)=\max_{u\in U}u\cdot P$ on the ordinary plane
and we extend by continuity. In the second condition we
may take any lift $x\in R_w^E$ of the inverse of Frobenius
applied to the reduction of $z$ in $k^E$. Such lifts exist
since $k$ is finite and differ by elements of $pR_w^E$.

\begin{theorem}[Local polynomial decomposition]\label{atomtransfer}
Let $x$ be an original integral function of the central
index, $1\le j\le m$ and $D\subseteq\mathcal M$ compact.
Suppose that in every auxiliary algebra the initial
conditions imply
\[
                    \tau(\bar x,P)\ge j\qquad(P\in D).
\]
For each $\epsilon>0$ there is a finite calculation of
total integral less than $\epsilon$ giving \eqref{atomdec}.
All terms belong to $A$. The remainder $b$ has a
representation at a depth $g_b$ satisfying
$g_b(P)>G$ for every $P\in D$. One calculation suffices
simultaneously for any finite list of such data.
\end{theorem}

\begin{proof}
Suppose the conclusion fails for $x,j,D$ and some $\epsilon>0$.
In every finite calculation of total integral $<\epsilon$,
\[
 x\notin F_j=I_G+pA+J^j,\qquad F_m\subseteq F_j\ne A .
\]
Indeed, membership would give \eqref{atomdec} by
\eqref{atomfiltration}, with $b\in I_G$ of constant depth $>G$.
The finitely many required occurrences can be used simultaneously.

\proofstep{Finite calculations}
Form expressions from integral functions of the central index
by ring operations and the two formal maps $\pi_\pm$ for each cut.
Use the directed set
\[
 \iota=(\mathcal T,\mathcal C,\mathcal I,N),\qquad
 \iota\le\iota'\ \Longleftrightarrow\
 \mathcal T\subseteq\mathcal T',\quad
 \mathcal C\subseteq\mathcal C',\quad
 \mathcal I\subseteq\mathcal I',\quad N\le N',
\]
where the three finite sets consist of expressions, cuts and
initial conditions, respectively, and $N\ge1$ is an integer.
Include $x,1$, all subexpressions and all functions and cuts
required by the data. Every finite collection thus occurs on
a tail. Fix a defining form $l(P)-b$ for each cut and replace
$b$ at $\iota$ by $b_\iota$ with
\[
 b_\iota=b\quad(b\ne0),\qquad 0<|b_\iota|<1/N\quad(b=0).
\]
Use one choice per cut. The calculations at different indices
need not extend one another.

At each index include both images of every listed argument
at its specified cut and then apply Lemma~\ref{vthreecells} with budget
$\epsilon/2$ to the perturbed cuts. Use its components and
properties \textup{(i)}--\textup{(iv)} in the following argument.
The choices at a fixed index are entirely finite.

\proofstep{The algebra and its maps}
Let $\mathcal U$ be an ultrafilter containing all tails.
Write $A_\iota,F_{i,\iota}$ for the final ring and ideals.
The classes of expressions form a subalgebra
\[
  \mathcal A\subseteq\prod_{\mathcal U}(A_\iota/F_{m,\iota}),
 \qquad
 [u]=[v]\ \Longleftrightarrow\
 \{\iota:u_\iota-v_\iota\in F_{m,\iota}\}\in\mathcal U .
\]
Evaluate each expression on its tail and arbitrarily elsewhere.
Ring operations agree with evaluation on a common tail, and
$pA_\iota\subseteq F_{m,\iota}$ gives the unital map
$R_w^E\to k^E\to\mathcal A$.

For a fixed cut, let $\mathcal C_{\iota,\pm}$ be the cells on
either side of its perturbed line. On the tail containing
$u_\nu$ and both images for every $\nu$, \textup{(i)} holds
for arbitrary lifts $c_\nu\in R_w$ of coefficients in $k$.
Indeed, combine repeated expressions and change representatives
modulo $pA\subseteq F_i$. At each such index, \textup{(i)}
and \textup{(ii)} give
\[
 \begin{aligned}
 \sum_\nu c_\nu u_\nu\in F_m
 &\ \Longrightarrow\ \sum_\nu c_\nu(u_\nu)_C\in F_m
                     \quad(\text{all }C)\\
 &\ \Longrightarrow\ \sum_\nu c_\nu\pi_\pm u_\nu
   \equiv\sum_{C\in\mathcal C_{\iota,\pm}}
                 \sum_\nu c_\nu(u_\nu)_C\equiv0\pmod{F_m},
 \end{aligned}
\]
since $I_G\subseteq F_m$. Thus both maps descend to
$k$-linear maps on $\mathcal A$ with $\pi_-+\pi_+=1$.

\proofstep{Closed spectra}
Taking closures in $\mathcal M$, define
\[
 \begin{aligned}
 D_{i,\iota}(u)&=\bigcup_{C:\,u_C\notin F_{i,\iota}}\overline C,\\
 P\in\Sigma_i([u])\quad&\Longleftrightarrow\quad
 \{\iota:D_{i,\iota}(u)\cap V\ne\varnothing\}\in\mathcal U
          \quad\text{for every open }V\ni P .
 \end{aligned}
\]
Failure for one $V$ excludes all of $V$. Hence the $\Sigma_i$
are closed, and $F_{i+1}\subseteq F_i$ gives
$\Sigma_i\subseteq\Sigma_{i+1}$. Suppressing $\iota$, we have
by \textup{(i)} on the corresponding tails
\[
 \begin{aligned}
 u-v\in F_m&\ \Longrightarrow\ u_C-v_C\in F_m\subseteq F_i
         \quad(\text{all }C)
         \ \Longrightarrow\ D_i(u)=D_i(v),\\
 D_i(u+v)&\subseteq D_i(u)\cup D_i(v),\qquad
 D_i(cu)=D_i(u)\quad(c\in R_w^\times).
 \end{aligned}
\]
Thus the spectra depend only on the class. The last line passes
to $\Sigma_i$ by intersecting the two neighborhoods of a point
outside both spectra and the corresponding members of $\mathcal U$.

By \textup{(i)}, \textup{(iii)} and $u=\sum_Cu_C$,
\[
 u\in F_m\ \Longleftrightarrow\ (\forall C)\ u_C\in F_m
       \ \Longleftrightarrow\ D_m(u)=\varnothing .
\]
If $[u]\ne0$, choose $P_\iota\in D_{m,\iota}(u)$ on a member
of $\mathcal U$. Compactness gives
$\lim_{\mathcal U}P_\iota\in\Sigma_m([u])$. Hence
$\Sigma_m([u])=\varnothing$ exactly when $[u]=0$.
For the closed sides $C_{\iota,\pm}$ of a perturbed cut,
\textup{(ii)} gives
\[
 D_{i,\iota}(\pi_\pm u)\subseteq D_{i,\iota}(u)\cap C_{\iota,\pm}
 \quad\Longrightarrow\quad
 \Sigma_i(\pi_\pm[u])\subseteq\Sigma_i([u])\cap C_\pm .
\]
Indeed, every point outside $C_\pm$ has a neighborhood disjoint
from $C_{\iota,\pm}$ for all sufficiently large $N$.

\proofstep{Localization}
For every neighborhood $V$ of $P\in\mathcal M$ there is a
neighborhood $V'$ of $P$ such that, on a tail,
\[
 \overline C\cap V'\ne\varnothing\quad\Longrightarrow\quad
                    \overline C\subseteq V .
\]
Choose a basic neighborhood in $V$ given by finitely many
strict coordinate inequalities. Between each finite endpoint
and the corresponding coordinate of $P$, possibly infinite,
choose a nonzero finite threshold. The stricter inequalities
define $V'$. On a tail all these cuts occur without perturbation.
The weak inequalities at the new thresholds imply the original
strict ones. In particular, two choices in the same cell closures
have the same limit whenever one converges along an ultrafilter
projecting to $\mathcal U$.

By \textup{(iii)} only the cell containing $O$ contributes to
$D_m(1)$, so $\Sigma_m(1)\subseteq\{O\}$. For each initial
condition choose $\varepsilon_0>0$ and $V\ni P$ by continuity.
On the tail also containing that condition, for every
$\overline C$ meeting $V'$ we obtain from \textup{(iii)}
\[
 \begin{aligned}
 g(P)>G
   &\ \Longrightarrow\ \inf_V g\ge G+\varepsilon_0
   \ \Longrightarrow\ u_C\in I_G\subseteq F_m,\\
 g(pP)>pG
   &\ \Longrightarrow\ \inf_{Q\in V}g(pQ)\ge pG+\varepsilon_0
   \ \Longrightarrow\ u_C\in J\subseteq F_1 .
 \end{aligned}
\]
Thus $P\notin\Sigma_m(\bar u)$ in the first case and
$P\notin\Sigma_1(\bar u)$ in the second.

\proofstep{Products}
For $P\in\Sigma_j([uv])$ consider triples
\[
 (\iota,B,Q),\qquad (uv)_B\notin F_{j,\iota},\quad Q\in\overline B ,
\]
on the tail containing $u,v,uv$. The requirements
$\iota\in U$ for $U\in\mathcal U$ and $Q\in V$ for
neighborhoods $V$ of $P$ have the finite intersection property
by definition of the spectrum. Extend them to an ultrafilter
$\mathcal V$ on the triples. Its projection contains, hence equals,
$\mathcal U$, and $\lim_{\mathcal V}Q=P$.

By \textup{(ii)}, \textup{(i)} and \textup{(iv)}, choose one
pair $C,C'$ at each triple with
\[
 (u_Cv_{C'})_B\notin F_j,\qquad u_Cv_{C'}\notin F_j,\qquad
 B\cap(C+C')\ne\varnothing .
\]
For this pair put
\[
 a=\max\{0\le i\le m:u_C\in F_i\},\qquad
 b=\max\{0\le i\le m:v_{C'}\in F_i\}.
\]
Since $F_0=A$, \eqref{atomfiltration} gives
$u_Cv_{C'}\in F_{\min(a+b,m)}$, whence $a+b<j$.
The pair $(a,b)$ is constant on a member of $\mathcal V$.
Choose ordinary points
\[
 P_1\in C\subseteq D_{a+1,\iota}(u),\qquad
 P_2\in C'\subseteq D_{b+1,\iota}(v),\qquad P_1+P_2\in B .
\]
By compactness and projection to $\mathcal U$,
\[
 Q_1=\lim_{\mathcal V}P_1\in\Sigma_{a+1}([u]),\qquad
 Q_2=\lim_{\mathcal V}P_2\in\Sigma_{b+1}([v]).
\]
Both points belong to the respective last spectra.
Since $P_1+P_2,Q\in\overline B$, localization gives
$\lim_{\mathcal V}(P_1+P_2)=P$. The closed addition relation
therefore gives
\[
 P=Q_1+Q_2,\qquad
 \tau([u],Q_1)+\tau([v],Q_2)\le a+b<j ,
\]
including the case $Q_1=Q_2=O$.

\proofstep{The compact set}
At any index, $D\cap D_j(x)=\varnothing$ would imply
by \eqref{atomfiltration}
\[
 \sum_{\overline C\cap D\ne\varnothing}x_C
     =h+pa+\sum_{\nu=1}^n\prod_{i=1}^j y_{\nu i},
 \qquad h\in I_G,\quad y_{\nu i}\in J .
\]
Choose $z_{\nu i}\in I_{pG}$ with
$y_{\nu i}^p\equiv z_{\nu i}\pmod{pA}$. For an occurrence
of $h$ at $(O,c)$, $c>G$, put
\[
 b=h+\sum_{\overline C\cap D=\varnothing}x_C .
\]
For every cell in this sum $K_C\ge G+2$ on $D$ by continuity
and density off $\overline C$. Hence $b$ has depth at least
$\min\{c,G+2\}>G$ on $D$, giving \eqref{atomdec}.

We must therefore have $P_\iota\in D\cap D_{j,\iota}(x)$
for some $P_\iota$ at every index. Compactness gives
\[
          \lim_{\mathcal U}P_\iota\in D\cap\Sigma_j(\bar x),
\]
contrary to the hypothesis applied to $\mathcal A$.
For a finite list divide $\epsilon$ among the calculations
and apply the result successively. Extensions preserve all
earlier representations and ideal memberships.
\end{proof}

\subsection{A common point for the mixed coefficients}\label{ss:a-common-point-for-the-mixed-coefficients}

\sectionopening{In this subsection, we apply the decomposition
of Section~\ref{atomtransfersec} to products indexed by
matchings. One decomposition will suffice on a whole strip.}

Fix one product $\prod_{i=1}^j y_i$ in \eqref{atomdec}
and the corresponding $z_i$. On $r\ge1$ vertices choose
a matching of $b_i$ disjoint edges of size $p$ for each
color $i$. Edges of different colors may intersect.
If the edges cover the vertices, then
\[
                 pb_i\le r\le p\sum_{i=1}^j b_i
                              \qquad(1\le i\le j).
\]
Consequently at $O$ we have
\begin{equation}\label{atommixed}
               \prod_{i=1}^j y_i^{r-pb_i}z_i^{b_i}
                                       \in I_{rG}.
\end{equation}
Indeed, choose occurrences of $y_i,z_i$ at $(O,0)$
and $(O,c_i)$, respectively, with $c_i>pG$.
Since $\sum_i b_i>0$, the product has intercept
\[
         \sum_i b_i c_i>pG\sum_i b_i\ge rG .
\]
The ideal property gives the same conclusion for integral
linear combinations at fixed $r$. This includes connected
configurations of several colors, for example
$z_1z_2(y_1y_2)^{p-1}$ at $r=2p-1$. The coefficient
of order zero is the unit with intercept zero. We use no
independence among colors or local index coordinates.

For $z\in R_w^E$ write $h_w(z)$ for a fixed lift of the
inverse Frobenius image just described. In the application
to \eqref{uppertest}, $F/\Q$ is Galois. At $w\mid v\mid p$
we take $h_w=\Frob_{w/p}^{-1}$ acting before reduction, so
\[
 h_w(z)^p\equiv z\pmod{pR_w^E},\qquad
 h_w|_K=\Frob_v^{-1}=h\quad(\Frob_v=\theta=h^{-1}).
\]
The local formulation of \cite[Definition 5.3]{E} uses
only the congruence at $w$.

\begin{corollary}[A single calculation on a strip]\label{atomstrip}
Work over $R_w$ at the unramified place $w\mid p$ of $F$
as in Section~\ref{atomops}. Let $I=[a,b]\subset(0,\infty)$
and $s_*\in I$. Take
$x_i,y\in R_w^E$ and $V_i=v_iD$, where $D=(1,0)$ and
$s(Q)=D\cdot Q$. Assume the local implication
\eqref{uppertest} over $k$ with $l=p s_*$, with
$\overline{h_w(x_i)}$ in the hypotheses and
$\overline{h_w(y)}$ in the conclusion.

Suppose the $x_i$ have representations at depths $L_i$ with
\[
 L_i(p\sigma Q)\ge p\sigma V_i\cdot Q
 \quad(\sigma\in I,\ l s(Q)\in\operatorname{int}S_i).
\]
Then for any $0<G\le3a/4$, \eqref{atomdec} holds with
$x=h_w(y)$ and $j=m$ simultaneously on
$\{P\in\mathcal M:s(P)\in I\}$.
\end{corollary}
\begin{proof}
Fix $G$ in this range and any auxiliary algebra satisfying
the initial conditions from the given representations at
this gap. For $\sigma\in I$ let $\rho_\sigma(Q)=\sigma Q$.
The map $\rho_\sigma$ is a homeomorphism of $\mathcal M$,
acting by positive dilation in every linear coordinate.
It carries the graph of ordinary addition onto itself,
hence also its closure. Pull back the spectra by
\[
 \Sigma_{j,\sigma}(u)=\rho_\sigma^{-1}(\Sigma_j(u)),\qquad
                 \tau_\sigma(u,Q)=\tau(u,\sigma Q).
\]
For each cut use the maps for its image under $\rho_\sigma$.
These spectra and maps satisfy the auxiliary algebra
conditions.

Lift a residue function $f$ by choosing one representative
for each value. At every vertex determining $f$, the same
indices determine its lift. For its defining polytope $U$,
\[
 \begin{aligned}
 h_U(Q)>3/4
 &\ \Longrightarrow\ h_U(\sigma Q)=\sigma h_U(Q)
                       >3\sigma/4\ge G\\
 &\ \Longrightarrow\ \tau_\sigma(f,Q)=m .
 \end{aligned}
\]
This is the first hypothesis of \eqref{uppertest}.
For the second, $h_w(x_i)^p\equiv x_i\bmod pR_w^E$.
Whenever $l s(Q)\in\operatorname{int}S_i$
and $V_i\cdot Q>3/4$,
\[
             L_i(p\sigma Q)\ge p\sigma V_i\cdot Q
                              >3p\sigma/4\ge pG ,
\]
so $\tau_\sigma(\overline{h_w(x_i)},Q)\ge1$.
The same $l$ works for every $i$ and every $Q$.
The local implication now gives
\[
 \begin{aligned}
 s(P)=\sigma\ &\Longrightarrow\ s(P/\sigma)=1\\
 &\Longrightarrow\,
 \tau(\overline{h_w(y)},P)=
             \tau_\sigma(\overline{h_w(y)},P/\sigma)=m .
 \end{aligned}
\]
The initial representations and $G$ were fixed before
varying $\sigma$. Since $s^{-1}(I)$ is compact in
$\mathcal M$, Theorem~\ref{atomtransfer} applies once to
the entire strip.
\end{proof}

For example, if $0.95s_*\le s\le1.05s_*$, then
\[
 0.55s\le0.5775s_*<G=2s_*/3<0.7125s_*\le3s/4 .
\]
We select the primes using the interior point $s_*$.

\section{Polynomial powers and an integral bound for decompositions}
\label{powmasksec}

\sectionopening{In this section, we bound the change in a normalized
supremum under the polynomial decompositions of Section~\ref{atomsec}.
We invert the integral formula for identity tensors and use signed
approximations to evaluate the supremum for one indeterminate.
We then eliminate the indeterminates in several expressions for
a common sum.}

We use the adelic comparison for placed tensors
of \cite[Theorem A.1]{ACH} and the polynomial formalism
of \cite[\S7]{E}. The comparison of linear models is
suggested by \cite[Appendix B]{TensorGeom}.

For transfer, common translation and the estimates for
decompositions and their upper envelopes, compare
\cite[Lemma 7.6, Theorem 7.8, Lemma 7.9,
Theorem 7.12 and Remark 7.13]{E}.
All logarithms are natural.

\subsection{Convexity and reduction of the local functionals}\label{ss:convexity-and-reduction-of-the-local-functionals}

\sectionopening{In this subsection, we prove joint convexity in
the positions of the indices and construct the residue field
functional used in Section~\ref{simulsec}.}

Over a field $k$, a \emph{placed tensor} is an element
of $\bigotimes_{i=1}^r k^{D_i}$ with a point $x_i\in\R^2$
assigned to each factor in its given basis. We group factors
at a common point and allow insertion or removal of trivial
one-dimensional factors. A restriction acts by one linear map
on the grouped space at each point. Products use the union
of the two point sets, grouping the factors there, whether
or not the sets coincide. In a direct sum on a specified
finite nonempty set $S$ containing the points of all
nontrivial factors, we give the summands disjoint blocks
at every point of $S$.

For a nonempty finite set $S$ put
\[
 W(S)=\tfrac12\operatorname{perimeter}(\operatorname{conv} S)
     =\int_{S^1}\max_{x\in S}x\cdot\theta\,d\mu(\theta),
 \qquad d\mu=\tfrac12\,d\theta ,
\]
with $W$ equal to length on segments.
This is the planar mean-width diversity of Bryant
and Tupper \cite[Example~10 and (3)]{BryantTupper}.
Their observation on diagonal tensors is recorded
in \cite[\S3.2, after (16)]{Zhou}.

For a number field $F$ use the absolute values and weights
$n_v=n_{v,F}$ of Section~\ref{ss:norms}. For an array $T=(T_j)$
put
\[
 F_v(T)=
 \begin{cases}
  \max_j |T_j|_v,&v\text{ finite},\\
  (\sum_j|T_j|_v^2)^{1/2},&v\mid\infty .
 \end{cases}
\]
At infinity use one embedding per place. At a finite place
a matrix over $F$ is integral if its entries lie in
$F\cap\mathcal O_{F_v}$.

\begin{definition}\label{powgeom}
A \emph{geometric functional} $H$ over $k$ assigns values to
all placed tensors over $k$. A \emph{local functional} $P_v$
at a finite place $v$ of $F$, of scale $\lambda>0$ for a
geometric functional $H$ over $F$, acts on placed tensors
over $F$. Both satisfy the following rules, with $Q=H$ or
$Q=P_v$.
\begin{enumerate}
\item $Q$ is real-valued off zero, $Q(0)=-\infty$, and for $a\ne0$,
\[
 Q(T\otimes U)=Q(T)+Q(U),\qquad
 H(a)=0,\qquad P_v(a)=\lambda\log|a|_v .
\]
Restrictions cannot increase $Q$. For $P_v$ we require this
only for integral maps. For $T\ne0$,
\[
 |Q(T;\mathbf x)-Q(T;\mathbf y)|
             \le\sum_i |x_i-y_i|\log D_i .
\]

\item For the direct sum on $S$, with $W=W(S)$,
\[
 Q\left(\bigoplus_{i=1}^m T_i\right)
 =W\log\sum_{i=1}^m e^{Q(T_i)/W}
 \le\max_i Q(T_i)+W\log m .
\]
At $W=0$ the middle expression means the maximum.
\end{enumerate}
In addition, $H(T;r\mathbf x)=rH(T;\mathbf x)$ for $r>0$,
and $P_v(T)\le H(T)+\lambda\log F_v(T)$ for $T\ne0$.
\end{definition}

For summands in the same spaces, adding the blocks locally gives
$Q(\sum_i T_i)\le Q(\bigoplus_i T_i)$. The maps are integral.
A direct sum of $D$ units on $S$ is the diagonal tensor
$\sum_{i=1}^D\bigotimes_{x\in S} e_i$ of value $W(S)\log D$.
In particular the identity of dimension $D$ between points
at distance $l$ has value $l\log D$.

We use \cite[Theorem~A.1(1)--(3) and the following support
convention]{ACH}. Item~(4) below records the choice of
measures in \cite[\S A.9, conclusion of the proof of
Theorem~A.1]{ACH}. The width there is the same, since for
a standard planar Gaussian $Z$, polar coordinates give
$\sqrt{2\pi}\,\E\max_{x\in S}x\cdot Z=W(S)$.

\begin{theorem}[Adelic comparison]\label{powadelic}
Let $F$ be a totally imaginary number field.
\begin{enumerate}
\item There is a geometric functional $H$ over $F$ and, for
each $\lambda>0$ and each place $v$, a Borel probability
law on functionals $P_v$ over the completion $F_v$. The law
is invariant under translations of the placements. The same
$H$ works at all scales.

\item On the support at a finite $v$, restriction to tensors
over $F$ gives local functionals of Definition~\ref{powgeom}.
On the support at infinity the product, scalar and movement
rules hold, maps of operator norm at most one at a point
cannot increase the value, and the direct sum uses
$W(S)+\lambda/2$ in place of $W(S)$. At every place $e^{P_v}$
is continuous in the coefficients, and at infinity $P_v$
is plurisubharmonic.

\item For every nonzero $T$ over $F$, the first inequality
below holds throughout the support at every place and the
second uses expectations under the respective laws,
\begin{equation}\label{powach}
 P_v(T)\le H(T)+\lambda\log F_v(T),\qquad
 \sum_v n_v\big(\E P_v(T)-H(T)\big)\ge0 .
\end{equation}
The sum converges and its terms are nonpositive outside
finitely many places.

\item With the topology of pointwise convergence the laws
can be taken to be Radon probabilities on compact spaces
of functionals. Each support has probability one and
meets every Borel set of positive probability.
\end{enumerate}
\end{theorem}

Indeed, in \cite[\S A.9]{ACH} the compact coordinate ranges
over $F$ give a product of compact spaces, and the measures
are chosen by weak-star compactness of Radon probabilities.
Evaluation on the completions is continuous on the supports
by uniform approximation. The complement of a support is a
union of open null sets. Every compact subset of this union
has a finite subcover and hence measure zero. Inner regularity
gives the last assertion.

Only the individual rules of Definition~\ref{powgeom} enter
the local comparisons below. Theorem~\ref{powadelic}(2)--(4)
supplies such functionals at each finite place.

For the next lemma we follow \cite[Lemmas~4.3--4.4]{E}
with the normalization of \eqref{powach}.

\begin{lemma}\label{powreduce}
Every $Q$ of Definition~\ref{powgeom} is jointly convex in
the placement on nonzero tensors. For any local functional
$P_v$ there is a geometric functional $J$ over the residue
field of $v$ such that for every $v$-integral array $T$ over $F$,
\[
              J(\bar T)\le P_v(T)\le H(T).
\]
\end{lemma}
\begin{proof}
For geometric convexity see \cite[Proposition~3.3]{Euclidean}
and \cite[Lemma~3.2]{TensorGeom}. We give the integral
argument since $P_v$ need not be homogeneous.

First move one index of dimension $d>1$ through distance
$l>0$. In $n$ copies group this index to dimension $D=d^n$.
Adjoin between the endpoints the identity on the $k$th
exterior power of a space of dimension $D$. Put
\[
 A=\binom Dk,\qquad A_\pm=\binom D{k\pm1},\qquad 1\le k<D .
\]
For exterior multiplication $L_i$ by the $i$th basis vector
and contraction $D_j$ by the $j$th coordinate we have
\[
                \delta_{ij}1=D_jL_i+L_iD_j .
\]
Place the new index $i$ at the midpoint and sum over the
old index $j$. In $D_jL_i$ the moving index of the
original tensor is on the right, with $L_i$ at the
midpoint and $D_j$ on the right. In $L_iD_j$ it is on the left, with $D_j$
on the left and $L_i$ at the midpoint. Thus the identity
dimensions on the two halves are $(A,A_+)$ and $(A_-,A)$,
respectively. All maps are integral. For endpoint values
$p_0,p_1$, subtracting $l\log A$ and dividing by $n$ gives
\[
 p_{\rm mid}\le\max\left\{
 p_1+\frac l{2n}\log\frac{A_+}{A},
 p_0+\frac l{2n}\log\frac{A_-}{A}\right\}+O(1/n).
\]
For $|c|\le l\log d$ take, for all large $n$,
\[
 k(c)=
 \begin{cases}
 \max(1,\lfloor D e^{-nc/l}\rfloor),&c>0,\\
 \lfloor D/2\rfloor,&c=0,\\
 D-k(-c),&c<0 .
 \end{cases}
\]
Then
\[
 \frac{A_+}{A}=\frac{D-k}{k+1},\qquad
 \frac{A_-}{A}=\frac{k}{D-k+1},\qquad
 \frac{l}{n}\log\frac{A_\pm}{A}\longrightarrow\pm c .
\]
Movement permits $c=p_0-p_1$, giving
$p_{\rm mid}\le(p_0+p_1)/2$. If $d=1$ or $l=0$ this
follows directly from movement.

Induct on the number of moving indices. In $p_{ij}$
let $i$ specify the endpoint of the first index and
$j$ the endpoints of all the others together. Applying
the two midpoint inequalities separately gives
\[
 p_{\rm mid}\le \tfrac12(p_{00}+p_{11})+u\Delta,\quad
 \Delta=p_{01}+p_{10}-p_{00}-p_{11},\quad u=\tfrac14 .
\]
We show that any universal coefficient $0<u\le1/4$
can be replaced by $u/2$. Only $\Delta>0$ needs proof.
Use the exterior identity with the added endpoints fixed and
\[
 c=\tfrac12(p_{00}-p_{10}+p_{01}-p_{11}),\qquad
 |c|\le l\log d .
\]
After subtracting $l\log A$ and dividing by $n$, the
endpoint values of each term are at most $p_{ij}$,
since both operators can act at the chosen endpoint.
For the first term at $01$ start instead at $11$ with
dimension $A_+$, and for the second at $10$ start at
$00$ with dimension $A_-$. The respective bounds become
\[
 \begin{aligned}
 p_{11}+c+o(1)&=p_{01}-\Delta/2+o(1),\\
 p_{00}-c+o(1)&=p_{10}-\Delta/2+o(1).
 \end{aligned}
\]
The endpoint weights $(1/2-u,u,u,1/2-u)$ are nonnegative.
Apply the universal bound to each nonzero term, then the
sum bound with error $O(1/n)$ after division. This gives
\[
 p_{\rm mid}\le\tfrac12(p_{00}+p_{11})+u\Delta-u\Delta/2+o(1).
\]
Let $n\to\infty$ and iterate. Continuity under movement
now gives joint convexity.

At a common point one can extract an entry of largest
absolute value and reverse the extraction. Thus for $T\ne0$
\[
 H(T;\mathbf 0)=0,\qquad P_v(T;\mathbf 0)=\lambda\log F_v(T).
\]
Gathering the indices at one point bounds the convex
function on each line of translates from above, so $Q$
is translation invariant.

For $U\ne0$ over the residue field choose a $v$-integral
lift $V$. Since $P_v(V;\mathbf 0)=0$, convexity and movement
give a finite limit
\[
 J(U;\mathbf x)=\lim_{s\downarrow0}\frac{P_v(V;s\mathbf x)}s
                  \le P_v(V;\mathbf x).
\]
For another lift $V'\ne V$, we have $F_v(V-V')<1$.
Hence for some $c>0$ and all sufficiently small $s>0$,
\[
 P_v(V-V';s\mathbf x)<-c,\qquad
 |P_v(V;s\mathbf x)|+|P_v(V';s\mathbf x)|=O(s).
\]
Writing either lift as the other plus their signed difference
gives, for $W=W(S)>0$,
\[
 |P_v(V;s\mathbf x)-P_v(V';s\mathbf x)|
       \le sW\log(1+e^{-c/(2sW)})=o(s).
\]
For $W=0$ the difference vanishes. Thus $J$ is independent
of the lift. Put $J(0)=-\infty$. Every residue map lifts
entrywise to $F\cap\mathcal O_{F_v}$, and nonzero residue
scalars lift to units. This gives restriction monotonicity
and scalar invariance. Products and movement pass to the
limit. For the direct sum on $S$ divide the rule at width
$sW(S)$ by $s$ before taking the limit. Rescaling $s$ gives
positive homogeneity, so $J$ is geometric. Finally
$P_v(T)\le H(T)$ for integral $T$ by Definition~\ref{powgeom}.
In particular this applies on the full-measure support in
Theorem~\ref{powadelic}(4).
\end{proof}

\subsection{Homogeneous components of polynomial powers}\label{ss:homogeneous-components-of-polynomial-powers}

\sectionopening{In this subsection, we define the normalized
supremum $p_Q$ by fixing total degrees in polynomial powers.
We prove invariance of $p_Q$ under the operations of
Section~\ref{atomops} and compare two systems by translating
a linear model.}

Start with a graph tensor whose central index $e$ at $O$
ranges over a nonempty finite set. Each other index is a
function of $e$, and the entry is the indicator of these
equalities. We also allow the unit as initial tensor.
For independent indeterminates $Y_i$ and polynomial
occurrences $u_j(e,Y)$, adjoin in one copy the coefficient
\[
                     [Y^{\mathbf r}]\prod_j u_j(e,Y)^{a_j},
                     \qquad 0^0=1 .
\]
A pair $C=(x,b)$ specifies an index at $x$ and the affine
function $C(P)=x\cdot P+b$. Assign pairs $C_i$ to the
indeterminates and $B_j$ to the occurrences.

In $N$ copies use separate indeterminates and coefficient
extractions. The indices at the assigned points are lists
of individual degrees and exponents with prescribed totals
\[
 \sum_{\nu=1}^N r_{i,\nu}=R_i,\qquad
 \sum_{\nu=1}^N a_{j,\nu}=A_j .
\]
All totals range independently over the nonnegative integers.
Call the resulting tensor $T$ a homogeneous component.
At scale $t>0$ define its weight and the normalized supremum by
\[
 S(T)=\frac1t\left(\sum_j B_j(0)A_j-\sum_i C_i(0)R_i\right),
 \qquad p_Q=\sup_{N,T}\frac{Q(T)+S(T)}N .
\]
Here and below $Q$ is as in Definition~\ref{powgeom}.
For $P_v$ all coefficients and operations are integral at $v$.
For a geometric functional the operations use the ground field.
In the absence of indeterminates and occurrences we recover
the value of the initial tensor.

Fix the system, $t$ and $Q$ in all repetitions. The component
$T_n$ at totals $nR_i,nA_j$ on $nN$ copies projects onto
$T^{\otimes n}$ by imposing the original totals in each
block locally. Hence
$n(Q(T)+S(T))\le Q(T_n)+S(T_n)$.
We may therefore use arbitrarily large multiples for upper
bounds. Taking common multiples for lower bounds gives
additivity of $p_Q$ on products of independent systems.
For a fixed component repeated $n$ times, polynomially many
choices of intermediate totals contribute at most
$O(\log(2+n))/(nN)=o(1)$ after normalization. We use this
estimate only for totals. Individual degree lists may be
exponentially numerous.

\begin{lemma}[Operations on occurrences]\label{powrules}
Adjoining any finite list of occurrences obtained by
\textup{(O1)--(O6)} of Definition~\ref{atomcalculation}
preserves $p_Q$, also in any larger system retaining the
original occurrences. This includes making the implicit
occurrence of an indeterminate explicit at its pair.
\end{lemma}
\begin{proof}
For a duplicate occurrence split a power index in each copy by
\[
                e_a\longmapsto\sum_{b+c=a}e_b\otimes e_c
\]
and project to the two prescribed totals. For the product
of $r$ polynomials at a common point with intercepts $b_i$,
use separate occurrences and equate their exponents. For
the common exponent $a$ the intercept contribution is
$a\sum_i b_i$. In particular a $p$th power uses the local
map $e_{pa}\mapsto e_a$, zero on the other basis vectors,
with $b(pa)=(pb)a$. This incurs no sum over intermediate
totals.

For a linear combination at a common pair use
\[
 \Big(\sum_i c_i u_i\Big)^a
   =\sum_{\sum_i b_i=a}\binom a{(b_i)}
                        \prod_i c_i^{b_i}u_i^{b_i}.
\]
Group by the totals of the $b_i$ over all copies. For each
choice of totals the coefficients define one local map
with unchanged weight. After repetition the number of
choices is polynomial, so the normalized sum error vanishes.

For an indeterminate at its own pair use
\[
 [Y_i^r]\,Y_i^a A=[Y_i^{r-a}]A,\qquad
             [Y_i^b]A=0\quad(b<0).
\]
The two changes in weight cancel. To adjoin a function
$u(j)$ of an index $j$ at a point with intercept zero, use
$e_j\mapsto e_j\otimes\sum_a u(j)^a e_a$ in each copy,
truncating at the prescribed total and projecting to that
total. A trivial index suffices for a constant at an unused
point. The zero polynomial gives zero at every positive
total and the original component at total zero, for any
pair. These maps are integral for $P_v$ and the polynomial
identities precede coefficient extraction.

For another occurrence of the same polynomial at a pair $B$
dominated by the maximum of its pairs $B_j$, Section~\ref{atomops}
gives $B=\sum_j\theta_jB_j+(O,b)$ with $\theta_j\ge0$,
$\sum_j\theta_j=1$ and $b\le0$. Before any local maps at the
additional index, convexity in its position and linearity
of the weight bound the normalized value by the weighted
average for duplicates at the $B_j$.

Conversely, setting the new total to zero recovers the
old system. Each argument leaves all other occurrences
in place, so induction realizes any finite list
simultaneously.
\end{proof}

A linear model has a trivial central index, indeterminates
$Z_i$ and homogeneous linear forms $L_j(Z)$. Include the
coordinates at their own pairs in the list of forms, with
no extra indices unless needed. Strictness means that for
each form with an explicit power index,
\[
            [Z_i]L_j\ne0\quad\Longrightarrow\quad B_j(0)<C_i(0).
\]
Here $j$ ranges only over the explicit occurrences. On a
compact neighborhood in the strict region choose $\gamma>0$
so that $C_i(0)-B_j(0)\ge t\gamma$ whenever $[Z_i]L_j\ne0$. Matching the factors in any nonzero
component to the indeterminates gives
\[
 D=\sum_j A_j=\sum_i R_i,\qquad S(T)\le-\gamma D .
\]
Each index has size at most
$\binom{D+N-1}D\le[e(1+D/N)]^N$. Gathering all indices at
one point and using integrality for $P_v$ gives
\[
 \frac{Q(T)+S(T)}N
 \le O\big(\log(2+D/N)\big)-\gamma D/N .
\]
The component of degree zero gives $p_Q\ge0$. Thus the
supremum is finite and we may restrict to $D\le c_*N$
uniformly on this neighborhood. Changing all intercepts by
at most $\epsilon$ within it leaves each array unchanged
and, for $D\le c_*N$, changes its weight per copy by at
most $2c_*\epsilon/t$.
It follows that $p_Q$ is locally Lipschitz in the intercepts
at fixed $t,Q$.

\begin{lemma}[Transfer of a linear model]\label{powtransfer}
Let $C$ be a system with finite normalized supremum.
Suppose that for a strict model $M$ the system $C$
gives $z_i$ at the pairs of its indeterminates and
$L_j(z)$ at the pairs of its linear forms. The $z_i$ may
be polynomials in the indeterminates of $C$. Adjoin
indeterminates $U$ and forms $Q_l(Z,U)$ to obtain a
strict model $M'$. Let $C'$ be obtained from $C$ by
adjoining those indeterminates and the occurrences
$Q_l(z,U)$. Then
\[
                  p_Q(C')+p_Q(M)\le p_Q(C)+p_Q(M').
\]
\end{lemma}
\begin{proof}
By Lemma~\ref{powrules} make the occurrences of $z_i$
and $L_j(z)$ explicit in $C$. In the product of $C$ and
$M'$ translate only the model indeterminates $Z_i$ by $z_i$.
Restore the old forms by subtraction. The two identities are
\[
 \begin{aligned}
 [Z_i^r]A(Z_i+z_i)
    &=\sum_{k\ge0}\binom{r+k}k z_i^k[Z_i^{r+k}]A(Z_i),\\
 L_j(Z)^b
    &=\sum_{h=0}^b(-1)^h\binom bh L_j(Z+z)^{b-h}L_j(z)^h .
 \end{aligned}
\]
The corresponding integral maps in each copy, before
coefficient extraction in $C$, are
\[
 \begin{aligned}
 (r_i+k_i,k_i)&\longmapsto r_i
     &&\text{with coefficient }\binom{r_i+k_i}{k_i},\\
 (b_j-h_j,h_j)&\longmapsto b_j
     &&\text{with coefficient }(-1)^{h_j}\binom{b_j}{h_j}.
 \end{aligned}
\]
Both preserve the weight. At the pair of $Z_i$ the extra
degree $k_i$ cancels the exponent of $z_i$, and at the pair
of $L_j$ the exponents sum to $b_j$.

Fix nonzero components of $C'$ and $M$ on a common number
of copies. In $M$ the total $Z$ degree equals the sum
of the exponents of the restored forms. These forms are
homogeneous in $Z$, so every factor $Q_l(Z+z,U)$ must
contribute its $Z$-constant term $Q_l(z,U)$ in each copy.
The resulting component is the prescribed product.

Let $D_{\rm old},D_{\rm new}$ denote the respective exponent
totals of the old and new model forms over all copies. The total number of powers
of $-L_j(z)$ is at most $D_{\rm old}$. The $Z$ degree before
translation is at most $D_{\rm old}+D_{\rm new}$ and the
prescribed degree is $D_{\rm old}$. Hence
\[
 \sum_{\nu,j}h_{j,\nu}\le D_{\rm old},\qquad
 \sum_{\nu,i}k_{i,\nu}\le D_{\rm new}.
\]
On repetition both bounds grow linearly and the number of
coordinates is fixed. Thus only polynomially many vectors of
intermediate totals occur. Normalize the sum bound, pass
to the limit and take suprema.
\end{proof}

\subsection{The integral for an identity tensor and the radial measure}\label{ss:the-integral-for-an-identity-tensor-and-the-radial-measure}

\sectionopening{In this subsection, we determine the change of
$p_H$ under a common translation of the pairs in a linear
model. Inverting the projection formula gives the radial measure
for the comparison in Section~\ref{atomphase}.}

Begin at $t=1$ with a geometric functional, denoted by
$H$ also over other fields. Take one indeterminate and
one explicit occurrence of that indeterminate at displacement
$x$ and intercept difference $-a<0$. The component of total degree $D$
is an identity tensor of dimension $\binom{D+N-1}D$.
We claim that
\[
 p_H=\sup_{N,D}\frac1N\left(|x|\log\binom{D+N-1}D-aD\right)
    ={\cal L}(x,-a),
\]
where
\[
 {\cal L}(x,-a)=
 \begin{cases}
 -|x|\log(1-e^{-a/|x|}),&x\ne0,\\
 0,&x=0 .
 \end{cases}
\]
For $x=0$ take $D=0$. Otherwise put $z=e^{-a/|x|}$.
The upper bound follows from
$\sum_{D\ge0}\binom{D+N-1}D z^D=(1-z)^{-N}$.
For $D=\lfloor(N-1)z/(1-z)\rfloor$ equality follows
in the limit by Stirling's formula \cite[(5.11.1)]{DLMF}.

In a strict model with $r$ indeterminates, adjoin each listed
form, including each coordinate, at its pair translated by
$A=(x,-a)$. Let $p_i$ denote the supremum after adjoining
the original list at $A,2A,\ldots,iA$, with $p_0$ the
original value. We show that
$p_1-p_0=r{\cal L}(A)$.
For the upper bound use subadditivity of $H$ in the
placement of a fixed component, by convexity and homogeneity.
Split the pairs into two lists. In the first repeat the
original pairs, preserving the supremum by Lemma~\ref{powrules}.
In the second put all original pairs at zero and all new
pairs at $A$.
The coordinates at zero and at $A$ give all the other forms,
leaving $r$ independent identity tensors.
Thus $p_1\le p_0+r{\cal L}(A)$.

A translation of an entire model preserves its supremum
by translation invariance and equality of the two total
degrees. In Lemma~\ref{powtransfer} take the translate at
$(i-1)A$ as model. Its coordinates and forms already occur
at their prescribed pairs. Hence
\[
 p_i-p_{i-1}\le p_1-p_0,\qquad
 rk{\cal L}(A)=r{\cal L}(kA)\le p_k\le p_0+k(p_1-p_0),
\]
where the lower bound uses just the last translated
coordinates. Divide by $k$ and let $k\to\infty$.

For $t>0$ define an even density off zero and a radial
measure on the plane by
\begin{equation}\label{powabel}
 g_t(y)=\frac{1}{4t^2\sinh^2(y/(2t))},\qquad
 \rho_t(r)=\frac1\pi\int_r^\infty
        \frac{-g'_t(y)}{\sqrt{y^2-r^2}}\,dy,\qquad
 d\nu_t(P)=\rho_t(|P|)\,d^2P .
\end{equation}
The projection onto any unit coordinate is $g_t(s)\,ds$
off zero. Indeed, for $s>0$ Tonelli's theorem gives
\[
 \begin{aligned}
 2\int_s^\infty\frac{\rho_t(r)r\,dr}{\sqrt{r^2-s^2}}
 &=\frac2\pi\int_s^\infty -g'_t(y)
     \left(\int_s^y\frac{r\,dr}
     {\sqrt{(r^2-s^2)(y^2-r^2)}}\right)dy\\
 &=\frac2\pi\int_s^\infty -g'_t(y)\,\frac\pi2\,dy=g_t(s).
 \end{aligned}
\]
For $x\ne0$, $a>0$, use $g_1(y)=\sum_{n\ge1}n e^{-ny}$
on $y>0$ to obtain
\[
 \int(x\cdot P-a)_+\,d\nu_1(P)
 =|x|\sum_{n\ge1}\frac{e^{-na/|x|}}n={\cal L}(x,-a).
\]
The identity holds also for $x=0$. We have
\[
 \rho_t(r)=t^{-3}\rho_1(r/t),\qquad
 \nu_t(E)=t^{-1}\nu_1(E/t),\qquad \nu_t\le\Lambda .
\]
For the last inequality put $u=y/(2t)>0$. Then
\[
 \frac{-g_t'(y)}{2/y^3}
             =\frac{u^3\cosh u}{\sinh^3u}\le1 .
\]
Indeed, writing $D(u)=u(3+2\sinh^2u)-3\sinh u\cosh u$,
\[
 \begin{aligned}
 (3\log(\sinh u/u)-\log\cosh u)'&=\frac{D(u)}{u\sinh u\cosh u},\\
 D(0)&=0,\qquad D'(u)=4\sinh u(u\cosh u-\sinh u)\ge0 .
 \end{aligned}
\]
Substitution in \eqref{powabel} gives
$\rho_t(r)\le\pi^{-1}\int_r^\infty
2\,dy/(y^3\sqrt{y^2-r^2})=1/(2r^3)$.
At fixed $t$ the projection also gives
\[
 \int_{|P|\ge R}(1+|P|)\,d\nu_t(P)
 \le4\int_{R/\sqrt2}^\infty(1+\sqrt2 y)g_t(y)\,dy
 \longrightarrow0\qquad(R\to\infty).
\]
Indeed one of the two coordinates has absolute value at
least $|P|/\sqrt2$. This tail estimate is used before
letting $t$ tend to infinity.

\subsection{Signed approximations for one indeterminate}\label{ss:signed-approximations-for-one-indeterminate}

\sectionopening{In this subsection, we express the normalized
supremum for one indeterminate as an integral of a convex
function. The formula will apply to the affine pieces in the
polynomial decompositions of Section~\ref{polsec}.}

Normalize the pair of the indeterminate to zero. Discard
zero forms by Lemma~\ref{powrules}. Nonzero scalar multiples
do not affect the geometric value. By the same lemma the
supremum depends monotonically on the following maximum
over the remaining explicit indices $\mathcal I$,
\[
 h(P)=\max\big(\{0\}\cup\{x_j\cdot P-a_j:j\in\mathcal I\}\big),
 \qquad a_j>0 .
\]
We claim $p_H(h)=\int h\,d\nu_1$. For any finite sum $Z$
of positive multiples of $(u\cdot P-b)_+$, $|u|=1$, $b>0$,
common translation gives
\[
              p_H(h+Z)=p_H(h)+\int Z\,d\nu_1 .
\]
It suffices to bound $h$ above and below by finite signed
sums of these functions with arbitrarily close integrals.
Indeed, move negative terms to the opposite side of each
inequality and use monotonicity.

For $q'>0$ put
$E_{q'}(P)=\sum_{i=1}^2\sum_{\pm}(\pm P_i-q'/2)_+$.
Then
\[
 E_{q'}(P)\ge(1/\sqrt2-1/2)|P|\quad(|P|\ge q'),\qquad
 \int E_{q'}\,d\nu_1=-4\log(1-e^{-q'/2}).
\]
Choose $q_0>0$ with $h=0$ on $|P|\le2q_0$.
Take a smooth probability kernel $\psi_\epsilon$ of radius
$\epsilon<q_0$ and a smooth cutoff $0\le\chi_R\le1$ equal
to one up to radius $R>2q_0$ and zero beyond $2R$.
Since $h$ is Lipschitz,
\[
 f=\chi_R(h*\psi_\epsilon),\qquad
 |h-f|\le C_{h,q_0}\epsilon E_{q_0}+C_h E_R .
\]
The majorant has arbitrarily small integral for small
$\epsilon$ and large $R$.

For this fixed real $f$ use Fourier inversion with kernel
$e^{i\xi\cdot P}$ and normalization included in $\widehat f$.
Since $f(0)=0$ and $\nabla f(0)=0$, we may subtract
$1+i\xi\cdot P$ from the kernel. For $s\in\R$, Taylor's
formula gives
\[
 e^{irs}-1-irs=-r^2\int_0^\infty
        \big(e^{irb}(s-b)_++e^{-irb}(-s-b)_+\big)\,db .
\]
Use polar coordinates and reverse the unit vector in the
second term. Since $\widehat f(-\xi)=\overline{\widehat f(\xi)}$,
\begin{align*}
 f(P)&=\int_{S^1}\int_0^\infty
              K(u,b)(u\cdot P-b)_+\,db\,du,\\
 K(u,b)&=-2\Re\int_0^\infty r^3\widehat f(ru)e^{irb}\,dr .
\end{align*}
Here $du$ is arc length. Rapid decay and $b\le |P|$
on the contributing interval justify the changes of order.
The kernel is bounded and continuous.

Restrict $b$ to $[\eta,M]$, with $0<\eta<q_0$ and $M$
larger than the support radius. For the resulting integral
$f_{\eta,M}$,
\[
 |f(P)-f_{\eta,M}(P)|\le
 \begin{cases}
 0,&|P|<\eta,\\
 C_f\eta |P|,&\eta\le |P|\le M,\\
 C_fM |P|,&|P|>M .
 \end{cases}
\]
On $S^1\times[\eta,M]$ the functions
$(u\cdot P-b)_+/|P|$, $|P|\ge\eta$, are bounded by one
and uniformly Lipschitz with constant $1+1/\eta$.
Choose a Riemann sum $S$ with
$|f_{\eta,M}(P)-S(P)|\le\epsilon'|P|$ uniformly for $|P|\ge\eta$.
Both expressions vanish below radius $\eta$. Thus
\[
 |f-S|\le C_f(\eta+\epsilon')E_\eta+C_f M E_M .
\]
For $\epsilon'\le\eta$ the integral of this bound is
$O_f(\eta|\log\eta|+M e^{-M/2})$ as $M\to\infty$ and
$\eta\downarrow0$. Adding and subtracting both majorants
from $S$ gives the desired bounds and proves the formula.

\subsection{Elimination of indeterminates in lists with a common sum}\label{ss:elimination-of-indeterminates-in-lists-with-a-common-sum}

\sectionopening{In this subsection, we evaluate $p_Q$ for
several lists of linear forms with a common sum. The difference
of two such evaluations bounds the increment in the polynomial
decompositions used in Section~\ref{uppersec}.}

\begin{theorem}\label{powlinear}
Let $(K_{ij})_j$ be finitely many nonempty lists of convex
functions, each the maximum of the affine functions assigned
to the occurrences of one summand. Put
\[
       g_i=\min_jK_{ij},\qquad G=\max_i g_i .
\]
Choose $a$ with $g_a(0)>g_i(0)$ for $i\ne a$. In every
other list suppose $K_{i0}(0)<K_{ij}(0)$ for $j>0$.
Use independent indeterminates $X_{aj}$ for all $j$ and
$X_{ij}$ for $i\ne a$, $j>0$. The common sum and the
remaining summands are
\[
             u=\sum_j X_{aj},\qquad
             u-\sum_{j>0}X_{ij}\quad(i\ne a).
\]
For each summand prescribe the occurrences corresponding
to its affine pieces. Give each indeterminate $X$ the
pair $C_X$ of its unique maximizing piece at zero, assumed
to exist. The corresponding occurrence is implicit.
For a geometric functional and for $P_v$ we have
\[
 p_Q=\int\Big(\sum_{ij}K_{ij}-\sum_i g_i+G-\sum_X C_X\Big)
                                                \,d\nu_t .
\]

For a single list $f_0,\ldots,f_s$ with sum zero, use
indeterminates $X_j$ for $j>0$ and the form $-\sum_{j>0}X_j$
at $f_0$. Suppose $f_j(0)>f_0(0)$ and $f_j$ has a unique
maximizing piece at zero for each $j>0$. Then
\begin{equation}\label{powdummy}
 p_d=\int\Big(\sum_{j=0}^s f_j-\min_j f_j
                    -\sum_{j>0}C_{X_j}\Big)\,d\nu_t .
\end{equation}
\end{theorem}
\begin{proof}
Begin with a geometric functional at $t=1$.
In a strict model suppose the only forms involving $X$ are
$X$ and $L+\epsilon X$ with $\epsilon\in\{1,-1\}$,
where $L$ involves only the other indeterminates.
Denote the respective maxima of the assigned affine
functions by $A,B$. Assume $B$ is affine near zero and
\[
 A=C_X\ \text{near zero},\qquad B(0)<C_X(0),\qquad
 K=\min(A,B)\ \text{convex}.
\]
Remove $X$ and the two forms, retaining $L$ with the
affine pieces of $K$. Since $K(0)=B(0)$, the reduced
model is strict. We claim
\[
       p=p_{\rm red}+\int(\max(A,B)-C_X)\,d\nu_1 .
\]
For $L=0$ omit it and apply the one-indeterminate formula.

Every affine piece of $K$ is bounded above everywhere by
both $A$ and $B$. At each such pair Lemma~\ref{powrules}
gives $L=(L+\epsilon X)-\epsilon X$ without changing
the original supremum.

Take a component of the reduced model and a component
for one indeterminate with maximum $\max(A,B)$, on a
common number of copies. For each occurrence in the
latter take $X$ or $L+\epsilon X$ at the corresponding pair.
In each copy let $d_A,d_B$ be the exponent sums of these
two types. The reduced factors are independent of $X$.
For $d\ge d_A+d_B$,
\[
 [X^d]X^{d_A}(L+\epsilon X)^{d_B}=
 \begin{cases}
 \epsilon^{d_B},&d=d_A+d_B,\\
 0,&d>d_A+d_B .
 \end{cases}
\]
Prescribing the total $X$ degree to be the sum of the
exponent totals forces $d=d_A+d_B$ in every copy.
The overall sign is fixed by the totals. We obtain the
product component with unchanged weight, giving the lower
bound.

Conversely, adjoin $X$ independently to the reduced model
with the affine pieces of $A$. The increase is
$\int(A-C_X)\,d\nu_1$. We now have $L+\epsilon X$ at the
pairs of $K$. Since $K=B$ near zero, take their common
maximizing piece as the pair of a single indeterminate
in a model with maximum $K$. Adjoin the remaining pieces
of $B$, all strictly lower at zero. Lemma~\ref{powtransfer}
and the one-indeterminate formula bound the increase by
$\int(B-K)\,d\nu_1$. This recovers every original occurrence.
Thus
\[
 p-p_{\rm red}\le\int(A-C_X+B-K)\,d\nu_1
                 =\int(\max(A,B)-C_X)\,d\nu_1 .
\]

To ensure convexity, first assume distinct intercepts
for the initial affine functions. Order these functions by
$a_1(0)>\cdots>a_l(0)$ and put
\[
                   Z=\sum_{i<j}(a_j-a_i)_+ .
\]
For any expression $D$ formed from the $a_i$ by minima
and maxima, $Z+D$ is convex. Indeed, on a line where $D$
switches from $a_i$ to $a_j$ with slopes $m_i,m_j$,
the slope jump of $Z+D$ is at least
$|m_j-m_i|+m_j-m_i\ge0$.
The term for this pair supplies the absolute difference,
also at a multiple crossing. Coincident restrictions to
the line cause no jump. This proves convexity on every line.

We have $Z=0$ near zero. For each $i<j$ in succession
adjoin the translate by $a_j-a_i$ of the entire current
list, including the coordinates. Each step replaces a
current maximum $D$ by
\[
       \max(D,D+a_j-a_i)=D+(a_j-a_i)_+ .
\]
All shifts have negative intercept, preserving strictness
and the pairs of the indeterminates. For $r$ indeterminates
the common translation formula gives a total increase
$r\int Z\,d\nu_1$.

Suppress the common term $Z$ in the notation. In a list
$i\ne a$ eliminate one independent indeterminate at a time
using the form indexed by zero. After eliminating a set
$J$ of indices $j>0$ this form and its function are
\[
       u-\sum_{\substack{j>0\\ j\notin J}}X_{ij},
       \qquad \min_{j\in J\cup\{0\}}K_{ij}.
\]
The latter has value $K_{i0}(0)$ at zero, strictly below
the intercept of every remaining indeterminate in the form.
All successive minima and maxima are affine near zero by
distinctness of intercepts. Restoring $Z$ makes each
minimum convex. At a step combining $A,B$ the contribution
is the integral of
\[
       Z+A+B-\min(A,B)-C_X .
\]
Apart from one $Z$ per elimination, the terms telescope to
\[
             \sum_jK_{ij}-g_i-\sum_{j>0}C_{X_{ij}} .
\]
The remaining form is $u$ with function $g_i$.
For a list of sum zero this calculation ends with zero
and gives \eqref{powdummy}, including $s=0$ when the
integrand vanishes.

If there are other lists, combine their occurrences of
$u$ using $B=\max_{i\ne a}g_i$. Use $u$ to eliminate
the indeterminates of list $a$. Since $B(0)<g_a(0)$,
each successive minimum at zero stays strictly below the
intercepts of the remaining indeterminates. Apart from
the translations, the contribution is
\[
 \begin{aligned}
 &\sum_jK_{aj}+B-\min(B,g_a)-\sum_j C_{X_{aj}}\\
 &\hspace{12mm}=\sum_jK_{aj}-g_a+G-\sum_j C_{X_{aj}} .
 \end{aligned}
\]
For a single list the last expression follows by
independence. All $r$ translation terms cancel.

In general perturb the intercepts to distinct values,
retaining the strict inequalities and the maximizing
pieces for the indeterminates. The local Lipschitz bound
preceding Lemma~\ref{powtransfer} gives continuity of the
geometric supremum. On a common neighborhood of zero,
\[
 G=g_a,\qquad g_i=K_{i0}\ (i\ne a),\qquad
 K_{ij}=C_{X_{ij}}\ \text{for every independent }X_{ij}.
\]
Thus the integrands vanish there, also for the list
of sum zero where $\min_j f_j=f_0$. Elsewhere the
exponential tails of the projections make a common
majorant linear in $|P|$ integrable. Dominated convergence
removes the perturbation.

Dividing the intercepts by $t$ replaces each function
$D(P)$ by $t^{-1}D(tP)$. Since
\[
 \int t^{-1}D(tP)\,d\nu_1(P)=\int D(P)\,d\nu_t(P)
\]
for the resulting integrands, the formulas hold at all
$t>0$. Reduction of the forms, whose nonzero coefficients
are $\pm1$, gives the same models in every characteristic.
Apply Lemma~\ref{powreduce} componentwise, including when
the reduction vanishes. Taking suprema gives
$p_J\le p_{P_v}\le p_H$. The two geometric values agree,
which proves the formulas for $P_v$.
\end{proof}

\begin{theorem}[Integral bound for a polynomial decomposition]\label{powmask}
Fix a system with finite normalized supremum $p_0$ at
$t>0$. Let $z$ be any polynomial in the current system,
possibly involving its auxiliary indeterminates, with a
representation at depth $g$ as in Section~\ref{atomops}.
For $s\ge0$ let $f_0,\ldots,f_s$ be finite maxima of affine
functions and suppose
\[
 f=\min_{0\le j\le s} f_j,\qquad
 f(0)=f_0(0)<g(0),\qquad f_0(0)<f_j(0)\quad(j>0).
\]
For $j>0$ assume that a unique piece of $f_j$ is maximal
at zero. Adjoin the decomposition \textup{(O7)} of
Definition~\ref{atomcalculation}, with independent new
indeterminates $z_j$ for $j>0$ and $z_0=z-\sum_{j>0}z_j$.
Write $p_1$ for the resulting supremum and $p_d$ for that
of the new list alone with $z=0$, the reference system.
For $Q$ as in Definition~\ref{powgeom}, using integral
operations for $P_v$,
\[
             0\le p_1-p_0-p_d\le\int(f-g)_+\,d\nu_t .
\]
The reference value is given by \eqref{powdummy} over
every field and is zero for $s=0$. The $f_j$ need not
be bounded. At fixed $t>0$ the estimate holds even if
the integral with respect to $\Lambda$ is infinite.
\end{theorem}
\begin{proof}
Take a nonzero reference component and an old component
on a common number of copies. In the reference component
the sum of the new exponent totals equals the total degree
in the new indeterminates. Keep those totals under
$-\sum_{j>0}z_j\mapsto z-\sum_{j>0}z_j$.
Each choice of a factor $z$ decreases the new degree
by one and no other factor can increase it. Thus the
resulting component is the product of the two components
with weights adding. Common repetitions give $p_1\ge p_0+p_d$.

Write the original representation at depth $g$ as
\[
 z=\sum_j x_{ij},\qquad
 G=\max_i\min_j K_{ij}\ge g ,
\]
where $K_{ij}$ is the maximum of the affine functions
assigned to $x_{ij}$. By Lemma~\ref{powrules} use separate
occurrences for each list, even for repeated summands.
Lower their intercepts separately by arbitrarily small
amounts to make them distinct. Write $G'$ for the
perturbed maximum of minima. Since $g(0)>f_0(0)$, we can
retain $G'(0)>f_0(0)$.

Apply Theorem~\ref{powlinear} with $a$ maximizing the
perturbed minimum at zero. In each other list omit from
the independent indeterminates the summand attaining
the minimum there. Its intercept is below those of all
indeterminates in its form, including those of list $a$.
This gives a strict model $M$. Substitution of the
actual summands supplies all required occurrences since
the sums agree.

Adjoin $f_0,\ldots,f_s$ as a further list with the same
sum, omitting index zero. The original indeterminates
and occurrences are unchanged. In $u-\sum_{j>0}X_j$ all
indeterminates have intercepts strictly above $f_0(0)$,
so the enlarged model $M'$ is also strict. In
Lemma~\ref{powtransfer} compare these models.
By Theorem~\ref{powlinear} the additional terms in the
integrand are
\[
 \sum_{j=0}^s f_j-f-\sum_{j>0}C_{X_j}+\max(G',f)-G' .
\]
Hence \eqref{powdummy} gives
\[
 p_1-p_0\le p_Q(M')-p_Q(M)
          =p_d+\int(f-G')_+\,d\nu_t .
\]
As the perturbations tend to zero the integrands vanish
on a common neighborhood of zero. The tails at fixed $t$
give an integrable majorant linear in the radius elsewhere.
Pass to the limit and use $(f-G)_+\le(f-g)_+$.
\end{proof}

As a consequence, fix an initial finite system with finite
normalized supremum. Take two lists $D,D'$ of decompositions
of polynomials $z$ in that system, using independent new
indeterminates. Let $D_z$ consist of the decompositions
of $z$ in $D$. Write
\[
 \widehat p_Q(D)=p_Q(D)-\sum_{d\in D}p_d,\qquad
 E_z=\max\big(\{g\}\cup\{f_d:d\in D_z\}\big),
\]
where $g$ is the original depth for $z$, $f_d$ the function
of decomposition $d$ and $p_d$ its reference value.

Define $E'_z$ similarly for $D'$. Use the same original
representation at depth $g$ for $z$ in both lists. If
$f_d(0)<g(0)$ for every decomposition of $z$ in either list,
then
\begin{equation}\label{powenv}
       \widehat p_Q(D)-\widehat p_Q(D')
                   \le\sum_z\int(E_z-E'_z)_+\,d\nu_t.
\end{equation}
Only this two-list comparison excludes $z$ involving
indeterminates newly adjoined in either list. For dependent
successive decompositions apply Theorem~\ref{powmask} one
step at a time, removing them in reverse order.

To prove \eqref{powenv}, adjoin both lists with independent
new indeterminates.
For each $z$ start at $E'_z$ and adjoin its decompositions
from $D$ successively. At the current maximum $E$ all
preceding representations together give depth $E$.
By Theorem~\ref{powmask} the increment after reference
subtraction is bounded by
\[
        \int(f-E)_+\,d\nu_t=\int(\max(E,f)-E)\,d\nu_t .
\]
The maximum becomes $\max(E,f)$, so these bounds telescope.
Using the lower bound in the opposite order gives
\[
 \widehat p_Q(D)\le\widehat p_Q(D,D')
 \le\widehat p_Q(D')+
         \sum_z\int\big(\max(E_z,E'_z)-E'_z\big)\,d\nu_t .
\]
The difference inside the integral vanishes near zero by
strictness. This proves \eqref{powenv}. For each single
decomposition Theorem~\ref{powmask} and $\nu_t\le\Lambda$
give the bound \eqref{atomcharge} uniformly in $t$. The
repetition argument fixes the finite list of points before
taking powers, so no uniform bound on the slopes of the
affine functions is required.

\section{Valuations from colored matchings}
\label{atomphase}

\sectionopening{In this section, we compare the local and
geometric suprema of Section~\ref{powmasksec}. A matching
expansion bounds the coefficient valuations from below.
The intercept bound at the origin in \eqref{atommixed}
allows us to use one additional index for a collection
of mixed monomials.}

We use divided powers with integral coefficients, so the
field in the comparison need not contain a root of $-p$.
For the comparison of upper envelopes and the choice
of active pieces we follow \cite[\S\S9,11.2]{E}.
We prove the local estimate by counting matchings.

\subsection{An integral matching polynomial}\label{ss:an-integral-matching-polynomial}

\sectionopening{In this subsection, we compute the valuation
bound for the matching polynomial and apply it to products
in the ideal decomposition of Section~\ref{atomtransfersec}.}

Fix a number field $F$ and a place $v\mid p$. Write $v_p$
for the additive valuation at $v$ with $v_p(p)=1$, so
$\log|a|_v=-v_p(a)\log p$ for $a\ne0$. For a polynomial
in the original indeterminates take the minimum coefficient
valuation over all central indices. Put
$d_p=(p-1)/p^2$ and $e_p=(p-1)^2/p^2$.
In the calculations of Section~\ref{atomsec} use $R_v$
and congruences modulo $pR_v$. At places where we apply
Theorem~\ref{atomtransfer} we assume $v$ unramified over $p$.

\begin{lemma}\label{matchingval}
For integral $u,z$ with $u^p-z$ divisible by $p$, put
\[
 \Phi_h(u,z)=\sum_{b=0}^{\lfloor h/p\rfloor}
       \frac{h!}{(h-pb)!(p!)^b b!}\,u^{h-pb}(-z)^b .
\]
Then
\[
 v_p(\Phi_h)\ge\lfloor h/p\rfloor-\lfloor h/p^2\rfloor
                                      \ge d_p h-e_p .
\]
\end{lemma}
\begin{proof}
The phase in \cite[\S9]{E} is modeled on Dwork's splitting
function \cite[p.~44, (5)]{Dwork}. For comparison,
\[
 \sum_{h\ge0}\Phi_h(u,z)\frac{w^h}{h!}
      =\exp(uw-zw^p/p!).
\]
For $w=\pi T$, $\pi^{p-1}=-p$, the exponent is
$\pi(uT-z'T^p)$ with $z'=-z/(p-1)!\equiv z\bmod p$.
We work directly over the original ring.

The coefficient of $u^{h-pb}(-z)^b$ counts matchings of
$b$ disjoint unordered $p$-element subsets of $h$ vertices.
Each edge contributes $-z$ and each isolated vertex $u$.
Partition the vertices into $l=\lfloor h/p\rfloor$ full
blocks of size $p$ and a remainder. Retain only the
edges that are not whole blocks. If these edges meet $a$
blocks, summing over omitted edges gives the factor
$(u^p-z)^{l-a}$.

Rotate the $a$ blocks independently and let $U\le\F_p^a$
be the stabilizer of the retained matching. A block is
active if the projection of $U$ onto it is nonzero.
An edge meeting an active block occupies a nonempty
proper subset of the block. Its $U$-orbit is nontrivial
and has size at most $p$ by disjointness, hence exactly
$p$. Each edge of this orbit uses one vertex of that
block. No fixed vertex can occur. Thus the orbit covers
exactly $p$ active blocks in full.

Distinct such orbits use disjoint blocks. On each group
of $p$ blocks the projection of $U$ has dimension at most
one, since fixing one block fixes every incident edge and
hence all its vertices. Thus $\dim U\le\lfloor a/p\rfloor$.
Summing equal weights over each orbit of retained matchings
under the full rotation group gives valuation at least
\[
 (l-a)+(a-\dim U)\ge l-\lfloor a/p\rfloor
                     \ge l-\lfloor l/p\rfloor .
\]
For $h=p^2q'+pj+c$, $0\le j,c<p$,
\[
 l-\lfloor l/p\rfloor-d_ph
          =\frac jp-\frac{(p-1)c}{p^2}\ge-e_p .
\]
\end{proof}

For a sequence $(J_h)_{h\ge0}$ write $J(w)=\sum_{h\ge0}J_h w^h/h!$.
Multiplication uses integer binomial coefficients.
For the algebra $A$ and ideals $I_{pG}$ of
\eqref{atomfiltration} at $v$, suppose
\[
 y=p a+\sum_{\ell=1}^L\prod_{i=1}^n x_{\ell i},
 \qquad x_{\ell i}^p-z_{\ell i}\in pA,\quad
 z_{\ell i}\in I_{pG},\quad 1\le n<p,
\]
with $a,x_{\ell i}\in A$ as in Section~\ref{atomsec}.
Define
\begin{equation}\label{matchseries}
 J^*(w)=\exp(pa w)
 \prod_{\ell=1}^L\left(\sum_{h\ge0}
    \prod_{i=1}^n\Phi_h(x_{\ell i},z_{\ell i})\frac{w^h}{h!}\right).
\end{equation}

\begin{lemma}\label{matchtrans}
We have $v_p(J_h^*)\ge n d_p h-nLe_p$.
Put $C(w)=J^*(w)\exp(-yw)$. For $r>0$ the divided-power
coefficient of order $r$ in either $C$ or $C^{-1}$ is
an integral sum of monomials in the displayed
$x_{\ell i},z_{\ell i}$. Each has degree at most $nr$
and occurs at $O$ with total intercept at least $rG$.
\end{lemma}
\begin{proof}
If $a_0$ vertices contribute to $\exp(pa w)$,
Lemma~\ref{matchingval} gives valuation at least
\[
 a_0+nd_p(h-a_0)-nLe_p\ge nd_p h-nLe_p,\qquad nd_p<1 .
\]
For fixed $\ell$ take one matching in each of $n$ colors
on the same vertices. A vertex unused in every color
contributes $\prod_i x_{\ell i}$. Selecting the set of
such vertices gives the factor $\exp(w\prod_i x_{\ell i})$.
These factors and $\exp(pa w)$ cancel against $\exp(-yw)$.

Every remaining vertex is covered. With $r$ vertices and
$b_i$ edges of color $i$, the weight is, up to sign,
\[
 \prod_i x_{\ell i}^{r-pb_i} z_{\ell i}^{b_i},
 \qquad \deg=nr-(p-1)\sum_i b_i\le nr .
\]
By \eqref{atommixed} with $j=n$ the total intercept is
at least $rG$. Orders add under multiplication, so both
bounds persist for products. Since $C(0)=1$, at order
$r$ only $k\le r$ contributes in
$C^{-1}=\sum_{k\ge0}(1-C)^k$. This proves the assertion
for the inverse.
\end{proof}

\subsection{Moving a single order index}\label{ss:moving-a-single-order-index}

\sectionopening{In this subsection, we apply the matching
expansion to representations such as those obtained in
Section~\ref{directcells}. By varying the position of the
order index, we compare the local supremum with the geometric
supremum at lower intercepts.}

Fix $c,t>0$ and put
$\lambda=c/t$ and $\Delta_n=cn d_p\log p$.
Write \eqref{atomdec} as $x=y+b$ with
$y=pa+\sum_{\ell=1}^L\prod_{i=1}^n x_{\ell i}$ as above.
Consider a new polynomial decomposition of $x$ with affine
constituents. Put
\[
 f(P)=\min_{0\le i\le s}(U_i\cdot P+q_i),\qquad
 q_0<0,\quad q_0<q_i\ (i>0),\qquad \sup f<G .
\]
Suppose $b$ has a representation at depth $g_b\ge f$
throughout the plane. Consider a finite list of such
decompositions, each with its own $G,n,L$ and separate
indeterminates. Denote the given list by $+$.
The list $-$ replaces every $q_i$ by $q_i-\Delta_n$ in
the corresponding decomposition. The initial data over
$F$ are integral at $v$ and have finite normalized supremum.

\begin{proposition}\label{matchaff}
With the reference values subtracted as in \eqref{powenv},
and the sum taken over the new systems, we have
\[
 \widehat p_{P_v}(+)\le \widehat p_H(-)
        +\frac{c e_p\log p}{t}\sum_{\rm systems} nL .
\]
\end{proposition}
\begin{proof}
Both $x,y\in A$ occur at $(O,0)$. In the presence of
the decomposition of $x$ we have
$y=x-b$ at depth $\min(f,g_b)=f$,
hence a representation at depth $\max(0,f)$ by including
the original occurrence. Conversely use $x=y+b$. The same
argument applies to $f-\Delta_n$. Adjoin the decompositions
of $x$ and $y$ with distinct indeterminates in either order.
By Theorem~\ref{powmask} the second increment after reference
subtraction is zero, also in the presence of the other
systems. We may therefore use $y$ in both lists.

Change signs of the new indeterminates if necessary. In
one copy write $d$ for the exponent at the zeroth affine
piece, $e_i$ for the degrees in the new indeterminates
and $h=d-\sum_{i>0}e_i$. Before extracting coefficients
in the original indeterminates the factor is
\[
  \begin{cases}
    \displaystyle\frac{d!}{h!\prod_{i>0}e_i!}J_h,& h\ge0,\\
    0,&h<0 ,
  \end{cases}
  \qquad J_h=y^h .
\]
With $k=\sum_{\nu=1}^N h_\nu$ the change in weight for
this decomposition is
\[
             -\frac{\Delta_n}t
             \sum_{\nu=1}^N\Big(d_\nu-\sum_{i>0}e_{i,\nu}\Big)
             =-\Delta_n k/t .
\]
In a nonzero reference component $h_\nu=0$ for every
$\nu$, so the reference value is unchanged.

We show that in a common enlargement of the initial
system, replacing $J$ by \eqref{matchseries} preserves
the supremum for each list and either functional.
For the two directions use $C$ and $C^{-1}$, respectively.
Write $c_r$ for the divided-power coefficients of the chosen
multiplier and $J$ for the sequence before the change,
either the powers of $y$ or $J^*$. The new factor is
\[
 \frac{d!}{h!\prod_{i>0}e_i!}
       \sum_{r=0}^h\binom hr J_{h-r}c_r
 =\sum_{r=0}^h\frac{d!}{(h-r)!\,r!\prod_{i>0}e_i!}
                                  J_{h-r}c_r .
\]
By Lemma~\ref{powrules} make the finitely many factor
occurrences of Lemma~\ref{matchtrans} explicit in the
initial system, retaining the decompositions giving them.
Use separate occurrences at $(O,0)$ for
$x_{\ell i}$ and at $(O,b_{\ell i})$, $b_{\ell i}>pG$,
for $z_{\ell i}$. Keep this enlargement fixed in both
directions.

For each decomposition group the terms by $R=\sum_\nu r_\nu$
and the exponent totals of these extra factors. Denote
the sum of the corresponding intercepts with multiplicities
by $\beta$. Lemma~\ref{matchtrans} gives $\beta\ge RG$.
At $O$ keep the list of orders $(r_\nu)_\nu$ as one index
and the individual exponents of the extra factors as
separate indices. Include the extra factors in the product
before the original coefficient extractions. Only at the
end do we apply the integral coefficients of the monomials
in $c_r$, in a single contraction at $O$.

By linear programming duality,
\[
 \begin{aligned}
 \sup f
 &=\sup_{P,a}\{a:\ a\le U_i\cdot P+q_i\ \text{for all }i\}\\
 &=\min\left\{\sum_i\alpha_i q_i:\ \alpha_i\ge0,\quad
       \sum_i\alpha_i=1,\quad \sum_i\alpha_i U_i=O\right\}.
 \end{aligned}
\]
Use minimizing weights $\alpha_i$ for convexity in the
position of the order index before contraction.
For this index at $U_0$ start with exponent $d-r$ for
the zeroth occurrence and multiply locally by $\binom dr$.
At $U_i$, $i>0$, start with degree $e_i+r$ in that
indeterminate and multiply by $\binom{e_i+r}r$.
For $0\le r\le h$ both give
\[
 \begin{aligned}
 \binom dr\frac{(d-r)!}{(h-r)!\prod_j e_j!}
 &=\binom{e_i+r}r\frac{d!}{(h-r)!(e_i+r)!\prod_{j\ne i}e_j!}\\
 &=\frac{d!}{r!(h-r)!\prod_j e_j!}.
 \end{aligned}
\]
Use zero for negative degrees. Both source entries vanish
for $r>h$. At fixed $R$ the source total at $U_0$ decreases
by $R$, or the one at $U_i$ increases by $R$. Thus the
maps give the same array with the order index at the
chosen point. Increase the original exponent totals for
the extra powers and split them at $O$, preserving the
original coefficient extractions.

Let $S_0$ be the required weight, $T_i$ the source
component and $V(U)$ the array before contraction with
the order index at $U$. For the given intercepts,
\[
 \begin{aligned}
 S(T_i)-S_0&=(\beta-Rq_i)/t\qquad(0\le i\le s),\\
 \sum_i\alpha_i\big(S(T_i)-S_0\big)
      &=\frac{\beta-R\sup f}{t}\ge\frac{R(G-\sup f)}t .
 \end{aligned}
\]
At the lower intercepts the bound increases by
$R\Delta_n/t$. If $V\ne0$ then all $T_i\ne0$ and
\[
 Q(V(O))+S_0
 \le\sum_i\alpha_i Q(V(U_i))+S_0
 \le\sum_i\alpha_i\big(Q(T_i)+S(T_i)\big).
\]
Contraction at $O$ can only decrease the value.

For several decompositions apply separate convexity in
their order indices and split the common exponents in one
operation. For each system $0\le R\le k$ and the added
degree is at most $nR$. Hence the number of choices of
intermediate totals is polynomial in $1+\sum k$. At fixed
totals the local maps sum over the individual choices in
all copies.

For either sequence, the component at multiplied totals
projects onto the prescribed product by imposing totals
in each group of copies, since coefficient extractions
remain separate. On repetition the normalized sum error
therefore tends to zero. Applying this in both directions
proves equality of the suprema. We keep the additional
occurrences through the comparison and then remove them
from the two original systems by Lemma~\ref{powrules}.

For the common tensor $T$ obtained after replacement,
Lemma~\ref{matchtrans} and integrality of the original
entries and multinomial coefficients give
\[
 v_p(T)\ge\sum n d_p k - N e_p\sum nL,\qquad
              \log F_v(T)=-v_p(T)\log p\quad(T\ne0) .
\]
Since $\lambda=c/t$ and $\Delta_n=cn d_p\log p$,
the individual bound of Definition~\ref{powgeom} in
\eqref{powach} gives, for the weights $S_\pm$,
\[
 \begin{split}
 P_v(T)+S_+(T)
 &\le H(T)+S_+(T)-t^{-1}\sum\Delta_n k
                    +N\lambda e_p(\log p)\sum nL\\
 &= H(T)+S_-(T)+N\lambda e_p(\log p)\sum nL .
 \end{split}
\]
Divide by $N$, take suprema and reverse the replacements.
The reference values agree by Theorem~\ref{powmask}.
\end{proof}

\subsection{Local bounds for individual affine pieces}\label{ss:local-bounds-for-individual-affine-pieces}

\sectionopening{In this subsection, we allow the change of
intercept to vary from one affine piece to another. We obtain
the local comparison used in Section~\ref{bridge} by partitioning
the intervals on which the upper envelope decreases.}

Let $s$ be the horizontal coordinate and put $D=(1,0)$.
For a function $z$ of the central index consider an
elementary system with two convex constituents,
\[
 \begin{aligned}
 W_z(s)&=\min(f(s),g(s)),\\
 f(s)&=\max_i(a_i s+b_i),\qquad
 g(s)=\max_j(a'_j s+b'_j),
 \end{aligned}
 \qquad a_i>0>a'_j,\quad f(0)<0<g(0).
\]
Assume $g$ has a unique maximizing piece $g_0$ at zero.
Give a new indeterminate $Y$ the pair of $g_0$. Prescribe
$z+Y$ at the pieces of $f$ and $Y$ at the remaining
pieces of $g$. The sign of $Y$ is immaterial. This is
a polynomial decomposition of the preceding kind, with
reference integrand $\max(f,g)-g_0$ by the one-indeterminate
formula. Several elementary systems may decompose the same
function.

A piece is active at $s$ if it maximizes its constituent,
that constituent equals $W_z(s)$ and $W_z(s)\ge0$.
Index by $i$ all pieces in a finite new list, including
those assigned to indeterminates. Write $u$ for their
intercept vector, $C$ for the initial system and $D(u)$
for the new list.

At the prescribed vector $u$, call a piece active if it
is active at some $s$. For each active piece choose a compact
interval $I_i\subset(0,\infty)$ containing its active set in
its interior. At $v\mid p$ assign integers
\[
 0\le n_i<p,\qquad n_i=0\ \text{on inactive pieces},
                  \qquad \sigma_i=n_i d_p\log p .
\]

\begin{proposition}\label{matchfacets}
Fix $C$, the new list at $u$, the intervals $I_i$, the
place $v$ and the integers $n_i$ as above. Assume the data
of $C$ and the functions to be decomposed are integral at
$v$ and $p_H(C)<\infty$ for every sufficiently large $t$.
For each $i$ with $n_i>0$, let $z$ be the function of its
system and fix a gap
\[
                  G_i>\max_{s\in I_i} W_z(s)
\]
at the prescribed intercepts.

For each such $i$ and every $\epsilon>0$, assume that a
single finite calculation at $v$ starting from $C$ has sum
of integrals \eqref{atomcharge} less than $\epsilon$ and
gives \eqref{atomdec} for $z$ with $j=n_i$, $G=G_i$,
together with a representation of its remainder $b^{(i)}$
at a depth satisfying
\[
             g_i^{\rm rem}(P)>G_i\qquad(s(P)\in I_i).
\]
The calculation may use its own fresh indeterminates.
It uses none from the new list and is independent of
$x,c,t,P_v$, where $x$ varies the intercept vector of that
list, including the pairs of its indeterminates.

There exist a closed ball $\mathcal B$ of positive radius
about $u$ and $c_0>0$ such that for every fixed $0<c<c_0$,
\begin{equation}\label{matchlocal}
 \limsup_{t\to\infty}\sup_{x\in\mathcal B}\sup_{P_v}
 \left(\widehat p_{P_v}(C+D(x))-
        \widehat p_H(C+D(x-c\sigma))\right)\le0 .
\end{equation}
The inner supremum is over all local functionals of
Definition~\ref{powgeom} of scale $\lambda=c/t$ for $H$.
Subtract only the reference values of the new systems at
the respective intercepts. The intervals and assignments
at $u$ remain fixed throughout the ball. A piece becoming
inactive retains its integer.
\end{proposition}
\begin{proof}
For large $t$ we have $p_{P_v}(C)\le p_H(C)<\infty$ by integrality.
Theorem~\ref{powmask} gives finiteness after every finite
sequence of the stated decompositions. In a neighborhood
of $u$ the strict inequalities at zero
and the maximizing pieces of the functions $g$ there
persist. The slope signs give a common compact interval
$[a_*,b_*]\subset(0,\infty)$ containing every set
$\{s:W_z(s)\ge0\}$. Shrink the neighborhood to retain
the strict bounds $\max_{I_i} W_z<G_i$ whenever $n_i>0$.

For $x$ and $x-c\sigma$ in this neighborhood, let
$E_z^+,E_z^-$ be the respective maxima of zero and all
functions $W_z$ for $z$ in the two lists. Where $E_z^+>E_z^-$,
choose a system attaining $E_z^+$. In it choose a constituent
attaining the minimum after lowering, then a piece $i$
maximizing that constituent before lowering. With $A_i$
its affine function at $x$,
\[
       0<E_z^+=W_z\le A_i\le E_z^-+c\sigma_i ,
               \qquad n_i>0 .
\]
We can choose $\mathcal B,c_0$ so that for all
$x\in\mathcal B$, $0<c<c_0$, both vectors stay in the
neighborhood and every such point lies in $I_i$.
Otherwise take $x\to u$, $c\downarrow0$ and a subsequence
with the choices fixed and $s$ converging in $[a_*,b_*]$.
At the limit $E_z^+=E_z^-$, so $A_i=W_z\ge0$ and $i$
still maximizes its constituent. This would be an active
point outside the interior of $I_i$. Thus $\mathcal B,c_0$
can be fixed before the auxiliary calculations.

For each $z$ subdivide the line at intersections of distinct
affine functions from the two lists for $z$, including zero.
Coincident functions require no cuts. With $J_z$ functions
counted with multiplicities, the number of intervals is
at most $1+\binom{J_z}2$, uniformly in $x,c$. All comparisons
are constant in each interior. Retain the closures of the
intervals with $E_z^+>E_z^-$. They cover the region of
strict decrease by continuity. On each such $[a,b]$ the
choices in its interior give, up to and including the endpoints,
\[
 [a,b]\subset I_i,\qquad E_z^+=L,\qquad L-c\sigma_i\le E_z^-,
                  \qquad \max_{[a,b]} L<G_i ,
\]
where $L$ is affine.

Fix $\epsilon>0$. If $r$ pieces have $n_i>0$, take for
each of them a calculation on its whole strip of total
integral below $\epsilon/(1+r)$. Use disjoint new
indeterminates. Write $\ell_i$ for the number of products
in \eqref{atomdec}. Replace $g_i^{\rm rem}$ by
the maximum of zero and the minima of the convex functions
assigned to the summands in its representations. This is
permitted since $b^{(i)}\in A$ occurs at $(O,0)$.
Each calculation uses only $C$ and serves for all intervals
assigned to the piece.

For each $[a,b]$ take a decomposition of $z$ with
independent new indeterminates and three affine constituents
\[
 B(s)=\min\{L(a)+M(s-a),\, L(s),\, L(b)-M(s-b)\}.
\]
Choose $M$ sufficiently large that the first affine function
is strictly lowest and negative at zero, and
\[
 M>\max\{|L'|,\operatorname{Lip}_s E_z^+,
         \operatorname{Lip}_s E_z^-,\operatorname{Lip}_s g_i^{\rm rem}\}.
\]
For $g_i^{\rm rem}$ this bound is uniform over all finite vertical
coordinates, since it is a finite maximum of minima of
finite maxima of affine functions. Now $B=L$ on $[a,b]$,
and outside it
\[
 B(s)=L(s_0)-M|s-s_0|,\qquad s_0\text{ the nearer endpoint}.
\]
Since $g_i^{\rm rem}>G_i$ throughout the strip, extension from
the endpoints to the entire plane gives
\[
 B\le E_z^+,\qquad B-c\sigma_i\le E_z^-,
              \qquad B\le g_i^{\rm rem},\qquad\sup B<G_i .
\]
Consequently the list at the lower intercepts together
with these decompositions has upper envelope $E_z^+$.
The equality includes the endpoints by continuity.

At each intermediate step subtract the individual reference
values for the auxiliary calculations and the new
decompositions at their current intercepts. Write
$\mathcal A$ for the calculations, $\mathcal D$ for the
decompositions defined by $B$, and $\mathcal D^-$ for
the latter with intercepts lowered by $c\sigma_i$.
Put $D^+=D(x)$ and $D^-=D(x-c\sigma)$. Adjoining
$\mathcal A$ cannot decrease the value for $P_v$ after
reference subtraction. Since each $z$ has its original
representation at depth zero, \eqref{powenv} in both
orders gives
\[
 \begin{aligned}
 \widehat p_{P_v}(C+D^+)
 &\le\widehat p_{P_v}(C+\mathcal A+D^+)\\
 &=\widehat p_{P_v}(C+\mathcal A+D^-+\mathcal D).
 \end{aligned}
\]
Apply Proposition~\ref{matchaff} to $\mathcal D$ in the
presence of $\mathcal A,D^-$. After lowering, the inequality
$B-c\sigma_i\le E_z^-$ gives zero increment for $H$ by
\eqref{powenv}. Adjoin $\mathcal A$ instead after $D^-$,
using its original representations at each step. Since
$\nu_t\le\Lambda$, Theorem~\ref{powmask} bounds the sum
of its increments after reference subtraction by $\epsilon$.
Thus
\[
 \begin{aligned}
 \widehat p_H(C+\mathcal A+D^-+\mathcal D^-)
 &=\widehat p_H(C+\mathcal A+D^-)\\
 &\le\widehat p_H(C+D^-)+\epsilon .
 \end{aligned}
\]

All new reference values agree across the functionals.
Combining the bounds yields
\[
 \begin{aligned}
 &\widehat p_{P_v}(C+D^+)-\widehat p_H(C+D^-)\\
 &\qquad\le\epsilon+\frac{c e_p\log p}{t}
    \left(\sum_z\left(1+\binom{J_z}{2}\right)\right)
    \max_{i:\,n_i>0} n_i\ell_i ,
 \end{aligned}
\]
with the empty maximum taken as zero. The $\ell_i$ may
depend on $\epsilon$, but the bound is independent of
$x\in\mathcal B$ and $P_v$.

Let $t\to\infty$ and then $\epsilon\downarrow0$.
For finitely many places take the smallest radius and
$c_0$, and a common lower bound on $t$ for any prescribed
error, as required in \eqref{walkback}. No coefficient
of the auxiliary local operations enters an archimedean
estimate.
\end{proof}

\section{Simultaneous comparison on one homogeneous component}
\label{simulsec}

\sectionopening{In this section, we choose one homogeneous component
for the local comparisons of Section~\ref{atomphase}. We adapt the
field tower and the coefficient estimates of
\cite[Theorem 4.2 and \S11]{E}. For the global comparison we use
a quadratic penalty in the space of intercepts. A separating
hyperplane determines a finite convex combination of trial
points. We also give a probabilistic proof with the same
trial points.}

\subsection{Geometric functionals on a field tower}\label{ss:geometric-functionals-on-a-field-tower}

\sectionopening{In this subsection, we extend the reduction
inequality of Section~\ref{powmasksec} to a tower of fields.
We fix the geometric functionals on the two unions of fields
before choosing the array and the finite places.}

Let $K$ be a number field and fix a finite place
$\mathfrak q$ of odd residue characteristic $q$.
Choose compatible primes in the tower
\[
 F_e=K(\zeta_{2^e}),\qquad
 \mathfrak a_{e+1}\mid\mathfrak a_e\mid\mathfrak q,\qquad
 k_e=\mathcal O_{F_e}/\mathfrak a_e\hookrightarrow k_{e+1}
 \quad(e\ge2).
\]
Here $e$ is the level of the tower. In Section~\ref{sec:lattice}
the notation $\mathfrak a_e$ denotes a coordinate ideal
indexed by $e\in\mathcal E$.

\begin{lemma}\label{simultower}
There are geometric functionals $H,J$ in the sense of
Definition~\ref{powgeom} over $\bigcup_e F_e$ and
$\bigcup_e k_e$, respectively, such that for each $F=F_e$,
$e\ge2$,
\[
  J(\bar A)\le H(A)\qquad
  (A\text{ a placed array integral at }\mathfrak a_e).
\]
Fix a nonzero placed array $A$ over $F$ integral at every
finite place, a finite set $S$ of finite places of $F$ and
$\lambda>0$. There exist individual local functionals
$P_v$ of scale $\lambda$ for $H|_F$ at $v\in S$ as in
Definition~\ref{powgeom}. They satisfy the bound
\[
 P_v(B)\le H(B)+\lambda\log F_v(B)
       \qquad(v\in S,\ 0\ne B\text{ over }F),
\]
and the simultaneous inequality
\begin{equation}\label{simulach}
 0\le\sum_{v\in S} n_v(P_v(A)-H(A))
             +\lambda\sum_{v\mid\infty}n_v\log F_v(A).
\end{equation}
\end{lemma}
\begin{proof}
For each $l\ge2$ the field $E=F_l$ is totally imaginary.
By Theorem~\ref{powadelic} take one $H_E$ for all scales in
\eqref{powach}. By part~\textup{(4)} choose a functional in
the support at $\mathfrak a_l$ at scale $1$ and use
Lemma~\ref{powreduce} to obtain $J_E$ over $k_l$.
Fix a free ultrafilter $\mathcal U$ in $l$ and set
\[
        H=\lim_{\mathcal U}H_E,\qquad J=\lim_{\mathcal U}J_E
\]
pointwise. Each finite collection of arrays and linear maps
is defined at every sufficiently large level. On moving the
indices of a nonzero array $B$ of dimensions $d_i$ from
their positions $x_i$ to the origin,
we obtain
\[
      0\le Q(B)\le\sum_i |x_i|\log d_i
              \qquad(Q=H_E\text{ or }J_E).
\]
Thus the limits exist on nonzero arrays. The rules of
Definition~\ref{powgeom} pass to the limits, as does the
reduction inequality by compatibility of the primes.
Each matrix over $k_l$ lifts entrywise over the local
ring at $\mathfrak a_l$.

Fix $F,A,S,\lambda$. In \eqref{powach} over $E\supseteq F$,
each finite term outside the places above $S$ is nonpositive.
Indeed $F_w(A)\le1$ there and the upper bound holds on the
support, which has full measure by
Theorem~\ref{powadelic}\textup{(4)}. At infinity use the
upper bound in \eqref{powach}.
For arrays over $F$ we have
\[
    F_w(B)=F_v(B)\quad(w\mid v),\qquad
    \sum_{w\mid v} n_{w,E}=n_v .
\]
For each $v\in S$ choose $w\mid v$ with
\[
 \E P_{w,\lambda}(A)\ge\mu_{v,l}
    :=\sum_{w'\mid v}\frac{n_{w',E}}{n_v}\E P_{w',\lambda}(A).
\]
Then $\Prob\{P_{w,\lambda}(A)\ge\mu_{v,l}-1/l\}>0$.
By Theorem~\ref{powadelic}\textup{(4)} this event meets
the support. Take $P_{v,l}$ there. All the individual
rules hold at once for this choice
\cite[Theorem A.1(2)--(3) and the following support convention]{ACH},
using the Radon property in
\cite[\S A.9, proof of Theorem A.1]{ACH}.

Restrict $P_{v,l}$ to $F$. Since $|\cdot|_w|_F=|\cdot|_v$,
a $v$-integral map over $F$ is $w$-integral, so the
individual rules persist with $H_E|_F$. At the origin
we can extract an entry of largest absolute value and
reverse the extraction by an integral map. Moving the
indices to the origin therefore gives, for $B\ne0$,
\[
 \big|P_{v,l}(B)-\lambda\log F_v(B)\big|
                       \le\sum_i |x_i|\log d_i.
\]
Substituting the bounds for $\mu_{v,l}$ in \eqref{powach} gives
\[
 \sum_{v\in S}n_v\big(P_{v,l}(A)-H_E(A)\big)
  +\lambda\sum_{v\mid\infty}n_v\log F_v(A)
                       \ge -l^{-1}\sum_{v\in S}n_v .
\]
Hence $P_v=\lim_{\mathcal U}P_{v,l}$ satisfies
\eqref{simulach} and all the individual rules with the
same $H$. No compatibility of the adelic distributions
under extension of fields is required.
\end{proof}

Fix $(H,J)$ before the index sets, the number of copies
and the subsequent optimizations. For each $v,\lambda$
the class of all individual local functionals for $H|_F$ is
nonempty by Lemma~\ref{simultower}. Proposition~\ref{matchfacets}
uses only the individual rules and holds uniformly on this
class. We take suprema over systems after passing to the
limit of fields.

\subsection{Weights and degree bounds}\label{ss:weights-and-degree-bounds}

\sectionopening{In this subsection, we bound the degrees
of the homogeneous components. This gives the estimate at
the infinite places used in Section~\ref{bridgedual} to bound
the norm of an integral ideal.}

Fix $F=F_e$ and a finite graph tensor $T$ over $F$.
The central index at $O$ determines all its other indices.
Take a finite list of elementary systems of
Section~\ref{atomphase}. System $j$ decomposes an integral
function $z_j$ of the central index, with its own
indeterminate $Y_j$, increasing constituent $f_j$ and
decreasing constituent $g_j$. We have $f_j(0)<0<g_j(0)$
and $g_j$ has a unique maximizing piece at zero. Fix
$h_j\ge0$ with $|\iota z_j|\le e^{h_j}$ for every index
and embedding $\iota$.

Write $C$ for the fixed earlier list, possibly empty.
The initial system of Proposition~\ref{matchfacets} is $T$
with $C$ adjoined. In the new list $D(x)$ alone we vary
the vector $x$ of all piece intercepts, including those
assigned to indeterminates. In a neighborhood of the
prescribed $x_0$ choose $s_{0j}>0$ for all systems so
that throughout this neighborhood
\[
          s\le s_{0j}\quad\Longrightarrow\quad
          f_j(s)<\min(0,g_j(s)).
\]
The affine piece of $g_j$ maximal at zero stays the same.
We retain every affine index, since the arrays and their
entries are independent of the intercepts. A form dominated
by the maximum of the remaining forms in the same constituent
leaves the supremum unchanged.

For a nonzero homogeneous component $A$ on $N$ copies let
$S_x(A)$ denote its weight. Write $\mathcal D_t(x)$ for the
sum of the separate normalized reference suprema over
\emph{all} systems in $C$ and $D(x)$. Put
\[
 \Phi_Q(A,x)=\frac{Q(A)+S_x(A)}N-\mathcal D_t(x),\qquad
 p_{Q,t}(x)=\sup_A\Phi_Q(A,x).
\]
Write $\Phi=\Phi_H$, $p_t=p_{H,t}$ and denote by $p_{t,-L}$
the analogous supremum after deleting $L\subseteq D$. Put
\[
              G_t(L)=p_t(x_0)-p_{t,-L}(x_0).
\]
On a smaller closed ball, $W_j=\min(f_j,g_j)$ can be
positive only on a common strip $0<a\le s\le b$. By
Lemma~\ref{powrules} each $z_j$ has a representation at
depth zero at $O$. Thus in \eqref{powenv} we use the
maximum of $(W_j)_+$ over all systems for the same
function, with value zero for the empty list. Comparing
with the graph tensor alone gives, for $Q=H$ or any
individual local functional,
\[
 \begin{aligned}
 0\le p_{Q,t}(x)-Q(T)
 &\le\sum_{j\in C\cup D}\int(W_j)_+\,d\Lambda\\
 &\le (|C|+|D|)M_0\Lambda\{a\le s\le b\}.
 \end{aligned}
\]
Here $M_0$ bounds all $(W_j)_+$ on $[a,b]$ and the
closed ball. In particular the suprema are finite,
also after any deletion. Maxima and minima are
$1$-Lipschitz for the supremum norm. Applying
\eqref{powenv} in both directions with $\nu_t\le\Lambda$
gives
\[
 \begin{aligned}
 |p_{Q,t}(x)-p_{Q,t}(x')|&\le C_{\rm Lip}\|x-x'\|_\infty,\\
 C_{\rm Lip}&=1+(|C|+|D|)\Lambda\{a\le s\le b\}<\infty .
 \end{aligned}
\]
The bound holds after any deletion and for every $t$.
Adjoining a system cannot decrease the supremum after
reference subtraction, by \eqref{powenv}. Hence with
$C_*=H(T)+(|C|+|D|)M_0\Lambda\{a\le s\le b\}$ independent
of $t$ and the component,
\begin{equation}\label{walkbounded}
 H(T)\le p_{t,-L}(x)\le p_t(x)\le C_*,
                 \qquad \Phi(A,x)\le C_* .
\end{equation}

In system $j$, let $A_j$ and $B_j$ be the total degrees of
the occurrences of $z_j+Y$ for $f_j$ and of $Y$ for the
remaining pieces of $g_j$, respectively. Denote the total
degree extracted in $Y$ by $R_j$. Set
\[
    D_j=\frac{A_j}{tN},\qquad
    k_j=\frac{A_j+B_j-R_j}{tN},\qquad
    \kappa=\sum_{j\in D} k_j,\qquad k=tN\kappa .
\]
In each copy,
\[
 [Y^e](z_j+Y)^aY^b=
 \begin{cases}
  \binom a{a+b-e}z_j^{a+b-e},&0\le a+b-e\le a,\\
  0,&\text{otherwise}.
 \end{cases}
\]
Thus $0\le A_j+B_j-R_j\le A_j$ and $0\le k_j\le D_j$.

Optionally fix finitely many subsets $I\subseteq C$.
For each $I$, increase all intercepts of the systems in $I$
by a common sufficiently small fixed $a_I>0$. Suppose the
resulting normalized supremum $p_t^{I,a_I}$ satisfies
\begin{equation}\label{simulcap}
             p_t^{I,a_I}(x)-p_t(x)\le a_I C_I
\end{equation}
uniformly on the ball for all sufficiently large $t$.

\begin{lemma}\label{simulnorm}
Fix $\tau>0$. For suitable fixed finite $M_j$, call a
homogeneous component corrected if
\[
 D_j\le 2/s_{0j},\qquad B_j/(tN)\le M_j,\qquad
            \sum_{j\in I} k_j\le C_I+\tau
\]
for all systems $j$ and all specified $I$. There exists
$a_0>0$ such that for all sufficiently large $t$, if $A$
fails any bound at $x$, some component $A'$ at the same
$x$, possibly on a different number of copies, satisfies
$\Phi(A',x)\ge\Phi(A,x)+a_0$.
Every corrected component satisfies
\begin{equation}\label{simularch}
 \begin{aligned}
 \frac1{tN}\sum_{v\mid\infty}n_v\log F_v(A)
 &\le\sum_j U_j+O\big(\log(2+t)/t\big),\\
 U_j&= k_jh_j+k_j\log(eD_j/k_j),
 \end{aligned}
\end{equation}
where $k_j\log(eD_j/k_j)=0$ for $k_j=0$.
The constants may depend on all fixed data.
\end{lemma}
\begin{proof}
Increase all intercepts of $f_j$ by a small fixed $a>0$.
The weight of the same component increases by $aD_j$ per
copy. Let $\Delta$ denote the change under this shift and
$g_{0j}$ the affine piece assigned to the indeterminate.
If several systems represent the same function, the increase
of the full positive envelope in \eqref{powenv} is at most
$\Delta[(\min(f_j,g_j))_+]$. Together with the reference
integrand we obtain
\[
 \begin{aligned}
 &\Delta\big(\max(f_j,g_j)-g_{0j}\big)
          +\Delta\big[(\min(f_j,g_j))_+\big]\\
 &\hspace{18mm}\le \Delta\max(f_j,g_j)+\Delta\min(f_j,g_j)=a .
 \end{aligned}
\]
Both changes vanish for $s\le s_{0j}$. Since $\nu_t\le\Lambda$
and the horizontal projection of $\Lambda$ off zero is
$ds/s^2$, comparison with the original family gives
\[
 p_t(x)-\Phi(A,x)\ge aD_j-a\int_{s_{0j}}^\infty\frac{ds}{s^2}
                =a(D_j-1/s_{0j}).
\]
Thus $D_j>2/s_{0j}$ allows an increase in $\Phi$ of at
least $a/(2s_{0j})$ in the original system.

Next raise the intercepts of all pieces of $g_j$ except
$g_{0j}$ by a small fixed $a>0$. They remain strictly below
$g_{0j}$ at zero. For some fixed $b_j>0$ the changes vanish
on $|s|<b_j$. The same argument gives
\[
 p_t(x)-\Phi(A,x)\ge a\big(B_j/(tN)-\Lambda\{|s|\ge b_j\}\big).
\]
Take $M_j=1+\Lambda\{|s|\ge b_j\}$, or $M_j=0$ if there are
no other pieces. A violation allows an increase of at least
$a/2$.

Raising all intercepts of system $j$ by $a$ preserves its
reference supremum and adds $ak_j$ to the weight per copy.
Thus \eqref{simulcap} gives
\[
  p_t(x)-\Phi(A,x)
      \ge a_I\Big(\sum_{j\in I}k_j-C_I\Big)
      >a_I\tau
\]
if the corresponding bound fails. Here an increase of
$a_I\tau/2$ suffices. Take $a_0$ to be the minimum of the
finitely many positive bounds so obtained.

For a corrected component, $R_j\le A_j+B_j=O(tN)$.
At each index of total degree $L'=O(tN)$ there are
\[
 \binom{N+L'-1}{L'}\le [e(1+L'/N)]^N
\]
weak compositions. Including the original graph indices,
the logarithm of the number of entries is $O(N\log(2+t))$.
The central indices determine all the functions in an entry.
Counting subsets in the $N$ copies bounds the product of
the binomial coefficients for system $j$ by
$\binom{tND_j}{tNk_j}$. Hence the absolute value of each
entry at every embedding is at most
\[
 \prod_j e^{tNk_jh_j}\binom{tND_j}{tNk_j}
       \le\exp\Big(tN\sum_j U_j\Big)
\]
by $\binom ab\le(ea/b)^b$ for $b>0$. The coefficient norm
now gives \eqref{simularch}.
\end{proof}

\subsection{Simultaneous inequalities by separation and a quadratic penalty}\label{ss:simultaneous-inequalities-by-a-stopped-random-walk}

\sectionopening{In this subsection, we prove the simultaneous
inequalities needed for the integral map of
Section~\ref{bridgeroute}. In \cite[\S11.2]{E} the
corresponding argument differentiates a limiting function
of the intercepts. Here the local comparison and strict
separation give a finite family of displacements of mean zero.
We first use an approximate maximum and then give a second
argument by stopping a walk.}

At $x_0$ write $\mathcal I_j$ for the set of active pieces
of system $j\in D$. For a nonempty finite set $S$ of
finite places of $F$, let $p_w$ be the residue characteristic
at $w\in S$. Write
\[
  \sigma(w)=(\sigma_i(w))_i,\qquad
  \sigma_i(w)=n_i(w)d_{p_w}\log p_w,\qquad
  0\le n_i(w)<p_w ,
\]
where $n_i(w)$ is an integer, zero on inactive pieces.

For $L\subseteq D$ take $P>0$ with $\sup_s W_j(s)\le P$
throughout the ball for every $j\in L$. For $\lambda=c/t$
and $\kappa>0$ put
\[
 y_w(A)=\frac{H(A)-\sup_{P_w}P_w(A)}{Nc\kappa}
       =\frac{H(A)-\sup_{P_w}P_w(A)}{\lambda k},
\]
where the supremum runs over \emph{all} individual local
functionals at $w$ of scale $\lambda$ for $H|_F$ in
Definition~\ref{powgeom}. For integral $A$ take the
simultaneous choice $(P_w)_{w\in S}$ in
Lemma~\ref{simultower} for this $A$. Then
\[
            P_w(A)\le\sup_{P'_w}P'_w(A)\le H(A).
\]
Substitute the first comparison into \eqref{simulach}
and divide by
$Nc=\lambda tN$ to obtain
\begin{equation}\label{walkheight}
 y_w(A)\ge0,\qquad
 \kappa\sum_{w\in S}n_w y_w(A)
     \le\frac1{tN}\sum_{v\mid\infty}n_v\log F_v(A).
\end{equation}

\begin{theorem}\label{simulmain}
Fix $F=F_e$, the pair $(H,J)$ of Lemma~\ref{simultower},
a finite graph tensor $T$ and elementary systems for
integral functions $z_j$ of its central index, with bounds
$|\iota z_j|\le e^{h_j}$. The earlier list $C$ is fixed.
Only the piece intercepts $x$ of the new list $D(x)$
vary. Assume $D\ne\varnothing$ and $\sup_s W_j(s)>0$
at $x_0$ for every $j\in D$. Fix the ball, the cutoffs
$s_{0j}$, $L\subseteq D$ and $P>0$ bounding $\sup_s W_j(s)$
on the ball for $j\in L$. Assume \eqref{simulcap} for
the specified subsets of $C$ and take the degree bounds
of Lemma~\ref{simulnorm} for a fixed $\tau>0$.

Fix a nonempty finite set $S$ of finite places of $F$,
the strips $I_i$ of the active pieces and the assignments
$n_i(w)$ above. At each $w\in S$ assume the hypotheses of
Proposition~\ref{matchfacets} at $x_0$ with $C$ adjoined
to $T$. In particular for each $n_i(w)>0$ and each
$\epsilon>0$ there is a single calculation on the entire
strip with sum of integrals \eqref{atomcharge} less
than $\epsilon$, independent of $x,c,t$ and the local
functional.

Let $\kappa_0,\gamma,\eta>0$. For all sufficiently small
fixed $c>0$ and then all sufficiently large $t$ with
\[
                    G_t(L)>P\kappa_0+\gamma ,
\]
there exist $x$ in the ball, a corrected homogeneous
component $A$ at $x$ with $\kappa>\kappa_0$, and weights
$\omega_i\ge0$ on the pieces active at $x_0$ satisfying
\begin{equation}\label{simuldom}
 \sum_{i\in\mathcal I_j}\omega_i=k_j/\kappa\quad(j\in D),
 \qquad
 y_w(A)\ge\sum_i\omega_i\sigma_i(w)-\eta\quad(w\in S).
\end{equation}
If $\limsup_t G_t(L)>P\kappa_0$, choose
$0<\gamma<\limsup_t G_t(L)-P\kappa_0$. The conclusion then
holds for arbitrarily large $t$ with the same $c$ for the
given $\eta$.
\end{theorem}
\begin{proof}
Shrink the ball so that inactive pieces remain inactive,
the fixed strips remain valid and
$|p_{t,-L}(x)-p_{t,-L}(x_0)|<\gamma/8$.
For $j\in L$ decrease all intercepts in system $j$ by
\[
       P_j(x)=\max(0,\sup_s W_j(s)).
\]
Since $f_j(0)<0$ and $g_j$ is strictly decreasing,
$P_j(x)<g_j(0)$. Thus the piece assigned to the indeterminate
remains positive at zero, while $(W_j-P_j(x))_+=0$.
The reference suprema are unchanged. By \eqref{powenv} the
new normalized supremum equals $p_{t,-L}(x)$. Evaluating
the same component before and after the shift gives
\begin{equation}\label{walkdelete}
 \Phi(A,x)\le p_{t,-L}(x)+\sum_{j\in L}P_j(x)k_j
             \le p_{t,-L}(x_0)+\gamma/8+P\kappa .
\end{equation}
The estimate is independent of the separation between systems
in $L$ and includes $L=D$, when $p_{t,-L}$ is constant.

For \eqref{matchlocal}, the strict decrease argument of
Proposition~\ref{matchfacets} gives a common closed ball
$\mathcal B$ about $x_0$ and $c_0>0$ for the finitely many
$w$. For $x\in\mathcal B$ and $0<c<c_0$, each region of strict
decrease lies in the strip of the piece chosen there. The
strict bounds on the strips persist even if a piece ceases
to be active. Allow a slightly larger ball for the shifted points.

Fix $0<c<c_0$ and $\epsilon>0$. The earlier reference
values agree for $P_w$ and $H$ by Theorem~\ref{powmask}.
Subtracting them in \eqref{matchlocal} and maximizing over
$S$ gives, for all
sufficiently large $t$,
\[
 \sup_{\substack{w\in S,\ x\in\mathcal B\\P_w}}
      \big(p_{P_w,t}(x)-p_t(x-c\sigma(w))\big)
 \le\epsilon/3,\qquad \lambda=c/t .
\]
The threshold for $t$ may depend on $c,\epsilon$ and the
fixed systems, including the intervals and meshes. It is
independent of $A,N$ and all subsequent choices in the walk.

For $\kappa>0$ choose, at each $w\in S$, a functional $P_w$
within $N\epsilon/3$ of the supremum at $A$. Then
\[
 \begin{aligned}
 \Phi(A,x)-c\kappa y_w(A)
   &\le \Phi_{P_w}(A,x)+\epsilon/3\\
   &\le p_{P_w,t}(x)+\epsilon/3\\
   &\le p_t(x-c\sigma(w))+2\epsilon/3 .
 \end{aligned}
\]
Approximate the last supremum within $\epsilon/3$ by a
component $A'$ at $x-c\sigma(w)$. This gives
\begin{equation}\label{walkback}
 \Phi(A',x-c\sigma(w))\ge
              \Phi(A,x)-c\kappa y_w(A)-\epsilon .
\end{equation}

Suppose no corrected component with $\kappa>\kappa_0$
satisfies \eqref{simuldom}. At each such component put
$\sigma_i=(\sigma_i(w))_{w\in S}$, $y(A)=(y_w(A))_{w\in S}$
and
\[
 \mathcal K(A)=\sum_{j\in D}\frac{k_j}{\kappa}
                     \operatorname{conv}\{\sigma_i:i\in\mathcal I_j\}.
\]
The failure of the inequalities means precisely that
\[
       \mathcal K(A)\cap\big(y(A)+\eta\one-\R_{\ge0}^{S}\big)
                =\varnothing ,
\]
where $\one$ is the vector of ones. These convex sets are
compact and closed, respectively. In strictly separating them,
orient the linear form $a$ to have larger values on
$\mathcal K(A)$. The negative coordinate rays in the second
set force $a_w\ge0$. Normalize by $\sum_w a_w=1$ and minimize
on each convex hull to obtain
\begin{equation}\label{walkseparate}
 \sum_{j\in D}k_j m_j
    >\kappa\left(\eta+\sum_{w\in S}a_w y_w(A)\right),
 \qquad m_j=\min_{i\in\mathcal I_j}a\cdot\sigma_i .
\end{equation}
We may choose $a$ anew at each component and each $x$.

Put $\Gamma=\sum_w a_w\sigma(w)$. Conditionally on the
present component and intercepts choose the displacement
\[
 \Delta x=
 \begin{cases}
      -c\sigma(w)&\text{with probability }a_w/2\quad(w\in S),\\
       c\Gamma&\text{with probability }1/2 .
 \end{cases}
\]
In the first case take the component in \eqref{walkback}.
For the second, first raise all intercepts of each new
system $j$ by $cm_j$, reaching $x_{\rm int}$. Its reference
value is unchanged. Thus
\[
 \Phi(A,x_{\rm int})=\Phi(A,x)+c\sum_{j\in D} k_jm_j .
\]
On the segment from $x_{\rm int}$ to $x+c\Gamma$ each
originally active intercept changes by $c(\Gamma_i-m_j)\ge0$.
The others decrease by $cm_j$, but remain inactive on
the whole segment. For fixed $s$, $(W_j(s))_+$ is piecewise
affine along the segment. Wherever positive it is given
piecewise by originally active forms and is therefore
nondecreasing. The earlier systems stay fixed.
Applying \eqref{powenv} with each list's own reference
values subtracted gives
\[
 p_t(x+c\Gamma)\ge p_t(x_{\rm int})\ge\Phi(A,x_{\rm int}).
\]
We can thus take a component at $x+c\Gamma$ with
$\Delta\Phi\ge c\sum_{j\in D} k_jm_j-\epsilon$.

Write $\E_{\rm cur}$ for conditional expectation at the
current step. By \eqref{walkseparate},
\[
 \begin{aligned}
 \E_{\rm cur}\Delta x&=\tfrac c2\Big(\Gamma-\sum_w a_w\sigma(w)\Big)=0,\\
 \E_{\rm cur}\Delta\Phi
 &\ge\tfrac c2\Big(\sum_{j\in D} k_jm_j
               -\kappa\sum_{w\in S}a_w y_w(A)\Big)-\epsilon\\
 &>c\kappa_0\eta/2-\epsilon .
 \end{aligned}
\]
Set $\beta_0=\kappa_0\eta/4$ and $\epsilon=c\beta_0$.
For a component requiring correction apply
Lemma~\ref{simulnorm} with $\Delta x=0$, choosing $c$ so
small that $\Delta\Phi\ge a_0\ge c\beta_0$. Thus at every
step, independently of $a$,
\[
    \E_{\rm cur}\Delta\Phi\ge c\beta_0,\qquad
    |\Delta x|\le cL_0,\qquad L_0=1+\max_w|\sigma(w)|.
\]

The assumed bound on $G_t(L)$ permits a starting component at
$x_0$ with
\[
       \Phi_{\rm start}>p_{t,-L}(x_0)+P\kappa_0+3\gamma/4 .
\]
Fix $r_0>0$ so that the ball of radius $2r_0$ about $x_0$
lies in $\mathcal B$ and in the neighborhood on which
\eqref{walkdelete} and \eqref{walkbounded} hold.

\proofstep{First conclusion by quadratic penalization}
Use the Euclidean norm in the finite space of intercepts.
The preceding expectations at a fixed state are just finite
weighted sums. We spell out the choice of constants, since
the separating form and the number of copies are allowed
to vary. Write $d_0$ for the number of intercepts and put
\[
 M_\sigma=\max_{w,i}|\sigma_i(w)|,\qquad
 C_{\rm pen}=\frac{C_*-H(T)+\gamma+1}{r_0^2}.
\]
Every $m_j$ lies in $[0,M_\sigma]$. Consequently
\[
 |x_{\rm int}-x|\le c\sqrt{d_0}M_\sigma,\qquad
 |c\Gamma|\le c\max_w|\sigma(w)|.
\]
After fixing the smaller ball choose $0<c<c_0$ sufficiently
small that
\[
 c\max\{L_0,\sqrt{d_0}M_\sigma\}\le r_0,\qquad
 c\beta_0\le a_0,\qquad C_{\rm pen}cL_0^2\le\beta_0/2 .
\]
These are conditions on fixed data. With $\epsilon=c\beta_0$
take $t$ above the uniform thresholds already specified and
satisfying the hypothesis on $G_t(L)$. In particular
\eqref{walkback} is available at all the points used below.
For $|x-x_0|<r_0$ the intermediate point and all trial points
lie in the closed ball of radius $2r_0$. The intervening
segment lies there by convexity.

Let $\mathcal A_t(x)$ comprise all nonzero components at $x$
allowed in the definition of $p_t(x)$, before imposing the
correction bounds. Put
\[
 \begin{aligned}
 V(A,x)&=\Phi(A,x)-C_{\rm pen}|x-x_0|^2,\\
 V_*&=\sup_{\substack{|x-x_0|\le2r_0\\A\in\mathcal A_t(x)}} V(A,x),
 &\delta_*&=\min\{\gamma/4,c\beta_0/4\}.
 \end{aligned}
\]
The starting component and \eqref{walkbounded} give
$H(T)<\Phi_{\rm start}\le V_*\le C_*$. Choose $V(A,x)>V_*-\delta_*$.
No compactness of the class of components is needed.
For $|x-x_0|\ge r_0$ we would have
\[
 V(A,x)\le C_*-C_{\rm pen}r_0^2=H(T)-\gamma-1 .
\]
For $\kappa\le\kappa_0$, including $\kappa=0$,
\eqref{walkdelete} would give
\[
 V(A,x)\le p_{t,-L}(x_0)+\gamma/8+P\kappa_0
                  <\Phi_{\rm start}-5\gamma/8 .
\]
Both are impossible. If correction were needed, the
replacement at the same $x$ would increase $V$ by at least
$a_0\ge c\beta_0>\delta_*$. Thus the selected component is
corrected and $\kappa>\kappa_0$.

If \eqref{simuldom} fails, use \eqref{walkseparate} at this
one state. Denote the successor pairs by $(A_\ell,x_\ell)$
with weights $p_\ell=a_w/2$ for $\ell=w$ and $p_+=1/2$.
Writing $h_\ell=x_\ell-x$, we obtain
\[
 \begin{aligned}
 \sum_\ell p_\ell h_\ell&=0,\qquad
 \sum_\ell p_\ell|h_\ell|^2\le c^2L_0^2,\\
 \sum_\ell p_\ell\big(|x_\ell-x_0|^2-|x-x_0|^2\big)
 &=2\left\langle x-x_0,\sum_\ell p_\ell h_\ell\right\rangle
                      +\sum_\ell p_\ell|h_\ell|^2,\\
 \sum_\ell p_\ell V(A_\ell,x_\ell)
 &\ge V(A,x)+c\beta_0-C_{\rm pen}c^2L_0^2\\
 &>V_*-\delta_*+c\beta_0/2>V_* .
 \end{aligned}
\]
Each term being averaged is at most $V_*$, even if its
component requires correction or uses a different number of
copies. This contradiction proves \eqref{simuldom}. For the
last assertion of the theorem, fix $\gamma$ in the indicated
open interval. The same $c$ works on the unbounded set of
$t$ for which the strict lower bound holds.

\proofstep{Second conclusion by a stopped walk}
We return to the supposition preceding \eqref{walkseparate}.
This argument uses only the estimates before the first conclusion
and the restrictions ensuring that trial points remain in the
larger ball. Start at the component of value $\Phi_{\rm start}$ and use
the indicated transition weights anew at each state.

Stop at the first corrected
component with $\kappa\le\kappa_0$, the first point with
$|x-x_0|\ge r_0$, or $J_0=\lceil c^{-2}\rceil$ steps,
whichever comes first. The family is finite and $a$ ranges
over the probability simplex, so the $m_j$ are uniformly
bounded. For all sufficiently small $c$, both possible types
of subsequent point and the intermediate point therefore lie
in the ball of radius $2r_0$ up to and including the stopping
time $\nu$.

The walk has finitely many possible paths. Since
$\E_{\rm cur}((x-x_0)\cdot\Delta x)=0$, summing up to $\nu$
gives
\[
 \E\Phi_{\rm end}\ge\Phi_{\rm start}+c\beta_0\E\nu,\qquad
 \E|x_{\rm end}-x_0|^2\le c^2 L_0^2\E\nu .
\]
Put $C_0=C_*-H(T)+1$ and let $\mathcal E$ denote the event
$|x_{\rm end}-x_0|\ge r_0$ or $\nu=J_0$. By \eqref{walkbounded},
\[
 \E\nu\le\frac{C_0}{c\beta_0},\qquad
 \Prob(\mathcal E)\le
   \left(\frac{c^2L_0^2}{r_0^2}+\frac1{J_0}\right)
                        \frac{C_0}{c\beta_0}=O(c).
\]
Outside $\mathcal E$, \eqref{walkdelete} gives
$\Phi_{\rm end}\le\Phi_{\rm start}-\gamma/2$.
In all cases the increase is at most $C_0$. Thus
\[
 0\le\E\Phi_{\rm end}-\Phi_{\rm start}
   \le-\tfrac\gamma2\big(1-\Prob(\mathcal E)\big)
                       +C_0\Prob(\mathcal E)<0
\]
for sufficiently small $c$, a contradiction. All bounds
on $c$ precede the choice of $t$ and the successive
applications of strict separation.
\end{proof}

\subsection{Omitting systems under a strict lower bound}\label{ss:omitting-systems-under-a-strict-lower-bound}

\sectionopening{In this subsection, we bound the change of the
normalized supremum when some systems are omitted. We give the
estimate for geometrically spaced centers in the form used in
Section~\ref{uppersec}.}

\begin{lemma}\label{simulomit}
Fix the graph tensor, systems, degree bounds, $L,P$ and
local data under the hypotheses of Theorem~\ref{simulmain},
without imposing a lower bound on $G_t(L)$. For some
$r>0$ suppose that for every $j\in D$ and $i\in\mathcal I_j$,
\begin{equation}\label{simulgain}
             \sum_{w\in S}n_w\sigma_i(w)\ge h_j+r .
\end{equation}
Let $U\ge0$ bound $\sum_{j\in C}U_j$ on corrected components
for all sufficiently large $t$. Then
\begin{equation}\label{simulfinal}
 \limsup_t G_t(L)\le
       \frac{4P}r\left(U+2e^{-r/2}\sum_{j\in D}1/s_{0j}\right).
\end{equation}
\end{lemma}
\begin{proof}
Since $k\log(eD/k)\le D$ for $0\le k\le D$, one may always
take $U=2\sum_{j\in C}(1+h_j)/s_{0j}$. For any such bound
$U$, suppose \eqref{simulfinal} fails. Set
\[
  \kappa_0=\frac4r\left(U+2e^{-r/2}\sum_{j\in D}1/s_{0j}\right).
\]
Choose $\gamma,\eta>0$ with $G_t(L)>P\kappa_0+\gamma$ along
an unbounded sequence and $\eta\sum_{w\in S}n_w\le r/8$.
For the components of Theorem~\ref{simulmain},
\eqref{walkheight}, \eqref{simuldom} and \eqref{simularch} give
\[
 \begin{aligned}
  \sum_{j\in D}k_j(h_j+r)-r\kappa/8
     &\le \kappa\sum_{w\in S}n_w y_w(A)\\
     &\le U+\sum_{j\in D} U_j+o_t(1).
 \end{aligned}
\]
Using $k\log(eD/k)\le (r/2)k+De^{-r/2}$ and $D_j\le2/s_{0j}$,
we obtain
\[
    \frac{3r}8\kappa\le U+2e^{-r/2}\sum_{j\in D}1/s_{0j}+o_t(1)
                        =\frac r4\kappa_0+o_t(1),
\]
contrary to $\kappa>\kappa_0$ since $\kappa_0>0$ is fixed.
\end{proof}

\begin{corollary}\label{simulprefix}
Take $n$ elementary systems at each of $b$ centers
$S_1,\ldots,S_b$, with $S_{l+1}\le e^{-\beta}S_l$ for some
$\beta>0$. At $S_l$ let $s_{0j}=S_l/2$ and $\sup W_j\le3S_l$.
Assume the hypotheses of Lemma~\ref{simulomit} for each list
of the first $l$ centers, $1\le l\le b$, deleting only
the systems at $S_l$, with the same earlier family, $r$
and $U$. Then
\[
 \limsup_t G_t(D)\le
  \frac{12}{r(1-e^{-\beta})}
        \left(S_1 U+4nb e^{-r/2}\right).
\]
\end{corollary}
\begin{proof}
Apply \eqref{simulfinal} to the first $l$ centers, deleting
only the systems at $S_l$. We may take $P=3S_l$ when the
bound is strict at the prescribed intercepts, as in our
application. In general use $P=3S_l+\varepsilon$ on a
sufficiently small ball and let $\varepsilon\downarrow0$.
The increments telescope, giving
\[
 \limsup_t G_t(D)\le
 \frac{12}r\sum_{l=1}^b\left(
      S_l U+4n e^{-r/2}\sum_{i\le l}\frac{S_l}{S_i}\right).
\]
For the last step use the geometric series bounds
\[
 \begin{aligned}
 \sum_{l=1}^b S_l&\le S_1\sum_{a=0}^{b-1}e^{-a\beta}
       \le\frac{S_1}{1-e^{-\beta}},\\
 \sum_{i\le l}\frac{S_l}{S_i}&\le\sum_{a=0}^{l-1}e^{-a\beta}
       \le\frac1{1-e^{-\beta}} .
 \end{aligned}
\]
\end{proof}

\section{The arithmetic upper bound for mixed residue fields}
\label{uppersec}

\sectionopening{In this section, we apply the simultaneous
comparison of Section~\ref{simulsec} to graph tensors over
a number field. Three families of intervals give the required
polynomial depths. Interpolation with one additional fixed
index then recovers the integral functions. We follow the choice
of functions and the local condition in \cite[\S5]{E}.
The argument uses neither of the two main tensor bounds
of \cite{E}.}

\subsection{Hypotheses and the upper bound}\label{ss:hypotheses-and-the-upper-bound}

\sectionopening{In this subsection, we state the prime sum
hypothesis and the conditions on the functions $x_i$ and $y_j$.
The local condition uses the auxiliary algebras of
Section~\ref{atomtransfersec} at the places above each prime
under consideration.}

Take $K,q,\mathfrak q,d,\delta,\xi,b$ as in
Section~\ref{sec:notation}, with $q$ odd. Fix the pair
$(H,J)$ of Lemma~\ref{simultower} and put
\[
 h\in\operatorname{Gal}(K/\Q),\qquad
 \theta=h^{-1},\qquad D=(1,0).
\]
In this section the digit order $m$ is any power of $q$ with
\begin{equation}\label{upperorder}
       X^{1/2-\delta}/q\le m\le X^{1/2-\delta/2}.
\end{equation}
Thus $\log m\asymp\log X$, $Xm^{-5\xi}>m$ and
\[
 \frac{m^{2+61\xi}}X\le X^{-\delta+(1/2-\delta/2)61\xi}=o(1).
\]
The lattice multiplicity in Section~\ref{sec:lattice} stays
unchanged. For each $X,m$ choose one $F=F_e$ with
$Q=|k_e|$ and $\log Q=O_q(\log m)$.

Let $L^\circ\subset[m^{-\xi},m^\xi]$ be a finite union of
closed intervals. For the last two groups we require
\begin{equation}\label{upperlength}
           m\big(b-|L^\circ|_{\log}\big)_+=o(1).
\end{equation}
In particular $|L^\circ|_{\log}\ge b-m^{-3}$ suffices.
We specify the additional conditions on the dilations
$\mathcal H$ only when estimating the first group.

Take a finite graph tensor $T$ as in Section~\ref{powmasksec}.
A function $f$ of the central index is given on $U$ if
$U$ is the convex hull of a nonempty finite set of points
at each of which the indices determine $f$.
Write $h_U$ for its support function. Assume the following conditions
with uniform estimates as $X\to\infty$.
\begin{enumerate}
\item The central index determines functions $y_j$ and
auxiliary functions $x_i$ with
\[
 \begin{aligned}
  y_j&\in\OO,& |y_j|&\le e^{H_*},& H_*&\ge0\quad(1\le j\le n),\\
  x_i&\in\mathcal O_F,& |x_i|&\le e^{h_i},& h_i&\ge0 .
 \end{aligned}
\]
Here $n\ge1$ and the bounds hold at every embedding and
every value of the index. Each $x_i$ is given on $K_i\ni O$
and $\bar x_i=x_i\bmod\mathfrak a_e$ belongs to $\F_{q_i}$
for some $q_i\in\{q,Q\}$.
\item Choose $v_i,s_i>0$. Let $S_i\subset[s_i,\infty)$
have $J_i$ compact interval components, possibly singletons,
with
\begin{equation}\label{uppertile}
 |S_i|_{\log}=\log q_i,\qquad
             \bigcup_{k\in\Z}q_i^k S_i=(0,\infty).
\end{equation}

For some fixed $C_0\ge1$ assume
\[
 \max\left\{v_i,J_i,1/s_i,\frac1n\sum_\ell 1\right\}
                   \le\exp((\log m)^{C_0})
\]
for every $i$, where the sum counts the auxiliary functions
with multiplicity. Require also
\begin{equation}\label{upperbudget}
 \sum_i(1+h_i)\alpha_i/s_i\le n m^{2+50\xi},\qquad
 \alpha_i=\int_{\{s>0,\ h_{K_i}\le2v_i s\}}s\,d\mu
\end{equation}
on the unit circle, with $s(P)=D\cdot P$.
\item For every unramified prime $p\ge X m^{-5\xi}$ take
all choices
\[
       v\mid p,\qquad\Frob_v=\theta,\qquad
       w\mid v\text{ in }F,\qquad l\in L^\circ .
\]
Let $h_w=\Frob_{w/p}^{-1}$ be the inverse of arithmetic
Frobenius over $\Q$. Apply automorphisms before reducing,
and use the same notation for the images in the algebra.
For every auxiliary algebra of Section~\ref{atomtransfersec}
over the residue field at $w$, require
\begin{equation}\label{uppertest}
 \left.
 \begin{aligned}
  \tau(f,P)&=m &&(f\text{ given on }U,\ h_U(P)>3/4),\\
  \tau(h_w(x_i),P)&\ge1 &&
   (ls(P)\in\operatorname{int} S_i,\ v_i s(P)>3/4)
 \end{aligned}
 \right\}
 \ \Longrightarrow\
 \begin{aligned}
  &\tau(h(y_j),P)=m\\
  &\quad(s(P)=1).
 \end{aligned}
\end{equation}
The first hypothesis ranges over all residue-field-valued
functions given on $U$. For each $j$ the conclusion holds on
the entire fiber, including both infinite vertical directions.
Alternatively, in the applications to strip decompositions one
may require the normalized finite calculation of
Corollary~\ref{vthreeplane} for the same local data in place
of the implication on the compact space. The two hypotheses
are sufficient separately. For the tensors constructed in
Proposition~\ref{carryfree} we use the finite calculation,
and prove the compact-space assertion as well.
\end{enumerate}

Put $V=1/100$. Form $T^+$ from $T$ by adjoining basis
indices for $\bar x_i$ at $v_iD$ and for the exact values
of $y_j$ at $VD$. Equal values of a function correspond
to the same basis vector.

\begin{theorem}\label{uppermain}
Assume \eqref{upperorder}, the three conditions above,
\eqref{upperlength} and $H_*\le mb/d+o(\log m)$.
Let $\mathcal H\subset[m^{-\xi},m^\xi]$ have
$\asymp\log m$ closed interval components, each of
logarithmic length at least a fixed positive constant.
Suppose
\begin{equation}\label{upperprime}
 \inf_{a\in\mathcal H}
 \sum_{ap/X\in L^\circ} d_p\log p
 \sum_{v\mid p} n_{v,K}\one_{\Frob_v=\theta}
                   \ge b/d+m^{-1+\xi}.
\end{equation}
Here $n_{v,K}=[K_v:\Q_p]/d$ and the primes are unramified.
Then
\begin{equation}\label{upperineq}
 J(T^+)-H(T)\le \mathcal B+o(n),\qquad
 \mathcal B=\sum_i\log q_i\,
              \big(W(K_i\cup\{v_iD\})-W(K_i)\big).
\end{equation}
The choice of $T$, the functions and $n$ may depend on
$(H,J)$. The error divided by $n$ tends to zero uniformly
over the stated range of $m$ for fixed uniform bounds in
the hypotheses.
\end{theorem}

We use \eqref{upperprime} only for the first group in
Theorem~\ref{uppermain}. Lemmas~\ref{upperauxiliary},
\ref{uppercentral}, \ref{upperlater}, \ref{upperexactbound}
and~\ref{upperresbound} below require no such hypothesis or
lower bound on the component lengths of $\mathcal H$. We
use them with a different first group in Sections~\ref{bridge}
and~\ref{mixmeasure}. We first let $t\to\infty$ at fixed
arithmetic data and fixed finite systems. Uniform estimates
as $X\to\infty$ apply to the resulting bounds.

\subsection{The angular integral for the auxiliary functions}\label{ss:the-angular-integral-for-the-auxiliary-functions}

\sectionopening{In this subsection, we bound the contribution
of the auxiliary functions $x_i$ to the normalized supremum
and to the coefficient estimate in Section~\ref{bridge}.
The piecewise affine functions, their
simultaneous shift and the three successive depths used below
follow \cite[\S\S12.1--12.2]{E}.}

On $s>0$ put $P=(s,su)$. The change of variables in
\eqref{atomcharge} gives
\[
 d\Lambda=\frac{ds}{s^2}\,d\omega(u),\quad
 d\omega(u)=\frac{du}{2(1+u^2)^{3/2}},\quad
 \Delta_i(v)=\int(v-h_{K_i}(1,u))_+\,d\omega(u).
\]
Since $O\in K_i$, only $s>0$ contributes to the width
increment in \eqref{upperineq}. Thus
\[
 W(K_i\cup\{v_iD\})-W(K_i)=\Delta_i(v_i),\qquad
 \alpha_i=\omega\{h_{K_i}(1,u)\le2v_i\}.
\]
Take
\[
        \eta_{\rm net}=\exp(-(\log m)^{C_0+2}),\qquad \rho=\eta_{\rm net}^2/4 .
\]
Use a logarithmic $\rho$-net on each component of $S_i$,
with $N_i\le2J_i+4\log(q_i)/\eta_{\rm net}^2$ centers in all.
At every such center $c$ take the elementary system for
$x_i$ associated with
\[
 \begin{aligned}
 T_c(s)&=(1+\eta_{\rm net})v_i s-(v_i/\eta_{\rm net})|s-c|,\\
 L_i(P)&=\max\{h_{K_i}(P),\max_c T_c(s)\}.
 \end{aligned}
\]
Write $I_i$ for this family of systems for $x_i$. Take
\[
 R_0=\log\Big(2+\frac4n\sum_i N_i/s_i\Big),\qquad
      \tau>0,\qquad \tau\sum_i(h_i+R_0)\le n .
\]

\begin{lemma}\label{upperauxiliary}
Assume \eqref{upperorder} and conditions \textup{(1)--(2)}
above. For all sufficiently large $m$, the systems in $I_i$
have cutoff $s_i/2$ and give $x_i$ a representation at
depth $L_i(P)$, with
\[
  L_i(P)\ge v_i s\qquad
  \big(s>0,\ \operatorname{dist}(\log s,\log S_i)\le\rho\big).
\]
Adjoining all these systems to $T$ increases the normalized
supremum for $H$, after reference subtraction, by at most
$\mathcal B+o(n)$ uniformly in $t$.

In the presence of
any additional elementary systems as in Section~\ref{simulsec},
\eqref{simulcap} holds with $C_{I_i}=2\alpha_i/s_i$. For
$j\in I_i$ use height bound $h_i$ and cutoff $s_i/2$.
For corrected components of Lemma~\ref{simulnorm} with these
bounds and the above $\tau$, put $U_{\rm low}=
\sum_i\sum_{j\in I_i}U_j$. Uniformly in the additional
systems,
\begin{equation}\label{upperold}
 \begin{aligned}
 U_{\rm low}&\le 2\sum_i(h_i+R_0)\alpha_i/s_i
                        +4e^{-R_0}\sum_i N_i/s_i+n\\
            &\le n m^{2+60\xi}.
 \end{aligned}
\end{equation}
\end{lemma}
\begin{proof}
For large $m$ the two affine constituents of $T_c$ have
opposite slope signs and $T_c(s)<0$ for $s\le s_i/2$.
On this interval the increasing constituent is strictly
smaller. The values at the vertices of $K_i$ give depth
$h_{K_i}$ by Lemma~\ref{powrules}. Together with the
representations at the centers this gives depth $L_i$.
Within logarithmic distance $\rho$ of $S_i$, some center
satisfies
\[
 |\log(s/c)|\le2\rho
 \ \Longrightarrow\ |1-c/s|\le e^{2\rho}-1\le\eta_{\rm net}^2
 \ \Longrightarrow\ L_i(P)\ge v_i s.
\]
Conversely $T_c(s)>0$ implies $s>0$ and
$|1-c/s|<\eta_{\rm net}(1+\eta_{\rm net})$, hence $|\log(s/c)|<2\eta_{\rm net}$ for
large $m$. The logarithmic length of this neighborhood of
$S_i$ is at most $\log q_i+4J_i\eta_{\rm net}$. By \eqref{powenv}
the increment for $I_i$ after reference subtraction is
at most the integral of $(\max_c T_c-h_{K_i})_+$ against
$\Lambda$, even if another family uses the same function.
Since $T_c(s)\le(1+\eta_{\rm net})v_i s$, the sum is bounded by
\[
 \begin{aligned}
 &\sum_i(\log q_i+4J_i\eta_{\rm net})\Delta_i((1+\eta_{\rm net})v_i)\\
 &\hspace{12mm}\le\mathcal B+O\left(\eta_{\rm net}\sum_i v_i(\log q_i+J_i)\right)
 =\mathcal B+o(n).
 \end{aligned}
\]
Here $0\le\Delta_i(v)\le v$ for $v\ge0$ and $\Delta_i$
is $1$-Lipschitz since $\int d\omega=1$. After division
by $n$ the error is
$O(\eta_{\rm net}\exp(O((\log m)^{C_0})))=o(1)$ by condition
\textup{(2)}.

Now allow additional elementary systems. Increasing all
intercepts in $I_i$ by the same sufficiently small
$\epsilon>0$ preserves the reference suprema. The shifted
functions remain below $h_{K_i}$ outside
$\{s\ge s_i/2,\ h_{K_i}(P)\le2v_i s\}$. Indeed they stay
negative for $s\le s_i/2$ and are at most
$(1+\eta_{\rm net})v_i s+\epsilon\le2v_i s$ for $s\ge s_i/2$.
Thus \eqref{powenv} gives
\[
 p_t^{I_i,\epsilon}(x)-p_t(x)
   \le\epsilon\alpha_i\int_{s_i/2}^{\infty}\frac{ds}{s^2}
   =2\epsilon\alpha_i/s_i.
\]
This proves \eqref{simulcap} with $C_{I_i}=2\alpha_i/s_i$
uniformly in the additional systems.

For a corrected component of Lemma~\ref{simulnorm},
\[
 \sum_{j\in I_i} k_j\le2\alpha_i/s_i+\tau,\qquad
 D_j\le4/s_i\quad(j\in I_i),\qquad
 \sum_{j\in I_i} D_j\le4N_i/s_i.
\]
Sum $k\log(eD/k)\le R_0k+De^{-R_0}$ and use the choice
of $\tau$ for the first inequality in \eqref{upperold}.
For the second, $4e^{-R_0}\sum_i N_i/s_i\le n$ and
$R_0=O((\log m)^{C_0+2})$, so \eqref{upperbudget}
bounds the first sum by $O(nm^{2+50\xi}(1+R_0))$.
\end{proof}

\subsection{Active affine pieces for the conjugate functions}\label{ss:active-affine-pieces-for-the-conjugate-functions}

\sectionopening{In this subsection, we choose an interval
for each active affine piece. The local calculation of
Section~\ref{atomsec} then applies on the entire interval
with one fixed choice of primes.}

For $z_j=h(y_j)$ take three groups of elementary systems of
successive depths $a=1/2,1/5,1/16$. In each group choose
\[
 0<r_0<\log2,\qquad C>4,\qquad (C-2)(1-e^{-r_0})>1 ,
\]
then $0<r_1<r_0/4$ with $C(e^{r_1}-1)<1/400$.
The first group may have parameters depending on $X$.
Write $\rho_g$ for $r_1$ in group $g=1,2,3$.

After fixing the digit order and all radii, choose
$M_{\rm mesh}$ as below. Let $Q_{\rm mesh}$ interpolate
$(x-1)^2$ on $[0,2]$ with step $1/M_{\rm mesh}$ and extend
it linearly at the ends. For a center $S$ and $x=s/S$ put
\[
 f,g=S\big(ax\pm C(x-1)+Q_{\rm mesh}(x)\big),\qquad
 W=\min(f,g).
\]

\begin{lemma}\label{uppercentral}
For $a\in\{1/2,1/5,1/16\}$, $S>0$, the above $r_0,C,r_1$
and any positive integer $M_{\rm mesh}$, these $f,g$
define an elementary system. Its cutoff can be taken to
be $S/2$, its maximum is $\sup W=aS<3S$ and
\begin{equation}\label{uppercore}
 \{W\ge0\}\subset\{|\log(s/S)|<r_0\},\quad
 W<1.1as\ (s>0),\quad
 W>0.8as\ (|\log(s/S)|\le r_1).
\end{equation}
Each active set has logarithmic diameter at most
$2/M_{\rm mesh}$. With $s_{0j}=S/2$ we have $D_j\le4/S$
on corrected components, independently of $C$.
\end{lemma}
\begin{proof}
The interpolant is convex with slopes in $[-2,2]$ and
$Q_{\rm mesh}(1)=0$. Thus $f,g$ are maxima of affine
pieces with positive and negative slopes, respectively.
The first mesh interval extends to the left, so $g$ has
a unique maximizing piece at zero. We have $f(0)<0<g(0)$
and $0\le Q_{\rm mesh}(x)\le2|x-1|$, whence
\[
 as-CS|x-1|\le W\le as-(C-2)S|x-1| .
\]
The upper bound is maximal at $x=1$ with value $aS=W(S)$.
For $x\le1/2$ it is strictly negative and $f<g$, giving
the cutoff and the assertion about $D_j$ by
Lemma~\ref{simulnorm}. For $x>0$,
\[
 \begin{aligned}
 |\log x|\ge r_0&\ \Longrightarrow\
              |x-1|/x\ge1-e^{-r_0},\\
 |\log x|\le r_1&\ \Longrightarrow\
              |x-1|/x\le e^{r_1}-1.
 \end{aligned}
\]
Since $(C-2)(1-e^{-r_0})>1$ and $1/400<0.2a$ for every
depth, this proves \eqref{uppercore}. Each active set
lies within one mesh interval and $1/2<x<2$, so its
logarithmic diameter is at most $2/M_{\rm mesh}$.
\end{proof}

We call $|\log(s/S)|\le r_1$ the central interval of
radius $r_1$.

Choose $2/M_{\rm mesh}<\min(\rho,\rho_1,\rho_2,\rho_3)/10$.
For each active piece take a point $s_*$ of its active set
and a closed interval $I$ containing that set in its interior,
such that for $\sigma\in I$,
\[
       |\sigma/s_*-1|<0.05,\qquad
       |\log(\sigma/s_*)|<\min(\rho,\rho_1/2,\rho_2/2,\rho_3/2).
\]
By compactness on the common strip, a sufficiently small
ball of intercepts, including the one for the indeterminate,
keeps the active sets in the chosen interiors and all
inactive pieces inactive. Assign primes at the prescribed
intercepts. Keep $s_*,I$ and these primes fixed throughout
the ball, even if $s_*$ leaves the active set or the piece
ceases to be active. The strict decrease argument in
\eqref{matchlocal} permits this choice in \eqref{walkback}.

If $p\ge Xm^{-5\xi}$ is unramified and $ps_*\in L^\circ$,
assign multiplicity $m$ at each $w\mid v\mid p$ with
$\Frob_v=\theta$. The cutoff in \eqref{uppertest} gives $p>m$.
These primes are unramified in $F$ since the cyclotomic
extension is unramified at odd primes. Thus
\[
 h_w(x_i)^p\equiv x_i\bmod p\mathcal O_{F,w},\qquad
 h_w(y_j)=z_j,\qquad \sum_{w\mid v}n_{w,F}=n_{v,K}.
\]
For $l=ps_*$ and $\sigma\in I$ we have $|\log(p\sigma/l)|<\rho$,
so
\[
 \begin{aligned}
 l s(P)\in\operatorname{int} S_i
 &\ \Longrightarrow\
  \operatorname{dist}(\log(p\sigma s(P)),\log S_i)<\rho\\
 &\ \Longrightarrow\ L_i(p\sigma P)\ge p\sigma v_i s(P),\\
 W(\sigma)&<0.55\sigma<2s_*/3<3\sigma/4 .
 \end{aligned}
\]
Apply Corollary~\ref{vthreeplane} in the finite case, or
Corollary~\ref{atomstrip} under \eqref{uppertest}, with
$G=2s_*/3$ over $F\cap\mathcal O_{F_w}$. Its residue
field is that of $F_w$, its maximal ideal is generated by
$p$, and the auxiliary coefficients belong to $F$.
The earlier system alone thus supplies the hypothesis of
Proposition~\ref{matchfacets}.

At the second and third depths we may also use primes
split completely in $K$. Take the preceding central intervals
below $m^{-\xi}$ and the new centers so small that every prime
used in this assignment exceeds $Xm^{-5\xi}$. Let $S'$ be a center at the
immediately preceding depth $a'$ of radius $\rho_{g-1}$.
For $|\log(ps_*/S')|\le\rho_{g-1}/2$ assign multiplicity one
at all places of $F$ above $p$. Since $z_j$ takes values
in $K$, we have $z_j^p\equiv z_j\bmod p$ in each localization.
For $\sigma\in I$,
\[
 |\log(p\sigma/S')|
 \le|\log(ps_*/S')|+|\log(\sigma/s_*)|<\rho_{g-1}.
\]
Thus $pI$ lies in the preceding central interval. Since
$\max I/\min I\le1.05/0.95$ and $a'/a\ge5/2$, choose
\[
               1.1a\max I<G'<0.8a'\min I.
\]
Throughout the strip the preceding system represents $z_j$
at $pP$ with depth greater than $0.8a'p\min I>pG'$.
Lemma~\ref{vthreesplit}, with gap $G'$, gives the required
decomposition of order one. The total weight
above $p$ is $\sum_{w\mid p} n_{w,F}=1$.

Since $ps_*<m^{-\xi}$ in this assignment, the two sets
of primes are disjoint for each
piece, though the assignments may vary from piece to piece.

\subsection{Three groups of intervals}\label{ss:three-groups-of-intervals}

\sectionopening{In this subsection, we choose three successive
families of intervals. The first uses the assumed lower bound
on the prime sum. For the other two we apply the prime theorem
in the fixed field of Section~\ref{sec:notation}.}

Take $B_g$ centers in group $g$ and all $n$ functions $z_j$
at each center, using $H_*$ as their common height bound.
The local calculations for group $g$ use only the earlier
groups and the auxiliary functions $x_i$. For a
piece $i$ put
\[
               \Gamma_i=\sum_{w\in S}n_{w,F}\sigma_i(w).
\]
Here $S$ is the union of the finite sets of assigned places.
If empty, use one place with all assignments zero.
With logarithmic spacing at least $\rho_g$ among the centers,
Corollary~\ref{simulprefix} applies with $\beta=\rho_g$
as soon as \eqref{simulgain} holds.

Hereafter $p_t$ denotes the normalized supremum
\emph{before} subtraction of the reference terms.
The differences $G_t$ include these subtractions as in
Section~\ref{simulsec}.

Under the hypotheses of Theorem~\ref{uppermain}, take
$r_0$ less than one quarter of the common lower bound for
the logarithmic lengths in $\mathcal H$. Use the same fixed
radii in all three groups. For depth $1/2$ take the geometric
midpoints of the components of $X^{-1}\mathcal H$ in decreasing
order. Their logarithmic spacing exceeds $2\rho_1$. The
central intervals are disjoint and lie below $m^{-\xi}$.
Each active point satisfies $Xs_*\in\mathcal H$, so
\[
 ps_*\in L^\circ\quad\Longrightarrow\quad
       p\ge X m^{-2\xi}>m.
\]
By \eqref{upperprime} and the local degree formula,
\[
 \Gamma_i=m\sum_{ps_*\in L^\circ} d_p\log p
                 \sum_{v\mid p}n_{v,K}\one_{\Frob_v=\theta}
       \ge mb/d+m^\xi .
\]
Since $H_*\le mb/d+o(\log m)$, we can take $r=m^\xi/2$
in \eqref{simulgain} for large $m$.

Write $B_t^{(1)}$ for the increment after subtracting the
reference terms. There are $B_1\asymp\log m$ centers, the
largest at most $m^\xi/X$. By \eqref{upperold} and
Corollary~\ref{simulprefix},
\[
 \begin{aligned}
 \frac1n\limsup_{t\to\infty} B_t^{(1)}
 &\ll m^{-\xi}\left(\frac{m^\xi}{X}m^{2+60\xi}
                       +(\log m)e^{-m^\xi/4}\right)\\
 &\ll \frac{m^{2+60\xi}}X+m^{-\xi}(\log m)e^{-m^\xi/4}=o(1)
 \end{aligned}
\]
by \eqref{upperorder}.

For the next lemma we use the representations supplied by
the first group on its central intervals. Write $M_*$ for
the maximum cardinality of the ranges of the $y_j$.

\begin{lemma}\label{upperlater}
Assume \eqref{upperorder}, \eqref{upperlength}, the three
conditions on the functions and $H_*\le mb/d+o(\log m)$.
The earlier family consists of the systems for $x_i$ of
Lemma~\ref{upperauxiliary} and, at each of $B_1$ centers,
the $n$ elementary systems of Lemma~\ref{uppercentral}
of depth $a=1/2$, one for each $z_j=h(y_j)$. Their
$B_1$ central intervals of logarithmic radius $\rho_1$
are disjoint and lie below $m^{-\xi}$. Allow the parameters
of this group to depend on $X$. Assume
\[
   \frac{B_1\rho_1}{4d}\ge 1+H_*-mb/d,\qquad
   \frac{B_1\rho_1}{\log\log m}\longrightarrow\infty .
\]
Neither a bound for the first increment nor the hypothesis
\eqref{upperprime} is required.

For fixed admissible radii $\rho_2,\rho_3$ we can choose
the last two groups with $B_2=\lceil(\log m)^2\rceil$ and
$B_3=O_{K,q,\rho_3}(m)$ centers. For $g=2,3$ set
$R_g=B_{g-1}\rho_{g-1}/(4d)$. The increments $B_t^{(g)}$
after subtracting the reference values satisfy
\[
    \frac1n\limsup_{t\to\infty} B_t^{(g)}
      \ll_{\rho_g}\frac{1+B_g e^{-R_g/2}}{R_g}=o(1).
\]
In the final system each $z_j$ has a representation at
depth at least $Vs$ on a common interval $[A,C']$ with
$0<A<C'$ satisfying \eqref{upperratio} below.
\end{lemma}

\begin{proof}
Fix $X,m$ and the preceding group before choosing the next.
As in \cite[\S12.2]{E}, use either of the weights
\[
       a_p=\frac{\one_{\Frob_p=[\theta]}}{|[\theta]|},
         \qquad a_p=\one_{p\ {\rm split\ in}\ K}.
\]
The Chebotarev prime theorem \cite{Chebotarev} in the form
\cite[(1.1)]{LO} and partial summation give
\[
        \Theta(Y):=\sum_{p\le Y}a_p\log p=Y/d+o_K(Y).
\]
For fixed $0<A<B$ put $u=A/s_*$ and $v=B/s_*$. Since
$d_p=1/p-1/p^2$, another partial summation gives
\[
 \begin{aligned}
 \sum_{A\le ps_*\le B}a_p d_p\log p
  &=\frac{\Theta(v)}v-\frac{\Theta(u)}u
       +\int_u^v\frac{\Theta(y)}{y^2}\,dy
       +O\left(\frac{\log u}u\right)\\
  &=\frac{\log(B/A)}d+o(1)\qquad(s_*\downarrow0).
 \end{aligned}
\]
The error on the first line includes the endpoint at $u$
and the sum with $p^{-2}$. On the second line we used
$\sup_{y\ge u}|\Theta(y)/y-1/d|=o(1)$ and
$\int_u^v dy/y=\log(B/A)$. The first weight is the sum over
the prescribed places of $K$ by Section~\ref{sec:notation}.

For $g=2,3$ let $E'$ be the union of the concentric halves
of the preceding central intervals. At each such center
the preceding system for \emph{each} $z_j$ supplies the
depth in \eqref{uppercore} needed at $pP$. At fixed $X$,
both $L^\circ$ and $E'$ are finite unions, with
$|E'|_{\log}=B_{g-1}\rho_{g-1}$. The first limiting value
multiplied by $m$ is $m|L^\circ|_{\log}/d\ge mb/d-o(1)$ by
\eqref{upperlength}. Thus for all sufficiently small $s_*$,
\[
 \begin{aligned}
 m\sum_{ps_*\in L^\circ}
          \frac{\one_{\Frob_p=[\theta]}}{|[\theta]|}d_p\log p
             &\ge mb/d-1,\\
 \sum_{ps_*\in E'}\one_{p\ {\rm split\ in}\ K}d_p\log p
             &\ge\frac{B_{g-1}\rho_{g-1}}{2d}=2R_g .
 \end{aligned}
\]
Hence $\Gamma_i\ge mb/d-1+2R_g\ge H_*+R_g$.
For $g=2$ the last inequality uses the bound on $B_1\rho_1$,
and for $g=3$ it uses $R_3\gg(\log m)^2$.

Since every active point satisfies $s_*<e^{r_0}S$, multiply
the upper bound on $s_*$ by $e^{-r_0}$ to bound the center
$S$. Decreasing the centers further ensures that all selected
primes exceed both $m$ and $Xm^{-5\xi}$ and that the new
central intervals lie below $m^{-\xi}$. This choice needs
no uniformity in the number or lengths of the preceding
intervals or in the auxiliary field.

At depth $1/5$ use the $B_2$ centers with logarithmic spacing
$3\rho_2$. For the fixed preceding family we may take
$U=2\sum_j(1+h_j)/s_{0j}$ in \eqref{simulfinal}, summing
only over that family, by Lemma~\ref{simulomit}. This
bound is finite before the new centers are chosen.
Choose the largest center $S$ so small
that $SU\le n$. Corollary~\ref{simulprefix} with $r=R_2$
gives the asserted bound, since
\[
 R_2/\log\log m\to\infty\quad\Longrightarrow\quad
           B_2 e^{-R_2/2}=o(1).
\]

At depth $1/16$, the inverse embedding matrix in a fixed
integral basis of $K$ bounds each integral coordinate of
$y_j$ by $C_K e^{H_*}$. Thus
\[
    M_*\le (1+2C_K e^{H_*})^d,\qquad
    \log M_*=O_{K,q}(m)
\]
independently of $n,F$. With $U$ now bounding all preceding
systems, choose $S$ below the common cutoff with $SU\le n$.
Take the centers
\[
    S e^{-j\rho_3},\qquad
    0\le j\le J_*=\left\lceil\rho_3^{-1}\log(M_*m^2)\right\rceil .
\]
Thus $B_3=J_*+1=O_{K,q,\rho_3}(m)$ and $B_3e^{-R_3/2}=o(1)$.
The same corollary with $r=R_3$ gives the required estimate.
Each upper limit is taken with finitely many centers fixed.

The last central intervals cover $[A,C']=[Se^{-J_*\rho_3},S]$.
Here the depth exceeds $(0.8/16)s>Vs$ and
$A/C'=e^{-J_*\rho_3}$, so
\begin{equation}\label{upperratio}
              A/C'\le1/(M_*m^2).
\end{equation}
\end{proof}

\subsection{Interpolation in characteristic zero at fixed totals}\label{ss:exact-recovery-at-one-choice-of-totals}

\sectionopening{In this subsection, we recover the integral
values of the functions $y_j$ by interpolation in characteristic
zero. The same estimate will enter the comparison in
Section~\ref{bridgepositive}. For the reduction to the residue
field, compare \cite[\S12.3]{E}.}

\begin{lemma}\label{upperexactbound}
Fix a finite list of elementary systems on $T$ over $F$.
Write $p_t,p_t^+$ for its normalized suprema for $H$ before
and after adjoining the exact indices of all $y_j$ at $VD$.
Suppose that each $z_j=h(y_j)$ has a representation at depth
at least $Vs$ throughout $A\le s\le C'$, with $0<A<C'$.
Under \eqref{upperratio},
\[
                \limsup_{t\to\infty}(p_t^+-p_t)\le 2Vn/m^2.
\]
Here $M_*$ bounds the number of values of each $y_j$.
\end{lemma}

\begin{proof}
Fix a central index $e_*$. For this comparison only, replace
each $z_j$ by $z=z_j+1-z_j(e_*)$, so $z(e_*)=1$.
Adjoining the constant at $VD$ with intercept zero preserves
the supremum by Lemma~\ref{powrules}. Thus $z$ still
has depth at least $Vs$ on $[A,C']$. Retain also its
occurrence at $(O,0)$ by \textup{(O5)}, so the available
depth is nonnegative everywhere.

For each translated function use a new indeterminate $Y$ at
$-VD$ with intercept $b'=VC'$ and an occurrence of $z+Y$
at $VD$ with intercept $-a'=-VA$. Then
\[
 \big(\min(Vs-a',b'-Vs)\big)_+
     \le Vs\,\one_{\{A\le s\le C'\}} .
\]
By Theorem~\ref{powmask} the normalized supremum with these
indeterminates in place of the exact indices equals
\[
 p_t+nL\ell_t((a'+b')/L),\qquad L=2V,\qquad
                 \ell_t(u)=-\log(1-e^{-u/t}).
\]

Fix a component with the exact indices on $N$ copies.
For one translated range $\mathcal X$ of cardinality $N_z$
and an integer $J_0\ge0$, put
\[
 P(U)=\prod_{x\in\mathcal X}(U-x),\qquad
 F_{x,d}(U)=\left(\frac{P(U)}{P'(x)}\right)^d
                  \prod_{y\in\mathcal X\setminus\{x\}}\frac{U-y}{x-y}.
\]
At $z\in\mathcal X$ the first factor vanishes to order $d$
and the second has value $\one_{x=z}$. Thus for $0\le r\le d$,
\[
 [Y^r]F_{x,d}(z+Y)=
 \begin{cases}
     0,&r<d,\\
     \one_{x=z},&r=d,
 \end{cases}
\]
since $[Y]P(x+Y)=P'(x)\ne0$.
For weak compositions $\mathbf d,\mathbf r$
of $J_0$ into $N$ parts it follows that
\begin{equation}\label{upperexact}
 [\mathbf Y^{\mathbf r}]\prod_{l=1}^N F_{x_l,d_l}(z_l+Y_l)
           =\one_{\mathbf d=\mathbf r}\one_{\mathbf x=\mathbf z}.
\end{equation}
Indeed $\mathbf r\ne\mathbf d$ implies $r_l<d_l$ for some $l$.
We recover the exact indices and an independent identity
tensor of dimension $\binom{N+J_0-1}{J_0}$ between $VD$
and $-VD$.

Take one homogeneous component on $N+1$ copies with all old
totals unchanged. For each translated function choose $J_0$
separately and prescribe the totals of $Y$ and $z+Y$, respectively, to be
\[
             J_0,\qquad N_zJ_0+N(N_z-1)
                     =\sum_{l=1}^N\deg F_{x_l,d_l}.
\]
In the extra copy fix every old degree and each new
indeterminate degree at zero. Project the central index to
$e_*$ and all remaining old indices to the corresponding
entries of the graph tensor.

For a monomial of degrees $a_l$ in the factors of
\eqref{upperexact}, give the extra occurrence of $z+Y$ degree
\[
           a_{N+1}=N_zJ_0+N(N_z-1)-\sum_{l=1}^N a_l\ge0 .
\]
It contributes $[Y^0](z(e_*)+Y)^{a_{N+1}}=1$.
All projections on the extra copy are coordinate
projections at the respective points. Summing the monomials
with their coefficients in \eqref{upperexact} is a linear
map at $VD$ on the single prescribed total, leaving the
indices at $-VD$ fixed. The same extra copy works for
all functions. Undoing the translations and applying
$h^{-1}$ to the indices of values is a permutation of
the bases. Thus none of these maps increases $H$.

Repeat the chosen component with exact indices in blocks,
projecting to the original totals in each block. Let the
resulting length $N$ tend to infinity. In addition to the
value for the repeated component with exact indices, the
identity tensor for each function contributes
\[
 L\log\binom{N+J_0-1}{J_0}
             -\frac{(N_z a'+b')J_0+Na'(N_z-1)}t
\]
to the weighted lower bound for the enlarged component.
At fixed $t$, the extra copy contributes $o(1)$ per copy
to the comparison of normalized suprema. Put
$\lambda_z=(N_z a'+b')/L$. By the identity tensor formula,
the limiting expression per copy is maximal for
\[
        J_0/N\longrightarrow(e^{\lambda_z/t}-1)^{-1}
\]
and then equals $L\ell_t(\lambda_z)-a'(N_z-1)/t$.
Taking the supremum over the components with exact indices
bounds $p_t^+-p_t$ by the sum over the functions of
\[
 \frac{a'(N_z-1)}t+
 L\left(\ell_t((a'+b')/L)-\ell_t(\lambda_z)\right).
\]
Since $L=2V$ throughout and $\ell_t(u)=\log(t/u)+o(1)$
at fixed $u>0$, each term tends as $t\to\infty$ to
\[
      2V\log\left(1+\frac{(N_z-1)A}{A+C'}\right)
          \le 2V\frac{M_* A}{C'}\le\frac{2V}{m^2}
\]
by $N_z\le M_*$ and \eqref{upperratio}.
\end{proof}

\subsection{Interpolation over the residue field for disconnected sets}\label{ss:recovery-on-a-disconnected-set-in-the-residue-field}

\sectionopening{In this subsection, we recover the reductions
of the auxiliary functions $x_i$ by Frobenius powers and
Vandermonde inversion. We extend the prime-field calculation
of \cite[Lemma 7.14]{E} to $Q$ values, as needed for the
functions in Section~\ref{highsec}.}

\begin{lemma}\label{upperresbound}
Fix a finite list of elementary systems for integral functions
on $T$, including the systems just constructed for $x_i$.
Assume \eqref{uppertile} and $\bar x_i\in\F_{q_i}$.
Let $p_t^+$ denote the normalized supremum for $H$ with
the exact indices of $y_j$ at $VD$, and $D_t$ the sum of
the reference suprema. Set $C_i=\max S_i$ and
$N_i^{\rm val}=\#\{\text{values of }\bar x_i\}$.
For every $t>0$,
\[
 J(T^+)\le p_t^+-D_t+\frac1t\sum_i(N_i^{\rm val}-1)v_i C_i .
\]
\end{lemma}

\begin{proof}
Reduce the original homogeneous components with the exact
indices of the $y_j$ already adjoined. Their coefficients
are integral, since the interpolation matrices do not occur.
Distinct basis indices stay distinct even for values congruent
modulo $\mathfrak a_e$. By Lemma~\ref{simultower},
$J(\bar A)\le H(A)$ for each such component $A$, so the
normalized supremum over the residue field is at most $p_t^+$.

For $k\ge0$ put $r=q_i^k$. We have $\bar x_i^r=\bar x_i$
and $r$-th powers distribute over sums. By the product
rule at one point in Lemma~\ref{powrules},
\[
 (u;v,b)\ \Longrightarrow\ (u^r;v,rb),\qquad
 v\cdot P+rb=r\big(v\cdot(P/r)+b\big).
\]
This restricts the power indices for $u$ to multiples
of $r$. Raising the identities for $\bar x_i$ therefore
gives depth $q_i^k L_i(P/q_i^k)$ without requiring the
indeterminates to be fixed by Frobenius.

For $C_i<s\le R'$ the covering by $q_i^\Z S_i$ gives
\[
 s/q_i^k\in S_i,\qquad 0\le k\le\log_{q_i}(R'/s_i),
 \qquad q_i^k L_i(P/q_i^k)\ge v_i s .
\]
Take the maximum of these finitely many depths and zero,
using the occurrence of $\bar x_i$ at $(O,0)$. Adjoin
$\bar x_i$ at $v_iD$ with intercept $-v_i C_i$ and no new
indeterminate. Apply Theorem~\ref{powmask} to the single
constituent $v_i(s-C_i)$, strictly negative at zero.
Its reference supremum vanishes by \eqref{powdummy},
so the normalized increase is at most
\[
       v_i\int_{s>R'}s\,d\nu_t\longrightarrow0
               \qquad(R'\to\infty,\ t\text{ fixed})
\]
by the exponential tails. The corresponding integral for
$\Lambda$ may be infinite.

Write $a=N_i^{\rm val}\le q_i$. For the distinct values $x$
of $\bar x_i$, the matrix $(x^r)_{x,\,0\le r<a}$ is invertible.
Thus the powers recover the basis index of $\bar x_i$.
In $N$ copies project each exponent to $0\le r_l<a$ and embed
the arrays in the common space of power indices. Grouping by
the total $R=\sum_l r_l$ gives
\[
 0\le R\le N(a-1),\qquad
        \frac{Rv_iC_i}{tN}\le\frac{(a-1)v_i C_i}{t}.
\]
The right side bounds the loss in weight per copy. There are
at most $N(a-1)+1$ homogeneous components. The direct sum rule
bounds the value of their sum by their largest value plus
$O(\log(2+N))$ for the fixed data.

Repeat a component with the desired index, project to the
totals in each block and let $N\to\infty$ as above. Recover
the auxiliary indices successively, retaining all those
already obtained. The original reference suprema are unchanged
by reduction. If in each system the total occurrence degree
equals the degree extracted in the auxiliary indeterminate,
every nonzero term has degree zero in the associated function.
The reference factors then separate, and common repetitions
approximate their respective suprema. Hence
\[
 J(T^+)+D_t\le p_t^+
           +\frac1t\sum_i (N_i^{\rm val}-1)v_i C_i,
\]
as claimed.
\end{proof}

\begin{proof}[Conclusion of Theorem~\ref{uppermain}]
For the first group obtained from $\mathcal H$ we have
$B_1\rho_1\asymp\log m$ and $H_*\le mb/d+o(\log m)$, so
Lemma~\ref{upperlater} applies. For the full list denote
the increments after reference subtraction by $L_t^{\rm low}$
for the auxiliary systems and $B_t^{(g)}$ for group $g$. Then
\[
    p_t-D_t=H(T)+L_t^{\rm low}+\sum_{g=1}^3 B_t^{(g)} .
\]
By Lemmas~\ref{upperexactbound} and~\ref{upperresbound},
letting $t\to\infty$ at fixed data gives
\[
 \begin{aligned}
 J(T^+)-H(T)&\le \frac{2Vn}{m^2}
      +\limsup_t L_t^{\rm low}+\sum_{g=1}^3\limsup_t B_t^{(g)}\\
 &\le\mathcal B+o(n)\qquad(X\to\infty).
 \end{aligned}
\]
Here Lemma~\ref{upperauxiliary} gives
$L_t^{\rm low}\le\mathcal B+o(n)$ and each of the three
groups contributes $o(n)$ in the upper limit.
This proves \eqref{upperineq}.
\end{proof}

\Needspace{9\baselineskip}
\part{Tensor geometry and additive decompositions over finite fields}\label{part:finite}

\section{Reflection of a distinguished tensor index}
\label{refsec}

\sectionopening{In this section, we prove a reflection inequality
for the permutation of one index in tensor powers. This gives the
initial estimate for each digit in the lower bound of
Section~\ref{carrysec}.}

We use the permutation construction of
\cite[Theorem~16.1 and Lemma~16.6]{E}.
The extension in \cite[Lemma 16.8]{E} is constructed for a
prescribed tensor. We construct one extension for all nonzero
tensors with a distinguished index. Diagonal increments in a
Euclidean region of dimension at most three determine the
limiting gradient of the distance to the additional point
as we approach $H_0$ from above. This identifies the
required midpoint.

\subsection{Spectral points and diagonal tensors}\label{ss:spectral-points-and-diagonal-tensors}

\sectionopening{In this subsection, we recall the spectral comparison
theorem and the geometric properties of diagonal tensors.
The inequalities for adjoining a common index will also be used
in Section~\ref{finsec}.}

In this subsection $k$ is any field. We use natural logarithms
in the statements from \cite[\S\S3--4]{TensorGeom}, multiplying
the spectral functionals there by $\log 2$.

Let $B$ be a finite set with $|B|\ge2$. Write $X\le Y$
when local linear maps send $Y$ to $X$. Use $X^n$ for the
tensor power and $lX$ for $l$ copies in a full direct sum
$\oplus_B$, with disjoint blocks at every point. For
$\varnothing\ne A\subseteq B$, let $D_A(l)$ be the diagonal
of size $l$ on $A$ with trivial factors elsewhere. Put
$E_{xy}(l)=D_{\{x,y\}}(l)$ and $D_B(0)=0$. The unit $1$
has one-dimensional spaces and coefficient one.

A spectral point is a map $\varphi$ to $\R_{\ge0}$ satisfying
\[
 \begin{gathered}
 \varphi(XY)=\varphi(X)\varphi(Y),\qquad
 \varphi(X\oplus_B Y)=\varphi(X)+\varphi(Y),\\
 \varphi(0)=0,\qquad\varphi(1)=1,\qquad
 X\le Y\ \Longrightarrow\ \varphi(X)\le\varphi(Y).
 \end{gathered}
\]
Matrix rank across any fixed nontrivial cut is an example.
The displayed conditions are closed and $\varphi(X)$ is
bounded by the tensor rank of $X$. Thus the spectrum is
compact for pointwise convergence.

We use Strassen's asymptotic spectrum theorem
\cite{Strassen} in the semiring form of
\cite[Definitions 2.4 and 3.1, Theorem 3.22]{WZ}.
For $X,Y\ne0$ it gives
\begin{equation}\label{refstrict}
 \begin{aligned}
 \varphi(X)\le\varphi(Y)\quad(\text{all }\varphi)
 \quad&\Longrightarrow\quad
 X^l\le C_l Y^l\quad(l\ge1),\\
 &\hspace{10mm} C_l\in\Z_{\ge1},\qquad \log C_l=o(l).
 \end{aligned}
\end{equation}

On nonzero tensors modulo local isomorphism, the two
operations and restriction satisfy
\[
 X\le X\oplus_B Y,\qquad
 1\le X\le D_B(\operatorname{rank}X),\qquad
 D_B(r)\le D_B(s)\ \Longleftrightarrow\ r\le s\quad(r,s>0).
\]
These follow from projection, selection of a nonzero entry,
rank decomposition, and rank across a nontrivial cut.
Restriction is compatible with both operations, so this
verifies the preorder hypotheses. Adjoin a formal zero,
neutral for sums and absorbing for products. For a zero
summand in nontrivial ambient spaces, local inclusions
and projections give mutual restrictions between $X\oplus_B0$
and $X$. The spectral points in \eqref{refstrict} extend
uniquely with $\varphi(0)=0$.

The strict form in \cite[Proposition 3.1]{TensorGeom} gives
$X^l\le CY^l$ for a single $C$ when
$\varphi(X)<\varphi(Y)$ at every spectral point. We use
the weak comparison \eqref{refstrict} with $\log C_l=o(l)$.

For $f=a\log\varphi$, $a>0$, set $f(0)=-\infty$,
$e^{-\infty}=0$ and put
\[
 \delta(A)=f(D_A(2))/\log2,\quad
 \delta(X\mid A)=\delta(A\cup X)-\delta(A),\quad
 d(x,y)=\delta(\{x,y\}).
\]
We abbreviate singletons by their points and unions by commas.
Since $D_B(2)=1\oplus_B1$, we have $\delta(B)=a$. More generally,
\[
 2^j\le l^n<2^{j+1}
 \quad\Longrightarrow\quad
 j f(D_A(2))\le n f(D_A(l))\le(j+1)f(D_A(2)).
\]
Thus $f(D_A(l))=\delta(A)\log l$ after dividing by $n$
and letting $n\to\infty$. Pairwise restrictions and equality
of incident indices in a spanning tree $\mathcal T$ on $A$ give
\[
       \operatorname{diam} A\le\delta(A)
                      \le\sum_{\{x,y\}\in\mathcal T}d(x,y).
\]

Adjoin trivial factors on $B\setminus A$ to evaluate tensors on
$A$. Put $e=\delta(A)$. For $e=0$, comparison with a diagonal
of size equal to the tensor rank gives $f(X)=0$ for $X\ne0$.
For $e>0$ it remains to prove that $\exp(f/e)$ on $A$
is additive under $\oplus_A$.

In $(X\oplus_A Y)^n$, local permutations put all terms of type
$j$ into one block $D_A(\binom nj)X^jY^{n-j}$. Each block is
a restriction of the whole. Conversely the sum of the blocks
is a restriction of their full direct sum on $B$. Thus for
$X,Y\ne0$,
\[
 0\le nf(X\oplus_A Y)-
 \max_{0\le j\le n}\left(e\log\binom nj+jf(X)+(n-j)f(Y)\right)
 \le a\log(n+1).
\]
After division by $e$ and exponentiation, that maximum
is the largest term in
$(\exp(f(X)/e)+\exp(f(Y)/e))^n$. Its ratio to the sum
is between $1/(n+1)$ and $1$. Taking $n$-th roots proves
additivity in the limit. Zero summands may be omitted.

The tree bounds for triples give the triangle inequality for
$d$. To move an index of dimension $q_i$ from $x_i$ to $y_i\ne x_i$,
contract it against $E_{x_i y_i}(q_i)$ at $x_i$. Moving in
both directions gives, for $T\ne0$,
\[
  |f(T;\mathbf x)-f(T;\mathbf y)|
              \le \sum_i d(x_i,y_i)\log q_i .
\]
Thus identifying points at distance zero preserves all values.

\begin{definition}[Spectral space]\label{refspace}
Following \cite[\S3.2]{TensorGeom}, a spectral space over $k$
is a metric space $(M,d)$ with values $f(T;\mathbf x)$ for
every finite placement of tensor indices in $M$. We group
indices at coincident points. Inserting trivial factors
preserves the values. We require $f(0)=-\infty$ and value zero
for nonzero tensors at a single point. For finite nonempty
$A\subseteq M$ put
\[
 \delta(A)=\frac{f(D_A(2))}{\log 2}.
\]
We require $\delta(\{x,y\})=d(x,y)$. For each $A$ of
positive diameter we require $\delta(A)>0$ and one spectral
point $\varphi_A$ on $A$ such that
\[
            f(T)=\delta(A)\log\varphi_A(T)
                 \qquad(0\ne T\text{ on }A).
\]
A spectral extension is an isometric embedding preserving
every placed tensor value.
\end{definition}

The preceding argument gives a spectral space on the metric
quotient of $B$. By \cite[Proposition~3.3]{TensorGeom}, every
spectral space has a complete geodesic spectral extension.
The same proposition gives stability under positive rescaling
of distances and values, completion and pointed metric
ultralimits, with simultaneous limits on all placed tensors.
By \cite[Theorem~3.4]{TensorGeom}, every complete geodesic
spectral space is CAT$(0)$.
See also \cite[\S2.3, Corollary~3.4 and Theorem~4.3]{Euclidean}.

In particular, at the point $m_t=[x,y]_t$ a fraction $t$ of
the way along the geodesic, we have
\[
 d(z,m_t)^2\le (1-t)d(z,x)^2+t d(z,y)^2
                                      -t(1-t)d(x,y)^2 .
\]
For $T\ne0$ and a common $0\le t\le1$,
\cite[Lemma~3.2]{TensorGeom} gives joint convexity
\begin{equation}\label{refjoint}
 f\big(T;([x_i,y_i]_t)_i\big)
 \le (1-t)f(T;\mathbf x)+t f(T;\mathbf y).
\end{equation}

For any nonempty finite $A$ in an isometrically embedded
convex region of $\R^D$, \cite[Theorem~4.2]{TensorGeom} gives
\begin{equation}\label{refwidth}
        \delta(A)=\sqrt{2\pi}\,\E\max_{x\in A}G\cdot x,
                   \qquad G\sim N(0,I_D).
\end{equation}
This extends the flat formula of \cite[Theorem~5.3]{Euclidean}.
For the convex-region argument see also the proof of
\cite[Lemma~2.2, pp.~8--9]{HC}. For $D=2$, polar integration
gives $\delta(A)=W(A)$.

Let $X\ne0$ be a tensor on a finite set in a spectral space
over any field $k$. At each point of a nonempty subset $A$
let the local space split into $l$ blocks. Suppose coefficients
vanish unless the block indices agree throughout $A$.
The resulting blocks $X_i$ are arbitrary tensors on the whole
point set subject to these block conditions. Outside $A$ they
may use the same spaces. For a finite set $C$ write $X^+_C$ for the
tensor with a copy of $i$ adjoined at every point of $C$.
For every probability vector $p$ on the nonzero blocks,
\cite[Corollary~4.1, (4.1)--(4.2)]{TensorGeom} gives
\begin{equation}\label{refcopy}
 \begin{aligned}
 f(X^+_C)&\le f(X)+\delta(C\mid A)\log l,\\
 f(X)&\ge\delta(A)\mathsf h(p)+\sum_{i:p_i>0} p_i f(X_i),
        \qquad \mathsf h(p)=-\sum_i p_i\log p_i .
 \end{aligned}
\end{equation}
We take $0\log0=0$. For the first bound see also
\cite[Proposition~5.2]{Euclidean} and \cite[Lemma~6.1]{E}.
For a related interpolation argument for trilinear forms over
sufficiently large fields, see L\"u~\cite[Proposition~2.1]{Lu}.

For a diagonal on $A'$ this gives
\[
 \varnothing\ne A\subseteq A'
 \quad\Longrightarrow\quad
 \delta(C\mid A')\le\delta(C\mid A).
\]
Convexity in the additional index and contraction against
the all-ones covector give $\delta(A,m)=\delta(A)$ for a
point $m$ on a geodesic segment with endpoints in $A$.
Iterate to obtain the equality throughout the planar convex
hull. We adjoin the actual basis vector at each point where
we use the common index.

\begin{lemma}\label{refplane}
Let $Q$ be a geometric functional over $k$ as in
Definition~\ref{powgeom}. For every finite planar $B$ with
$W(B)>0$ the map
\[
                  \varphi_{Q,B}(T)=\exp\big(Q(T)/W(B)\big)
\]
is a spectral point. Thus $Q$ gives a spectral space on the
whole plane with its Euclidean metric. In the base-two
convention of \cite[Appendix~A]{TensorGeom}, $Q/\log 2$
is an ordinary spectral system on $\R^2$. This applies to
both $H$ and $J$ of Lemma~\ref{simultower} and to their
restrictions to subfields.
\end{lemma}
\begin{proof}
Write $W=W(B)>0$ and $\varphi=\varphi_{Q,B}$. Since
$Q(0)=-\infty$ and $Q(1)=0$, $\varphi$ fixes zero and one.
The product, restriction and full direct sum rules give
\[
 \begin{aligned}
 \varphi(XY)&=\varphi(X)\varphi(Y),&
 X\le Y&\ \Longrightarrow\ \varphi(X)\le\varphi(Y),\\
 \varphi(X\oplus_B Y)&=e^{Q(X)/W}+e^{Q(Y)/W},&
 Q(D_B(2))&=W\log 2 .
 \end{aligned}
\]
In particular $\delta(B)=W(B)$, and two-point widths equal
Euclidean distances. At a single point every nonzero tensor
is mutually reducible to the unit by local linear maps.
The values agree under insertion of trivial factors. Hence
Definition~\ref{refspace} holds and
$Q/\log 2=W(B)\log_2\varphi$ on $B$.

Lemma~\ref{powreduce} gives the geometric rules for the
residue functional in the tangent limit. In particular the
direct sum there has width $sW(B)$ before division by $s$.
The rules pass to the pointwise ultralimits in
Lemma~\ref{simultower}, since each finite list of tensors
and local maps is defined at every sufficiently large level.
They persist on restriction of the coefficients to a subfield.
\end{proof}

In particular \eqref{refcopy} holds for $H$ and $J$, also
when $A$ is a singleton, as used in Lemma~\ref{finbounds}.

\subsection{Permutations in a tensor power}\label{ss:permutations-in-a-tensor-power}

\sectionopening{In this subsection, we prove that the value of the
permutation sum has a limit after normalization. We will apply
this result to the geometric functional over the residue field
of Section~\ref{simulsec}.}

For the rest of this section fix a finite field $k$ and a
planar geometric functional $J$ over $k$, for example the
restriction of the second functional of Lemma~\ref{simultower}
to $\F_q$. Let $V=(-1,1)$, $H_0=(-1,0)$ and $e_1=(1,0)$.
Let $S$ be a finite subset of the closed lower half-plane
containing $H_0,H_0\pm e_1/2$. For a finite set
$B\supseteq S\cup\{V\}$ put $I=B\sqcup\{v\}$, where
$v$ is an additional formal point.

For a tensor $U$ on $I$, permute only the $v$-indices of $U^n$
by $\pi$, with action $(\pi c)_h=c_{\pi^{-1}(h)}$. Write
$P^v_\pi U^n$ for the result with those indices placed in a
separate factor at $V$. On $B$ put
\[
 T_n(U)=\sum_{\pi\in\mathfrak S_n}
       \left(\bigotimes_{x\in S}e_\pi(x)\right)\otimes P^v_\pi U^n,
\]
where $e_\pi(x)$ is the basis vector at $x$.
Since $S\ne\varnothing$, projection onto one permutation gives
$U\ne0\Rightarrow T_n(U)\ne0$. For $U\ne0$ set
\[
 T_0(U)=1,\qquad t_0(U)=0,\qquad
 t_n(U)=J(T_n(U))-W(S)\log(n!).
\]

For a nonempty list $\mathcal L=(\pi_i)_{i=1}^m$ define
$T_{\mathcal L}(U)$ with basis index $i$ at the points of $S$,
keeping repeated permutations as distinct indices. We claim
\[
            J(T_{\mathcal L}(U))-W(S)\log m\le t_n(U).
\]
Take $\mathcal L'=(\sigma\pi_i)_{\sigma,i}$, where
$(\sigma,i)\in\mathfrak S_n\times\{1,\ldots,m\}$.
For fixed $\sigma$ the block is locally equivalent to
$T_{\mathcal L}(U)$ by a permutation at $V$ and a basis
change on $S$. At every point of $S$ use
$(\sigma,i)\mapsto(\sigma\pi_i,i)$ to obtain
\[
 \begin{aligned}
 J(T_n(U))+W(S)\log m
   &=J(T_{\mathcal L'}(U))\\
   &\ge J(T_{\mathcal L}(U))+W(S)\log(n!),
 \end{aligned}
\]
where the inequality is \eqref{refcopy} with uniform
distribution on the $\sigma$-blocks. This proves the claim.

For $n=i+j$, the list from $\mathfrak S_i\times\mathfrak S_j$
acting on consecutive blocks gives $T_i(U)T_j(U)$ and has
length $i!j!$. A singleton list has nonnegative value by
selecting a nonzero entry. The claim gives
\[
           t_{i+j}(U)\ge t_i(U)+t_j(U),\qquad t_n(U)\ge0 .
\]
Also $T_n(1)=D_S(n!)$, so $t_n(1)=0$. A restriction of $U$
induces one of $T_n(U)$ since the $n$-fold power of the
local map at $v$ commutes with the permutations at $V$.
Thus $t_n$ is monotone on nonzero tensors.

Let $X$ be on $B$ and $Z$ on $S\cup\{v\}$ with trivial factors
elsewhere. For nonzero factors we have
\[
 \begin{aligned}
 t_n(UX)&=t_n(U)+nJ(X),\\
 t_n(UZ)&=t_n(U)+nJ(Z\text{ with }v\text{ at }V).
 \end{aligned}
\]
In the first identity $X^n$ factors out. In the second,
use the common index $\pi$ to permute the factors of $Z^n$
at every point of $S$ by the same $\pi$ as at $v$. This
invertible blockwise map leaves the entire power $Z^n$
unchanged.

If the index at $x\in I$ has dimension $q_x$, place $U$
at $H_0$ and transmit its indices by identity tensors.
Thus
\[
 U\le E_{H_0v}(q_v)\prod_{x\in B\setminus\{H_0\}}E_{H_0x}(q_x)
 \quad\Longrightarrow\quad
 t_n(U)\le n\left(|V-H_0|\log q_v+
               \sum_{x\in B}|x-H_0|\log q_x\right)
\]
by the two identities and $H_0\in S$. Superadditivity and
this bound give the finite limit
$t(U)=\lim_n t_n(U)/n=\sup_{n\ge1} t_n(U)/n$.

In the product $T_n(U)T_n(U')$ use the change
$(\pi_1,\pi_2)\mapsto(\sigma,\pi_1)$ at the points of $S$,
where $\sigma=\pi_2\pi_1^{-1}$. For fixed $\sigma$, permuting
the second distinguished factor at $V$ by $\sigma^{-1}$
identifies that block with $T_n(UU')$. Applying
\eqref{refcopy} with the uniform distribution on the blocks
gives
\[
 J(T_n(U))+J(T_n(U'))\ge W(S)\log(n!)+J(T_n(UU'))
 \quad\Longrightarrow\quad t_n(UU')\le t_n(U)+t_n(U').
\]
Taking limits gives subadditivity of $t$.

\subsection{The full direct sum identity}\label{ss:the-full-direct-sum-identity}

\sectionopening{In this subsection, we use the direct sum formula
of Section~\ref{powmasksec} to determine the scale at which the
exponential of the limit is additive.}

Put $b=W(B)$, $a=b+W(S,V)-W(S)$, where
$W(S,V)=W(S\cup\{V\})$, and set
\[
 \Phi(U)=e^{t(U)/a}\quad(U\ne0),\qquad \Phi(0)=0.
\]
We have $a\ge b>0$ and $\Phi(1)=1$. Since $t$ is monotone
and subadditive under tensor products, $\Phi$ is monotone
and submultiplicative.

\begin{lemma}\label{refsum}
For full direct sums on $I$,
\[
              \Phi(U\oplus_I X)=\Phi(U)+\Phi(X).
\]
\end{lemma}
\begin{proof}
Delete any zero summand by restriction and inclusion of its
unused local subspaces. For $U,X\ne0$, in $T_n(U\oplus_I X)$
let $c$ be the common binary sequence of block indices on the
original points and $d=\pi c$ its copy on the additional
factor at $V$. Put $j=\#\{h:c_h\text{ selects }U\}$.
The sequence $d$ selects $U$ exactly $j$ times as well.
At $V$ project away the pairs with unequal counts. They
have zero coefficients, so inclusion recovers the tensor.
Grouping by $j$ gives a full direct sum on $B$.

Order the positions on the original factors by $c$ and those
on the additional factor at $V$ by $d$, preserving order
within each block. The two orders at $V$ refer to separate
factors. At each point with the permutation index, the
bijection
\[
 (c,\pi)\ \longleftrightarrow\ (c,d,\pi_U,\pi_X),\qquad
 (\pi_U,\pi_X)\in\mathfrak S_j\times\mathfrak S_{n-j},
\]
uses the induced permutations of the two ordered blocks.
At fixed $j$ the four entries on the right vary independently.
With $M_j=\binom nj$ the summand is therefore locally
equivalent to
\[
              D_B(M_j)D_{S,V}(M_j)T_j(U)T_{n-j}(X).
\]
Both sequences are retained as indices, so the equivalence
introduces no scalar multiplicity in $k$. The normalized
value of the block is
\[
 \begin{aligned}
 &t_j(U)+t_{n-j}(X)+(b+W(S,V))\log M_j
                            -W(S)\log\frac{n!}{j!(n-j)!}\\
 &\qquad =t_j(U)+t_{n-j}(X)+a\log M_j .
 \end{aligned}
\]
The direct sum on $B$ has scale $b$. Hence
\[
 e^{t_n(U\oplus_I X)/b}
   =\sum_{j=0}^n M_j^{a/b} e^{(t_j(U)+t_{n-j}(X))/b}.
\]

For fixed $U$, the error $|t_j(U)-jt(U)|$ is bounded on each
initial segment and at most $\epsilon j$ beyond a sufficiently
large initial segment. Thus $t_j(U)=jt(U)+o(n)$ uniformly
for $0\le j\le n$, and likewise for $X$. Put
$u_j=M_j\Phi(U)^j\Phi(X)^{n-j}$ and $p=a/b\ge1$. Then
\[
 \begin{aligned}
 e^{t_n(U\oplus_I X)/a}&=e^{o(n)}\|(u_j)_{j=0}^n\|_p,\\
 \frac{(\Phi(U)+\Phi(X))^n}{n+1}
       &\le\|(u_j)_{j=0}^n\|_p
                \le(\Phi(U)+\Phi(X))^n .
 \end{aligned}
\]
The second line uses the binomial formula and comparison with
the $\ell^1$ norm. Taking $n$-th roots gives the assertion.
\end{proof}

\subsection{A common spectral extension}\label{ss:a-common-spectral-extension}

\sectionopening{In this subsection, we extend the planar functional
with prescribed values on two families of tensors. The position
of the additional point gives the reflection inequality for the
permutations of Section~\ref{packsec}.}

The next lemma is the existence assertion of Bug\'ar and Vrana
\cite[Corollary~3.24, (73)]{BV}. On $I=B\sqcup\{v\}$ the
corresponding data are
\[
 S_0=\mathcal R,\qquad g=\Phi,\qquad
 Q(X)=\max\{r\in\Z_{\ge0}:D_I(r)\le X\},\qquad Q(0)=0 .
\]
Here $D_I(0)=0$ and rank across a nontrivial cut bounds
the maximum. Direct sums and products of restrictions
give superadditivity and supermultiplicativity of $Q$.
It is monotone and fixes zero and one. Additivity gives
$\Phi(D_I(r))=r$. As $D_I(r)Y$ is a full direct sum
of $r$ copies of $Y$,
\[
 \Phi(XY)\ge\Phi(D_I(Q(X))Y)=Q(X)\Phi(Y).
\]
We prove the assertion for this tensor semiring by finite sets
of inequalities.

\begin{lemma}\label{refcommon}
Suppose $\Phi$ is monotone, additive for full direct sums
and submultiplicative, and fixes zero and one.
If $\Phi$ is multiplicative on a unital subsemiring
$\mathcal R$, there is a spectral point satisfying
\[
             \varphi\le\Phi,\qquad
             \varphi|_{\mathcal R}=\Phi|_{\mathcal R}.
\]
\end{lemma}
\begin{proof}
Impose finitely many bounds
$\varphi(U_i)\le\Phi(U_i)$ for $U_i\ne0$ and
$\varphi(X_j)\ge\Phi(X_j)$ for $0\ne X_j\in\mathcal R$.
Include the $X_j$ among the $U_i$.
With the empty product equal to one, set
\[
 D=\prod_j X_j,\qquad
 \mathcal N=(DU_i)_i\ \sqcup\
                       \left(\prod_{l\ne j}X_l\right)_j .
\]
A failed upper or lower bound gives, respectively,
\[
 \begin{aligned}
 N=DU_i:\quad
  \frac{\varphi(N)}{\varphi(D)}
    &=\varphi(U_i)>\Phi(U_i)\ge\frac{\Phi(N)}{\Phi(D)},\\
 N=\prod_{l\ne j}X_l:\quad
  \frac{\varphi(N)}{\varphi(D)}
    &=\frac1{\varphi(X_j)}>\frac1{\Phi(X_j)}
                                  =\frac{\Phi(N)}{\Phi(D)}.
 \end{aligned}
\]
Use submultiplicativity in the first line and multiplicativity
on $\mathcal R$ in the second. The denominators are positive
since every nonzero tensor restricts to the unit. If the
finite system has no solution, compactness and continuity give
\[
 \min_\varphi\max_{N\in\mathcal N}
       \frac{\varphi(N)\Phi(D)}{\varphi(D)\Phi(N)}
       \ge e^\epsilon>1.
\]

Choose an integer $K>2|\mathcal N|$ and
$L\ge\max(\Phi(D),\max_{N\in\mathcal N}\Phi(N))$.
For $m\ge1$ form the integer multiples
\[
 A_m=K\lceil(L/\Phi(D))^m\rceil D^m,\qquad
 B_m=\bigoplus_{N\in\mathcal N}
                         \lceil(L/\Phi(N))^m\rceil N^m .
\]
The maximizing numerator at each $\varphi$, the bounds
$u\le\lceil u\rceil\le2u$ for $u\ge1$ and
$\Phi(N^m)\le\Phi(N)^m$ give
\[
 \begin{aligned}
 e^{m\epsilon}(L\varphi(D)/\Phi(D))^m
     &\le\varphi(B_m),\\
 \varphi(A_m)&\le 2K(L\varphi(D)/\Phi(D))^m,\\
 \Phi(B_m)&\le 2|\mathcal N|L^m .
 \end{aligned}
\]
Fix $m$ with $e^{m\epsilon}>2K$. By \eqref{refstrict},
$A_m^l\le C_lB_m^l$ with $C_l^{1/l}\to1$.
Since $A_m\in\mathcal R$ and $\Phi(A_m)\ge KL^m$,
\[
 (KL^m)^l\le\Phi(A_m^l)\le C_l\Phi(B_m)^l
                             \le C_l(2|\mathcal N|L^m)^l.
\]
Taking $l$-th roots would give $K\le2|\mathcal N|$ in
the limit. Hence every finite system of these inequalities has
a solution. Each inequality defines a closed subset of the
spectrum, so compactness gives a common solution.
\end{proof}

\begin{theorem}[Reflection of the permuted index]\label{refdirect}
Let $S$ be a finite subset of the closed lower half-plane
containing $H_0=(-1,0)$ and $H_0\pm e_1/2$, where
$e_1=(1,0)$. Put $V'=(-1,-1)$. For every nonzero tensor
$U$ on finitely many points of the plane and $v$,
\[
                         t(U)\ge J(U\text{ with }v\text{ at }V').
\]
\end{theorem}

\begin{proof}
Extend the functional to the plane with $v$ adjoined and
use diagonal increments to locate the midpoint of $V,v$.
For finite $B\supseteq S\cup\{V\}$ let $\mathcal R$ be the
unital subsemiring generated by tensors on $B$ and tensors
on $S\cup\{v\}$, extended by trivial factors on $I$.
For nonzero $X,Z$ on the respective sets the identities
for $t_n$ give
\[
            t(XZ)=J(X)+J(Z\text{ with }v\text{ at }V).
\]
Products stay in each family, so $\Phi$ is multiplicative
on products of generators. Distribute products over full
sums and apply Lemma~\ref{refsum} to obtain multiplicativity
on $\mathcal R$.

By Lemma~\ref{refcommon} there is a spectral functional
$J_B=a\log\varphi\le t$ with equality on both generator
families. Its diagonal function $\delta_B$ is $W$ on $B$
and is $W$ on $S\cup\{v\}$ with $v$ placed at $V$. Thus
\[
 \delta_B(v\mid B)=a-b=W(S,V)-W(S)=\delta_B(v\mid S)=:c_0>0 .
\]
Indeed $V$ lies above the convex hull of $S$, so the
support function increases on an open arc. For
$S\subseteq A\subseteq B$, decreasing increments give
\[
              c_0\le\delta_B(v\mid A)\le c_0.
\]

Take an ultrafilter containing every tail of these finite sets
ordered by inclusion. For fixed $B_0\supseteq S\cup\{V\}$
and every $B\supseteq B_0$,
\[
                  \delta_B(B_0,v)=W(B_0)+c_0>0 .
\]
Write $s_{B_0}=W(B_0)+c_0$. By compactness of the spectrum
on $B_0,v$ and the restriction to subsets proved above,
for $U\ne0$ on this set we may take
\[
 \varphi_{B_0}(U)=\lim_{\mathcal U}\exp\bigl(J_B(U)/s_{B_0}\bigr),
 \qquad
 J^\sharp(U)=s_{B_0}\log\varphi_{B_0}(U)
           =\lim_{\mathcal U}J_B(U),
\]
where $\mathcal U$ denotes the chosen ultrafilter.
For $B_0\subseteq B_1$, adjoining trivial factors on
$B_1\setminus B_0$ preserves $J_B(U)$ for each $B\supseteq B_1$
and also preserves $t(U)$. Hence the unnormalized values
$J^\sharp$ agree for nested sets and give a single extension
$J^\sharp\le t$ on the plane with $v$ adjoined.
Equality holds on both generator families. In particular
the plane embeds isometrically.

By Definition~\ref{refspace} the metric quotient is a spectral
space. Pass to a complete geodesic spectral extension by
\cite[Proposition~3.3]{TensorGeom}, retaining every value of
$J^\sharp$. On the original plane we have
\begin{equation*}\tag{R}\label{reflectconst}
 \delta(v\mid S,X)=c_0\quad(X\text{ a finite set}),
 \qquad \rho(x):=d(x,v)\ge c_0\quad(x\text{ a point}).
\end{equation*}
Here a diagonal at a singleton is a nonzero local vector,
so $\delta(\{x\})=0$. Then decreasing increments give
$\rho(x)=\delta(v\mid x)\ge\delta(v\mid S,x)=c_0$.

\smallskip
\noindent\emph{Distances in a tangent space.}
Let $A$ be a differentiability point of $\rho$ in the open
upper half-plane. These points are dense. The triangle
inequality gives $|\rho(x)-\rho(y)|\le|x-y|$. Squared
distance comparison on the plane gives
\[
 \begin{aligned}
 \rho((1-t)x+ty)^2
 &\le (1-t)\rho(x)^2+t\rho(y)^2-t(1-t)|x-y|^2\\
 &\le ((1-t)\rho(x)+t\rho(y))^2
 \qquad(0\le t\le1),
 \end{aligned}
\]
so $\rho$ is convex. On any closed disc of radius $r_0$
and center $A_0$ in the upper half-plane,
$\rho(x)-K|x-A_0|^2$ has an interior maximum $P$ when
$K>1/r_0$, since the boundary value is at most
$\rho(A_0)+r_0-Kr_0^2<\rho(A_0)$. For small $h$,
maximality and convexity give
\[
 \begin{aligned}
 -K|h|^2
 &\le \rho(P+h)-\rho(P)-2K(P-A_0)\cdot h
 \le K|h|^2 .
 \end{aligned}
\]
The upper bound is maximality and the lower bound follows
from the same bound at $-h$ and
$\rho(P+h)+\rho(P-h)\ge2\rho(P)$. Thus $\rho$ is
differentiable at $P$.

Write $r=\rho(A)>0$ and $g=\nabla\rho(A)$, with $|g|\le1$.
Take a pointed ultralimit at $A$, scaling distances and
spectral values by $1/e$ along $e\downarrow0$. By
\cite[Proposition~3.3]{TensorGeom} this is a spectral space.
For any fixed finite list with $d(A,x_{i,e})=O(e)$ its
diagonal value is
\[
 \delta\big(\{[x_{i,e}]_{\mathcal V}\}_i\big)
   =\lim_{\mathcal V} e^{-1}\delta\big(\{x_{i,e}\}_i\big),
\]
where $\mathcal V$ is the ultrafilter in $e$. At a point
of multiplicity $h$ the copies of the common index are equivalent
to one copy by $e_j\mapsto e_j^{\otimes h}$ and its left inverse.
Geodesics and the squared distance inequality pass to the limit by
taking the same fraction of each segment. The points
$A+eu$ represent a Euclidean plane with origin $A$. Put
$Z_e=[A,v]_e$ and let $z$ be its limit point. Since
$d(A,Z_e)=er$, we have $d(z,0)=r$.
For each fixed $u$,
$\rho(A+eu)^2=r^2+2er\,g\cdot u+o(e)$. Squared distance
comparison on $[A,v]$ followed by division by $e^2$ gives
\[
 \begin{aligned}
 d(A+eu,Z_e)^2
    &\le (1-e)e^2|u|^2+e\rho(A+eu)^2-e(1-e)r^2,\\
 d(z,u)^2&\le |u|^2+2rg\cdot u+r^2=|\widehat z-(u,0)|^2,\\
 \widehat z&=r(-g_x,-g_y,\sqrt{1-|g|^2})\in\R^3 .
 \end{aligned}
\]

For each point $y$ of the limit space,
$u\mapsto d(y,u)^2-|u|^2$ is convex on the plane. The
correction term in squared distance comparison cancels
the correction term for the squared Euclidean norm.
Since $|\widehat z-(u,0)|^2-|u|^2$ is affine, the function
\[
           u\longmapsto d(z,u)^2-|\widehat z-(u,0)|^2
\]
is convex and bounded above by zero on the whole plane.
It is constant by restriction to lines and equals zero
at the origin.

If $\widehat z$ lies in the plane the distance identity
identifies $z$ with it. Otherwise take
\[
 y=[p,z]_t,\qquad \widehat y=(1-t)(p,0)+t\widehat z,
 \qquad p\in\R^2,\quad 0\le t\le1 .
\]
For $u$ in the plane, comparison on $[p,z]$ gives
\[
 \begin{aligned}
 d(y,u)^2&\le (1-t)|p-u|^2+t|\widehat z-(u,0)|^2
                          -t(1-t)|\widehat z-(p,0)|^2\\
         &=|\widehat y-(u,0)|^2 .
 \end{aligned}
\]
The difference is convex and bounded above by zero on the
plane, with equality at $p$. Hence $d(y,u)=|\widehat y-(u,0)|$
for all $u$. For $y'=[p',z]_{t'}$ with representative
$\widehat y'$, we also have
\[
 d(y,p')=|\widehat y-(p',0)|,\qquad
 d(y,z)=(1-t)d(p,z)=|\widehat y-\widehat z|.
\]
Comparison on $[p',z]$ then gives
$d(y,y')\le|\widehat y-\widehat y'|$. For unequal heights,
the line between the representatives meets the base plane
at $(u,0)$ outside the open segment, and
\[
 d(y,y')\ge|d(y,u)-d(y',u)|=|\widehat y-\widehat y'|.
\]
For equal heights vary $t'$ and pass to the limit.
Thus the convex hull of the plane and $\widehat z$ embeds
isometrically, as required for the Gaussian diagonal formula.

\smallskip
\noindent\emph{The vertical component.}
We use the thin triangle of \cite[\S16.2]{E} in this tangent
space. Take $p_1=(1/2,\epsilon)$ with $\epsilon>0$ so small
that $2\epsilon\max_{s\in S}|A_x-s_x|< A_y$. Put
$B_1=A+ee_1$ and $C_1=A+ep_1$.

For a direction $(u,w)$, the projection of $C_1$ exceeds
both projections of $A,B_1$ only if
$\epsilon w>|u|/2$, in particular $w>0$. Then
\[
              (u,w)\cdot(A-s)
                 \ge w A_y-|u|\,|A_x-s_x|>0
                              \qquad(s\in S).
\]
Thus the support increment of $C_1$ over $\{A,B_1\}$
equals its support increment over $\{A,B_1\}\cup S$
in every direction. Integrating gives the first equality in
\[
 \begin{aligned}
 \delta(C_1\mid A,B_1)
 &=\delta(C_1\mid A,B_1,S)\\
 &=\delta(C_1\mid A,B_1,S,v,Z_e)\\
 &\le\delta(C_1\mid A,B_1,Z_e)
 \le\delta(C_1\mid A,B_1).
 \end{aligned}
\]

For the second equality, \eqref{reflectconst} gives
the same increment by $v$ with or without $C_1$.
Once $A,v$ are present, adjoining $Z_e\in[A,v]$ preserves
both diagonal values. The two inequalities are decreasing
increments. Thus the first and penultimate expressions
coincide. The points $A,B_1,C_1,Z_e$ are within $O(e)$
of $A$. Division by $e$ and passage to the pointed limit give
\[
           \delta(p_1\mid 0,e_1,z)=\delta(p_1\mid 0,e_1).
\]

Apply \eqref{refwidth} with $D=3$ in the isometrically
embedded convex region above.
For $G\sim N(0,I_3)$ put $h=\max(0,G\cdot e_1)$, with
planar vectors embedded at height zero. The two increments
are the normalized integrals of
$(G\cdot p_1-\max(h,G\cdot\widehat z))_+$ and
$(G\cdot p_1-h)_+$. Their difference in the opposite order is
\[
       \sqrt{2\pi}\,\E\min\{(G\cdot p_1-h)_+,
                           (G\cdot\widehat z-h)_+\}=0 .
\]
Continuity, nonnegativity and full Gaussian support imply
that the minimum vanishes everywhere. At $G=(0,1,t)$
we obtain
\[
 \min\{\epsilon,r(-g_y+t\sqrt{1-|g|^2})_+\}=0
             \quad(t\in\R)
 \quad\Longrightarrow\quad |g|=1,\qquad g_y\ge0.
\]
Finally $X\mapsto \rho(X)^2-|X|^2$ is convex by squared
distance comparison. Its tangent at $A$ gives
\[
      \rho(X)^2\ge r^2+|X-A|^2+2r g\cdot(X-A).
\]

Take $A\to H_0$ through differentiability points from above,
passing to a subsequence with $g\to\gamma$. Agreement with
the placement at $V$ on $S\cup\{v\}$ gives
$\rho(H_0)=1$ and $\rho(H_0\pm e_1/2)^2=5/4$. At
$X=H_0\pm e_1/2$ the tangent inequalities give
\[
 \frac54\ge1+\frac14\pm\gamma_x
 \quad\Longrightarrow\quad
 \gamma_x=0,\qquad\gamma=(0,1),
\]
using $|\gamma|=1$ and $\gamma_y\ge0$. At $X=V$ the same
inequality gives $\rho(V)^2\ge1+1+2=4$. Since
$d(V,H_0)+d(H_0,v)=2$, we have $d(V,v)=2$ and
$H_0=[V,v]_{1/2}$.

Let $X$ list the planar points of $U$. Apply \eqref{refjoint}
in the extension to the all-$V$ placement, of value zero,
and $(X,v)$. Their midpoint lies in the original plane. Thus
\[
 t(U)\ge J^\sharp(U;X,v)
      \ge2J(U;(V+X)/2,H_0)=J(U;X,V').
\]
The last equality uses translation invariance and homogeneity
under $x\mapsto 2x-V$, which sends $(V+X)/2$ to $X$ and
$H_0$ to $V'$.
\end{proof}

\subsection{The diagonal tensor for the digits}\label{ss:the-diagonal-tensor-for-the-digits}

\sectionopening{In this subsection, we apply the reflection inequality
to a diagonal tensor. We express the leading constant in the lower
bound as the angular integral used in Section~\ref{filtsec}.}

For $w>T\ge3$ put
\[
 O=(0,0),\quad L=(-w,0),\quad C=(-wT,-w),\quad Z=(w,w),
 \qquad K_1=\operatorname{conv}\{O,L,C,Z\}.
\]
Include $O$ in $S$. Take the product of two diagonal tensors
with coefficient one and independent indices $Y\in k^n$ at
the vertices of $K_1$ and $\pi\in\mathfrak S_n$ at the points
of $S$. Write $C_n$ for the increment in $J$ on adjoining
$\pi Y$ at $V$, and put $q=|k|$.

\begin{proposition}\label{refseed}
One has
\[
 \lim_n\frac{C_n}{n\log q}\ge
 \frac{\sqrt2+\sqrt{(wT-1)^2+(w-1)^2}-w\sqrt{T^2+1}}2
 \ge\frac12\left(\sqrt2-\frac{T+1}{\sqrt{T^2+1}}\right).
\]
\end{proposition}
\begin{proof}
Take $U=D_{K_1,v}(q)$, with a polygon in the subscript
denoting its vertices. Use $B$ containing all planar points
of the construction. Then $T_n(U)$ consists of the two
diagonals and the additional index $\pi Y$ at $V$. Hence
\[
 \begin{aligned}
 J(T_n(U))&=nW(K_1)\log q+W(S)\log(n!)+C_n,\\
 \lim_n\frac{C_n}{n\log q}
      &=\frac{t(U)}{\log q}-W(K_1)
        \ge W(K_1\vee\{V'\})-W(K_1).
 \end{aligned}
\]
Use existence of $t(U)$ and Theorem~\ref{refdirect}, with
$V'=(-1,-1)$ and $\vee$ denoting the convex hull of the union.

The identities $L=(C+Z)/(T-1)$ and $2/(T-1)\le1$
give $K_1=\operatorname{conv}\{C,O,Z\}$. Since $O\in[V',Z]$,
the enlarged hull is $\operatorname{conv}\{C,V',Z\}$.
The difference of half-perimeters is
$(\sqrt2+|C-V'|-|C|)/2$. The first inequality follows
by inserting the coordinates in this expression. For the
second, project $C-V'$ onto $C/|C|$ to obtain
\[
       |C-V'|\ge |C|-\frac{T+1}{\sqrt{T^2+1}} .
\]
\end{proof}

Consequently, with $c_*=(\sqrt2-1)/2$,
$\lim_n \frac{C_n}{n\log q}\ge c_*-1/(2T)$. On the unit circle,
\[
 \int_{\{s>0,\ r>s\}}(r-s)\,d\mu(s,r)
     =\frac12\int_{\pi/4}^{\pi/2}(\sin\theta-\cos\theta)\,d\theta
     =c_* .
\]

\section{Finite additive decompositions and successive residue digits}
\label{finsec}

\sectionopening{In this section, we compare additive
decompositions in finite abelian groups for the two
characteristics of Section~\ref{carrysec}. For two
decompositions of the same element we complete a matrix
with prescribed sums, one residue digit at a time.}

The construction and the use of minima of support
functions follow \cite[Definition~6.2, Theorems~6.3
and 6.6 and Lemma~14.2]{E}. The interpolation for the
matrix completion uses linear forms over the prime field.

\subsection{The normalized increment of an additive decomposition}\label{ss:the-normalized-increment-of-an-additive-decomposition}

\sectionopening{In this subsection, we apply the diagonal
inequality of Section~\ref{refsec} to bound the variation
of the normalized increment with the defining polytopes.}

Let $A=\sum_e e_e(O)\otimes A_e\ne0$ be a centered tensor.
The index at $O$ specifies $e$, and the $A_e$ are arbitrary.
Fix a finite abelian group $G$, a function $x(e)\in G$
and a nonempty list $K=(K_i)_{i=1}^k$ of polytopes
containing $O$. In the \emph{finite additive decomposition}
$A[x;K]$ we sum for each $e$ over
\[
       u\in G^k,\qquad \sum_{i=1}^k u_i=x(e).
\]
The index at $O$ records $(e,u)$, and each vertex of
$K_i$ carries $u_i$. Successive decompositions have
separate summation variables. By \eqref{refcopy} we may
also adjoin $u_i$ at any point of $K_i$.

For a geometric functional $J$ on the plane over any
coefficient field put
\[
 \begin{gathered}
 f=\min_i h_{K_i},\qquad
 B_G(K)=\log|G|\int\Big(\sum_i h_{K_i}-f\Big)\,d\mu,\\
 R_A(x;K)=J(A[x;K])-J(A)-B_G(K).
 \end{gathered}
\]
For simultaneous decompositions we subtract the sum of
the individual terms $B_G$. The functions may depend
arbitrarily on the original index. For $n$ components
with the same list $K$ we may use $G^n$, since
$B_{G^n}(K)=nB_G(K)$.

To compute the value of the zero-sum tensor alone,
consider the subgroup
\[
 \left\{\left(u,(u_i)_{1\le i\le k,\ v\in\operatorname{vert} K_i}\right)
        : u\in G^k,\quad\sum_i u_i=0\right\}
\]
of the product of the coordinate groups. The tuple $u$
occurs at $O$ and the other coordinates at the indicated
vertices $v$. Group the factors at coincident points.

For a finite nonempty set $L$, finite abelian groups $G_j$
and a subgroup
$\mathcal C\le\prod_{j\in L}G_j$, put
\[
 T_{\mathcal C}=\sum_{c\in\mathcal C}\bigotimes_{j\in L}e_{c_j},
 \qquad L_g(t)=\{j:g\cdot x_j>t\},
\]
where the $j$th factor is placed at $x_j$. By
Lemma~\ref{refplane} of Section~\ref{refsec},
$J/\log 2$ is an ordinary spectral
system on the whole plane. Thus the Gaussian cut formula
\cite[Theorem~A.1]{TensorGeom} applies in every characteristic.
Multiplying the base-two identity by $\log 2$ gives
\[
 \begin{aligned}
 J(T_{\mathcal C})&=\frac{\sqrt{2\pi}}2\,
                  \E_g\int_{\R}\log r_g(t)\,dt,
                    \qquad g\sim N(0,I_2),\\
 r_g(t)&=\operatorname{rank}_{L_g(t)\mid L\setminus L_g(t)} T_{\mathcal C}
   =\frac{|\pi_{L_g(t)}\mathcal C|\,
           |\pi_{L\setminus L_g(t)}\mathcal C|}{|\mathcal C|},
 \end{aligned}
\]
with $\pi_U$ the coordinate projection onto $U$.

For the zero-sum subgroup above and $t>0$, the side
containing $O$ specifies $u$.
The other side specifies, up to repetitions, $u|_I$ for
$I=\{i:h_{K_i}(g)>t\}$. Distinct restrictions give
disjoint nonempty sets of full tuples. Any proper subset
of coordinates varies freely, and the full tuple satisfies
one sum constraint. Thus
\[
 \begin{aligned}
 r_g(t)&=|G|^{|I|-\one_{I=\{1,\ldots,k\}}},\\
 \int_0^\infty\log r_g(t)\,dt
   &=(\log|G|)\left(\sum_i h_{K_i}(g)-f(g)\right).
 \end{aligned}
\]
Reversing $g$ gives the same expectation for $t<0$.
In polar coordinates $\sqrt{2\pi}\,\E|g|/(2\pi)=1/2$,
so the value is $B_G(K)$, even in characteristic dividing
$|G|$. The subgroup formula applies here only to the
zero-sum tensor. We impose no subgroup condition on $A$.

\Needspace{7\baselineskip}
\begin{lemma}\label{finbounds}
The increment $R_A(x;K)$ depends on $K$ only through
$f=\min_i h_{K_i}$. Write it as $R_A(x;f)$.
For another minimum $g$ of such support functions,
\begin{equation}\label{finprofile}
 \begin{aligned}
 0\le R_A(x;f)&\le\log|G|\int f\,d\mu,\\
 R_A(x;g)-R_A(x;f)&\le\log|G|\int(g-f)_+\,d\mu .
 \end{aligned}
\end{equation}
The map $\tau\mapsto R_A(x;\tau f)$ is convex on
$[0,\infty)$, vanishes at zero and satisfies
$R_A(x;f)\ge R_A(x;\tau f)/\tau$ for $0<\tau\le1$.
\end{lemma}
\begin{proof}
If $x=\sum_i x_i$ with $x_i$ determined at every vertex
of $K_i$, local subtraction $u_i\mapsto u_i-x_i$
separates the zero-sum tensor as a factor. Thus
$R_A(x;K)=0$. Joint convexity in the positions and
$B_G(\tau K)=\tau B_G(K)$ give convexity of
$\tau\mapsto R_A(x;\tau K)$.

Temporarily adjoin $x$ at the vertices of a square of
radius $\epsilon$ about $O$, obtaining $A_\epsilon$.
For all sufficiently small $\tau\ge0$ the square contains
$\tau K_1$, so $(x,0,\ldots,0)$ gives
$R_{A_\epsilon}(x;\tau K)=0$. Convexity gives
$R_{A_\epsilon}(x;\tau K)\ge0$ for every $\tau\ge0$.
In either order of adjunction the extra indices change
the value by $O(\epsilon\log|G|)$. Let $\epsilon\downarrow0$.

At $O$ sum over the free coordinates $u_1,\ldots,u_{k-1}$,
with $u_k=x-\sum_{i<k}u_i$. Projection to zero in the
free coordinates is a left inverse. Adjoining the
summands at their vertices now gives
\[
 R_A(x;K)\le(\log|G|)\sum_i W(K_i)-B_G(K)
             =(\log|G|)\int f\,d\mu .
\]

Repeating $K_i$ leaves the increment unchanged. An
independent diagonal on $K_i$ supplies $v$, and the
local change $u_i\mapsto(u_i-v,v)$ is reversible.
The increase in $B_G$ equals the diagonal value
$W(K_i)\log|G|$.

Suppose $K_i\subseteq L_i$ for all $i$, with
$g=\min_i h_{L_i}$. The decomposition on $L$ supplies
one on $K$. Adjoining the two in either order and using
nonnegativity gives
\[
 R_A(x;L)=R_A(x;K)+R_{A[x;K]}(x;L)\ge R_A(x;K).
\]
By \eqref{refcopy} adjoining the same summands on $L$
gives the upper bound
\[
 \begin{aligned}
 R_A(x;L)-R_A(x;K)
  &\le(\log|G|)\sum_i\big(W(L_i)-W(K_i)\big)
                           -B_G(L)+B_G(K)\\
  &=(\log|G|)\int(g-f)\,d\mu .
 \end{aligned}
\]
For arbitrary $K,L$ repeat their entries on the product
of the index sets. A common enlargement is
\[
 M_{ij}=K_i\vee L_j:=\operatorname{conv}(K_i\cup L_j),
 \qquad
 \min_{ij}h_{M_{ij}}=\max\big(\min_i h_{K_i},\min_j h_{L_j}\big).
\]
Thus $R_A(x;L)-R_A(x;K)\le R_A(x;M)-R_A(x;K)$ gives
the second bound in \eqref{finprofile}, since
$\max(f,g)-f=(g-f)_+$. Interchanging $K,L$ when $f=g$
proves independence of the list. The first bound gives
$R_A(x;0)=0$, so convexity yields the dilation inequality.
\end{proof}

\subsection{Comparison of linear forms over the prime field}\label{ss:comparison-of-linear-forms-over-the-prime-field}

\sectionopening{In this subsection, we compare the increments
for linear forms on a given tuple and on a free tuple.
Vandermonde inversion recovers the finite indices, as in
Section~\ref{polsec}.}

Let $q$ be prime and work over a field of characteristic $q$.
Suppose the center of $A$ determines $z(e)\in\F_q^m$.
Let $\mathcal L,\mathcal L'$ be two lists of linear
forms over $\F_q$, each occurrence assigned a point.
The values $P(z)$ for $P\in\mathcal L$ are already
determined at their points. Adjoin the values $P(z)$
for $P\in\mathcal L'$ at their points to obtain $A'$.

Let $D,D'$ have a free tuple $y\in\F_q^m$ at $O$,
the occurrences $P(y)$ from the lists $\mathcal L$ and
$(\mathcal L,\mathcal L')$, respectively,
and no other indices. We give the interpolation proof of the
prime-field case $e=1$ of \cite[Lemma~6.5]{E}, keeping track
of the two successive limits. This case suffices since
Theorem~\ref{finjoin} treats one digit at a time.

\begin{lemma}\label{finlinear}
With the above notation,
\[
                  J(A')-J(A)\le J(D')-J(D).
\]
\end{lemma}
\begin{proof}
Let $S$ be the finite set of points in the four tensors.
The assertion is immediate for $|S|=1$. Otherwise
$W(S)>0$ and $\exp(J/W(S))$ is a spectral point by
Lemma~\ref{refplane}. We use the scalar extension clause
of \cite[Proposition~3.1]{TensorGeom}, ``Under any field
extension the possible joint evaluations on tensors
defined over the ground field stay the same.''
See also \cite[Lemma~2.3]{Euclidean}. Thus on $S$ there is
one spectral point $\widetilde\varphi$ over an algebraic
closure of the coefficient field such that, with
$\widetilde J=W(S)\log\widetilde\varphi$,
\[
 \widetilde J(T)=J(T)\qquad (T=A,A',D,D').
\]
We use $\widetilde J$ only on $S$.

Count all occurrences in $D'$, including repetitions
at different points, and denote their number by $h$.
Fix an integer $c\ge1$ with $q^c>h$. For each integer
$b\ge1$ take $A^b(D')^{b+c}$ and choose $\F_q$-linear
isomorphisms
\[
 \F_q^b\simeq E=\F_{q^b},\qquad
 \F_q^{b+c}\simeq F=\F_{q^{b+c}}
\]
with the indicated fields inside the algebraic closure.
Use the first identification for all coordinates and
forms on the $b$ copies of $z$, the second for all those
on the $b+c$ copies of $y$. Both commute with the forms
since their coefficients lie in $\F_q$. Write the resulting
tuples as $z\in E^m$, $y\in F^m$.

Put $V(t)=(1,t,\ldots,t^{q^b-1})$. For $\lambda\ne0$
in the algebraic closure keep $A^b$ and apply the local
maps
\[
 e_{P(y)}\longmapsto
 \begin{cases}
   V(P(y)-\lambda P(z)), &P\in\mathcal L,\\
   V(\lambda^{-1}P(y)), &P\in\mathcal L'.
 \end{cases}
\]
The cases refer to occurrences. For $P\in\mathcal L$
the point already determines $P(z)$, so we may adjoin
that redundant index and act separately on its blocks.
The second map uses only $P(y)$. At $O$, where $z$ is
determined, use the map
\[
 e_y\longmapsto\sum_{u\in E^m}\ell_y(u+\lambda z)e_u ,
\]
where $\ell_y$ is the product Lagrange cardinal polynomial
for $y$ on $F^m$.

For fixed $z$ select one coordinate of each vector
assigned to a form. Their product $Q(y)$ satisfies
$\deg_{y_i}Q\le h(q^b-1)<q^{b+c}=|F|$ for every $i$.
Since $A^b$ is independent of $y$, successive univariate
interpolation gives at the central index $u$
\[
         \sum_{y\in F^m}\ell_y(u+\lambda z)Q(y)=Q(u+\lambda z).
\]
The interpolation identity holds throughout the algebraic
closure, with no inclusion required between $E$ and $F$.

After this evaluation the two arguments of $V$ are
\[
 \begin{aligned}
 P(u+\lambda z)-\lambda P(z)&=P(u),\\
 \lambda^{-1}P(u+\lambda z)&=P(z)+sP(u),\qquad s=\lambda^{-1}.
 \end{aligned}
\]
The resulting tensor $T(s)$ is polynomial of degree at
most $D_b=h(q^b-1)$. At $s=0$ both arguments belong to
$E$. The columns $V(a)$, $a\in E$, form an invertible
Vandermonde matrix. Invert at every occurrence and undo
the $\F_q$-linear identifications to obtain $(A')^bD^b$
from $T(0)$.

Apply Bini's interpolation method \cite{Bini} over the
infinite algebraic closure. For the complex case see
\cite[\S16.1]{TensorGeom}, and for its use after scalar
extension in positive characteristic see
\cite[proof of Lemma~A.2]{TensorGeom}.
For $s\ne0$ the maps give
\[
        \widetilde J(T(s))\le bJ(A)+(b+c)J(D').
\]
Since $\deg T(s)^l\le lD_b$, its constant term $T(0)^l$
is a linear combination of the values at $lD_b+1$
distinct nonzero points. Thus $O_b(l+1)$ evaluations
suffice even in characteristic $q$. Absorb each nonzero
interpolation coefficient in a local map. The sum is a
restriction of the full direct sum on $S$, so
\[
 \begin{aligned}
 l\big(bJ(A')+bJ(D)\big)
 &\le \widetilde J(T(0)^l)\\
 &\le l\big(bJ(A)+(b+c)J(D')\big)+W(S)\log(lD_b+1).
 \end{aligned}
\]
At fixed $b$ the last term is $O_b(\log(l+1))$.
Divide by $l$ and let $l\to\infty$ to obtain
\[
        bJ(A')+bJ(D)\le bJ(A)+(b+c)J(D').
\]
Divide by $b$ and let $b\to\infty$ with $c$ fixed.
\end{proof}

\subsection{Completing a matrix one digit at a time}\label{ss:completing-a-matrix-one-digit-at-a-time}

\sectionopening{In this subsection, we combine two
decompositions by successive reduction to the prime field.
This applies in particular to the residue groups of
Section~\ref{lowsec}.}

\begin{theorem}\label{finjoin}
Let $G$ be a finite abelian $q$-group and work in
characteristic $q$. For two additive decompositions of
the same $x$ on lists $K,L$ we have
\begin{equation}\label{finjoinid}
 R_A(x;\max(f,g))=R_A(x;f)+R_{A[x;K]}(x;g),
 \qquad f=\min_i h_{K_i},\quad g=\min_j h_{L_j}.
\end{equation}
\end{theorem}
\begin{proof}
First take $G=\Z/q^a\Z$. Let $r,s$ be the lengths of
$K,L$ and put $M_{ij}=K_i\vee L_j$. In $T_0$ adjoin
to $A$ two independent decompositions of $x$,
\[
           \sum_{i=1}^r u_i=x=\sum_{j=1}^s v_j .
\]
An index determined at all vertices of $M_{ij}$ may
also be adjoined at any vertex of $K_i$ or $L_j$ without
changing the value.

For $0\le d\le a$ form $T_d$ by summing, for each
$(u,v)$, over all matrices $P$ satisfying
\[
 P_{ij}\in\Z\cap[0,q^d),\qquad
 \sum_jP_{ij}\equiv u_i\pmod{q^d},\qquad
 \sum_iP_{ij}\equiv v_j\pmod{q^d}.
\]
The full matrix occurs at $O$ and $P_{ij}$ at every
vertex of $M_{ij}$. At $d=0$ only $P=0$ occurs.

Fix $d<a$. By \eqref{refcopy}, copy each $P_{ij}$ to
the vertices of $K_i$ and $L_j$ without changing $J$, since
$K_i,L_j\subseteq M_{ij}$. Each vertex of $K_i$ now determines
$u_i$ and $(P_{ij})_j$, and each vertex of $L_j$ determines $v_j$
and $(P_{ij})_i$. Thus the respective vertices determine
\[
 \rho_i=\frac{u_i-\sum_jP_{ij}}{q^d}\bmod q,\qquad
 \sigma_j=\frac{v_j-\sum_iP_{ij}}{q^d}\bmod q .
\]
Changing an integer representative changes the quotient
by a multiple of $q^{a-d}$. The sums include all previous
digits of $P$, and
\[
 \sum_i\rho_i-\sum_j\sigma_j
 \equiv\frac{\sum_i u_i-\sum_j v_j}{q^d}
 \equiv0\pmod q
\]
since the integer numerator belongs to $q^a\Z$.

Adjoin independent $w_{ij}\in\F_q$ for $i<r,j<s$
at $O$ alone. Projection to $w=0$ is a left inverse.
Apply Lemma~\ref{finlinear} to the tuple
\[
       (\rho_1,\ldots,\rho_r,\sigma_1,\ldots,\sigma_{s-1},
                                     (w_{ij})_{i<r,j<s}).
\]
The original forms are the prescribed sums, including
$\sigma_s=\sum_i\rho_i-\sum_{j<s}\sigma_j$.
The new forms, at the vertices of the respective $M_{ij}$,
are
\[
 \begin{aligned}
 Z_{ij}&=w_{ij} &&(i<r,\ j<s),\\
 Z_{is}&=\rho_i-\sum_{j<s} w_{ij} &&(i<r),\\
 Z_{rj}&=\sigma_j-\sum_{i<r} w_{ij} &&(j<s),\\
 Z_{rs}&=\rho_r-\sum_{j<s}Z_{rj}
          =\sigma_s-\sum_{i<r}Z_{is}.
 \end{aligned}
\]
Equality of the totals gives the last equality. These
formulas specify the unique matrix with the required sums
and submatrix $w$, including $r=1$ or $s=1$.

For the free tuple, the common total is unrestricted.
For each $j$ change the sign of $\sigma_j$ at every vertex of
$L_j$. The forms $(\rho,-\sigma)$ give the zero-sum tensor on
the list $(K,L)$.
The free $w$ at $O$ alone leaves its value unchanged.
The inverse map on an arbitrary $Z$ is
\[
 Z\longmapsto
 \left(\Big(\sum_jZ_{ij}\Big)_{i\le r},
       \Big(\sum_iZ_{ij}\Big)_{j<s},(Z_{ij})_{i<r,j<s}\right),
\]
so each of the $q^{rs}$ matrices occurs once.
By \eqref{refcopy}, copy each $Z_{ij}$ to the vertices
of $K_i$ and $L_j$ without changing $J$. The prescribed
sums can now be computed at their vertices. Remove the
sums and then the extra copies. This leaves independent
diagonals on the $M_{ij}$. With $B_q=B_{\F_q}$ the
increment at this step is thus at most
\[
 \begin{aligned}
 &(\log q)\left(\sum_{ij}W(M_{ij})-\sum_iW(K_i)
                      -\sum_jW(L_j)+\int\min(f,g)\,d\mu\right)\\
 &\hspace{35mm}= B_q(M)-B_q(K)-B_q(L),
 \end{aligned}
\]
since $\min_{ij}h_{M_{ij}}=\max(f,g)$ and
$\min(f,g)+\max(f,g)=f+g$.

For the actual tuple, let $\widetilde Z_{ij}$ represent
$Z_{ij}$ in $\{0,\ldots,q-1\}$. Put
\[
 \begin{gathered}
 P'_{ij}=P_{ij}+q^d\widetilde Z_{ij},\\
 \sum_jP'_{ij}\equiv u_i\pmod{q^{d+1}},\qquad
 \sum_iP'_{ij}\equiv v_j\pmod{q^{d+1}}.
 \end{gathered}
\]
The congruences follow from the definitions of
$\rho_i,\sigma_j$. Conversely, for each lift $P'$,
\[
 P_{ij}=P'_{ij}\bmod q^d,\qquad
 \widetilde Z_{ij}=\lfloor P'_{ij}/q^d\rfloor .
\]
This recovers $w$ at $O$ and reverses the change of
indices at each vertex of $M_{ij}$. Discard the extra
copies of $P_{ij}$ by contraction against the all-ones
covector. Every lift occurs once, giving $T_{d+1}$.

At $d=a$ every matrix of total $x$ occurs once, since
its sums determine both decompositions. Contract the sum
indices against the all-ones covectors and remove the redundant
sums at $O$. Thus $J(A[x;M])\le J(T_a)$.
Summing over $0\le d<a$ and using $B_G=aB_q$, we get
\[
 J(A[x;M])-J(T_0)\le B_G(M)-B_G(K)-B_G(L).
\]
Subtracting the zero-sum terms proves $\le$ in
\eqref{finjoinid}. For $G=\prod_\ell G_\ell$ with cyclic
factors the sets of decompositions at each central index
are Cartesian products. Apply the comparison to one
factor at a time, retaining all others in the centered
tensor, and use $B_G=\sum_\ell B_{G_\ell}$.

For the reverse inequality let $T_0$ again have the two
decompositions on $K,L$, now for the full group $G$.
Let $T$ have all three decompositions on $M,K,L$,
independent for each central index. Adjoin the decomposition
on $M$ first. As above, copy each entry to the vertices
of $K_i$ and $L_j$. The matrix sums give decompositions on
$K$ and $L$, so translation by these sums reduces the two
independent decompositions to zero-sum tensors.
The extra copies leave $J$ unchanged by \eqref{refcopy}.
Adjoining the decomposition on $M$ last gives a nonnegative
increment by Lemma~\ref{finbounds}.
Thus
\[
 J(A[x;M])+B_G(K)+B_G(L)=J(T)\ge J(T_0)+B_G(M),
\]
as required.
\end{proof}

\subsection{Operations on finite additive decompositions}\label{ss:operations-on-finite-additive-decompositions}

\sectionopening{In this subsection, we give the rules for
sums, products and changes of summands used for the residue
classes in Section~\ref{highsec}. We also compare increments
on two independent tensor factors.}

We say that $x$ is \emph{determined on} $f$ if
$R_{A'}(x;f)=0$ for every nonzero centered extension
$A'$ retaining the specified local data and their
identities. Such an extension may refine the central
index and include additional factors. In particular
we may adjoin further decompositions before applying
this property.

Determination at every vertex of $K$ gives determination
on $h_K$. By \eqref{finprofile} we may decrease the
bound. For the $q$-groups above, determination on both
$f$ and $g$ gives determination on $\max(f,g)$ by
\eqref{finjoinid}.

Suppose $x,y$ are determined on $f=\min_i h_{K_i}$,
$g=\min_j h_{L_j}$, respectively. An additive map
preserves the bound $f$ for $x$. For $x+y$ we may take
$\min(f,g)$, and for a biadditive map applied to $(x,y)$
we may take
\begin{equation}\label{fincon}
 (f*g)(P)=\inf_{P_1+P_2=P}\big(f(P_1)+g(P_2)\big).
\end{equation}
Indeed, for decompositions $x=\sum_i u_i$, $y=\sum_j v_j$,
apply the additive map to the $u_i$. For $x+y$ take all
the summands of both sums. For a biadditive map $\beta$ use
\[
 \beta(x,y)=\sum_{i,j}\beta(u_i,v_j),\qquad
 f*g=\min_{i,j}(h_{K_i}*h_{L_j})=\min_{i,j}h_{K_i\cap L_j}.
\]
Finite minima commute with the infimum. For $h_K*h_L$
the dual linear program takes convex combinations of the
vertices of $K,L$ with the same resulting point $u$ and
maximizes $u\cdot P$. The primal problem is feasible and
bounded below since $O\in K\cap L$. Duality gives
$h_K*h_L=h_{K\cap L}$.

First adjoin the decompositions of the arguments.
At every vertex of $K_i\cap L_j$ we may adjoin both
summands and hence determine $\beta(u_i,v_j)$. In all
three cases the resulting decomposition makes the
normalized increment of a further decomposition of the
result zero. Adjoin this last decomposition first and
use nonnegativity for the others to obtain the stated
rules in every extension.

If $e$ is determined on $f$, then
\begin{equation}\label{finreplace}
                     R_A(x+e;f)=R_A(x;f).
\end{equation}
First adjoin $e=\sum_i v_i$ on the same polytopes.
Local addition $(u_i,v_i)\mapsto(u_i+v_i,v_i)$ identifies
the decompositions of $x$ and $x+e$. In either system
the decomposition of $e$ may instead be adjoined last
with zero normalized increment. This proves equality
of the increments. Equality of all projection ranks after
removing the auxiliary decomposition does not follow.

\begin{lemma}\label{finpast}
Let $A=A_0\otimes A_1$ with $u\in\F_q^n$ a function
of the first central index and $x\in\F_q^n$ a function
of the second. Write $I_f=\int f\,d\mu$. If $0<\tau\le1$
and
\[
           R_{A_1}(x;\tau f)\ge n(\tau I_f\log q-\epsilon),
\]
then
\[
           R_A(u-x;f)
            \ge n(I_f\log q-\epsilon/\tau-\tau I_f\log q).
\]
\end{lemma}
\begin{proof}
Adjoin a decomposition of $u$ on $\tau f$, obtaining
$\widehat A$. Subtraction from its summands identifies
the decompositions of $u-x$ and $x$ on $\tau f$.
Independence leaves the increment for $x$ unchanged.
Therefore
\[
 R_{\widehat A}(u-x;f)\ge
    \tau^{-1}R_{\widehat A}(u-x;\tau f)
                 =\tau^{-1}R_{A_1}(x;\tau f).
\]
Let $A'$ be $A$ with the decomposition of $u-x$ on $f$.
Interchanging the two decompositions gives
\[
 \begin{aligned}
 R_A(u-x;f)
 &=R_{\widehat A}(u-x;f)+R_A(u;\tau f)-R_{A'}(u;\tau f)\\
 &\ge\tau^{-1}R_{A_1}(x;\tau f)-n\tau I_f\log q ,
 \end{aligned}
\]
since both increments for $u$ lie in $[0,n\tau I_f\log q]$.
The hypothesis gives the result.
\end{proof}

\section{From polynomial depths to finite additive decompositions}
\label{polsec}

\sectionopening{In this section, we compare prescribed
polynomial depths with the normalized increments of
finite additive decompositions. For Section~\ref{filtsec}
we interpolate the depths themselves and use one shell
per function. A single extra copy of the tensor at fixed
totals permits the final Vandermonde inversion.}

Fix a prime $q$, a geometric functional $J$ over $\F_q$
and a finite graph tensor $A$. We use the geometric case
of Section~\ref{powmasksec} and the polynomial decompositions
of \cite[\S\S7--8,12--15]{E}. See in particular
\cite[Definition 8.1 and Theorem 8.2]{E}.
For finite additive decompositions we use $R_A$.
For each polynomial decomposition we take separate
auxiliary indeterminates and subtract the normalized
supremum of its reference system, obtained by setting
the function to zero.

\subsection{Polynomial depth and finite calculations}\label{ss:polynomial-depth-and-finite-calculations}

\sectionopening{In this subsection, we derive rules for
polynomial depths from Section~\ref{atomsec} and control
the errors in a finite calculation when the affine
functions are perturbed.}

A polynomial $x$ has depth $g$ if it admits a
representation at depth $g$ as in Definition~\ref{atomcalculation}
of Section~\ref{atomops}, now over $\F_q$.
With $e$ ranging over the central
index set $E$, the identities hold in
$(\F_q^E)[Y_1,\ldots,Y_l]$. Thus $x^q=x$ for
$x\in\F_q^E$, with no such relation on an indeterminate.
The prescribed depths are nonnegative continuous
piecewise affine lower bounds on finite subdivisions.

Every continuous piecewise affine $g$ on such a
subdivision is a finite minimum of convex piecewise
affine functions \cite[Remark~7.5]{E}. For affine
equations $L_j=0$ of the subdivision lines choose
$c_j>0$ large enough that
\[
 Z=\sum_j c_j|L_j|=\max_i B_i,\qquad
 g+Z\ \text{is convex},\qquad g=\min_i(g+Z-B_i),
\]
where the $B_i$ are affine. Indeed the upward slope
jumps of $Z$ compensate for the downward jumps of $g$
on generic lines. Continuity gives convexity on all lines.

In a finite calculation lower the intercepts by small
generic amounts. In each decomposition the constituent
minimizing at zero is then unique, and each constituent
has a unique affine piece maximizing there. Assign the
minimizing constituent to the remaining difference and
each other constituent to an auxiliary indeterminate.

An error of at most $\epsilon$ is uniform on the entire
plane. At fixed $t$ a single perturbation of the finitely
many decompositions gives all required identities and
representations at depths $g-\epsilon$ for the respective
prescribed $g$. These bounds may have either sign.
For functions of the central index the occurrence at $O$
also gives depth zero, so we may use $(g-\epsilon)_+$.

The following rules hold with arbitrarily small errors.
For a system of finite normalized supremum, the increase
is at most the sum of the corresponding reference values.
For \textup{(O1)--(O6)} this is Lemma~\ref{powrules}.
Each decomposition \textup{(O7)} below uses
Theorem~\ref{powmask} on the current system, with fresh
indeterminates. Thus the polynomial being decomposed may
involve earlier indeterminates. The depths may be unbounded
and need not vanish at zero.
\begin{enumerate}
\item Determination at every vertex of $K$ gives depth
$h_K$. Addition takes the minimum of the two depths.
Bounds for the same polynomial combine by taking their
maximum. Any depth may be decreased.

\item Suppose $x$ has prescribed depth $g$ and
$\min_i g_i\le g$. For $g_i=\min_j K_{ij}$ with convex
constituents $K_{ij}$, use one decomposition and group
its summands as
\[
             x=\sum_{i,j}x_{ij}=\sum_i x_i,\qquad
             x_i=\sum_j x_{ij}.
\]
This assigns depth $g_i$ to $x_i$ up to the perturbation.
If the original
error is at most $\epsilon>0$, lower the intercepts of
the $K_{ij}$ by generic amounts between $2\epsilon$ and
$3\epsilon$. The perturbed constituents satisfy
\[
         \min_{i,j}\widetilde K_{ij}
               \le \min_i g_i-2\epsilon
               \le g-2\epsilon<g-\epsilon .
\]
Thus the inequality at zero is strict and
Theorem~\ref{powmask} gives
\[
  0\le p_1-p_0-p_d\le
   \int\big(\min_{i,j}\widetilde K_{ij}-g+\epsilon\big)_+
                        \,d\nu_t=0 .
\]
In particular the enlarged system still has finite supremum
and each $x_i$ has depth at least $g_i-3\epsilon$.
Keep the same polynomials $x_i$ at all subsequent occurrences.

\item Multiplication gives the infimal convolution
\eqref{fincon}, as in \cite[Remark~7.5]{E}. Apply rule
\textup{(2)} to each factor
in turn, taking the convex constituents of its depth
as the prescribed depths of the summands. For two
such constituents write
\[
 F_1(P)=\max_{(u,b)\in U}(u\cdot P+b),\qquad
 F_2(P)=\max_{(u',b')\in U'}(u'\cdot P+b'),
\]
where $U,U'$ are the convex hulls of the respective
lists of affine data. Linear programming duality gives
\[
 (F_1*F_2)(P)=
 \max_{\substack{(u,b)\in U\\(u,b')\in U'}}(u\cdot P+b+b').
\]
Indeed the primal problem takes the infimum over
$P_1+P_2=P$. It is feasible and bounded below since
the unperturbed constituents are nonnegative. The
constraint $u=u'$ on $U\times U'$ leaves a polytope
with finitely many vertices.

At each common point $u$ the convexity rule assigns the
two affine forms to the respective summands. Equating
the exponents gives the product at $(u,b+b')$. Distribute
over all pairs of summands and commute the finite minima
with the infimum. Uniform errors add.

\item If $x$ has depth $g$, then $x^{q^l}$ has depth
$q^l g(P/q^l)$. Frobenius preserves sums, and restriction
to exponents divisible by $q^l$ replaces $u\cdot P+b$
by $u\cdot P+q^l b$. The error increases by a factor
of at most $q^l$.
\end{enumerate}

These rules bound the total uniform error by a fixed
multiple of the initial perturbation. In simultaneous
calculations use separate indeterminates for the additional
decompositions and retain all previous polynomial
identities. Letting the finitely many perturbations tend
to zero gives the estimates also for ties at zero,
without requiring attainment there.

\subsection{The normalized increment for prescribed depths}\label{ss:the-normalized-increment-for-prescribed-depths}

\sectionopening{In this subsection, we apply the integral
estimates of Section~\ref{powmasksec} to define a normalized
increment for prescribed depths. We then prove convexity
under interpolation of these depths.}

Let $\mathcal P=((x_i,g_i))$ be a finite list of functions
of the central index with bounded nonnegative piecewise
affine depths vanishing near zero. At fixed $t>0$ take
one perturbed decomposition for each entry with disjoint
sets of auxiliary indeterminates. Write $p$ for the
normalized supremum for $J$ after these adjunctions
and $p_{d,i}$ for the individual reference suprema.
Define
\[
        C_t(\mathcal P)=\lim_{\text{perturbations}\to0}
                        \Big(p-J(A)-\sum_i p_{d,i}\Big).
\]

To see that the limit exists, compare two versions with
perturbed depths $\widetilde g_i,\widetilde g_i'$.
Both lists decompose only the original functions $x_i$,
independent of all auxiliary indeterminates. Adjoin them
in either order and apply \eqref{powenv} with initial
depth zero at the center. The absolute
difference of the normalized increments is at most
\[
       \sum_i\|(\widetilde g_i)_+
                  -(\widetilde g_i')_+\|_{L^1(\nu_t)} .
\]
Indeed, for repeated occurrences of $x$ the bound in
\eqref{powenv} uses the maximum over $i$ with $x_i=x$,
and $|\max_i a_i-\max_i b_i|\le\sum_i|a_i-b_i|$.

Since the perturbations lower the affine functions,
all these positive parts vanish with the original depths
on a common disk $U=\{|P|<\epsilon\}$. By the polar
formula of Section~\ref{atomsec},
\[
 \nu_t(\R^2\setminus U)\le\Lambda(\R^2\setminus U)
        =\pi\int_\epsilon^\infty\frac{dr}{r^2}
        =\frac{\pi}{\epsilon}.
\]
Thus for each perturbed depth
\[
 \|(\widetilde g)_+-g\|_{L^1(\nu_t)}
 \le \Lambda(\R^2\setminus U)\,\|\widetilde g-g\|_\infty
 \longrightarrow 0 .
\]
This proves existence and independence of the representations.
Passing to the limit in both orders gives
\[
 |C_t(\mathcal P)-C_t(\mathcal P')|
       \le \sum_i\|g_i-g_i'\|_{L^1(\nu_t)}
\]
for the same list of functions. In particular $C_t$ is
continuous in these distances. It is nonnegative and
vanishes when all depths are zero.

\begin{definition}[Depths after a prescribed list]\label{polavailable}
Each prescribed entry $(x,g)$ supplies the depth $g$ for $x$
up to the initial perturbation. As in
\cite[Definition~8.1]{E}, we say that depths $G_i$ are \emph{obtained after $\mathcal P$}
if for every $\epsilon>0$ we can perturb the prescribed
decompositions downwards by at most $\epsilon$ and derive
all the depths $G_i-\epsilon$ simultaneously by the four rules
of Section~\ref{ss:polynomial-depth-and-finite-calculations}.
In every further application of \textup{(O7)}, the new minimum
$f$ and a depth $g$ already available for that polynomial
must satisfy
\[
              f(P)\le g(P)\quad(P\in\R^2),\qquad f(0)<g(0).
\]
\end{definition}

By Theorem~\ref{powmask}, each such auxiliary decomposition
has zero increment after subtraction of its reference value.
Suppose a function $x$ of the central index has depth
$G$ obtained after $\mathcal P$. Let $f$
be a further admissible prescribed depth for $x$. Then
\[
 0\le C_t(\mathcal P,(x,f))-C_t(\mathcal P)
                   \le\int(f-G)_+\,d\nu_t .
\]
Indeed, first adjoin the auxiliary decompositions giving
depth $(G-\eta)_+$ for $x$. By Theorem~\ref{powmask}
the further increment is at most
\[
 \int\big(f-(G-\eta)_+\big)_+\,d\nu_t
 \le \int(f-G)_+\,d\nu_t+\eta\nu_t(\operatorname{supp} f).
\]
In reverse order the auxiliary decompositions contribute
at least their reference suprema. Now let $\eta\downarrow0$
with $t$ and the data fixed.

\begin{lemma}\label{polconv}
At fixed $t$ the increment is convex under pointwise
linear interpolation of the depths for a fixed list of
functions. Suppose each depth is bounded by the minimum
of the support functions for a finite additive decomposition
of the same field-valued function, with summands in
$\F_q$ componentwise. Then
\begin{equation}\label{polfinite}
          C_t(\mathcal P)\le
                 R_A(\text{joint finite additive decompositions}).
\end{equation}
\end{lemma}
\begin{proof}
For two depths of the same function let $A_i,B_j$ be
their perturbed convex constituents. In each list give
index zero to the unique minimizing constituent at zero.
Let $L_i,L_j'$ be the respective unique maximizing
affine pieces at zero. For $0<v<1$ use every pair of
affine pieces in forming
\[
 \begin{aligned}
 H_{ij}&=(1-v)A_i+vB_j,\\
 \min_{i,j}H_{ij}&=(1-v)\min_i A_i+v\min_j B_j .
 \end{aligned}
\]
The convexity rule allows redundant pieces. The unique
minimizing index at zero is $(0,0)$. For each other
index the maximizing piece there is
$L_{ij}=(1-v)L_i+vL_j'$.

At fixed totals the polynomial arrays are independent
of $v$, and their positions and weights are affine in
$v$. Joint convexity of $J$ gives convexity of each
normalized value and hence of their supremum. By
\eqref{powdummy} the reference integrand
\[
       \sum_{ij}H_{ij}-\min_{ij}H_{ij}
                          -\sum_{(i,j)\ne(0,0)}L_{ij}
\]
is affine in $v$ by the minimum identity above.
For one constituent it is zero. Subtract the reference
terms for the whole list and let the perturbations tend
to zero. The pointwise limit is convex on $0<v<1$.

For $\mathcal P_v$ with depths $(1-v)g_i+vg_i'$, the
continuity estimate gives
\[
 |C_t(\mathcal P_v)-C_t(\mathcal P_w)|
       \le |v-w|\sum_i\|g_i'-g_i\|_{L^1(\nu_t)}
                       \qquad(0\le v,w\le1).
\]
For $0<a<v<b<1$ we have
\[
 (b-a)C_t(\mathcal P_v)\le
 (b-v)C_t(\mathcal P_a)+(v-a)C_t(\mathcal P_b).
\]
By continuity we may let $a\downarrow0$, $b\uparrow1$,
or take both limits. This proves convexity on $[0,1]$
without choosing minimizing constituents at the endpoints.

For \eqref{polfinite} let $A_{\rm fin}$ denote $A$ with
the specified finite additive decompositions and $B$
the sum of their zero-sum terms. At fixed perturbations
write $p(A),p(A_{\rm fin})$ for the normalized suprema
with the same polynomial decompositions and $d_0$ for
the sum of their reference values. On $A_{\rm fin}$ each
finite summand is determined at every vertex of its
polytope. The perturbed minimum still lies below the
finite depth and is strictly negative at zero. Hence
Theorem~\ref{powmask} gives
\[
                     p(A_{\rm fin})=J(A_{\rm fin})+d_0.
\]

Conversely, fix a nonzero homogeneous component $T$ on
$N$ copies of $A$. It retains the original indices at
$O$, and the remaining degree indices are part of the
arbitrary tensor at each central index. Adjoining the
finite summands leaves the polynomial coefficients
unchanged. This gives precisely the component $T_{\rm fin}$
on $A_{\rm fin}$ at the same totals. For fixed original
indices the finite decompositions are independent across
the $N$ copies. By Lemma~\ref{finbounds},
\[
       S(T_{\rm fin})=S(T),\qquad
       J(T_{\rm fin})\ge J(T)+NB .
\]
Divide by $N$ and take the supremum. Then
$p(A_{\rm fin})\ge p(A)+B$, so
\[
           p(A)-J(A)-d_0\le J(A_{\rm fin})-J(A)-B .
\]
Letting the perturbations tend to zero proves
\eqref{polfinite}.
\end{proof}

\subsection{One shell for each function}\label{ss:one-shell-for-each-function}

\sectionopening{In this subsection, we bound the change
of the geometric functional when a function is adjoined
at a point, as for the permuted vector in
Section~\ref{packsec}. Frobenius powers reduce the
integral estimate to one shell for each function.}

Let $z_i$ be field-valued functions of the central index
with depths $G_i\ge0$ obtained after $\mathcal P$ in the
sense of Definition~\ref{polavailable}. Fix points $V_i$ and positively
homogeneous piecewise linear gauges $\rho_i$, strictly
positive off zero. Let $A^+$ be $A$ with the basis
indices $z_i$ adjoined at $V_i$. For Frobenius and
the argument on one common shell see
\cite[Lemma~7.14, Theorem~8.2 and Corollary~8.3]{E}.

\begin{proposition}\label{polshell}
With these data,
\begin{equation}\label{polread}
 J(A^+)-J(A)\le\limsup_{t\to\infty}C_t(\mathcal P)
     +\sum_i\int_{\{1\le\rho_i\le q\}}
                          (V_i\cdot P-G_i(P))_+\,d\Lambda(P).
\end{equation}
\end{proposition}
\begin{proof}
For $0<\eta<1/2$ prescribe for $z_i$ the depth
\[
 \min\big\{(V_i\cdot P)_+,\,
       C(\rho_i(P)-1+\eta)_+,\,
       C(q+\eta-\rho_i(P))_+\big\}.
\]
Choose $C$ large enough that
$C\eta\ge\max_{1\le\rho_i\le q}(V_i\cdot P)_+$ for
every $i$. This depth equals $(V_i\cdot P)_+$ throughout
the closed shell $1\le\rho_i\le q$ and vanishes outside
$1-\eta<\rho_i<q+\eta$. All the enlarged closed
shells are compact and avoid zero. Their boundaries
have measure zero by polar integration.

By Theorem~\ref{powmask} and $\nu_t\le\Lambda$, after
subtraction of the reference terms the increment is
bounded by the sum of the integrals in \eqref{polread}
up to an error tending to zero with the perturbations
and the thickness $\eta$.

Choose $a_i>\max_{\rho_i\le1}(V_i\cdot P)_+$.
Since $z_i^{q^j}=z_i$ as functions of the central index,
the power rule and homogeneity give the depth
\[
 q^j(V_i\cdot(P/q^j))_+=(V_i\cdot P)_+
              \qquad(q^j\le\rho_i(P)\le q^{j+1})
\]
before perturbation. Fix $t,\eta$ and $R>1$, and put
$J_R=\lfloor\log_q R\rfloor$. The intervals with
$0\le j\le J_R$ cover $1\le\rho_i\le R$. Let $\delta$ bound
the loss in the prescribed depths on the original closed
shells, uniformly in $i$. Such a bound tends to zero with
the perturbations, since the list is finite and the shells
are compact. Choose the perturbations so small that
\[
 \max_{0\le j\le J_R}q^j\delta=q^{J_R}\delta
             \le R\delta<\min_i a_i .
\]
For $q^j\le\rho_i(P)\le q^{j+1}$ in this cover the power
rule therefore gives a depth at least
\[
 q^j\big((V_i\cdot(P/q^j))_+-\delta\big)
 \ge (V_i\cdot P)_+-R\delta>V_i\cdot P-a_i .
\]
On $\rho_i\le1$ we have
$V_i\cdot P-a_i<0$. Use also the depth zero at $O$.
Theorem~\ref{powmask} with the single affine piece
$V_i\cdot P-a_i$ has reference value zero. Thus the
additional increment for an occurrence of $z_i$ at
$(V_i,-a_i)$ is bounded in the limit by
\[
                     \int_{\rho_i>R}(V_i\cdot P)_+\,d\nu_t(P).
\]
At fixed $t$ remove all perturbations in the finite
calculation, then let $\eta\downarrow0$ and finally
$R\to\infty$. The last integral tends to zero. Indeed
$\rho_i(P)\ll_i|P|$ and for $P=(P_1,P_2)$ and $u>0$,
\[
 |P|\one_{\{|P|>u\}}
   \le 2\sum_{j=1}^2 |P_j|\one_{\{|P_j|>u/2\}} .
\]
For $L>0$ the projected density in \eqref{powabel} gives
\[
 \int_L^\infty s g_t(s)\,ds
  =\frac{L/t}{e^{L/t}-1}-\log(1-e^{-L/t})
  \ll (1+L/t)e^{-L/t}\qquad(L\ge t).
\]
Indeed $g_t(s)=-t^{-1}\frac{d}{ds}(e^{s/t}-1)^{-1}$
for $s>0$. These tails tend to zero as $L\to\infty$
at fixed $t$. The convergence is not uniform in $t$,
since at fixed $L$ the integral grows like $\log t$.

Now adjoin the final occurrences first and then the
polynomial decompositions in their original order.
This gives the same system, and each decomposition
contributes at least its reference value. Hence the
normalized supremum $p'_t$ for the final occurrences
alone satisfies
\[
 p'_t\le J(A)+C_t(\mathcal P)+
        \sum_i\int_{1\le\rho_i\le q}
                        (V_i\cdot P-G_i(P))_+\,d\Lambda(P).
\]

Fix a central index $e_*$ and put
\[
      \widetilde z_i=z_i+1-z_i(e_*),\qquad
      \widetilde z_i(e_*)=1 .
\]
A constant occurs at $V_i$ with intercept zero without
changing the normalized supremum. Lower its intercept to
$-a_i$ and apply the binomial formula in both directions.
Thus the translation preserves $p'_t$.

In this proof let $M_i$ be the number of distinct values
of $z_i$. Take $N+1$ copies with total exponent
$N(M_i-1)$ at each respective point. In the extra copy
fix the central index to $e_*$ and contract the other
indices of the graph tensor. Project in the first $N$
copies onto $0\le d_{i,j}\le M_i-1$. Every retained
list determines the last exponent locally, with
\[
 d_{i,N+1}=N(M_i-1)-\sum_{j=1}^N d_{i,j}\ge0,\qquad
 \widetilde z_i(e_*)^{d_{i,N+1}}=1 .
\]
For each original index $e$ the vector at $V_i$ is now
\[
 \big(1,\widetilde z_i(e),\ldots,\widetilde z_i(e)^{M_i-1}\big).
\]
The $M_i$ distinct values give an invertible Vandermonde
matrix over $\F_q$. Local inversion and the inverse
translations recover $(A^+)^N$ from this single
homogeneous component. Its weight is
$-Nt^{-1}\sum_i(M_i-1)a_i$, so
\[
 J(A^+)\le(1+1/N)p'_t+
                       t^{-1}\sum_i(M_i-1)a_i .
\]
Let $N\to\infty$ first and then take the upper limit
as $t\to\infty$.
\end{proof}

\section{An integral construction with one interval for each product}
\label{packsec}

\sectionopening{In this section, we construct the integer vectors
whose residues we estimate in Section~\ref{filtsec}. We divide the
slopes for each factor into geometric intervals and retain one
interval for each pair of factors.}

The permutation and the two pairs of factors in the power construction
come from \cite[\S\S13--17.3, in particular Definition~17.2]{E}.
For the integral and angular decompositions we adapt
\cite[Lemma~15.1 and Corollary~15.2]{E}. Differences of
decompositions of the same vector, with independent box
variables, give the angular summands. We first establish
the integral identities and error estimates, then estimate
depths and verify the local conditions.

\subsection{An integral decomposition and its error}\label{ss:an-integral-decomposition-and-its-error}

\sectionopening{In this subsection, we bound the change in a
geometric functional by reducing an integral decomposition modulo
an integer and applying Section~\ref{finsec}.}

Let $K\ni O$ be a polytope. Suppose $X$ is a function of the
central index determined at each vertex of $K$, with values in
a fixed lattice of rank $r_0$ and $\|X\|\le e^h$, $h\ge0$.
We use $\Z$ with the absolute value or $\OO$ with the maximum
over the embeddings. For $a\ge1$ let $L=\lceil e^{h+a}\rceil$.
In a fixed basis take an independent index $u$ at $O$ ranging
over $\mathcal U=[0,L)^{r_0}\cap\Z^{r_0}$.
For polytopes $A,B\ni O$ adjoin the two summands of
$X=u+(X-u)$ at the indicated vertices, with all required
repetitions,
\[
 \begin{array}{c|cc}
 \text{summand}&u&X-u\\ \hline
 \text{vertices}&\operatorname{vert}(K\vee A)&
                       \operatorname{vert}(K\vee B)
 \end{array}
 .
\]
Further tensor factors preserving these data are allowed if,
for each fixed choice of the preceding indices, they are
independent of $u$.

For any geometric functional the increment $\Delta$ lies in an
interval with left endpoint
\[
             \Delta_0=r_0\log L\,W(K\vee A\vee B)
\]
and length at most
\begin{equation}\label{packsplit}
 C(h+a+1)\int(\min(h_A,h_B)-h_K)_+\,d\mu
               + C e^{-a}\operatorname{rad}(B)
\end{equation}
where $\operatorname{rad}(B)=\max_{x\in B}|x|$ and $C$
depends only on the lattice and its norm. This bound holds
for every $h\ge0$ and $a\ge1$. The restriction
$h\le\mathcal R$ below concerns the angular construction
alone. In particular Section~\ref{highsec} may use
\eqref{packsplit} with larger $h$, retaining the factor
$h+a+1$.

Indeed, put $G=(\Z/L\Z)^{r_0}$. Reduction gives a bijection
\[
 \mathcal U\longrightarrow
   \{(v,w)\in G^2:v+w=\bar X\},\qquad
 u\longmapsto(\bar u,\bar X-\bar u).
\]
At each vertex reduction acts by the linear map
$e_z\mapsto e_{\bar z}$, in particular for $z=X-u$.
This coarsening cannot increase the functional. At $O$ the
original index and $\bar u$ recover $u$ and $X-u$, so the
result is the full finite additive decomposition on
$K\vee A,K\vee B$. Lemma~\ref{finbounds} applies in every
characteristic, giving
\[
 \Delta\ge(\log|G|)\int\max(h_{K\vee A},h_{K\vee B})\,d\mu
         =\Delta_0 .
\]

For the upper bound, the diagonal for $u$ on $K\vee A$ gives
$X-u$ at every vertex of $K$. If $N$ counts the possible
values of $X-u$, then \eqref{refcopy} gives
\[
 \Delta\le r_0\log L\,W(K\vee A)
         +(\log N)\big(W(K\vee B)-W(K)\big).
\]
The coordinate bounds in the fixed basis give
\[
 N\le(L+O(e^h))^{r_0},\qquad
 \log N\le r_0\log L+O(e^{-a}).
\]
Now $0\le W(K\vee B)-W(K)\le\pi\operatorname{rad}(B)$ and
\[
 \begin{aligned}
 &W(K\vee A)+W(K\vee B)-W(K)-W(K\vee A\vee B)\\
 &\hspace{25mm}=\int(\min(h_A,h_B)-h_K)_+\,d\mu .
 \end{aligned}
\]
Subtracting $\Delta_0$ proves \eqref{packsplit}. Since
$\max(\|u\|,\|X-u\|)\ll L$, the logarithmic norm bound
increases by at most $a+O(1)$.

Compare two calculations with the same boxes, adjoining in
one of them functions of the original indices or their finite
additive decompositions. For fixed original indices the new
variables are independent of the box variables. Thus adjoining
them before or after the calculation gives tensors related by
local bijections. If box $i$ gives increments $\Delta_i,\Delta_i'$
in a common interval of length $\varepsilon_i$, then
\[
 \left|\sum_i\Delta_i'-\sum_i\Delta_i\right|
 \le\sum_i|\Delta_i'-\Delta_i|\le\sum_i\varepsilon_i .
\]
The same estimate compares the graph tensors in two
characteristics, since the integral operations on the finite
index sets precede the choice of coefficient field.

\subsection{Decomposition into angular intervals}\label{ss:decomposition-into-angular-intervals}

\sectionopening{In this subsection, we construct the angular
summands used in Section~\ref{lowsec}. The error estimate is
uniform in the distances between successive endpoints.}

Let $\mathcal R$ be a large auxiliary parameter independent of
the lattice rank $R$ in Section~\ref{sec:lattice}. Throughout
this section and Section~\ref{filtsec} put
$W_0=\mathcal R^{1000}$ and $L'=\mathcal R^{3000}$.
Subdivide the circle into $b_0<\mathcal R$ arcs, including
both vertical rays among the endpoints. For $h\le\mathcal R$
we construct $X=\sum_I X_I$ with one term for each arc $I$.
Its defining polytope $K_I$ satisfies
\[
 K_I\supseteq K,\qquad
 h_{K_I}(P)\ge W_0|P|\quad(P\text{ outside the open sector of }I).
\]
This includes both boundary rays. Each summand uses at most two
successive decompositions. The logarithmic width increases by
$O(\log\mathcal R)$ and the total error is $O(\mathcal R^{-16})$.

For $P=(s,r)$ start with $X=X_++X_-$. On $s>0$ adjoin the
triangle with vertices $O,(-2L',\pm2W_0)$, and on $s<0$ its
reflection. The smaller of the two additional support functions
in \eqref{packsplit} has integral
\[
 \int(2W_0|r|-2L'|s|)_+\,d\mu
       \ll W_0^2/L',
\]
since it vanishes unless $|s|\le (W_0/L')|r|$.

Let $K_+$ be the enlarged polytope for $X_+$. Order the angles
as $-\pi/2=\theta_0<\cdots<\theta_{d+1}=\pi/2$.
For $1\le i\le d$ put
\[
 n_i=(-\sin\theta_i,\cos\theta_i),\qquad
 p_i=L'n_i/\|n_i\|_\infty,\qquad E=[-W_0,W_0]^2.
\]
At each interior angle decompose the same $X_+$ as
$z_i+(X_+-z_i)$, using independent boxes and adjoining,
respectively, the polytopes
\[
 \begin{aligned}
 A_i&=\operatorname{conv}\big(\{O\}\cup
             (\operatorname{conv}\{p_j:j\ge i\}+E)\big),\\
 B_i&=\operatorname{conv}\big(\{O\}\cup
             (\operatorname{conv}\{-p_j:j\le i\}+E)\big).
 \end{aligned}
\]

The points $\pm p_j$ lie on the sides of a square, so the number
of vertices of each added polytope is bounded absolutely.
Set $z_0=0,\ z_{d+1}=X_+$ and $A_{d+1}=B_0=\{O\}$. Then
\[
 \begin{aligned}
 X_+&=\sum_{i=0}^d(z_{i+1}-z_i),\\
 z_{i+1}-z_i&=(X_+-z_i)-(X_+-z_{i+1}).
 \end{aligned}
\]
Since $A_{i+1}\subseteq A_i$ and $B_i\subseteq B_{i+1}$
whenever defined, the two expressions determine this difference
at the vertices of $K_+\vee A_{i+1}\vee B_i$.
For $P=(\cos\phi,\sin\phi)$ on the open right semicircle,
\[
 \begin{aligned}
 \phi\ge\theta_{i+1},\ i<d&\ \Longrightarrow\
     h_{A_{i+1}}(P)\ge h_E(P)\ge W_0,\\
 \phi\le\theta_i,\ i>0&\ \Longrightarrow\
     h_{B_i}(P)\ge h_E(P)\ge W_0 .
 \end{aligned}
\]
Indeed $p_{i+1}\cdot P\ge0$ and $-p_i\cdot P\ge0$ in the
respective cases.
On $s\le0$ the triangle gives $2L'|s|+2W_0|r|\ge W_0|P|$.

To estimate the error at $\theta_i$, first take $s\le0$. Then
\[
 \begin{cases}
 h_{B_i}(P)&(r\ge0),\\
 h_{A_i}(P)&(r<0)
 \end{cases}
 \ \le\ L'|s|+W_0(|s|+|r|)\le h_{K_+}(P).
\]
On the open right semicircle, if $\phi\le\theta_i$ and $j\ge i$,
the minimum of the sine on $[\theta_i-\phi,\pi/2-\phi]$
occurs at an endpoint. Hence
\[
 p_j\cdot P\le -L'\min\{\sin(\theta_i-\phi),\cos\phi\}.
\]
For $\phi\ge\theta_i$ and $j\le i$ the same argument bounds
$-p_j\cdot P$ with $\phi-\theta_i$ in place of $\theta_i-\phi$.
Thus
\[
 \min(h_{A_i},h_{B_i})(P)
 \le\big(\sqrt2 W_0-L'\min\{\sin|\phi-\theta_i|,\cos\phi\}\big)_+ .
\]
The right side vanishes except on intervals of total length
$O(W_0/L')$ about $\theta_i$ and the endpoints, uniformly in
the spacing of the angles.

For $X_-$ reverse both coordinates. With $a=3\log L'$ at
each of the $b_0-1$ binary decompositions we obtain
\[
 \text{total error}\ll b_0\big((h+\log L')W_0^2/L'+(L')^{-2}\big)
                     \ll\mathcal R^{-16}.
\]
We retain all intermediate indices. The construction requires
no independence among the final summands.

\subsection{Two sums of products at each degree}\label{ss:two-sums-of-products-at-each-degree}

\sectionopening{In this subsection, we use the permutation of
Section~\ref{refsec} to form a difference of two sums of products.
The two lists of first factors are the same at every degree.}

Fix the odd prime $q$ of Lemma~\ref{simultower} and take
\[
 \begin{gathered}
 k=q^\ell,\qquad \ell\in\Z_{\ge1},\qquad k\le\mathcal R^{1/100},
 \qquad \chi=\mathcal R^{-1/2}/k,\\
 T=\mathcal R^8,\qquad U=\mathcal R^{12},\qquad g=\mathcal R^{-20}.
 \end{gathered}
\]
Put $D=(1,0)$, $V=(-1,1)$ and
\[
 \begin{aligned}
 S&=[-\mathcal R^{1200},\mathcal R^{1200}]\times[-\mathcal R^{1200},0],\\
 K_c&=\operatorname{conv}\{O,(-W_0,0),W_0(-T,-1)\},\\
 K_1&=K_c\vee\{W_0(1,1)\}.
 \end{aligned}
\]
Take independent indices $Y\in\{0,\ldots,q-1\}^n$ and
$\pi\in\mathfrak S_n$ at the vertices of $K_1$ and $S$,
respectively. Include the vertices and additional points
for the permutation in Proposition~\ref{refseed} with $w=W_0$.
Throughout, \eqref{refcopy} justifies repetitions of indices.
Since $K_c\subseteq K_1\cap S$, every vertex of $K_c$
determines $b=\pi Y$. We retain the full tuple at $O$.

Apply the integral decomposition at $K_c$, adjoining the
following segments for the upper and lower summands,
respectively,
\[
 A=[O,\mathcal R^{23}(3g,-1)],\qquad
 B'=[O,\mathcal R^{23}(3g,1)] .
\]
Then $K_c\vee A\subseteq S$ and, for $s>0$,
\[
 \begin{aligned}
 r/s\le 2g &\ \Longrightarrow\
    h_A(P)=\mathcal R^{23}(3gs-r)\ge\mathcal R^3s,\\
 r/s\ge-2g &\ \Longrightarrow\
    h_{B'}(P)=\mathcal R^{23}(3gs+r)\ge\mathcal R^3s .
 \end{aligned}
\]
Moreover
\[
 \int\min(h_A,h_{B'})\,d\mu
 =\int(3\mathcal R^3s-\mathcal R^{23}|r|)_+\,d\mu
 \ll\mathcal R^3g=\mathcal R^{-17}.
\]
For $a=100\log\mathcal R$ and $h\le\mathcal R$,
\eqref{packsplit} therefore gives error
$O(\mathcal R^{-16}+\mathcal R^{-100+23})=O(\mathcal R^{-16})$.

On the right semicircle use the endpoints
\[
 t_j=\min\{g(1+\chi/64)^j,U\}\quad(0\le j\le B),\qquad
 B=\left\lceil\frac{32\log\mathcal R}{\log(1+\chi/64)}\right\rceil .
\]
Since $U/g=\mathcal R^{32}$, we have $t_0=g$, $t_B=U$ and
$B=O(k\sqrt{\mathcal R}\log\mathcal R)$. Take the $B$ intervals
$[t_{j-1},t_j]$, their negatives, the central interval $[-g,g]$
and both unbounded intervals. Including the left semicircle
gives, uniformly for $k\le\mathcal R^{1/100}$,
\[
  2B+4=O(\mathcal R^{51/100}\log\mathcal R)<\mathcal R
\]
arcs for all sufficiently large $\mathcal R$.

Write $b=u+a_-$, with upper summand $u$ and lower summand
$a_-$, and set $v_1=u$. At each degree $2\le i\le k$ the
two pairs of factors are
\begin{equation}\label{packpair}
                  (Y,\pi^{-1}v_{i-1}),\qquad(a_-,v_{i-1}).
\end{equation}
The inverse permutation is available on the entire upper
polytope. Decompose both factors in each pair, retaining the
same decompositions of $Y,a_-$ at every degree. For each pair
form the $B^2$ coordinatewise products $xy$ at the vertices of
$K_c$ with
\[
 I_x=[x_-,x_+]\subseteq[-U,-g],\qquad
 I_y=[y_-,y_+]\subseteq[g,U].
\]
Put $d'=y_--x_+\ge2g$. For the angular decomposition of $xy$
take the vertical rays and the two endpoints of
\begin{equation}\label{packinterval}
 I_w=\big[(1/i+\chi)x_-+(1-1/i-\chi)y_-,\
                    (1/i-\chi)x_++(1-1/i+\chi)y_+\big].
\end{equation}

Of the four components retain $w$ on $I_w$. Each of the
three summands of $xy-w$ has support function at least
$W_0|P|$ on the closed sector of $I_w$. At the vertices
of $K_c$ form
\begin{equation}\label{packsum}
    R_i=\pi\sum_{\text{first pair}}w-
                       \sum_{\text{second pair}}w
\end{equation}
and put
\[
 v_i=\begin{cases}
        \text{upper summand of }R_i,&2\le i<k,\\
        R_k,&i=k .
      \end{cases}
 \qquad o=v_k .
\]
Thus only the selected component of each product enters $o$.

Assign $Y$ degree one. Decomposition, permutation and addition
in a common degree preserve it, and
$\deg(xy)=\deg x+\deg y$. Write $h_z$ for the support function
of the defining polytope of a component $z$, distinct from its
arithmetic height. The components of $Y$ retain $K_1$, those of
$a_-$ retain the lower polytope, and both lists of second
components retain the upper polytope. All contain $K_c$.
We keep the intermediate terms of every angular decomposition
for the exact sum and the stated polytopes.

Count each complete angular decomposition, vector sum,
permutation, subtraction, upper and lower decomposition, or
multiplication with selection as one step. Only the selected
component of a product is a main component. For the other
summands we use their actual defining polytopes.
Let $d_z$ be the maximum number of successive steps leading
to a main component $z$. Starting with $d_Y=0$, $d_{v_1}=2$
we add at most seven steps per degree. Thus $d_*=\max_z d_z\le12k$.

\subsection{A restriction on closed angular sectors}\label{ss:a-restriction-on-closed-angular-sectors}

\sectionopening{In this subsection, we compare the horizontal
coordinate of the first summand with that of the sum. The
estimate at degree $q$ also gives the separation of intervals
used in Section~\ref{highsec}.}

\begin{lemma}\label{packrestrict}
For sufficiently large $\mathcal R$, take
$k=q^\ell\le\mathcal R^{1/100}$, $\ell\ge1$, and
$\chi=\mathcal R^{-1/2}/k$. At any degree $2\le i\le k$
let $x,y$ be components of either pair in \eqref{packpair}
with $I_x\subseteq[-U,-g]$ and $I_y\subseteq[g,U]$.
Write $h_x,h_y$ for the support functions of their defining
polytopes and $I_w$ for the interval in \eqref{packinterval}.
Suppose $P=(s,r)=P_x+P_y$, $P_\nu=(s_\nu,r_\nu)$ for
$\nu=x,y$, and
\[
 \mathcal R^{-1/4}\le s\le qk+1,\qquad r/s\in I_w,\qquad
 \max\{h_x(P_x),h_y(P_y)\}\le\mathcal R^2 .
\]
Then $P_x,P_y$ lie in their respective open angular sectors and
\begin{equation}\label{packratio}
      s_x,s_y>0,\qquad |s_x/s-1/i|\le65\chi/64 .
\end{equation}
The assertion also holds on the closed graph of addition in
$\mathcal M$.
\end{lemma}
\begin{proof}
The geometric subdivision gives
\[
 |I_x|+|I_y|\le\frac{\chi}{64}(-x_++y_-)=\frac{\chi d'}{64}.
\]
By monotonicity and connectedness,
\[
 I_w=\{\lambda a_x+(1-\lambda)a_y:
          a_x\in I_x,\ a_y\in I_y,\ |\lambda-1/i|\le\chi\}.
\]
In particular $|I_w|\le 2\chi d'+|I_x|+|I_y|\le3\chi d'$.
Fix $a_w\in I_w$ and a corresponding $\lambda$.
With $\lambda$ fixed, varying both slopes gives
\[
 |a_w-\lambda a_x-(1-\lambda)a_y|
       \le |I_x|+|I_y| \qquad(a_x\in I_x,\ a_y\in I_y).
\]
Since $a_y-a_x\ge d'$, for all three slopes in their closed
intervals we obtain
\begin{equation}\label{packtriple}
 \left|\frac{a_y-a_w}{a_y-a_x}-\frac1i\right|
                                             \le65\chi/64 .
\end{equation}
As $1/i,1-1/i\ge1/k$ and $k\chi=\mathcal R^{-1/2}$,
\[
 \min\{|a_y-a_w|,|a_w-a_x|\}
 \ge d'(1/k-65\chi/64)\ge d'/(2k)
\]
for large $\mathcal R$.

For $\nu=x,y$ the angular support bound gives
\[
 P_\nu\text{ outside its open sector}
 \quad\Longrightarrow\quad
 |P_\nu|\le\mathcal R^2/W_0=\mathcal R^{-998}.
\]
On the closed graph approximate by ordinary sums with both
support functions at most $2\mathcal R^2$. The lower bounds
$s_x,s_y\ge-2\mathcal R^{-998}$ and boundedness of $s_x+s_y$
give upper bounds for $s_x,s_y$. In the sectors
$|r_\nu|\le U s_\nu$, and outside we have
$|r_\nu|\le2\mathcal R^{-998}$.
The limiting equation is therefore ordinary addition.

If both vectors lie outside their open sectors,
$s\le2\mathcal R^{-998}<\mathcal R^{-1/4}$. If only $P_x$
lies outside, take $a_y=r_y/s_y$. Then
\[
      s d'/(2k)\le |r-a_y s|=|r_x-a_y s_x|
                         \le(1+U)\mathcal R^{-998},
\]
contrary to $s\ge\mathcal R^{-1/4}$, $d'\ge2g$,
$k\le\mathcal R^{1/100}$ and $U=\mathcal R^{12}$. The other
case is symmetric. Both horizontal coordinates are now positive.
With $a_w=r/s$ and $a_\nu=r_\nu/s_\nu$, we have
$s_x/s=(a_y-a_w)/(a_y-a_x)$, so \eqref{packtriple} gives
\eqref{packratio}.
\end{proof}

For $\mathcal R^{-1/4}\le s\le qk+1$, at most one summand of
an angular decomposition or an upper and lower decomposition
has support function below $\mathcal R^2$.
Indeed the open sectors are disjoint and
$W_0|P|\ge W_0s>\mathcal R^2$. For the upper and lower
summands the larger support function is at least
$3\mathcal R^3s>\mathcal R^2$. Also
\[
 h_S(P)=\mathcal R^{1200}(|s|+(-r)_+)\le\mathcal R^2
 \quad\Longrightarrow\quad |s|+(-r)_+\le\mathcal R^{-1198}.
\]
By continuity of the linear coordinates these assertions
extend to infinite vertical coordinates.

For $i=k=q$ the three interval lengths are at most $d'/q^2$
and the ratio in \eqref{packtriple} lies in $[1/(2q),2/q]$.
With $L_{\rm geom}=\mathcal R^{21}$ we have
\[
 L_{\rm geom}\ge\max(1000q,1/d',U),\qquad
 L_{\rm geom}^{10}\le W_0 .
\]
Count the negative bounded intervals once for each of the two
lists of first factors, since both lists are fixed throughout.
Integrating $\cos\theta$ from $-\arctan U$ to $-\arctan g$ gives
\begin{equation}\label{packangle}
 \sum_x\int_{\{s>0,\ r/s\in I_x\}}s\,d\mu
        =\frac{U}{\sqrt{1+U^2}}-\frac{g}{\sqrt{1+g^2}}<1 .
\end{equation}

\subsection{A second coordinate and the geometric bounds}\label{ss:a-second-coordinate-and-the-geometric-bounds}

\sectionopening{In this subsection, we extend the integral
construction to pairs of coordinates. For both versions we
compare the two geometric functionals of Section~\ref{simulsec}
and estimate the increment from adjoining the permuted vector.}

Fix $(\alpha)=\mathfrak q$ as before. At degree $i$ use,
coordinatewise,
\[
 X\in\Z,\qquad L\in\OO,\qquad Z=L+\alpha^iX .
\]
Initially $(X,L)=(Y,A_0)$ with $A_0$ an independent diagonal
in $\{0,\ldots,q-1\}^n$ at the vertices of $K_1$.
Decompose $X,L$ separately on the same polytopes with
independent boxes. Add and subtract pairs in a common degree
and permute the coordinates together. For degrees $a,b$ put
\begin{equation}\label{packpairmult}
 X'=X_1X_2,\qquad L'=L_1 Z_2+\alpha^a X_1L_2,\qquad
                   L'+\alpha^{a+b}X'=Z_1Z_2 .
\end{equation}

The $X$ coordinates thus give the original integer calculation
and the $Z$ coordinates satisfy the same sum and product
identities in $\OO$. In either version $o$ is the final
vector of $X$ coordinates.

Set $B_\alpha=\max(1,\max_\sigma|\sigma\alpha|)$.
For each component $z$ of degree $i$, including intermediate
terms, choose successive bounds before choosing the indices,
\[
 \begin{aligned}
 D_z&\ge\max(1,|X|,B_\alpha^{-i}\max_\sigma|\sigma L|),\\
 h_X&=\log D_z,\qquad h_L=\log D_z+i\log B_\alpha .
 \end{aligned}
\]
The two boxes use $h_X,h_L$, respectively. For a single
coordinate omit $L$ and its bound. Start with $D_z=q$.
For a signed sum use the sum of the bounds, and for a
permutation permute the bounds. For either summand in a
decomposition of $z$ into two terms take $C_K e^aD_z$, where $C_K$
accounts for the fixed bases and rounding. For a product
take $3D_{z_1}D_{z_2}$.

Since $|\sigma Z|\le2B_\alpha^iD_z$, \eqref{packpairmult}
gives for the product of components $z_1,z_2$
\[
 |X'|\le D_{z_1}D_{z_2},\qquad
 B_\alpha^{-a-b}|\sigma L'|
       \le 3D_{z_1}D_{z_2}.
\]
An angular decomposition has boundedly many successive steps,
so the logarithmic width increases by $O_{K,q,\alpha}(\log\mathcal R)$.
The first factors have this same bound throughout. A sum of
at most $2B^2$ components adds at most
$\log(2B^2)=O(\log\mathcal R)$ and permutations preserve the
bounds. Induction on $i$ gives
\begin{equation}\label{packsize}
      h_X,h_L,\log\max(1,\max_\sigma|\sigma Z|)
                              =O_{K,q,\alpha}(i\log \mathcal R)
\end{equation}
throughout. Since $i\le k\le\mathcal R^{1/100}$, this verifies
$h\le\mathcal R$ for all sufficiently large $\mathcal R$,
independently of $n$.

The two fixed first lists and the two second lists at each
degree $2,\ldots,k$ require $2+2(k-1)=2k$ angular decompositions.
Each has $2B+3$ binary decompositions. Each of the $2(k-1)B^2$
products requires three, and there are $k-1$ decompositions
into upper and lower summands. Thus the number of applications
of the lattice estimate per scalar coordinate is
\[
 2k(2B+3)+6(k-1)B^2+k-1=O(k^3\mathcal R\log^2\mathcal R).
\]
For pairs we count once for $X$ and once for $L$. In either
case the error over $n$ positions is
\[
 O_{K,q,\alpha}\big(nk^3\mathcal R\log^2\mathcal R
                              \cdot\mathcal R^{-16}\big)
       =O_{K,q,\alpha}(n\mathcal R^{-13}).
\]

Let $\mathcal T$ be the graph tensor with all box variables.
In the paired case adjoin $A_0$ also at $10kD$ to obtain
$\mathcal T^*$, and put
\[
 \mathcal B_0=n\log q\,\big(W(K_1\vee\{10kD\})-W(K_1)\big).
\]
In the single case $(\mathcal T^*,\mathcal B_0)=(\mathcal T,0)$.
We use $H,J$ of Lemma~\ref{simultower}, restricting $J$ to $\F_q$.

\begin{proposition}\label{packreveal}
There is $\mathcal R_0=\mathcal R_0(K,q,\alpha)$ such that
for each $\mathcal R\ge\mathcal R_0$ and fixed $H,J$ as
above, there is $n_0$ for which the following holds for
every $n\ge n_0$, every $k=q^\ell\le\mathcal R^{1/100}$,
$\ell\ge1$, and both constructions.
\begin{equation}\label{packgain}
 \begin{aligned}
 J(\mathcal T^*)&\ge H(\mathcal T)+\mathcal B_0-O(n\mathcal R^{-13}),\\
 J(\mathcal T^*,b@V)-J(\mathcal T^*)&\ge
                          n(c_*\log q-O(\mathcal R^{-8})).
 \end{aligned}
\end{equation}
Here $b@V$ denotes the full vector of $q$-ary basis indices at
$V$, and $c_*=(\sqrt2-1)/2$. The implied constants may depend
on $K,q,\alpha$.
\end{proposition}
\begin{proof}
Before the decompositions, the independent diagonals have equal
geometric values in both characteristics. For $Q=H,J$ we have
$Q(T\otimes U)=Q(T)+Q(U)$ also on different point sets.
In the paired case the diagonal for $A_0$ is a separate
factor before and after adjoining $b=\pi Y$ at $V$.
Its enlargement to $10kD$ contributes exactly $\mathcal B_0$,
and it cancels in the increment for $b$. Thus that increment
in $J$ is the same $C_n$ as for the two diagonals of
Proposition~\ref{refseed}. At fixed geometry, taking
$T=\mathcal R^8$ there gives
\[
 \lim_{n\to\infty}\frac{C_n}{n\log q}
 \ge c_*-\tfrac12\mathcal R^{-8},
 \qquad
 \frac{C_n}{n\log q}\ge c_*-\mathcal R^{-8}\quad(n\ge n_0).
\]
At fixed $\mathcal R$ there are finitely many admissible
$k$, so one threshold suffices for all of them. For finitely
many digit positions take the maximum of these thresholds.

Apply \eqref{packsplit} to each decomposition, first in the
two characteristics and then with and without $b$ at $V$.
The other functions are adjoined where determined, with the
original indices retained. These adjunctions and repetitions
inside the corresponding convex hulls preserve both geometric
values. Summing the interval lengths gives
\[
 \begin{aligned}
 J(\mathcal T^*)-H(\mathcal T)
        &\ge\mathcal B_0-O_{K,q,\alpha}(n\mathcal R^{-13}),\\
 J(\mathcal T^*,b@V)-J(\mathcal T^*)
        &\ge C_n-O_{K,q,\alpha}(n\mathcal R^{-13}).
 \end{aligned}
\]
The stated bounds follow.
\end{proof}

\section{The residue of the selected sum on an angular interval}
\label{filtsec}

\sectionopening{In this section, we prove a lower bound for the
normalized increment of the residue of the signed sum in
Section~\ref{packsec}. We group the products by their first
component and compare the sum with a power.}

The angular localization, comparison with a power and radial
cancellation follow the method of \cite[Theorem~17.1,
Lemmas~18.1--18.2 and Proposition~18.3]{E}. For each coordinate
of a retained first component we use the same auxiliary
indeterminate at every degree. Two expressions for a sum of
second components give a common depth before we take the
infimal convolution.

\begin{theorem}\label{filtmain}
Fix $H,J$ as in Proposition~\ref{packreveal}. After
increasing $\mathcal R_0=\mathcal R_0(K,q,\alpha)$ if
necessary, the following holds for all
$\mathcal R\ge\mathcal R_0$ and all $n\ge n_0$ of that
proposition. Take
\[
 k=q^\ell\le\mathcal R^{1/100},\quad \ell\ge1,\qquad
                 \mathcal R^{-1/2}\le\tau\le1 .
\]
Let $\mathcal T^*$ be either tensor of Section~\ref{packsec}.
For a finite additive decomposition as in Section~\ref{finsec}
let $F$ be the minimum of its support functions. Assume
\[
 0\le F\le s_+,\qquad
 F(s,r)>0\ \Longrightarrow\
          s>0,\quad 1.9\le r/s\le3.1 .
\]
Then
\begin{equation}\label{filtineq}
 \frac1n R_{\mathcal T^*}(o\bmod q\,;\tau F)
       \ge\tau(\log q) I_F-O_{K,q,\alpha}(\tau \mathcal R^{-1/2}),
                       \qquad I_F=\int F\,d\mu .
\end{equation}
Here the additive group is $\F_q^n$ and $J$ is restricted
to $\F_q$. The threshold $n_0$ is independent of
$k,\tau,F$. The implied constant is uniform in
$\mathcal R,k,\tau,n$ and the defining list of polytopes.
\end{theorem}

\subsection{A polynomial decomposition of each retained first component}\label{ss:a-polynomial-decomposition-of-each-retained-first-component}

\sectionopening{In this subsection, we use the polynomial
decompositions of Section~\ref{powmasksec} to separate each
retained first component into two terms. Convexity gives a
strict inequality when the horizontal coordinates are
sufficiently far from their mean.}

Reduce the first integer coordinates modulo $q$, retaining
their notation. Apply the polynomial rules of Section~\ref{polsec}
with coordinatewise products. For a permutation the formula
\[
        (\pi Y)_i=\sum_j\one_{\pi(j)=i}Y_j
\]
gives the infimal convolution with the support function of the
polytope defining $\pi$. Put
\[
 c=\mathcal R^{-3},\qquad C=\mathcal R^2,\qquad
 \zeta=\mathcal R^{-3/2},\qquad Q(x)=\frac{(x-1)^2}{2q}.
\]
Let $\psi$ interpolate $Q$ linearly on $[1,q]$ with mesh at
most $\mathcal R^{-2}$. Extend it by zero to the left and by
the tangent at $q$ to the right. Then $\psi$ is convex and
$1$-Lipschitz, with $0\le\psi(x)\le x/2$ on $[1,q]$.
Write $\Phi_i(s)=i\psi(s/i)$. For $1\le i\le k$,
$\sum_{j=1}^i s_j=s=it$ and $1+\chi\le t\le q-\chi$, we have
\begin{equation}\label{filtgap}
 \sum_{j=1}^i\psi(s_j)\ge
 \Phi_i(s)+\zeta\,\one_{\max_j|s_j-t|\ge\chi}.
\end{equation}
Indeed, with $\ell_t(x)=Q(t)+Q'(t)(x-t)$ we have on $[1,q]$
\[
 \psi(x)-\ell_t(x)\ge Q(x)-\ell_t(x)=\frac{(x-t)^2}{2q},
 \qquad 0\le\psi(t)-Q(t)\le\frac{\mathcal R^{-4}}{8q}.
\]
On either exterior ray $\psi-\ell_t$ is smallest at the
endpoint, whose distance from $t$ is at least $\chi$. Thus
if $\max_j|s_j-t|\ge\chi$, then
\[
 \begin{aligned}
 \sum_j\psi(s_j)-i\psi(t)
  &=\sum_j(\psi(s_j)-\ell_t(s_j))-i(\psi(t)-Q(t))\\
  &\ge\frac{\chi^2}{2q}-\frac{k\mathcal R^{-4}}{8q}>\zeta
 \end{aligned}
\]
for large $\mathcal R$, since $\chi^2=\mathcal R^{-1}/k^2$
and $k\le\mathcal R^{1/100}$. Otherwise convexity suffices.
Taking $s_1=s_x$ and $s_2=\cdots=s_i=(s-s_x)/(i-1)$ gives
\[
 \psi(s_x)+\Phi_{i-1}(s-s_x)
 \ge\Phi_i(s)+\zeta\,\one_{|s_x-t|\ge\chi}\qquad(i\ge2).
\]

Put
\[
 D_0(s)=(q/c)(q+c-s)_+,\qquad p(s)=\min(\psi(s),D_0(s)).
\]
Prescribe depth $c'p$ for $Y$, $0<c'\le c$. Until we
return to the original units in \eqref{filtdiff}, write
\[
  \operatorname{depth}_{c'}(z)=\operatorname{depth}(z)/c'.
\]
All depth bounds in this calculation, including
$H_Z,H_{z-Z},H_{\mathcal Y_0}$ below, are in these units.
Minima, maxima and infimal convolution commute with
division by $c'$. For $z$ given on its defining polytope
we may use the unscaled support function as a weaker bound,
\[
   \operatorname{depth}_{c'}(z)\ge h_z/c'\ge h_z
       \qquad(h_z\ge0,\ c'\le1).
\]
The Lipschitz bound for $p$ gives
\[
 |p(s)-p(s-s')|\le(q/c)|s'|
       \le h_S(s',r')=\mathcal R^{1200}(|s'|+(-r')_+).
\]
Hence $\operatorname{depth}_{c'}(b)\ge p$ for $b=\pi Y$.

For $1\le s\le q+c$ at most one summand of each decomposition
has support function below $C$, by Section~\ref{packsec}.
If $z=\sum_j z_j$ has $\operatorname{depth}_{c'}(z)\ge p$
and $h_{z_i}<C$, then
\[
 z_i=z-\sum_{j\ne i}z_j,\qquad
 \operatorname{depth}_{c'}(z_i)\ge\min(p,C)=p .
\]
For all other summands $h_{z_j}\ge C$ suffices. Thus $u,a_-$
and all first components have depth $p$, which vanishes outside
this range.

For every retained first component $x$ take a single polynomial
decomposition
\[
 x=X_x+E_x,\qquad
 \operatorname{depth}_{c'}(X_x)\ge\psi(s),\qquad
 \operatorname{depth}_{c'}(E_x)\ge\max(D_0(s),h_x(P)).
\]
This is allowed since
\[
 \min\{\psi,\max(D_0,h_x)\}\le\max(p,h_x).
\]
At zero $\psi(0)=0<D_0(0)$ and the second convex function
has a unique maximizing affine form. Use one auxiliary
indeterminate per coordinate for that function, the same at
every degree, with the vanishing downward perturbations of
Section~\ref{polsec}. For this split and the further
decompositions used in convolutions, apply
Theorem~\ref{powmask} to one decomposition at a time,
even for polynomials in earlier auxiliary indeterminates.
Lower the new intercepts as in
Section~\ref{polsec} so the perturbed minimum lies below
the available depth, strictly at zero. Thus the simultaneous
calculation satisfies Definition~\ref{polavailable}. Each
auxiliary decomposition has zero increment after subtraction
of the reference value.
This permits the unbounded convex functions in this finite
calculation. We do not apply the two-list comparison
\eqref{powenv} to these auxiliary polynomials.

Since $X_x=x-E_x$ we have
$\operatorname{depth}_{c'}(X_x)\ge\max(\psi,h_x)$.
Write $S_1,S_2$ for the sums of the $X_x$ arising from the two pairs,
respectively. Then $\widehat u=\pi S_1-S_2$ has depth $\psi(s)$
everywhere, and
\begin{equation}\label{filterror}
 \operatorname{depth}_{c'}(u-\widehat u)\ge C
               \qquad(1\le s\le q-2q\chi).
\end{equation}
Indeed for $1/2\le s\le q-q\chi$,
\[
 D_0(s)\ge q^2\chi/c>C,\qquad
 h_x(P)<C\ \Longrightarrow\
 -U<-T-2\mathcal R^{-998}<r/s<-2g .
\]
The lower slope bound follows from $K_c$, the upper from $K_1$
or the lower polytope. The point is inside the open sector
of the first component, so every component with $h_x(P)<C$
is retained. Thus $Y-S_1$ and $a_--S_2$ have depth at least
$C$ there, by the bounds for the $E_x$ and the omitted terms.

Now $u-\widehat u=\pi(Y-S_1)-(a_--S_2)$. In the convolution
with $h_S$, a displacement $P'=(s',r')$ satisfies
\[
 h_S(P')<C\ \Longrightarrow\
 |s'|\le\mathcal R^{-1198},\qquad r-r'\le r+\mathcal R^{-1198}.
\]
This keeps $s-s'$ in the preceding interval for
$1\le s\le q-2q\chi$. If $h_S(P')\ge C$, this term alone
suffices for any required lower bound at most $C$.

\subsection{Grouping the second components}\label{ss:grouping-the-second-components}

\sectionopening{In this subsection, we prove the depth estimate
by induction on the degree. For each first component we apply
the multiplication rule of Section~\ref{polsec} to a sum of
second components selected by the slope.}

For $1\le i\le k$ set
\[
 \begin{aligned}
 a_i&=16q(k+i)\chi,& J_i&=[1+a_i,q-a_i],\\
 L_i&=10qkT(k-i+1),& e&=a_k=32q\mathcal R^{-1/2}.
 \end{aligned}
\]
Thus $L_1+2<U$. Jensen's inequality for the infimal
convolution gives everywhere
\[
 \operatorname{depth}_{c'}(\widehat u^i)(P)
 \ge\inf_{\sum P_\nu=P}\sum_{\nu=1}^i\psi(s_\nu)
 =\Phi_i(s).
\]
We prove
\begin{equation}\label{filtband}
 \operatorname{depth}_{c'}(v_i-\widehat u^i)\ge\Phi_i(s)+\zeta
                \qquad(s/i\in J_i,\ r\le L_i).
\end{equation}
Then \eqref{filtband} and
$v_i=(v_i-\widehat u^i)+\widehat u^i$ give $v_i$ depth
$\Phi_i(s)$ on the same set. For $i=1$ use $v_1=u$,
$J_1\subset[1,q-2q\chi]$ and \eqref{filterror}.

Let $i\ge2$. For the first pair take $\theta=\pi^{-1}$ and
in the second $\theta=\mathrm{id}$. Write
\[
 z=\theta v_{i-1}=\sum_{y\in\mathcal Y}y,\qquad
 Z=\theta\widehat u^{i-1},
\]
with $\mathcal Y$ the complete list of second components.
The depth $H_Z$ of $Z$ satisfies $H_Z(P_y)\ge\Phi_{i-1}(s_y)$
everywhere. By induction the depth $H_{z-Z}$ satisfies
$H_{z-Z}(P_y)\ge\Phi_{i-1}(s_y)+\zeta$ whenever
\[
 1+a_{i-1}+q\chi\le\frac{s_y}{i-1}\le q-a_{i-1}-q\chi,
 \qquad r_y\le L_{i-1}-1 .
\]
Indeed $\Phi_{i-1}$ is $1$-Lipschitz, so
$|\Phi_{i-1}(s_y-s')-\Phi_{i-1}(s_y)|\le h_S(P')$.
In the second estimate, $h_S(P')<C$ keeps the displaced point
within the induction range. If $h_S(P')\ge C$, then
$C>\Phi_{i-1}(s_y)+\zeta$ on the indicated set.

Fix a retained first component $x$. We claim that
\begin{equation}\label{filtgroup}
 \operatorname{depth}_{c'}\Big(\sum_{y\ {\rm retained}}w_{xy}
              -X_xZ\Big)\ge\Phi_i(s)+\zeta
\end{equation}
whenever
\[
 1+a_i-q\chi\le t=s/i\le q-a_i+q\chi,\qquad r\le L_i+1.
\]
At such a point put
\[
 \mathcal Y_0=\{y\text{ retained}:r/s\in I_{w_{xy}}\},
 \qquad A_{\mathcal Y_0}=\sum_{y\in\mathcal Y_0}y-Z ,
\]
including both endpoints of each interval. Since $x=X_x+E_x$,
\[
 \begin{aligned}
 \sum_{y\ {\rm retained}}w_{xy}-X_x Z
  ={}&\sum_{y\ {\rm retained},\,y\notin \mathcal Y_0}w_{xy}
       -\sum_{y\in \mathcal Y_0}(xy-w_{xy})\\
    &+\sum_{y\in \mathcal Y_0}E_x y+X_x A_{\mathcal Y_0} .
 \end{aligned}
\]

The first two sums have depth at least $C$ by the angular
support bounds. For $y\in\mathcal Y_0$ consider the convolution
for $E_x y$ at $P=P_x+P_y$. If both $h_x(P_x),h_y(P_y)<C$,
Lemma~\ref{packrestrict} gives
\[
 |s_x-t|\le65s\chi/64<3qi\chi,\qquad
 s_x\le q-q\chi,\qquad D_0(s_x)>C.
\]
If either support function is at least $C$, that term alone
suffices. Thus the third sum also has depth at least
$C>\Phi_i(s)+\zeta$.

For $L\subseteq\mathcal Y$ set
$m_L=\min(\{C\}\cup\{h_y:y\in L\})$, so $m_\varnothing=C$.
The polynomial identities
\[
 A_{\mathcal Y_0}
   =\sum_{y\in\mathcal Y_0}y-Z
   =(z-Z)-\sum_{y\in\mathcal Y\setminus\mathcal Y_0}y
\]
use the same indeterminates. By the maximum rule of
Section~\ref{polsec} they give the single depth
\[
 H_{\mathcal Y_0}=\max\big\{\min(H_Z,m_{\mathcal Y_0}),
               \min(H_{z-Z},m_{\mathcal Y\setminus\mathcal Y_0})\big\}.
\]
We take its infimal convolution with $\max(\psi,h_x)$
for $X_x$. It suffices to treat $h_x(P_x)<C$.

If $m_{\mathcal Y_0}(P_y)=C$ and $|s_x-t|\ge\chi$, the first
minimum and \eqref{filtgap} give
\[
 \begin{aligned}
 \psi(s_x)+H_{\mathcal Y_0}(P_y)
 &\ge\psi(s_x)+\min(\Phi_{i-1}(s_y),C)\\
 &\ge\min(\Phi_i(s)+\zeta,C)=\Phi_i(s)+\zeta .
 \end{aligned}
\]

Otherwise either $|s_x-t|<\chi$ or $m_{\mathcal Y_0}(P_y)<C$.
In the latter case apply Lemma~\ref{packrestrict} to a
$y\in\mathcal Y_0$ with $h_y(P_y)<C$. In either case
\[
 \begin{aligned}
 |s_x-t|&\le3qi\chi,\qquad 1\le s_x\le q-q\chi,\\
 \left|\frac{s_y}{i-1}-t\right|
      &=\frac{|s_x-t|}{i-1}\le6q\chi .
 \end{aligned}
\]
Since $a_i-a_{i-1}=16q\chi$, this leaves a margin of
$(16-1-6)q\chi=9q\chi$ inside $J_{i-1}$. In particular
$i-1\le s_y\le q(i-1)$, so uniqueness after
Lemma~\ref{packrestrict} applies. Also $K_c$ gives
\[
 r_x\ge-Ts_x-\mathcal R^{-998},\qquad
 r_y\le L_i+1+Tq+\mathcal R^{-998}<L_{i-1}-1 .
\]

We show $m_{\mathcal Y\setminus\mathcal Y_0}(P_y)=C$.
If $m_{\mathcal Y_0}(P_y)<C$, the unique component with
support function below $C$ belongs to $\mathcal Y_0$.
Otherwise $|s_x-t|<\chi$. If $y\notin\mathcal Y_0$ had
$h_y(P_y)<C$, the upper polytope would give
$2g<r_y/s_y\le L_1<U$. Hence $y$ belongs to a retained
positive interval. The two slopes lie in $I_x,I_y$ and
\[
 \frac rs=\frac{s_x}{s}\frac{r_x}{s_x}
             +\left(1-\frac{s_x}{s}\right)\frac{r_y}{s_y},
 \qquad
 \left|\frac{s_x}{s}-\frac1i\right|
       =\frac{|s_x-t|}{s}<\chi .
\]
By \eqref{packinterval} this puts $r/s$ in the closed interval
$I_{w_{xy}}$, contradicting $y\notin\mathcal Y_0$.

The second minimum now gives, by convexity,
\[
 \begin{aligned}
 \psi(s_x)+H_{\mathcal Y_0}(P_y)
 &\ge\psi(s_x)+\min(\Phi_{i-1}(s_y)+\zeta,C)\\
 &\ge\min(\Phi_i(s)+\zeta,C)=\Phi_i(s)+\zeta .
 \end{aligned}
\]
For each fixed subset of the retained second components,
the identity for $\sum_{y\ {\rm retained}}w_{xy}-X_xZ$
gives a depth on the entire plane. We may take the maximum
over these finitely many identities before evaluating at $P$.
Thus the choice of $\mathcal Y_0$ depending on $P$ proves
\eqref{filtgroup}.

Sum over $x$, apply the outer permutation with margins
$q\chi,1$, and subtract. For each central index the same
auxiliary indeterminates give
\[
 \pi(S_1\,\pi^{-1}\widehat u^{i-1})-S_2\widehat u^{i-1}
 =(\pi S_1-S_2)\widehat u^{i-1}=\widehat u^i .
\]
This proves \eqref{filtband} for $R_i$, hence for $v_k$ at $i=k$.

For $i<k$ write $R_i=v_i+(R_i-v_i)$. The support bounds give
\[
 \begin{aligned}
 r/s\ge-2g&\ \Longrightarrow\ \operatorname{depth}_{c'}(R_i-v_i)\ge C,\\
 r/s<-2g&\ \Longrightarrow\ \operatorname{depth}_{c'}(v_i)\ge C .
 \end{aligned}
\]
In the first case subtract the lower summand from $R_i$.
In the second we need the stronger depth for $\widehat u^i$.
Before convolution, combine the depth $\psi$ of $\widehat u$
with that from $\widehat u=u-(u-\widehat u)$.

For any $P=\sum_{\nu=1}^i P_\nu$, if some
$|s_\nu-s/i|\ge\chi$, use \eqref{filtgap}. Otherwise every
$s_\nu\in[1,q-2q\chi]$ and
\[
  \sum_{\nu=1}^i\frac{s_\nu}{s}\frac{r_\nu}{s_\nu}
   =\frac rs<-2g
   \quad\Longrightarrow\quad
   \min_\nu\frac{r_\nu}{s_\nu}<-2g .
\]
At such an argument the upper polytope of $u$ and
\eqref{filterror} give depth at least $C$ for $\widehat u$.
The maximum taken before convolution therefore gives
$\widehat u^i$ depth at least $\Phi_i(s)+\zeta$ in the
second case. This completes \eqref{filtband}.

Put $I=[1+2e,q-2e]$. For $s/k\in I$ and $1.9\le r/s\le3.1$
we have $r\le3.1qk<L_k$. Since $k=q^\ell$, Frobenius is
additive and $u^k=u$ as a function of the central index. Thus
\[
 o-b=(o-\widehat u^k)+(\widehat u-u)^k-a_- .
\]
We use no identity $\widehat u^k=\widehat u$ for the
polynomial in the auxiliary indeterminates. By the power rule
and \eqref{filterror}, since $s/k\in I\subset[1,q-2q\chi]$,
\[
 \operatorname{depth}_{c'}((\widehat u-u)^k)(P)
 \ge k\,\operatorname{depth}_{c'}(\widehat u-u)(P/k)\ge kC .
\]
By \eqref{filtband} at $i=k$ and the lower polytope,
\[
 \operatorname{depth}_{c'}(o-\widehat u^k)\ge\Phi_k(s)+\zeta,
 \qquad \operatorname{depth}_{c'}(a_-)\ge\mathcal R^3s .
\]
At fixed $\mathcal R,n,k,c'$ and fixed polytopes the finite
calculation multiplies the initial error by a bounded factor,
including the factor $k$ from Frobenius. Take the initial
perturbations small enough that the total error in these
units is at most $\zeta/2$. Returning to the original units
gives
\begin{equation}\label{filtdiff}
 \operatorname{depth}(o-b)\ge c'\big(k\psi(s/k)+\zeta/2\big)
        \qquad(s/k\in I,\ 1.9\le r/s\le3.1).
\end{equation}

\subsection{Cancellation in the radial integrals}\label{ss:cancellation-in-the-radial-integrals}

\sectionopening{In this subsection, we cancel the common radial
term in the upper and lower estimates. This yields the bound
for the normalized increment used in Section~\ref{carrysec}.}

\begin{proof}[Conclusion of Theorem~\ref{filtmain}]
For $d_j(x)=(\min(x-1-je,q-je-x))_+$ put
\[
 \begin{aligned}
 H_0(P)&=\min\{\Phi_k(s),(qk/e)d_1(s/k),(L_k-r)_+\},\\
 G(P)&=\min\{\tau F(P),(qk/e)d_2(s/k)\}.
 \end{aligned}
\]
Both functions are bounded and vanish near zero, with
$\operatorname{supp}H_0\subseteq\{s/k\in J_k,\ r\le L_k\}$.
Since $\Phi_k(s)\le s/2$ for $1\le s/k\le q$ and $\tau F\le s_+$,
\[
 \begin{aligned}
 G(P)>0&\ \Longrightarrow\
 s/k\in I,\quad r\le3.1qk,\quad H_0(P)=\Phi_k(s),\\
 1+3e\le s/k\le q-3e&\ \Longrightarrow\ G(P)=\tau F(P).
 \end{aligned}
\]
Indeed $d_1\ge e$ on $I$ and $d_2\ge e$ on the inner interval.

For all coordinates of $Y,o$ take the three lists of
prescribed polynomial depths
\[
 \mathcal P_0=(cp,cH_0),\qquad
 \mathcal P_1=(0,G),\qquad
 \mathcal P_v=((1-v)cp,(1-v)cH_0+vG).
\]
All these depths are bounded and vanish for $s\le1$.
For Lemma~\ref{polconv} the projection formula gives, even
with $r$ unrestricted,
\[
 \nu_t\{s\ge1\}\le\Lambda\{s\ge1\}=\int_1^\infty\frac{ds}{s^2}=1 .
\]
Put
\[
 \Gamma=\{s>0,\ r>s\},\qquad
 D_\psi=\left(\int_\Gamma s\,d\mu\right)
                         \int_1^q\psi(x)\frac{dx}{x^2}.
\]
For $\mathcal P_0$ use \eqref{filtband} with $c'=c$ to obtain
the prescribed depth of $o$. We may let the uniform error
tend to zero at fixed data since $H_0$ vanishes near zero.
Theorem~\ref{powmask} then gives
\[
       C_t(\mathcal P_0)/n\le\int(cp-h_{K_1})_+\,d\Lambda .
\]
For $s>0$ use $x=s$ on each ray of unit direction $\theta$.
The radial density is $s(\theta)\,dx/x^2$. For $r<-s$ bound
the integrand by $cp$ and reflect in the horizontal axis.
Since $p=\psi$ on $[1,q]$ and $p=0$ beyond $q+c$,
\[
 \int_{\{s>0,\ r<-s\}}cp\,d\Lambda
  =c\left(\int_\Gamma s\,d\mu\right)\int_1^{q+c}p(x)\frac{dx}{x^2}
  =cD_\psi+O_q(c^2).
\]
For $s>0,\ r\ge-s$, positivity requires
\[
      0\le W_0(s+r)\le h_{K_1}(P)<cp(s),
      \qquad 0\le 1+r/s\ll_q c/W_0 .
\]
This angular range contributes $O_q(c^2/W_0)$. Consequently
\[
 C_t(\mathcal P_0)/n\le cD_\psi+O_q(c^2),\qquad
 C_t(\mathcal P_1)\le R_{\mathcal T^*}(o\bmod q\,;\tau F).
\]
For the second inequality apply Lemma~\ref{polconv} with the
single polytope $\{O\}$ for each coordinate of $Y$ and the
prescribed joint decomposition for $o$. The former adds no
increment and the latter suffices since $G\le\tau F$.
Choose
\[
       v=\frac{c\zeta}{4qk\tau+c\zeta},\qquad
       c'=(1-v)c,\qquad vG\le vqk\tau=c'\zeta/4 .
\]

Apply \eqref{polread} to $\mathcal P_v$ for all components of
$b$ at $V=(-1,1)$, with
\[
 \rho(P)=k^{-1}\max(s,T^{-1}\|P\|_\infty),\qquad
 \Omega=\{1\le\rho\le q\}.
\]
The two radii on each ray have ratio $q$. On $s\le0$ the
common polytope gives depth at least $W_0(-s)_+$. Positivity
of the integrand requires $r>(W_0-1)|s|$, a set of angles of
length $O(W_0^{-1})$. The contribution is $O_q(W_0^{-1})$.
On $s>0$ the integral at depth zero is
\[
 \int_{\Omega\cap\{s>0\}}(r-s)_+\,d\Lambda
       =(\log q)\int_\Gamma(r-s)\,d\mu=c_*\log q.
\]

We subtract two terms. On $1+2c\le r/s\le T$, $s>0$,
the shell is $1\le x=s/k\le q$. The identity $b^k=b$
for residues and the power rule give depth
$c'k p(s/k)=c'k\psi(x)$ there. Where $G>0$,
$b=o-(o-b)$ and \eqref{filtdiff} give depth at least
\[
 \min\{c'k\psi(x)+vG,c'(k\psi(x)+\zeta/2)\}
                          =c'k\psi(x)+vG .
\]
Where $G=0$ the power rule suffices. Since $G>0$ implies
$s/k\in I$ and $1.9\le r/s\le3.1$, the finite identities
above give, on the whole plane, the following depth of $b$
after $\mathcal P_v$ in the sense of
Definition~\ref{polavailable},
\[
                  \max\{h_{K_c},c'k p(s/k)+vG\}.
\]
For large $\mathcal R$ every slope with $G>0$ lies in
$[1+2c,T]$. On this range with $P\in\Omega$ and $s>0$,
\[
 h_{K_c}=0,\qquad
 c'k\psi(x)+vG\le c's/2+c'\zeta/4\le2cs\le r-s .
\]

Write $\Gamma'=\{s>0,\ 1+2c\le r/s\le T\}$. The radial
density in $x=s/k$ is $s(\theta)\,dx/(kx^2)$. Since
$\mu(\Gamma\setminus\Gamma')\ll c+1/T$, the first term is
\[
 \begin{aligned}
 \int_{\Omega\cap\Gamma'}c'k\psi(s/k)\,d\Lambda
 &=c'\left(\int_{\Gamma'}s\,d\mu\right)
                         \int_1^q\psi(x)\frac{dx}{x^2}\\
 &\ge c'D_\psi-O_q(c'(c+1/T)).
 \end{aligned}
\]
For the second term use $F(\lambda\theta)=\lambda F(\theta)$
for $\lambda>0$. On the inner interval $1+3e\le x\le q-3e$
we have $G=\tau F$, so for $s(\theta)>0$,
\[
 G\big(kx\theta/s(\theta)\big)\frac{s(\theta)}{kx^2}
        =\frac{\tau F(\theta)}x .
\]
All directions with $F>0$ belong to $\Gamma'$, so
\[
 \int_\Omega vG\,d\Lambda
 \ge v\tau I_F\log\frac{q-3e}{1+3e}
 \ge v\tau I_F(\log q-O_q(e)).
\]

Combining \eqref{packgain}, \eqref{polread} and the convexity
in Lemma~\ref{polconv}, we obtain
\[
 \begin{aligned}
 c'D_\psi+v\tau I_F(\log q-O_q(e))-O(\mathcal R^{-8}+c^2)
    &\le\limsup_{t\to\infty} C_t(\mathcal P_v)/n\\
    &\le c'D_\psi+v R_{\mathcal T^*}(o\bmod q\,;\tau F)/n
                                                   +O_q(c^2).
 \end{aligned}
\]
Here the order of limits is that of Proposition~\ref{polshell}.
Fix $\mathcal R,n,k,\tau$ and the polytopes. With the
notation of its proof, let the perturbations tend to zero
at fixed $t,\eta,R$, then take $\eta\downarrow0$ and
$R\to\infty$ in this order. The tail estimate is needed
only at fixed $t$. Finally let the number of copies tend
to infinity before $t\to\infty$.

Cancel $c'D_\psi$ and divide by $v$. Since
$0\le I_F\le\int s_+\,d\mu=1$ and $e=O_q(\mathcal R^{-1/2})$,
the error from the logarithm is $O_q(\tau\mathcal R^{-1/2})$.
For the remaining errors use
\[
 \begin{aligned}
 \frac{\mathcal R^{-8}+c^2}{v}
 &= (\mathcal R^{-8}+c^2)
                 \left(1+\frac{4qk\tau}{c\zeta}\right)\\
 &= O_q(\mathcal R^{-6}+k\tau\mathcal R^{-3/2})
  = O_q(\tau\mathcal R^{-1/2})
 \end{aligned}
\]
by $k\le\mathcal R^{1/100}$ and $\tau\ge\mathcal R^{-1/2}$.
This proves \eqref{filtineq}.
\end{proof}

\Needspace{9\baselineskip}
\part{Integral interpolation and the successive digits}\label{part:digits}

\section{An integral norm correction for the higher positions}
\label{normcut}

\sectionopening{In this section, we construct the two polynomials
used at the higher digit positions in Section~\ref{highsec}.
The first is divisible by a prescribed power of a linear form.
The second interpolates the integers $0\le b<B_\circ$ with
multiplicity $k$, where $B_\circ$ increases with $m$.}

These polynomials replace the binary correction of
\cite[\S\S19--20]{E}. One conjugate linear form gives the
specified local condition. Truncating a reciprocal series
forces a lower bound on the degree in the auxiliary variables.
Their coefficients and the multiplier at each digit position
then absorb the denominators of Hermite interpolation.

Let $m\ge1$ be any integer. For a primitive $2^e$-th root
of unity $\zeta$ put
\[
 E=K(\zeta),\qquad g=[E:K],\qquad a=\operatorname{ord}_{2^e}(q).
\]
At the mixed residue place take $a$ independent auxiliary
residues $A_i$, each with $q$ possible values. We use
\[
 L=\gamma b+T_{\rm pad}\sum_{0\le i<a}A_i\zeta^i,\qquad
 b\in\Z,\quad \gamma,T_{\rm pad}\in\OO\setminus\{0\}.
\]

\subsection{An optimal homogeneous correction}\label{ss:an-optimal-homogeneous-correction}

\sectionopening{In this subsection, we determine the least
degree compatible with the prescribed congruence and
divisibility by a power of the specified linear form.
This power will be used in the ideal filtration of
Section~\ref{atomsec}.}

Take independent variables $B,Z_0,\ldots,Z_{a-1}$, with
$B$ representing the integer to be corrected.
For $G_E=\operatorname{Gal}(E/K)$ put
\[
 Z_\sigma=\sum_{i<a}\sigma(\zeta)^i Z_i,\qquad
 N(T)=\prod_{\sigma\in G_E}(1+T Z_\sigma)^m,\qquad
 H_i=[T^i]N(T)^{-1}.
\]

The coefficients of $N,H_i$ are $G_E$-invariant algebraic
integers, hence belong to $\OO$. For $l\ge1$ set
$k=mg+l-1$ and define
\begin{align}
 U(B,\mathbf Z)&=\prod_\sigma(B+Z_\sigma)^m
                       \sum_{i=0}^{l-1}H_i B^{l-1-i},\label{normkeep}\\
 C(B,\mathbf Z)&=B^k-U(B,\mathbf Z)
                =\sum_{j=l}^k B^{k-j} C_j(\mathbf Z).
                    \label{normremove}
\end{align}

\begin{proposition}\label{normcutoptimal}
In \eqref{normremove}, $C_j$ is homogeneous of degree $j$.
At every embedding the coefficient norms satisfy
\[
              \|U\|_1+\|C\|_1\le\exp(O(k\log(2a))).
\]
For $a\ge2$, $k$ is the least degree $n$ of a homogeneous
$P\in K[B,\mathbf Z]$ satisfying
\[
 P\equiv B^n\pmod{(Z_0,\ldots,Z_{a-1})^l},\qquad
 (B+Z_{\rm id})^m\mid P\quad\text{in }E[B,\mathbf Z].
\]
\end{proposition}
\begin{proof}
Each $H_i$ is homogeneous of degree $i$ in $\mathbf Z$.
Homogenizing
\[
        N(T)\sum_{i=0}^{l-1}H_iT^i\equiv1\pmod{T^l}
\]
to degree $k$ gives the expansion of $C$. At every embedding,
$(1+aT)^{mg}$ and $(1-aT)^{-mg}$ majorize the coefficient
norms of $N(T)$ and its reciprocal. Hence
\[
 \begin{aligned}
 \|U\|_1&\le(1+a)^{mg}\sum_{i<l}\binom{mg+i-1}{i}a^i
       \le (1+a)^{mg}2^k a^{l-1},\\
 \|C\|_1&\le1+\|U\|_1.
 \end{aligned}
\]

For minimality, conjugation gives $(B+Z_\sigma)^m\mid P$
for every $\sigma$. The forms are monic in $B$ and their
coefficients $\sigma(\zeta)$ of $Z_1$ are distinct. Thus
\[
 \begin{aligned}
 P&=\prod_{\sigma\in G_E}(B+Z_\sigma)^m\,R,\\
 R(1,Z_0,0,\ldots,0)&\equiv(1+Z_0)^{-mg}\pmod{Z_0^l}.
 \end{aligned}
\]
The coefficient of $Z_0^{l-1}$ is
$(-1)^{l-1}\binom{mg+l-2}{l-1}\ne0$ in characteristic zero.
Hence $n-mg=\deg R\ge l-1$.
\end{proof}

Take $l=m$ in \eqref{normkeep}. Under the substitution
\[
 B=b,\qquad Z_i=T_{\rm pad}A_i/\gamma,\qquad
 B+Z_{\rm id}=L/\gamma,
\]
$U$ retains $m$ factors $L/\gamma$, whereas every monomial
of $C$ has degree at least $m$ in the auxiliary variables.
Since \eqref{normremove} uses only the original coordinates
and coefficients in $K$, the integral decompositions of
distinct monomials need not respect the Galois action.

\subsection{The full cyclotomic resultant}\label{vthreeres}
The relative norm gives the minimum over $K$. For the
recurrence it is useful to have a common polynomial over
$\Z$, regardless of the intersection of $K$ with the
cyclotomic field. We give the degree and the substitution
explicitly. Write
\[
 g_{\rm cyc}=2^{e-1},\quad
 Z_{[u]}=\sum_{i=0}^{a-1}\zeta^{ui} Z_i,\quad
 \mathcal U_e=\{1\le u<2^e:u\ {\rm odd}\}.
\]
Thus $Z_{[1]}=Z_{\rm id}$. We use $e\ge2$.

\begin{proposition}[Integral cyclotomic correction]\label{vthreecyc}
For $l\ge1$ put $k_{\rm cyc}=mg_{\rm cyc}+l-1$ and
\[
 \begin{aligned}
 N_{\rm cyc}(T)
 &=\operatorname{Res}_X\left(X^{g_{\rm cyc}}+1,\
                   1+T\sum_{i<a}X^i Z_i\right)^m,\\
 H_i^{\rm cyc}&=[T^i]N_{\rm cyc}(T)^{-1},\\
 U_{\rm cyc}&=\prod_{u\in\mathcal U_e}(B+Z_{[u]})^m
                    \sum_{i=0}^{l-1}H_i^{\rm cyc}B^{l-1-i},
 \qquad C_{\rm cyc}=B^{k_{\rm cyc}}-U_{\rm cyc}.
 \end{aligned}
\]
Then $U_{\rm cyc},C_{\rm cyc}\in\Z[B,\mathbf Z]$ are homogeneous
of degree $k_{\rm cyc}$, and
\[
 (B+Z_{[1]})^m\mid U_{\rm cyc}\ \text{ over }E,\qquad
 C_{\rm cyc}\in(Z_0,\ldots,Z_{a-1})^l,\qquad
 \|U_{\rm cyc}\|_1+\|C_{\rm cyc}\|_1\le e^{O(k_{\rm cyc}\log(2a))}.
\]
If $a\ge2$, the minimum degree with rational coefficients
under the congruence and divisibility conditions of
Proposition~\ref{normcutoptimal} is $k_{\rm cyc}$.
\end{proposition}
\begin{proof}
Over $\Z[T,\mathbf Z]$ multiplication by the second polynomial
on the quotient by $X^{g_{\rm cyc}}+1$ has a square matrix
in the basis $1,X,\ldots,X^{g_{\rm cyc}-1}$. Its determinant
is the resultant in the indicated order. Over the fraction
field with $\zeta$ adjoined, evaluation at the distinct
roots $\zeta^u$ diagonalizes the matrix. Thus
\[
 N_{\rm cyc}(T)=\prod_{u\in\mathcal U_e}(1+T Z_{[u]})^m
            \in\Z[T,\mathbf Z],\qquad N_{\rm cyc}(0)=1 .
\]
The determinant argument also applies when a specialization
lowers the degree of the second polynomial. If
$N_{\rm cyc}=\sum_i N_i T^i$, then
\[
 H_0^{\rm cyc}=1,\qquad
 H_j^{\rm cyc}=-\sum_{i=1}^{\min(j,mg_{\rm cyc})}
                           N_iH_{j-i}^{\rm cyc}.
\]
This proves integrality and homogeneity of degree $j$ without
division. In the Laurent polynomial ring in $B$ we have
\[
 U_{\rm cyc}=B^{k_{\rm cyc}}N_{\rm cyc}(B^{-1})
                     \sum_{i<l}H_i^{\rm cyc}B^{-i}.
\]
The product after $B^{k_{\rm cyc}}$ has constant coefficient
one, coefficients zero in degrees $1,\ldots,l-1$ in $B^{-1}$,
and degree at most $mg_{\rm cyc}+l-1$. This proves both
integrality in $B$ and the asserted ideal membership.
The factor at $u=1$ gives the required divisibility.

Every embedding preserves $|\,\zeta^u\,|=1$. Put $d'=mg_{\rm cyc}$.
By the binomial series and the triangle inequality,
\[
 \begin{aligned}
 \|H_i^{\rm cyc}\|_1&\le\binom{d'+i-1}{i}a^i,\\
 \|U_{\rm cyc}\|_1&\le (1+a)^{d'}a^{l-1}
                        \binom{d'+l-1}{l-1},\\
 \|C_{\rm cyc}\|_1&\le1+\|U_{\rm cyc}\|_1.
 \end{aligned}
\]
Finally apply Proposition~\ref{normcutoptimal} with base
field $\Q$ and extension $\Q(\zeta)$. For divisibility one
may descend from $E$ by division by the monic polynomial
$(B+Z_{[1]})^m$. Its remainder over $\Q(\zeta)$ vanishes
if it vanishes after extending scalars. The distinctness
used for minimality requires $Z_1$, hence $a\ge2$.
\end{proof}

\paragraph{Dependence on the coefficient field.}
For $K=\Q(i)$, $e=3$, one has $[K(\zeta_8):K]=2$ and
$g_{\rm cyc}=4$. For instance $q=5$ gives
$a=\operatorname{ord}_8(5)=2$. With $l=m$ the two degrees are
$3m-1$ and $5m-1$. To see the cancellation explicitly, take
$m=l=2$. Since $\prod_{u\in\mathcal U_3}(X-\zeta_8^u)=X^4+1$,
\[
 \begin{aligned}
 N_{\rm cyc}(T)&=\big((1+TZ_0)^4+T^4Z_1^4\big)^2,\\
 H_0^{\rm cyc}&=1,\qquad H_1^{\rm cyc}=-8Z_0,\\
 U_{\rm cyc}&=\big((B+Z_0)^4+Z_1^4\big)^2(B-8Z_0)\\
 &\equiv (B^8+8B^7Z_0)(B-8Z_0)
                \equiv B^9\pmod{(Z_0,Z_1)^2}.
 \end{aligned}
\]
The factor with $u=1$ occurs twice before expansion. The
example concerns only the algebraic identity. For the digit
construction we use the growing $e$ of Section~\ref{lowsec}
and $l=m$ in the full product.
The substitution above gives, in $E$,
\[
 U_{\rm cyc}(b,T_{\rm pad}\mathbf A/\gamma)
       =(L/\gamma)^m
         \left.\frac{U_{\rm cyc}}{(B+Z_{[1]})^m}
                         \right|_{B=b,\ \mathbf Z=T_{\rm pad}\mathbf A/\gamma}.
\]
The quotient here is a polynomial evaluated after division,
so the formula includes $L=0$. Each term from $C_{\rm cyc}$
has the scalar factor $(T_{\rm pad}/\gamma)^d$ with $d\ge m$.
The next lemma supplies the interpolation polynomial to
which this correction will be applied.

\subsection{Hermite interpolation at the integer values}\label{ss:hermite-interpolation-at-the-integer-values}

\sectionopening{In this subsection, we find one denominator
for the interpolating polynomial and all its translates at
the prescribed integers. We fix this denominator before
the integer decompositions of Section~\ref{packsec}.}

We use Hermite's construction by reciprocal Taylor series
\cite[pp.~70--71]{Hermite}. In the convention of
\cite[\S2]{DKSS}, the Hasse derivatives of $P$ at $b$ are
$[Y^i]P(b+Y)$. We bound their common denominator at all
the prescribed integers.

\begin{lemma}\label{normcutcancel}
Let $k\ge1$ and $B_\circ\ge2$ be integers and set
\[
 D_0=k B_\circ-1,\qquad F_\circ=(B_\circ-1)!,
              \qquad D_{\rm int}=F_\circ^{2k}.
\]
There is a unique $P_0\in\Q[X]$ with $\deg P_0\le D_0$ and
$X^k\mid P_0$ such that
\[
 P_0(b+Y)=b+\sum_{f=k}^{D_0}D_f(b)Y^f
               \qquad(b\in\Z,\ 0\le b<B_\circ).
\]
It satisfies $D_{\rm int}P_0\in\Z[X]$ and
$D_{\rm int}D_f(b)\in\Z$ for all $b,f$. Moreover
\[
 \log\Big(1+\|D_{\rm int}P_0\|_1+
        \max_{b,f}|D_{\rm int}D_f(b)|\Big)
              =O(kB_\circ\log(2B_\circ)).
\]
\end{lemma}
\begin{proof}
For $b,u\in\{0,\ldots,B_\circ-1\}$ write
\[
 \begin{aligned}
 A_b(X)&=\prod_{u\ne b}(X-u)^k,\qquad
 c_{b,i}=[T^i]A_b(b+T)^{-1},\\
 P_0(X)&=\sum_b b A_b(X)\sum_{i=0}^{k-1}c_{b,i}(X-b)^i .
 \end{aligned}
\]
Modulo $(X-b)^k$ we have
\[
 A_u(X)\equiv0\quad(u\ne b),\qquad
 A_b(X)\sum_{i=0}^{k-1}c_{b,i}(X-b)^i\equiv1.
\]
Thus $P_0(b+Y)\equiv b\bmod Y^k$, in particular $X^k\mid P_0$,
and $\deg P_0\le k(B_\circ-1)+k-1=D_0$.
The difference of two solutions is divisible by
$\prod_{b=0}^{B_\circ-1}(X-b)^k$ of degree $D_0+1$, so it
vanishes.

For the denominators use
\[
 \begin{aligned}
 |A_b(b)|&=(b!(B_\circ-1-b)!)^k\mid F_\circ^k,\\
 A_b(b+T)^{-1}&=\frac1{A_b(b)}
       \prod_{u\ne b}\left(1+\frac{T}{b-u}\right)^{-k}.
 \end{aligned}
\]
Each term of degree $i$ in the product has integral binomial
coefficients and $i$ factors $(b-u)^{-1}$ counted with
multiplicity. Since $b-u\mid F_\circ$ for $u\ne b$,
\[
 F_\circ^{k+i}c_{b,i}\in\Z,\qquad
 i<k\ \Longrightarrow\ k+i<2k .
\]
Hence $D_{\rm int}P_0$ and its integer translates are integral.

For $0\le i<k$,
\[
 |c_{b,i}|\le[T^i](1-T)^{-k(B_\circ-1)}\le2^{kB_\circ}.
\]
Using $\|X-u\|_1\le1+B_\circ$ in each factor gives
\[
 \begin{aligned}
 \|P_0\|_1&\le k B_\circ^2\,2^{kB_\circ}(1+B_\circ)^{D_0},\\
 \max_{b,f}|D_f(b)|&\le(1+B_\circ)^{D_0}\|P_0\|_1 .
 \end{aligned}
\]
Together with $\log D_{\rm int}\le2kB_\circ\log B_\circ$
this proves the claimed bound.
\end{proof}

\section{A common choice of data and the lower digit positions}
\label{lowsec}

\sectionopening{In this section, we choose the data of
Section~\ref{uppersec} for both ranges of digit positions
and prove the local and geometric estimates in the lower range.}

The two pairs of factors, the initial pair of
coordinates and the division into lower and higher positions
follow \cite[\S\S13,17.3,18.1]{E}. In both ranges we apply
the joint estimate of Theorem~\ref{filtmain} to the same
integer arrays as in the arithmetic calculation.

\subsection{Fields and intervals}\label{ss:fields-and-intervals}

\sectionopening{In this subsection, we fix the intervals
and choose generators of the powers of the split prime ideal.
We also specify the cyclotomic extension in the norm
construction of Section~\ref{normcut}.}

In Sections~\ref{lowsec}--\ref{carrysec} fix
$K,q,\mathfrak q,d,\alpha,b,\delta,\xi$ as in
Section~\ref{sec:notation}, with $q\ge1000$.
Take $h,\theta$ as in Section~\ref{uppersec}.
Here $m$ denotes any digit order in \eqref{upperorder},
\[
 m=q^{u_m},\quad u_m\in\Z_{\ge1},\qquad
 q^{-1}X^{1/2-\delta}\le m\le X^{1/2-\delta/2}.
\]
For fixed $q,\delta$ put $\varepsilon_0=(1/2-\delta)(3-2\xi)-1>0$.
Uniformly in $m$ we have $\log m\asymp\log X$ and
\[
 \begin{aligned}
 m^{2+61\xi}/X&\le X^{-\delta+(1/2-\delta/2)61\xi}=o(1),\\
 Xm^{2\xi}/m^3&\le q^{3-2\xi} X^{-\varepsilon_0}=o(1).
 \end{aligned}
\]
Consequently
\[
 X\ge X_0(q,\delta)\quad\Longrightarrow\quad
              m<Xm^{-5\xi}\le Xm^{2\xi}<m^3.
\]

For the digit construction take finite unions of closed
intervals $L^\circ,L$ satisfying
\begin{equation}\label{lowtile}
 \begin{gathered}
 L^\circ\subset L\subset [m^{-\xi},m^\xi],\qquad
 \operatorname{dist}(L^\circ,\R\setminus L)\ge m^{-16},\\
 |L|_{\log}=b,\qquad\bigcup_{a\in\Z}q^a L=(0,\infty),
 \qquad \#\pi_0(L)+\#\pi_0(L^\circ)=O_q(m^2)
 \end{gathered}
\end{equation}
with ordinary distance in the first line. Every local
assertion is conditional on the two hypotheses in
\eqref{uppertest}, for each $l\in L^\circ$. With the implied
constant in the component bound fixed, all estimates are
uniform in the digit order, the pair of interval sets and the local data.

We require no lower bound on $|L^\circ|_{\log}$ or on
individual interval lengths. The set $\mathcal H$, the
length condition
\eqref{upperlength} and the prime sum hypothesis
\eqref{upperprime} enter the upper estimate of
Theorem~\ref{uppermain}. The dependence on $L^\circ,L$ below is
only through \eqref{lowtile}. Sections~\ref{bridgepositive}
and~\ref{mixmeasure} verify it for the original sets at the
larger order and for the sets obtained by removing short
intervals at the endpoints, respectively.

Put
\[
 c=b/d,\quad N=\lfloor m^{1+2\xi}\rfloor,\qquad
 j_0=\lceil N/2\rceil,\qquad A=\lfloor\sqrt{\log m}\rfloor .
\]

Uniformly for large $X$,
\[
 \frac{N}{m\log m}\longrightarrow\infty,\qquad
                     m+A<j_0<N .
\]
To choose generators of $\mathfrak q^j$, subtract the mean
$d^{-1}\log|\N_{K/\Q}\alpha^j|=cj$ from the logarithms
of the conjugate absolute values and reduce modulo the
unit lattice \cite[Proposition~15.11]{Suth}, as in
\cite[\S3.6]{E}. This gives
\[
 \beta_0=1,\qquad (\beta_j)=\mathfrak q^j,\qquad
       \max_\sigma\big|\log|\sigma\beta_j|-cj\big|\le C_K .
\]
By complete splitting,
$\mathfrak q^N\cap\Z=q^N\Z$ and $|\OO/\mathfrak q^N|=q^N$.
Hence the natural map gives
\[
          \Z/q^N\Z\xrightarrow{\ \sim\ }G_N:=\OO/\mathfrak q^N .
\]

Fix $H,J$ and the tower of Lemma~\ref{simultower} once
and for all. Take the least $e\ge2$ for which
$a=\operatorname{ord}_{2^e}(q)\ge4u_m$. Put
\[
 E=F_e=K(\zeta),\qquad \zeta=\zeta_{2^e},\qquad
 g_E=[E:K],\qquad Q=q^a.
\]
For odd $q$, the order modulo $2^e$ is a power of two and
at most doubles at each step. Factoring differences of
squares gives
\[
 v_2(q^{2^t}-1)=v_2(q^2-1)+t-1\quad(t\ge1).
\]
Thus $e$ exists and
\[
 4u_m\le a<8u_m,\qquad m^4\le Q<m^8,\qquad
 2^{e-1}\le 2^{v_2(q^2-1)-2}a=O_q(u_m).
\]

We have $K_{\mathfrak q}=\Q_q$. The least $f$ for which
$\F_{q^f}$ contains a primitive $2^e$-th root is $a$, since
$2^e\mid q^f-1$ precisely when $a\mid f$. The roots are
simple and lift uniquely in the unramified extension
\cite[Lemmas~9.15--9.16 and Corollary~10.16]{Suth}. Hence
\[
 k_e=\F_Q=\bigoplus_{i=0}^{a-1}\F_q\bar\zeta^i,\qquad
 a\le g_E\le2^{e-1}=O_q(\log m).
\]
Every odd prime unramified in $K$ is unramified in $E$.

For Section~\ref{highsec} specialize
Proposition~\ref{vthreecyc} at $l=m$. The size calculation is
unchanged since $a\le g_E\le g_{\rm cyc}=O_q(\log m)$.
More precisely, for all sufficiently large $m$,
\[
 B_\circ=\lfloor m^{\xi/4}\rfloor\ge2,\qquad
 k=mg_{\rm cyc}+m-1=O_q(m\log m).
\]
By Lemma~\ref{normcutcancel},
\[
 \begin{aligned}
 D_0+1&=kB_\circ=O_q(m^{1+\xi/4}\log m),\\
 (1+k/m)\log D_{\rm int}
 &\le 2(1+k/m)kB_\circ\log B_\circ\\
 &\ll_q m^{1+\xi/4}\log^3m=o(m^{1+\xi}).
 \end{aligned}
\]
Here $l,k$ refer only to interpolation and the norm
construction.

We use two reductions.
\begin{enumerate}
\item At $\mathfrak a_e$ reduce the auxiliary values
directly. An element of $k_e$ indexing a basis vector
need not be a coefficient. For arrays with entries in
$\{0,1\}$ we may restrict $J$ to $\F_q$ and retain every
index.
\item In \eqref{uppertest} fix any allowed $p,v,w,l$ and
any of the specified auxiliary algebras. Under the two
hypotheses, denote by $[f]$ the image of an $E$-valued
integral function after applying $h_w$ and reducing at $w$.
This is a ring map, with
\[
 h_w|_K=h,\qquad p>m,\qquad h_w(x)^p\equiv x\pmod w
                         \quad(x\in\mathcal O_E).
\]
For $f$ given on its original defining polytope $U$ we have
$h_U(P)>3/4\Rightarrow\tau([f],P)=m$.
\end{enumerate}

\subsection{A common additive decomposition}\label{ss:a-common-additive-decomposition}

\sectionopening{In this subsection, we choose three segments
whose support functions give the angular restriction in
Section~\ref{filtsec}. We then specify the estimates to be
proved at every digit position.}

We use the three defining polytopes of \cite[\S14.1]{E}.
Put $L_y=m^{10}$, $A_y=L_y(2,-1)$, $B_y=L_y(-3,1)$ and
\[
 \begin{aligned}
 K_y&=\operatorname{conv}\{O,A_y,B_y\},\\
 D_1&=D,\qquad D_2=2D-A_y,\qquad D_3=2D-B_y,\\
 F&=\min_{1\le i\le3} h_{[O,D_i]},\qquad I_F=\int F\,d\mu .
 \end{aligned}
\]
For $P=(s,r)$ with $s>0$ put $u'=r/s$. Then
\[
 \frac{h_{K_y}}s=L_y\max(0,2-u',u'-3),\qquad
 \frac Fs=\min\{1,(2-h_{K_y}/s)_+\}.
\]
Thus $0\le F\le s_+$, and $F>0$ implies
\[
 s>0,\qquad 1.9\le2-2/L_y<u'<3+2/L_y\le3.1 .
\]
With $\Delta=\tfrac12(3/\sqrt{10}-2/\sqrt5)>0$ we obtain
\begin{equation}\label{lowangle}
 0\le I_F-\Delta\le 2m^{-10},\qquad
 \int\min(F,h_{K_y})\,d\mu\le2m^{-10}.
\end{equation}
Indeed $s\,d\mu=d\omega(u')$ on this semicircle, and
\[
 2\le u'\le3\ \Longrightarrow\ F=s,\quad h_{K_y}=0,\qquad
 \int_2^3\frac{du'}{2(1+u'^2)^{3/2}}=\Delta .
\]
The two adjacent intervals have length at most $2/L_y$
each and density at most $1/2$, giving a total error
$\le2/L_y$ in either integral.

For each $m\le j<N$ apply the construction of
Sections~\ref{packsec}--\ref{filtsec} with independent indices
at distinct positions. Fix an integer $b_*\ge q^{25}$
sufficiently large for all estimates with fixed $K,q,\alpha$.
Choose the parameters as follows.
\begin{equation}\label{lowschedule}
 \begin{array}{c|ccc}
                   &\mathcal R_j&k&\tau_j\\ \hline
     m\le j<j_0 & m^{100}&m&\mathcal R_j^{-1/2}\\
     j_0\le j<N &(b_*+N-j)^4&q&\mathcal R_j^{-1/2}
 \end{array}
\end{equation}
Here $\mathcal R=\mathcal R_j$ and $k$ is the degree in
Sections~\ref{packsec}--\ref{filtsec}. In both ranges $k$ is
a power of $q$ with $k\le\mathcal R_j^{1/100}$. Indeed, in the
second range, for all sufficiently large $m$,
\[
 q^{100}\le b_*^4\le\mathcal R_j\le (b_*+N)^4
            =O(m^{4+8\xi})\le m^5 .
\]
The choice of $b_*$ covers bounded $N-j$ as well.
At fixed $X,m$ the geometries in \eqref{lowschedule}
are independent of $L^\circ,L$. Choose
\[
       n\ge\max_{m\le j<N} n_0(\mathcal R_j)
\]
using the thresholds of Proposition~\ref{packreveal} and
Theorem~\ref{filtmain} for the fixed $H,J$. In the lower
range $k=\mathcal R_j^{1/100}$ is allowed. The error
bounds divided by $n$ are uniform in $n$ and the intervals.

At each position retain all indices at $O$ and adjoin
the specified data at every vertex of their defining polytope.
By the diagonal width formula, a further copy at any point
of that polytope leaves the spectral value unchanged.
This applies separately to each index determined at every
vertex. Write $T_j$ for the resulting tensor, $T_j^*$ for
its extension by the residue indices of the auxiliary
functions at $j$, and $\mathcal B_j$ for their contribution
to \eqref{upperineq}.

At each position $z_j$ denotes a vector of $n$ adjusted
digits, distinct from the conjugated functions of
Section~\ref{uppersec}. We require
\begin{equation}\label{lowgoals}
 \begin{aligned}
 J(T_j^*)-H(T_j)&\ge\mathcal B_j-n b_j,\\
 R_{T_j^*}(o_j\bmod q\,;\tau_j F)&\ge
                 n(\tau_j b I_F-\epsilon_j),\\
 \tau([z_j],P)&=m\quad(s=1),\\
 z_j-\beta_j o_j&\text{ is determined in }G_N^n\text{ on } F
                                      \text{ in }T_j^* .
 \end{aligned}
\end{equation}
Here $o_j$ is the integer vector $o$ of Section~\ref{packsec}.
The third line is conditional on both hypotheses of
\eqref{uppertest} for the given $p,v,w,l$ and auxiliary
algebra. It is required coordinatewise on the entire
fiber $s=1$, including both infinite vertical directions,
also after pullback to a larger index set. The last
assertion must hold in every admissible extension as in
Section~\ref{finsec}.

\subsection{One auxiliary function at each lower position}\label{ss:one-auxiliary-function-at-each-lower-position}

\sectionopening{In this subsection, we use the additive
decompositions of Section~\ref{finsec} to determine the
difference between the adjusted digit and the corresponding
multiple of the integer coordinate. The same induction
gives the required local order.}

\begin{proposition}\label{lowdigit}
Assume \eqref{upperorder} and \eqref{lowtile}. For all
sufficiently large $X$ and then all sufficiently large
$n$ at these data, \eqref{lowgoals} holds uniformly for
$m\le j<j_0$. For its third line take any admissible
$p,v,w,l$ and auxiliary algebra satisfying both hypotheses
of \eqref{uppertest}. The bounds are
\[
 b_j,\epsilon_j=O(m^{-100}),\qquad
       |\sigma z_j|\le\exp(cj+O(m\log m))
\]
at every embedding and in each coordinate. The total
contribution to the left side of \eqref{upperbudget}
from these positions is $O(nm^{2+3\xi})$.
\end{proposition}
\begin{proof}
Use $X$ for the first integer coordinate as in
Section~\ref{packsec} and $L'$ for the second coordinate
to distinguish it from the set $L$. Start with
$(X,L')=(Y,A_0)$ and at degree $i$ put $Z=L'+\alpha^iX$.
For each coordinate take
\[
 (x_i,K_i,q_i,v_i,S_i,s_i)
   =(A_0+\alpha Y,K_1,q,10m,L/m,m^{-1-\xi}).
\]
Since $0\le A_0,Y<q$, the logarithmic width is at most
$\log((q-1)(1+B_\alpha))$. By \eqref{lowtile},
\[
 \begin{gathered}
 S_i\subset[s_i,\infty),\quad |S_i|_{\log}=b,\qquad
 \bigcup_{a\in\Z}q^aS_i=(0,\infty),\\
 J_i=O_q(m^2),\qquad 1/s_i=m^{1+\xi}.
 \end{gathered}
\]
There are at most $nN$ such functions. Using
$\alpha_i\le\int_{s>0}s\,d\mu=1$, we bound their
contribution to \eqref{upperbudget} by
\[
 \sum_i(1+h_i)\alpha_i/s_i\ll nNm^{1+\xi}\le nm^{2+3\xi}.
\]

At $\mathfrak a_e$,
\[
 \alpha\in\mathfrak q,\quad 0\le A_0<q
 \quad\Longrightarrow\quad
 x_i\equiv A_0\pmod{\mathfrak a_e}.
\]
The residue determines $A_0$ exactly. Thus, up to a permutation
of indices, $T_j^*$ is the starred tensor of
Proposition~\ref{packreveal}, with $\mathcal B_j=\mathcal B_0$.
Since $\mathcal R_j=m^{100}$, the first two bounds in
\eqref{lowgoals} follow from \eqref{packgain} and
\eqref{filtineq} with
\[
 b_j\ll\mathcal R_j^{-13}=m^{-1300},\qquad
 \epsilon_j\ll\tau_j\mathcal R_j^{-1/2}=m^{-100}.
\]
Put
\[
 z_j=(\beta_j/\alpha^m)Z_{\rm out}
       =\beta_j o_j+(\beta_j/\alpha^m)L'_{\rm out}.
\]
Since $(\beta_j/\alpha^m)=\mathfrak q^{j-m}$, the
multiplier is integral and
\[
 \log|\sigma(\beta_j/\alpha^m)|=cj+O(m),\qquad
 \log\max(1,|\sigma Z_{\rm out}|)=O(m\log\mathcal R_j)
\]
by the choice of $\beta_j$ and \eqref{packsize}. This
gives the asserted size bound and, coordinatewise,
\[
 \sum_{j=m}^{j_0-1}\max_\sigma|\sigma z_j|
 \le N\exp(cN/2+O(m\log m))=o(e^{cN}).
\]

Only the order calculation uses the local data and
algebra of the third line. In the independent calculation
in $G_N$, reduce the integer factors modulo $q^N$ using
$\Z/q^N\Z\simeq G_N$.
For each main component $z$ of
degree $i$ construct a homogeneous function $f_z\ge h_z$
of a finite additive decomposition on which $L'_z$ is
determined in $G_N$.
We prove simultaneously that
\begin{equation}\label{lowband}
 |s/i-1/m|\le3(12m-d_z)\chi
 \quad\Longrightarrow\quad
 \tau([Z_z],P)\ge i,\qquad f_z(P)\ge1 .
\end{equation}

The order assertion includes the compactification of
Section~\ref{atomtransfersec}. The bound on $f_z$ concerns
the ordinary plane. Here $\chi=\mathcal R_j^{-1/2}/m$ and
$d_z\le12m$. For any immediate predecessor $x$,
$d_x\le d_z-1$. Thus on the band for $z$,
\[
 \begin{aligned}
 |t-s/i|\le3\chi
 &\ \Longrightarrow\ |t-1/m|\le3(12m-d_x)\chi,\\
 |s/i-1/m|&\le36m\chi=36m^{-50},\\
 \mathcal R_j^{-1/4}&\le1/(2m)\le s\le2\le qm+1 .
 \end{aligned}
\]

Initially $i=1$ and $Z=A_0+\alpha Y$. Uniformly in
$l\in L^\circ$,
\[
 \begin{aligned}
 |mls-l|&\le36m^{1+\xi}\mathcal R_j^{-1/2}
                =36m^{-49+\xi}\le\tfrac12m^{-16},\\
 \operatorname{dist}(ls,\R\setminus(L/m))
   &\ge (m^{-16}-|mls-l|)/m\ge\tfrac12m^{-17}.
 \end{aligned}
\]
Hence $ls\in\operatorname{int}(L/m)$ even at the endpoints
of $L^\circ$, independently of the component lengths.
Since $10ms\ge5>3/4$, the second hypothesis of
\eqref{uppertest} gives $\tau([Z],P)\ge1$. The additional
index gives $f_{\rm in}=h_{K_1}\vee10ms_+$.
Here $\vee,\wedge$ denote pointwise maximum and minimum.

Apply the rules of Section~\ref{finsec}. For a signed sum
$z=\sum_x\pm x$ take
\[
                f_z=h_z\vee\bigwedge_x f_x .
\]
The union rule gives the order bound. For a component $z$
in a decomposition of a function with associated bound $g$,
take
\[
          f_z=h_z\vee\Big(g\wedge\bigwedge_{z'\ne z}h_{z'}\Big).
\]
If $h_z(P)\ge1$, the defining polytope suffices for both
assertions. Otherwise the estimates after
Lemma~\ref{packrestrict} give
$h_{z'}(P)\ge\mathcal R_j^2$ for every other summand $z'$.
Subtracting these summands from the original component gives
both assertions for $z$.

Let $\lambda=\pi$ or $\pi^{-1}$. For $z=\lambda x$
and each coordinate $h$ take
\[
 z_h=\sum_{a=1}^n\one_{\lambda(a)=h}x_a,\qquad
 f_{z_h}=h_{z_h}\vee\bigwedge_{a=1}^n(h_S*f_{x_a}).
\]
Each indicator is determined at every vertex of $S$.
For each term apply the product rule and the infimal
convolution \eqref{fincon}. Write $P=P_1+P_x$ with $P_1$ assigned
to the indicator. If $h_S(P_1)>\mathcal R_j^2$, the
convolution sum exceeds one and $P_1$ lies outside the
last spectrum of the indicator. Otherwise, for a
permutation in degree $i$,
\[
 \mathcal R_j^{1200}|s_1|\le h_S(P_1)\le\mathcal R_j^2
 \quad\Longrightarrow\quad
 |s_x/i-s/i|\le |s_1|\le\mathcal R_j^{-1198}<3\chi .
\]
This holds also on the closed graph of addition, since
$s,s_1$ are finite. Thus $P_x$ lies in the preceding band.
It follows that $(h_S*f_x)(P)\ge1$, and no decomposition in the
product rule has sum of orders below $i$. Since
$s>0$, the exception for two zero points does not arise.

Finally, suppose the first and second factors have degrees
$1,i-1$ and $z$ is the selected summand of their product.
By \eqref{packpairmult} the product satisfies
\[
 Z_{xy}=Z_xZ_y,\qquad L'_{xy}=L'_x Z_y+\alpha X_x L'_y .
\]
Both $Z_y$ and $X_x$ are determined at every vertex of
their respective defining polytopes. Thus in the
decomposition formula take
\[
             g=(f_x*h_y)\wedge(h_x*f_y).
\]

Suppose $h_z(P)<1$. Outside the angular interval of $z$,
$h_z(P)\ge\mathcal R_j^{1000}|P|$ and
$s\ge\mathcal R_j^{-1/4}$, a contradiction. This also
excludes infinite vertical coordinates. For
$P=P_x+P_y$ with $h_x(P_x),h_y(P_y)\le\mathcal R_j^2$,
Lemma~\ref{packrestrict} gives $s_x,s_y>0$ and
\[
 \begin{aligned}
 |s_x-s/i|&\le65s\chi/64\le130\chi/64,\\
 |s_y/(i-1)-s/i|&=|s_x-s/i|/(i-1),\\
 \max\{|s_x-s/i|,\ |s_y/(i-1)-s/i|\}
                    &\le130\chi/64<3\chi .
 \end{aligned}
\]
Both factors therefore lie in their respective bands.
In either convolution, a larger support value alone
suffices since $f_x\ge h_x$ and $f_y\ge h_y$. Hence
$g(P)\ge1$.

For the order bound, points in the last spectra of the
two factors satisfy $h_x(P_x),h_y(P_y)\le3/4$.
Every such decomposition has $s_x,s_y>0$ and
\[
       \tau([Z_x],P_x)+\tau([Z_y],P_y)\ge1+(i-1)=i .
\]
Thus $P$ lies outside the $i$th spectrum of the product.
The other summands have support functions at least
$\mathcal R_j^2$ there. Subtracting them proves
\eqref{lowband} for $z$.

At degree $m$ the band contains all of $s=1$, including
both infinite vertical directions. Put $u=\beta_j/\alpha^m$.
Since $(u)=\mathfrak q^{j-m}$ and $w$ lies over $p>m\ge q$,
the prime below $w$ on $h_w(K)$ does not divide $(h_w(u))$.
Thus
\[
 v_w(h_w(u))=0,\qquad c=\overline{h_w(u)}\in k^\times .
\]
In the auxiliary algebra $[z_j]=c[Z_{\rm out}]$. Applying
the scalar axiom at each level gives
\[
 \Sigma_i([z_j])=\Sigma_i([Z_{\rm out}])\quad(1\le i\le m),
 \qquad \tau([z_j],P)=m\quad(s(P)=1).
\]
Only the residue in $k$ needs to be nonzero. If the auxiliary
algebra is zero, all these spectra are empty by the axiom for
$\Sigma_m(0)$ and nestedness. On the ordinary plane
homogeneity and nonnegativity give $f_{\rm out}\ge s_+\ge F$.
Multiplication by $\beta_j/\alpha^m\in\OO$ is additive on
$G_N$. Adjoining the finite additive decompositions
successively therefore gives determination of
$z_j-\beta_j o_j=(\beta_j/\alpha^m)L'_{\rm out}$ on $F$,
as required in the last two assertions of \eqref{lowgoals}.
\end{proof}

\section{The higher digit positions and degree-dependent hyperplanes}
\label{highsec}

\sectionopening{In this section, we construct the higher
digits of Section~\ref{lowsec}. The initial degree remains
bounded even near $N$. We correct the last products by the
norm of Section~\ref{normcut} and the interpolation of
Lemma~\ref{normcutcancel}. Polynomial translation gives both
the prescribed order and the finite additive decomposition
for the same adjusted digits.}

For the separation of small displacements we follow
\cite[\S\S19--20]{E}. Compare Lemma~19.3 and Theorem~20.1
there for the binary correction and the separation of
terms of high degree in the auxiliary variables.
For the factorization with a fixed decomposition see also
\cite[Theorems~3.6--3.7]{EGK}. Here the hyperplane
depends on the total degree.

For $j_0\le j<N$ specialize the parameters
$\mathcal R,L_{\rm geom}$ of Section~\ref{packsec}
according to \eqref{lowschedule}, with
\[
 \mathcal R_j=(b_*+N-j)^4,\qquad
 L_{\rm geom,j}=\mathcal R_j^{21},\qquad
 \tau_j=\mathcal R_j^{-1/2}.
\]

\begin{proposition}\label{highdigit}
Take the field, generators and finite additive decomposition
of Section~\ref{lowsec}. Let $m$ range over the powers
of $q$ in \eqref{upperorder}. For each choice of local data in
\eqref{uppertest}, assume its two hypotheses when asserting
the order in the third line of \eqref{lowgoals}. We need only
\[
 X^{1/2-\delta}/q\le m\le X^{1/2-\delta/2},\qquad
 l\in L^\circ\subseteq[m^{-\xi},m^\xi].
\]
For all sufficiently large $X$ and then all sufficiently
large $n$ at the fixed data, \eqref{lowgoals} holds for
every $j_0\le j<N$ with
\[
 \begin{gathered}
 b_j=O(\mathcal R_j^{-13})+m^{-200},\qquad
 \epsilon_j=O(\mathcal R_j^{-1})+m^{-200},\\
 |\sigma z_j|\le\exp\big(cj+O(1+\log\mathcal R_j)\big)
 \quad\text{coordinatewise at every embedding } \sigma .
 \end{gathered}
\]
In total we use at most $nm^4$ auxiliary
functions. Their contribution is $O(nm^{2+4\xi+\xi/4}\log m)$
in \eqref{upperbudget}. The bounds are uniform in
$m,j,L^\circ$ and require no hypothesis on $\mathcal H$
or on the prime sum.
\end{proposition}

\begin{proof}
The local calculation uses $X$ only through the lower
bound for the primes under consideration. Uniformly in \eqref{upperorder},
\[
 \frac pm\ge\frac{Xm^{-5\xi}}m
        \ge X^{1-(1/2-\delta/2)(1+5\xi)}\longrightarrow\infty .
\]
The remaining estimates use only $m\to\infty$ through powers
of $q$. At fixed $m$ take $n$ above the maximum of the
finitely many thresholds in Proposition~\ref{packreveal}
and Theorem~\ref{filtmain} for the geometries in
\eqref{lowschedule}. These thresholds do not depend on
$L^\circ$.

\subsection{The last multiplication and the residue coordinates}\label{ss:the-last-multiplication-and-the-residue-coordinates}

\sectionopening{In this subsection, we decompose the first
factors in the last multiplication of Section~\ref{packsec}.
For each retained entry we use a fixed number of
residues and one quotient. Each of these integers
gives one auxiliary function.}

Use the single integer construction at degree $q$ and
keep its signed sum $o_j$. Here $k$ denotes the degree
of the correction. For all sufficiently large $m$,
the choice of $b_*$ gives
\[
 q^{100}\le\mathcal R_j\le (b_*+N)^4\le m^5 .
\]
In particular the estimates for degree $q$ in
Section~\ref{packsec} hold even when $N-j$ stays bounded.
Put
\[
 \begin{aligned}
 k&=mg_{\rm cyc}+m-1,\quad r_0=\lfloor m^\xi\rfloor,\quad
              \gamma=\beta_{r_0},\\
 Z&=(mL_{\rm geom,j})^{60},\quad V_0=(mL_{\rm geom,j})^{40},\quad
              B_0=(mL_{\rm geom,j})^{35},\\
 \kappa&=\xi/4,\quad B_\circ=\lfloor m^\kappa\rfloor\ge2,
                        \quad D_0=kB_\circ-1,\\
 v&=(100q(D_0+1))^{-1},\qquad s_*=\tfrac18 v m^{-\xi},\\
 L'&=\exp(5\log^4m),\qquad L'_{\rm init}=m^{20000}.
 \end{aligned}
\]
In \eqref{packsplit} use parameter $3\log\lambda$, with
\[
 \lambda=\begin{cases}
 L'_{\rm init}&\text{for both initial decompositions of each }x,\\
 L'&\text{in all subsequent decompositions}.
 \end{cases}
\]
For a unit normal $u$ and a given polytope $K'$ use
$K'\vee T(u)$ on $u\cdot P>0$ and $K'\vee T(-u)$ on
$u\cdot P<0$, where
\[
 T(u)=\operatorname{conv}\{O,-\lambda u+2Zu^\perp,
                                 -\lambda u-2Zu^\perp\}.
\]
Both polytopes contain $K'$. Since
$Z\le m^{6360}\le\min(L',L'_{\rm init})$ for large $m$,
\[
 u\cdot P\le0
 \quad\Longrightarrow\quad
 h_{T(u)}(P)=\lambda|u\cdot P|+2Z|u^\perp\cdot P|\ge Z|P|.
\]
Replacing $u$ by $-u$ treats the other side.
For a sector of angle $<\pi$ decompose successively
along its two boundary lines, each time retaining
the side containing the sector. On the closed sector
both complementary summands have support function
$\ge Z|P|$. Outside the open sector the retained summand
has the same bound.

For each retained entry $x$ of the two lists of first
factors in the last multiplication, apply this construction
once to $I_x$, starting with the defining polytope of $x$.
Take the independent nonnegative box variable as the
retained summand $x^+$ in the second decomposition.
The initial logarithmic width is $O_{K,q}(1+\log\mathcal R_j)$
at degree $q$. By \eqref{packsplit} each decomposition adds
$O(\log m)$, so $0\le x^+\le m^{C_{\rm box}}$ with
$C_{\rm box}$ independent of $j,n,m$.

Fix an integer $t_\circ>(C_{\rm box}+1)/\kappa$ and
distinct primes $p_1,\ldots,p_{t_\circ}$.
Let $P_i$ be the largest power of $p_i$
at most $B_\circ-1$. For all sufficiently large $m$,
\[
 P_i>(B_\circ-1)/p_i,\qquad
 P_*=\prod_{i=1}^{t_\circ} P_i>
       \frac{(B_\circ-1)^{t_\circ}}{\prod_{i=1}^{t_\circ} p_i}
             >m^{C_{\rm box}}.
\]
Define
\[
 \begin{aligned}
 b_i&\equiv x^+(P_*/P_i)^{-1}\pmod{P_i},
               \quad 0\le b_i<P_i\quad(1\le i\le t_\circ),\\
 b_{t_\circ+1}&=\frac{\sum_{i=1}^{t_\circ}(P_*/P_i)b_i-x^+}{P_*}.
 \end{aligned}
\]
For every $i\le t_\circ$,
\[
 \sum_{h=1}^{t_\circ}(P_*/P_h)b_h
     \equiv (P_*/P_i)b_i\equiv x^+\pmod{P_i}.
\]
Pairwise coprimality gives $b_{t_\circ+1}\in\Z$. Since
\[
 -1<-\frac{x^+}{P_*}\le b_{t_\circ+1}
       =\sum_{i=1}^{t_\circ}\frac{b_i}{P_i}-\frac{x^+}{P_*}<t_\circ
\]
and $t_\circ$ is fixed, for large $m$ we obtain
\[
 \begin{aligned}
 x^+&=\sum_{h=1}^{t_\circ+1} w_h b_h,\qquad 0\le b_h<B_\circ,\\
 (w_1,\ldots,w_{t_\circ+1})
    &=(P_*/P_1,\ldots,P_*/P_{t_\circ},-P_*).
 \end{aligned}
\]
We have $\log|w_h|=O(\log m)$ for every $h$. Each $b_h$
is determined at every vertex of the defining polytope
$U$ of $x^+$.

With $F_\circ,D_{\rm int}$ as in Lemma~\ref{normcutcancel}
we put
\[
 a_q=\operatorname{ord}_q(F_\circ),\qquad
 u_\circ=F_\circ/\alpha^{a_q},\qquad
 T_{\rm pad}=u_\circ^{\lceil 2k/m\rceil}.
\]
As $q$ splits completely and $(\alpha)=\mathfrak q$,
\[
 \operatorname{ord}_{\mathfrak p}u_\circ
 =\begin{cases}
 \operatorname{ord}_{\mathfrak q}F_\circ-a_q=0
                     &(\mathfrak p=\mathfrak q),\\
 \operatorname{ord}_{\mathfrak p}F_\circ\ge0
                     &(\mathfrak p\ne\mathfrak q).
 \end{cases}
\]
Thus $u_\circ\in\OO$ is a unit at $\mathfrak q$. By
$a_q=\sum_{i\ge1}\lfloor(B_\circ-1)/q^i\rfloor\le B_\circ/(q-1)$
and $\log F_\circ\le B_\circ\log B_\circ$,
\[
 \max_\sigma\log^+|\sigma T_{\rm pad}|
     =O_{K,q}\big(kB_\circ\log(2B_\circ)/m\big)
     =o(m^\xi).
\]
For each $b_h$ at each entry and coordinate take an independent
tuple $(A_i)_{0\le i<a}\in\{0,\ldots,q-1\}^a$, determined
at every vertex of $U$. Assign one auxiliary function
\begin{equation}\label{highlow}
 \begin{aligned}
 L_h&=\gamma b_h+T_{\rm pad}\sum_{i<a}\zeta^i A_i,\\
 (K_i,q_i,v_i,S_i,s_i)&=(U,Q,V_0,[s_*,Qs_*],s_*).
 \end{aligned}
\end{equation}
All products with second factors at this entry and
coordinate use the same $b_h$ and tuple. At $\mathfrak a_e$,
$\bar\gamma=0$ and $\overline{T_{\rm pad}}\ne0$. By
the basis in Section~\ref{lowsec},
\[
 \{0,\ldots,q-1\}^a\xrightarrow{\ \sim\ }\F_Q,\qquad
 (A_i)_{i<a}\longmapsto
 \overline{L_h}=\overline{T_{\rm pad}}\sum_{i<a}\bar\zeta^i\bar A_i
\]
is independent of $b_h$.

The interval in \eqref{highlow} has logarithmic length
$\log Q$ and $\bigcup_{r\in\Z}Q^r[s_*,Qs_*]=(0,\infty)$.
For every $l\in L^\circ$,
\begin{equation}\label{highinterior}
 l[v/4,2]\subset [2s_*,2m^\xi]\subset(s_*,Qs_*),
                            \qquad V_0 v/4>3/4 .
\end{equation}
Indeed $lv/4\ge2s_*$, $2l\le2m^\xi$ and
$Q\ge m^4>1600q(D_0+1)m^{2\xi}$ for large $m$.
Also $V_0v/4=V_0/(400q(D_0+1))\to\infty$.
Only $m^{-\xi}\le l\le m^\xi$ enters these bounds,
irrespective of the lengths and number of components
of $L^\circ$.

\subsection{Linear forms for a selected product}\label{ss:linear-forms-for-a-selected-product}

\sectionopening{In this subsection, we choose the linear
forms that distinguish the two factors and their selected
product. Their degree increments will control translation
in the local calculation of Section~\ref{uppersec}.}

Fix $w$ selected from $xy$ at degree $q$ in either pair.
Here $w$ denotes the product component and $v$ the degree
increment, independently of the places in \eqref{uppertest}.
As in Lemma~\ref{packrestrict}, let $x_+$ be the right
endpoint of $I_x$ and $d'=y_--x_+$. Put
\[
 \begin{aligned}
 \ell(P)&=(r-x_+s)/d',&
 F_i(P)&=s-(1+1/(4q)-iv)\ell(P)\qquad(0\le i\le D_0),\\
 E_w&=\{0.9\le s\le1.1,\ r/s\in I_w\}.&&
 \end{aligned}
\]
Identify each slope interval with its sector in $s>0$.
The lengths in Section~\ref{packsec} give
\[
 \frac{\ell}{s}\in
 \begin{cases}
 [-q^{-2},0] &\text{on } I_x,\\
 [1,1+q^{-2}] &\text{on } I_y .
 \end{cases}
\]
On $I_w$ the endpoints in \eqref{packinterval} and
$\chi=\mathcal R_j^{-1/2}/q\le q^{-51}$ yield
\[
 \begin{aligned}
  \ell/s&\ge 1-(1/q+\chi)(1+q^{-2})\ge1-2/q,\\
  \ell/s&\le(1-1/q+\chi)(1+q^{-2})\le1-1/(2q).
 \end{aligned}
\]
Since $D_0v<1/(100q)$,
$1+1/(4q)-iv>1+6/(25q)$ throughout. Hence
\[
 F_i<0\text{ on }I_y,\qquad F_0\ge s/(4q)\text{ on }I_w,\qquad
 F_i-F_{i-1}=v\ell\quad(i\ge1).
\]
By Section~\ref{ss:places}, $q\ge1000$, so
\[
 P\in E_w\quad\Longrightarrow\quad
 \ell(P)\ge\tfrac9{10}(1-2/q)\ge0.8982>0.89 .
\]
Set $C=1+4L_{\rm geom,j}^2$ and
$\eta=(1+2L_{\rm geom,j}^2)/Z$. By Section~\ref{packsec},
$L_{\rm geom,j}\ge\max(1000q,1/d',U_s)$, where
$U_s=\mathcal R_j^{12}$ bounds the absolute slopes.
The Euclidean dual norm satisfies
\[
 \|\ell\|=\sqrt{1+x_+^2}/d'\le
 L_{\rm geom,j}\sqrt{1+L_{\rm geom,j}^2}\le 2L_{\rm geom,j}^2,
 \qquad \|F_i\|\le C.
\]
We shall use
\begin{equation}\label{highscale}
 \begin{gathered}
 2CL_{\rm geom,j}^{-10}<0.9/(4q),\qquad
 2L_{\rm geom,j}^{-8}+(D_0+1)\eta<0.01,\\
 C/Z<v/3,\qquad 2-L_{\rm geom,j}^{-10}-(D_0+1)/Z>1.1,\\
 Z>2V_0,\qquad Z\ge B_0,\qquad
 V_0/\sqrt{1+L_{\rm geom,j}^2}\ge B_0>10C/v .
 \end{gathered}
\end{equation}
Indeed $C\le5L_{\rm geom,j}^2$ and $L_{\rm geom,j}\ge1000q$
give $2CL_{\rm geom,j}^{-10}\le10(1000q)^{-8}$.
For the remaining inequalities use
\[
 \begin{aligned}
 D_0+1&=kB_\circ=O_q(m^{1+\kappa}\log m),&
 C/Z&\le5m^{-60}L_{\rm geom,j}^{-58},\\
 \frac{V_0}{B_0}&=(mL_{\rm geom,j})^5,&
 \frac{10C}{vB_0}&\ll_q
       m^{1+\kappa-35}(\log m)L_{\rm geom,j}^{-33}.
 \end{aligned}
\]
These estimates are uniform even for the last position.

\subsection{An integral recurrence for the correction}\label{ss:an-integral-recurrence-for-the-correction}

\sectionopening{In this subsection, we decompose the
monomials in the correction of Section~\ref{normcut}
by multi-index degree. The lower bound on the degree
in the auxiliary variables ensures that the resulting
multipliers are integral.}

For truncation length $m$, put $U_*=U_{\rm cyc}$ and
$C_*=C_{\rm cyc}$ in Proposition~\ref{vthreecyc}. We have
\[
 B^k=U_*+C_*,\qquad
 C_*=\sum_\nu c_\nu B^{k-d_\nu}\mathbf Z^\nu,
 \qquad d_\nu=|\nu|\in[m,k],\qquad c_\nu\in\Z .
\]
For $f\ge k$ multiply by $B^{f-k}$. The exponent of $B$ in
the correction is then $f-d_\nu\ge0$. No additional
coordinate is needed for an odd $u$ that does not come
from an automorphism over $K$. Each $Z_{[u]}$ is already a
linear combination of the same $a$ variables over $E$.

Take $P_0,D_f$ from Lemma~\ref{normcutcancel}. Fix $b_h$
and put $\mathbf a=(b_h,A_0,\ldots,A_{a-1})$.
For each $k\le f\le D_0$ and $c_\nu\ne0$ use a separate array
\[
 \mu=(f-d_\nu,\nu),\qquad |\mu|=f,\qquad 0\le\theta\le\mu .
\]
The order is componentwise, $<$ excludes equality and
$\binom{\theta}{\rho}=\prod_i\binom{\theta_i}{\rho_i}$.
For $\theta<\mu$ we have $1\le f-|\theta|\le D_0$.
Write $\operatorname{neg}_t$ for the summand on $F_t<0$
in a new integer decomposition along $F_t=0$.

The preceding tuple at $O$ determines each integer to be decomposed.
Use $\{O\}$ as its polytope, adding the indicated triangles
for the two summands. In increasing order of $|\theta|$ put
\begin{equation}\label{highsubsetrec}
 \begin{aligned}
 H^\mu_0&=\operatorname{neg}_f(D_{\rm int}D_f(b_h)y),\\
 G^\mu_\theta&=\sum_{\rho<\theta}\binom{\theta}{\rho}
       \mathbf a^{\theta-\rho}H^\mu_\rho
                                      &&(0<\theta\le\mu),\\
 H^\mu_\theta&=-\operatorname{neg}_{f-|\theta|}(G^\mu_\theta)
                                      &&(0<\theta<\mu),\\
 H^\mu_\mu&=-G^\mu_\mu .
 \end{aligned}
\end{equation}

For each $\theta<\mu$ perform the decomposition once, even
when the integer is zero. Choose the independent box variable
once and use
the same summands thereafter. At $\theta=\mu$ decompose
$H^\mu_\mu$ along the two boundary lines of $I_w$ and
retain $R_{h,f,\nu}$. The second decomposition starts
with the enlarged polytope of the first.

Keep the full tuple at $O$ and both summands at the vertices
of their respective polytopes. After forming all the integers
in \eqref{highsubsetrec}, introduce the multipliers
\[
 \begin{aligned}
 u_\mu&=c_\nu\frac{\beta_j T_{\rm pad}^{d_\nu}}
                            {\gamma^{d_\nu}D_{\rm int}}\\
      &=c_\nu\frac{\beta_j}{\gamma^{d_\nu}\alpha^{2ka_q}}\,
             u_\circ^{\lceil 2k/m\rceil d_\nu-2k}.
 \end{aligned}
\]

Here $D_{\rm int}=F_\circ^{2k}$ and
$\lceil 2k/m\rceil d_\nu-2k\ge0$ since $d_\nu\ge m$.
The remaining denominator is supported at $\mathfrak q$.
Using $d_\nu\le k=O_q(m\log m)$ and $\kappa<\xi$, we get
\[
 \begin{aligned}
 \operatorname{ord}_{\mathfrak q}
    (\gamma^{d_\nu}\alpha^{2ka_q})
 &=d_\nu r_0+2ka_q\\
 &=O_{K,q}(m^{1+\xi}\log m+m^{1+\kappa}\log m)\\
 &=o(N)<N/2\le j=\operatorname{ord}_{\mathfrak q}\beta_j
 \end{aligned}
\]
for all sufficiently large $m$. Hence $u_\mu\in\OO$,
including at the other primes above $q$. Define
\begin{equation}\label{highadjust}
 z_w=\beta_j w+\sum_{h,f,\nu}w_h u_\mu R_{h,f,\nu}.
\end{equation}
We form $z_j$ from these $z_w$ by \eqref{packsum}
with the original signs and permutation.

\subsection{Translation of the integral coefficients}\label{ss:translation-of-the-integral-coefficients}

\sectionopening{In this subsection, we combine the
recurrences in a single polynomial identity. Its
coefficients separate the two half-planes in each
degree and retain the support bounds needed for
Section~\ref{finiteapplication}.}

Fix a product and one integer $b_h$ for its first factor.
On polynomials of degree at most $D_0$ in
$\mathbf W=(B,\mathbf Z)$ write
\[
  (\Theta_{\mathbf a}P)(\mathbf W)=P(\mathbf W+\mathbf a),
  \qquad \nabla_{\mathbf a}=\Theta_{\mathbf a}-1.
\]
For each array set
\[
 V^\mu_0=D_{\rm int}D_f(b_h)y,\qquad
 V^\mu_\theta=-G^\mu_\theta\quad(0<\theta\le\mu).
\]
For $\theta<\mu$ the pair
$(H^\mu_\theta,V^\mu_\theta-H^\mu_\theta)$ gives the
negative and positive summands for $F_{f-|\theta|}=0$,
both negated when $\theta\ne0$. At $\theta=\mu$,
$V^\mu_\mu=H^\mu_\mu$.

Use subscripts $\lambda$ for coefficients of
$\mathbf W^\lambda$. Over the ring of $\OO$-valued
functions of the full central tuple of $T_j$, including
the new boxes and auxiliary tuples, define
\[
 \begin{aligned}
 \mathcal P&=\sum_\mu u_\mu\mathbf W^\mu V^\mu_0,\\
 \mathcal X_\lambda&=\sum_{\mu\ge\lambda}u_\mu
             \binom{\mu}{\lambda} V^\mu_{\mu-\lambda},\\
 \mathcal N_\lambda&=\sum_{\mu\ge\lambda}u_\mu
             \binom{\mu}{\lambda} H^\mu_{\mu-\lambda}
                    \quad(\lambda\ne0),\qquad \mathcal N_0=0 .
 \end{aligned}
\]
Then
\begin{equation}\label{hightranslate}
            \mathcal X=\mathcal P-\nabla_{\mathbf a}\mathcal N .
\end{equation}
Indeed, for $\lambda<\lambda'\le\mu$,
\[
 \binom{\lambda'}{\lambda}\binom{\mu}{\lambda'}
 =\binom{\mu}{\lambda}\binom{\mu-\lambda}{\mu-\lambda'}.
\]
With $\theta=\mu-\lambda$, the index $\rho=\mu-\lambda'$
runs over $0\le\rho<\theta$. By \eqref{highsubsetrec},
\[
 \begin{aligned}
 (\nabla_{\mathbf a}\mathcal N)_\lambda
 &=\sum_{\mu>\lambda}u_\mu\binom{\mu}{\lambda}
       \sum_{\rho<\theta}\binom{\theta}{\rho}
              \mathbf a^{\theta-\rho} H^\mu_\rho\\
 &=\sum_{\mu>\lambda}u_\mu\binom{\mu}{\lambda}G^\mu_\theta
 =\mathcal P_\lambda-\mathcal X_\lambda .
 \end{aligned}
\]
Here $V^\mu_\theta=-G^\mu_\theta$ for $\theta>0$,
and $\mu=\lambda$ gives $\mathcal P_\lambda$ in
$\mathcal X_\lambda$. The calculation uses no division
and includes $\lambda=0$, since only $\lambda'>\lambda$
enters the difference.

For $t=|\lambda|>0$ we have
$f-|\mu-\lambda|=t$. The summands of $\mathcal N_\lambda$
and $\mathcal X_\lambda-\mathcal N_\lambda$ therefore come
from $F_t<0$ and $F_t>0$, respectively. Write $h_t^-,h_t^+$
for the support functions of the corresponding triangles
with vertex $O$. Each defining polytope contains the
respective triangle. Its lower bound on the support
function passes to sums by the union rule for spectra
and the minimum rule for finite additive decompositions.

At $\lambda=0$, $\binom{\mu}{0}=1$, so
\[
 R_h=\sum_\mu u_\mu R_{h,f,\nu},\qquad
 \mathcal X_0=R_h+E_{h,1}+E_{h,2},\qquad
 z_w=\beta_j w+\sum_h w_h R_h ,
\]
where $E_{h,i}$ sums the $i$th complementary summands of
the final decompositions with weights $u_\mu$. These sums
require no further integer decomposition.

\subsection{Translation in the auxiliary algebra}\label{ss:translation-in-the-auxiliary-algebra}

\sectionopening{In this subsection, we use the common
linear maps of Section~\ref{atomtransfersec} to
invert the polynomial translation identity. The
norm factors then control the order of terms whose
translations lie in the middle interval.}

Fix local data as in Section~\ref{lowsec}. Apply the inverse
Frobenius at the chosen lift to every coefficient and
function before reduction. We suppress the brackets.
For $1\le t\le D_0$ use a single pair $J_t,1-J_t$
throughout the product, for $F_t\le0$ and $F_t\ge0$
respectively. Put
\[
 J_0=0,\qquad
 (\mathcal J P)_\lambda=J_{|\lambda|}P_\lambda,\qquad
 \varepsilon P=P_{\mathbf 0}.
\]
For any translation vector $\mathbf c$ over the algebra set
\[
 \mathcal K_{\mathbf c}
   =\varepsilon(1+\nabla_{\mathbf c}\mathcal J)^{-1}
   =\varepsilon\sum_{i=0}^{D_0}(-\nabla_{\mathbf c}\mathcal J)^i .
\]
Indeed $\nabla_{\mathbf c}\mathcal J$ lowers degree,
so $(\nabla_{\mathbf c}\mathcal J)^{D_0+1}=0$.
The identity $\Theta_{\mathbf c}=1+\nabla_{\mathbf c}\mathcal J+
\nabla_{\mathbf c}(1-\mathcal J)$ gives
\begin{equation}\label{highoperator}
 \mathcal K_{\mathbf c}\Theta_{\mathbf c}
   =\varepsilon+\mathcal K_{\mathbf c}
                      \nabla_{\mathbf c}(1-\mathcal J).
\end{equation}
Let $L$ be a possibly rectangular matrix over the
residue field and $S_L P(\mathbf W)=P(L\mathbf W)$.
Homogeneity of the substitution and residue-field
linearity give
\[
 \Theta_{\mathbf c}S_L=S_L\Theta_{L\mathbf c},\qquad
 \mathcal J S_L=S_L\mathcal J,\qquad
 \varepsilon S_L=\varepsilon .
\]
It follows that $\mathcal K_{\mathbf c}S_L=\mathcal K_{L\mathbf c}$.
Thus one may repeat a translation entry or write it as
a sum in separate variables, keeping $D_f(b_h)y$ inside
each coefficient. No idempotence or commutation with
multiplication is needed.

Write $\Sigma=\Sigma_m$ for the last spectrum. For a
triple $(P_1,P_2,P_3)$ in the closed addition relation
choose a net $(P_{1,\alpha},P_{2,\alpha},
P_{1,\alpha}+P_{2,\alpha})$ in the ordinary plane
converging to the triple. For linear forms $L,L_1,L_2$
and finite $a_1,a_2$ we have
\[
 \begin{aligned}
 L(P_i)\le a_i\ (i=1,2)&\ \Longrightarrow\
                       L(P_3)\le a_1+a_2,\\
 L_i(P)\le a_i\ (i=1,2)&\ \Longrightarrow\
                       (L_1+L_2)(P)\le a_1+a_2 .
 \end{aligned}
\]
For the first implication add the bounds $a_i+\varepsilon'$
on a tail of the net and let $\varepsilon'\downarrow0$.
For the second use one net tending to $P$ for both forms.
Reversing signs gives the lower bounds and avoids
subtraction of infinite coordinates.

For a net tending to a point outside the ordinary plane,
$|P_\alpha|\to\infty$, since a bounded subnet would have
a convergent subnet in the plane. By compactness the
directions $P_\alpha/|P_\alpha|$ have a cluster point $u$.
Two distinct cluster points would give opposite signs for
some linear form, contradicting convergence of that coordinate.
Thus the directions converge to $u$ and
\[
        L(u)\gtrless0\quad\Longrightarrow\quad
                 L(P_\alpha)\longrightarrow\pm\infty
\]
with corresponding signs.

Suppose $f$ is given on $K'$ and $h_{K'}(P)\ge Z|P|$
outside an open sector $I$. By \eqref{uppertest},
\[
           \Sigma(f)\subseteq I\cup\{|P|\le1/Z\}.
\]
At infinity membership in $I$ is decided by the limiting
direction. On its boundary the support function is positive
on the unit circle, so continuity and homogeneity imply
$h_{K'}(P_\alpha)\to\infty$.

For $K'=U$ we have $\ell\le0$, $s>0$ on the open sector
of $I_x$, and $\|\ell\|/Z\le\eta$ on using the norm bound.
Hence the $b_h$, the auxiliary residues, their scalar
linear combinations and all further half-plane
decompositions of these elements satisfy
\begin{equation}\label{highletter}
                  \ell\le\eta,\qquad s\ge-1/Z
                  \qquad\text{on }\Sigma .
\end{equation}

For the original angular decompositions
$W_0=\mathcal R_j^{1000}\ge L_{\rm geom,j}^{10}$.
Consequently
\[
 \Sigma(y)\subseteq I_y\cup\{|P|\le L_{\rm geom,j}^{-10}\},
 \qquad
 \Sigma(x-x^+)\subseteq\{|P|\le L_{\rm geom,j}^{-10}\}.
\]
Indeed, each of the two complementary summands of $x-x^+$
inherits the bound $L_{\rm geom,j}^{10}|P|$ from $x$
off $I_x$ and has the bound $Z|P|$ on $I_x$. Since
$F_0<0$ on $I_y$, the product rule gives
\[
 F_0\le2CL_{\rm geom,j}^{-10}
       \quad\text{on }\Sigma((x-x^+)y).
\]
On $E_w$ each original complementary summand of $xy-w$
has support function $>3/4$.
Using \eqref{highscale} and $F_0\ge0.9/(4q)$ there, we get
\[
 \begin{gathered}
 \Sigma\Big(w-\sum_h w_h b_h y\Big)
 \subseteq \Sigma(w-xy)\cup\Sigma((x-x^+)y),\\
 \Sigma\Big(w-\sum_h w_h b_h y\Big)\cap E_w=\varnothing .
 \end{gathered}
\]

Set
\[
 \mathbf a_*=(b_h,(T_{\rm pad}A_i/\gamma)_{i<a}),\qquad
 Q_y(B)=\sum_{f=k}^{D_0}B^{f-k}D_f(b_h)y .
\]
The prime divisors of $D_{\rm int},\gamma,T_{\rm pad}$
lie over $q$ or primes $\le B_\circ-1$. As $p>m>B_\circ$
and $p\ne q$, their conjugates are units at the chosen place.
We divide by $\gamma$ in the translation vector only in
this calculation. By scalar substitution and
Lemma~\ref{normcutcancel},
\[
 \begin{aligned}
 \mathcal K_{\mathbf a}\mathcal P
       &=\beta_j\mathcal K_{\mathbf a_*}(C_*Q_y),\\
 \Theta_{\mathbf a_*}(P_0(B)y)
       &= b_h y+(U_*+C_*)Q_y .
 \end{aligned}
\]
For the first equality, $D_{\rm int}$ cancels and
\[
 Z_i\longmapsto T_{\rm pad}Z_i/\gamma,\qquad
 B^{k-d_\nu}\mathbf Z^\nu B^{f-k}
 \longmapsto (T_{\rm pad}/\gamma)^{d_\nu}
                    B^{f-d_\nu}\mathbf Z^\nu .
\]
For the second use
$P_0(b_h+B)y=b_hy+B^kQ_y(B)$ for every value of $b_h$
and $B^k=U_*+C_*$. Clearing $D_{\rm int}$ gives
polynomial identities, so reduction requires no division
by $f!$.

Since $P_0(0)=0$ and $\mathcal K_{\mathbf a_*}$ fixes
constants, applying \eqref{highoperator} to
$P_0(B)y$ gives
\begin{equation}\label{highsign}
 \begin{aligned}
 b_h y+\mathcal K_{\mathbf a_*}(C_*Q_y)
     &=\mathcal K_{\mathbf a_*}\nabla_{\mathbf a_*}
                    (1-\mathcal J)(P_0(B)y)\\
     &\quad-\mathcal K_{\mathbf a_*}(U_*Q_y).
 \end{aligned}
\end{equation}
For the first term on the right, every nonzero coefficient
of $P_0(B)y$ is a scalar multiple of $y$ in some degree
$f>0$. Since $F_f<0$ on $I_y$,
\[
 \Sigma((1-J_f)y)\subseteq\{|P|\le L_{\rm geom,j}^{-10}\}
                      \subseteq\{\ell\le2L_{\rm geom,j}^{-8}\}.
\]
A degree decrease of $i$ introduces $i$ translation
entries. By \eqref{highletter}, the first term therefore
satisfies $\ell\le 2L_{\rm geom,j}^{-8}+D_0\eta<0.01$
on its last spectrum and misses $E_w$.

In Proposition~\ref{vthreecyc} keep the $m$ factors $B+Z_{\rm id}$
of $U_*$ before expanding the others. With the prescribed
inverse Frobenius understood,
\[
                 (B+Z_{\rm id})(\mathbf a_*)=L_h/\gamma .
\]
Use a separate variable for each occurrence. First cut
at $s=v/4$, then cut the upper part at $s=2$. The two
complementary pairs sum to the identity, so the three
pieces still sum to the translation entry. Their last
spectra lie respectively in
\[
           s\le v/4,\qquad v/4\le s\le2,\qquad s\ge2 .
\]
To track the $m$ distinguished factors, label the $f$ linear
factors of a term of $U_*Q_y$ by a set $A$ of size $f$,
including a separate label for each copy of $B$. Before
substituting the linear forms, the term is $aW^A$, where
$W^A=\prod_{\nu\in A}W_\nu$ and $a$ includes the coefficient
of $Q_y$. The substitution identity
$\mathcal K_{\mathbf c}S_L=\mathcal K_{L\mathbf c}$
allows repeated rows of $L$. Thus equal forms retain separate
labels. For the three pieces of a translation entry use the
same identity with $W_\nu$ replaced by
$W_\nu^-+W_\nu^0+W_\nu^+$. Expand in these variables
before applying the inverse operator. Thus
\[
 a\prod_{\nu\in A}(W_\nu^-+W_\nu^0+W_\nu^+)
   =\sum_{\sigma:A\to\{-,0,+\}}\mathcal P_\sigma,
 \qquad
 \mathcal P_\sigma=a\prod_{\nu\in A}W_\nu^{\sigma(\nu)} .
\]
For the common vector $\mathbf c$ of all three entries per
label, linearity gives
\[
 (1+\nabla_{\mathbf c}\mathcal J)^{-1}
       \sum_\sigma\mathcal P_\sigma
   =\sum_\sigma\mathcal X_\sigma,\qquad
 \mathcal X_\sigma=(1+\nabla_{\mathbf c}\mathcal J)^{-1}
                                      \mathcal P_\sigma .
\]
For fixed $\sigma$ only the selected variables occur, since
translation and coefficient maps introduce no new variables.
Denote them by $W_\nu$ and their entries by $c_\nu$.

For every subset $H\subseteq A$ and coefficient $a'$ we have
\begin{equation}\label{labelleddecrease}
 (\nabla_{\mathbf c}\mathcal J)(a'W^H)
   =\sum_{H'\subsetneq H}
       \left(J_{|H|}(a')\prod_{\nu\in H\setminus H'}c_\nu\right)
       W^{H'} .
\end{equation}
Indeed the term $H'=H$ in the translated product cancels
the untranslated monomial. Consequently a contribution to
$\varepsilon(\nabla_{\mathbf c}\mathcal J)^r(aW^A)$ follows
a chain
\[
 A=H_0\supsetneq H_1\supsetneq\cdots\supsetneq H_r=\varnothing .
\]
The last equality follows from evaluation at zero. In particular
\[
 A=\bigsqcup_{j'=1}^r(H_{j'-1}\setminus H_{j'}),
 \qquad \sum_{j'=1}^r |H_{j'-1}\setminus H_{j'}|=f .
\]
Each label, including each of the $m$ distinguished ones,
therefore supplies exactly one translation entry. At the next
step $J_{|H'|}$ acts on the entire coefficient in parentheses
in \eqref{labelleddecrease}. No factor has been moved through
a half-plane map.

All entries satisfy \eqref{highletter}, including the
other forms $Z_{[u]}$ by scalar linearity over the residue
field. Indeed each $\zeta^{ui}$ is a unit at the test place.
Applying inverse Frobenius to a coefficient still gives a
scalar, and the $u=1$ factor uses the same transformed
coefficients as $L_h$.

A factor from the upper interval forces
\[
             s\ge2-L_{\rm geom,j}^{-10}-(D_0+1)/Z>1.1 .
\]
Indeed, before the first half-plane map, $y$ contributes
at worst $-L_{\rm geom,j}^{-10}$ and $D_f(b_h)$ contributes
at worst $-1/Z$ as one function given on $U$.
The remaining translation entries each contribute
at worst $-1/Z$.

Suppose all $m$ distinguished factors come from the middle
interval. For each such factor $\chi'$,
\eqref{highinterior} and \eqref{uppertest} give
$\tau(\chi',P)\ge1$ on $v/4\le s\le2$. The closed
half-plane maps exclude every other point from its last
spectrum. Hence the bound holds globally, with
$0\notin\Sigma(\chi')$.

At each degree decrease multiply by the entries one
at a time. For a middle factor the second point of the
product rule in Section~\ref{atomsec} satisfies
$s\ge v/4>0$. Thus the sum of the orders applies.
If the previous global lower bound was $j'$, the next
one is at least $\min(m,j'+1)$. For every other factor
even the exceptional maximum preserves $j'$.
Half-plane maps only shrink the spectra. After $m$
middle factors the order is $m$. It remains to treat
terms with a contribution from the lower interval.

\subsection{Elimination of translation variables}\label{ss:elimination-of-translation-variables}

\sectionopening{In this subsection, we eliminate selected
variables in the auxiliary algebra and in the finite
group. The same translation identity gives a bound on
the last spectrum and a finite additive decomposition
in the sense of Section~\ref{finsec}.}

Use \eqref{hightranslate} in the following two settings.
\begin{enumerate}
 \item Fix $\sigma$ with $\sigma^{-1}(-)\ne\varnothing$.
 Use the selected translation entries in place of $\mathbf a$
 and put
 \[
 \mathcal P=\mathcal P_\sigma,\qquad
 \mathcal X=\mathcal X_\sigma,\qquad
 \mathcal N=\mathcal J\mathcal X_\sigma .
 \]
 Eliminate $W_\nu^-$ for each $\nu\in\sigma^{-1}(-)$.
 The identity
 $\mathcal X_\sigma+\nabla_{\mathbf c}\mathcal J\mathcal X_\sigma
 =\mathcal P_\sigma$ holds for the full inverse applied to
 this summand. Individual chains in \eqref{labelleddecrease}
 need not satisfy it.
 \item In the finite calculation on $T_j^*$ use the original
 weighted coefficients of \eqref{hightranslate} in every
 extension preserving the stipulated data. Form $u_\mu$
 in $\OO$ before reducing in $G_N$, without conjugation.
 Reduce all integer arguments, including $A_i$ and $b_h$,
 modulo $q^N$ using $\Z/q^N\Z\simeq G_N$. Multiplication there is
 biadditive, and the multipliers act additively without
 division by $\gamma$. Eliminate all variables of the
 auxiliary tuple.
\end{enumerate}
Write $\pi$ for setting the eliminated variables to zero,
$\rho$ for evaluating them at the eliminated entries
$\mathbf e$, and $\Theta_0=1+\nabla_0$ for translation
in the remaining variables. In both settings
$\pi\mathcal P=0$, by the lower-interval factor in the
first and $d_\nu\ge m$ in the second. Put
\[
 \mathcal V=\rho\mathcal N,\qquad
 \mathcal A=\mathcal V-\pi\mathcal N,\qquad
 \mathcal G=-\nabla_0\mathcal V .
\]

For the full translation $\Theta$ we have
$\pi\Theta=\Theta_0\rho$. Hence \eqref{hightranslate} gives
\[
 \pi\mathcal X=-\pi(\Theta-1)\mathcal N
              =-\Theta_0\mathcal V+\pi\mathcal N .
\]
Consequently
\begin{equation}\label{highpair}
 \pi\mathcal X=\mathcal G-\mathcal A,\qquad
 \pi\mathcal N=\mathcal V-\mathcal A,\qquad
 \pi(\mathcal X-\mathcal N)=\mathcal G-\mathcal V .
\end{equation}

For a remaining exponent $\lambda$ of degree $t$ write
\[
 \mathcal A_\lambda=
    \sum_{1\le|\nu'|\le D_0-t}
             \mathbf e^{\nu'}\mathcal N_{\lambda,\nu'},
                \qquad r'=|\nu'| .
\]
First consider $F_t\ge0$. In the formal calculation each
eliminated entry has $s\le v/4$ on its last spectrum.
On the sector of $I_x$ we have $\ell/s\in[-q^{-2},0]$,
and in the ball we use the dual norm. Thus
\[
 F_{t+r'}\le
 \begin{cases}
 (1+2/q^2)v/4<v/3 &\text{in the sector},\\
 C/Z<v/3 &\text{in the ball}.
 \end{cases}
\]
On $\Sigma(\mathcal N_{\lambda,\nu'})$ we have
$F_{t+r'}\le0$ by the half-plane decomposition.
On the spectrum of each summand, the product rule gives
\[
 F_t\ge0\quad\Longrightarrow\quad
 r'v\ell=F_{t+r'}-F_t\le r'v/3
 \quad\Longrightarrow\quad \ell\le1/3 .
\]
Thus $\ell\le1/3$ on $\Sigma(\mathcal A_\lambda)\cap\{F_t\ge0\}$
by the union rule.

In the finite calculation put $\Phi=10\ell_+$.
The bijection following \eqref{highlow} gives each
auxiliary residue on $U\vee\{V_0D\}$ in $T_j^*$.
Its support function satisfies
\[
 h_{U\vee\{V_0D\}}(P)\ge
 \begin{cases}
 Z|P|&\text{off }I_x,\\
 V_0|P|/\sqrt{1+L_{\rm geom,j}^2}&\text{on }I_x
 \end{cases}
 \quad\ge B_0|P|.
\]
On $F_{t+r'}\ge0$ the negative summand has
$h_{t+r'}^-\ge Z|P|$. By \eqref{highscale},
\[
 h_{U\vee\{V_0D\}}\wedge h_{t+r'}^-
     \ge\psi_{t+r'},\qquad
 \psi_{t+r'}=(10/v)(F_{t+r'})_+ .
\]
As the support function of a segment,
$\psi_{t+r'}*\psi_{t+r'}=\psi_{t+r'}$.
Applying \eqref{fincon} to the $r'$ entries and
$\mathcal N_{\lambda,\nu'}$ gives determination of the
product on $\psi_{t+r'}$.

On $F_t\ge0$,
$\psi_{t+r'}=(10/v)(F_t+r'v\ell)_+\ge10r'\ell_+\ge\Phi$.
Thus $\mathcal A_\lambda$ is determined on the minimum
$a_\lambda$ of these bounds over its summands, with
$a_\lambda\ge\Phi$ in that region. Use $a_\lambda=\Phi$
for an empty sum.

Descend from $t=D_0$ to $1$. The two global assertions
for $|\lambda|=t$ are
\[
 \begin{aligned}
 \ell&\le1/3+(D_0-t)\eta &&\text{on }\Sigma(\mathcal V_\lambda),\\
 \mathcal V_\lambda&\text{ is determined on }\Phi
                              &&\text{in the finite calculation}.
 \end{aligned}
\]
Both hold first for $\mathcal G_\lambda$, since
$-\nabla_0\mathcal V$ uses only higher degrees and
starts with an empty sum. For a decrease from $t+i$ to
$t$, \eqref{highletter} gives
\[
      1/3+(D_0-t-i)\eta+i\eta=1/3+(D_0-t)\eta .
\]
For the remaining integer in the finite calculation
$h_U\ge\Phi$ by the sector and support bounds, and
$\Phi*\Phi=\Phi$.

In the formal calculation $\pi$ preserves the degree
of each surviving term, so
$(\pi\mathcal N)_\lambda=J_t(\pi\mathcal X)_\lambda$.
Substitution from \eqref{highpair} yields
\[
 \mathcal V_\lambda=\mathcal A_\lambda+
 J_t(\mathcal G_\lambda-\mathcal A_\lambda)
 =J_t\mathcal G_\lambda+(1-J_t)\mathcal A_\lambda .
\]
The last term uses only $F_t\ge0$. No commutation of $J_t$
with evaluation at $\mathbf e$ is required.

In the finite calculation \eqref{highpair} gives two
expressions for the same coefficient,
\[
 \mathcal V_\lambda=\mathcal A_\lambda+(\pi\mathcal N)_\lambda
 =\mathcal G_\lambda-\big(\pi(\mathcal X-\mathcal N)\big)_\lambda .
\]
Addition in each expression and \eqref{finjoinid} together
give determination on
\[
        (a_\lambda\wedge h_t^-)\vee(\Phi\wedge h_t^+)\ge\Phi .
\]
Indeed the dual norm estimate for $\ell$ and
$Z=(mL_{\rm geom,j})^{60}$ give
\[
 \Phi(P)\le10\|\ell\||P|\le20L_{\rm geom,j}^2|P|\le Z|P|.
\]
On $F_t\ge0$ both $a_\lambda$ and $h_t^-$ dominate $\Phi$,
and on $F_t\le0$ so does $h_t^+$. Both arguments apply
on the line.

At degree zero the same decrease estimate holds for
$\mathcal G_0$. Use $\mathcal X_0=\mathcal G_0-\mathcal A_0$
on $F_0\ge0$ without any further decomposition by degree.
In the formal calculation \eqref{highscale} gives
\[
 P\in\Sigma(\mathcal X_0)\cap E_w
 \quad\Longrightarrow\quad
 0.89<\ell(P)\le1/3+(D_0+1)\eta<1/3+0.01 ,
\]
a contradiction.

In the finite calculation $\mathcal X_0$ is determined
on $g_0=\Phi\wedge a_0$. On $I_w$,
\[
 F_0\ge0,\qquad g_0=\Phi=10\ell\ge10(1-2/q)s\ge s_+ .
\]
Let $h_R,h_1,h_2$ be the respective minima of the support
functions for the retained summands and the two complementary
summands in the final sums. The retained expression for
$R_h$ and $R_h=\mathcal X_0-E_{h,1}-E_{h,2}$ hold on the
whole plane in every admissible extension. Taking the
maximum of their bounds gives determination on
\[
                  h_R\vee(g_0\wedge h_1\wedge h_2)\ge s_+ .
\]
Indeed $h_1,h_2\ge s_+$ on the closed sector, and
$h_R\ge s_+$ outside the open sector.

\subsection{Comparison with the integral coefficients}\label{ss:comparison-with-the-integral-coefficients}

\sectionopening{In this subsection, we compare the
formal inverse with the integral recurrence and
obtain the two assertions on the adjusted digits
used in Section~\ref{carrysec}.}

Return to the conjugated images of the weighted integral
coefficients. Put
$\widehat{\mathcal X}=(1+\nabla_{\mathbf a}\mathcal J)^{-1}\mathcal P$.
For $t=|\lambda|>0$,
\[
 \begin{aligned}
 \mathcal N_\lambda-J_t\widehat{\mathcal X}_\lambda
    &=J_t(\mathcal X_\lambda-\widehat{\mathcal X}_\lambda)\\
    &\quad+(1-J_t)\mathcal N_\lambda
                -J_t(\mathcal X_\lambda-\mathcal N_\lambda).
 \end{aligned}
\]
By the support bounds on the opposite closed half-planes,
including their boundary line,
\[
 \Sigma((1-J_t)\mathcal N_\lambda)
   \cup\Sigma(J_t(\mathcal X_\lambda-\mathcal N_\lambda))
      \subseteq\{|P|\le1/Z\}\subseteq\{\ell\le\eta\}.
\]
Subtract the translation identities to obtain
\[
 \mathcal X-\widehat{\mathcal X}
  =-\nabla_{\mathbf a}
       (\mathcal N-\mathcal J\widehat{\mathcal X}).
\]
The left side vanishes in degree $D_0$. Suppose the
difference in parentheses satisfies
$\ell\le(D_0-t-i+1)\eta$ in each higher degree $t+i$.
A decrease by $i$ bounds $\ell$ on the last spectrum
of the left side in degree $t$ by
\[
               (D_0-t-i+1)\eta+i\eta=(D_0-t+1)\eta .
\]
For $t>0$ the preceding identity for
$\mathcal N_\lambda-J_t\widehat{\mathcal X}_\lambda$
then gives the same bound. The descent starts with
an empty sum at $D_0$ and ends with $(D_0+1)\eta$
at degree zero.

Consequently the last spectra of
$\mathcal X_0-\mathcal K_{\mathbf a}\mathcal P$,
$E_{h,1}$ and $E_{h,2}$ all miss $E_w$. Hence
\[
 \Sigma\big(R_h-\beta_j\mathcal K_{\mathbf a_*}(C_*Q_y)\big)
                      \cap E_w=\varnothing .
\]
In \eqref{highsign} the first term on the right misses
$E_w$ and the second has order $m$ there by the three
cases above. Thus $\tau(R_h+\beta_j b_h y,P)=m$
for $P\in E_w$. In
\[
 z_w=\beta_j\Big(w-\sum_h w_h b_h y\Big)
          +\sum_h w_h(R_h+\beta_j b_h y)
\]
the first parenthesis also has order $m$ on $E_w$.
This proves the order assertion for \eqref{highadjust}
on that sector in $0.9\le s\le1.1$.

On the rest of the strip the support bounds for $w$
and the retained summands suffice, including at infinite
vertical coordinates. For each permutation indicator $f$
in \eqref{packsum}, its defining polytope gives
\[
 P_1\in\Sigma(f)\quad\Longrightarrow\quad
 |s(P_1)|\le\frac{3}{4\mathcal R_j^{1200}}<0.1 .
\]
In the closed addition relation, $s(P)=1$ therefore
forces $0.9<s(P_2)<1.1$ for the other point. Thus
$\tau(z_j,P)=m$ on $s=1$. This argument uses only
the given functions, their polytopes and the two
hypotheses of \eqref{uppertest}, so it persists under
pullback to any larger index set.

In the finite calculation the same indicators are determined
on $s_+$ and $s_+*s_+=s_+$. Since the integral multipliers
in \eqref{highadjust} act additively on $G_N$, the difference
$z_j-\beta_j o_j$ is determined on $s_+\ge F$.

\subsection{Number of decompositions, heights and angular bounds}\label{ss:number-of-decompositions-heights-and-angular-bounds}

\sectionopening{In this subsection, we sum the errors
from the integer decompositions in the two comparisons
of Section~\ref{filtsec}. We then bound the heights
and angular integrals for the higher digits.}

In \eqref{highsubsetrec} fix each box length from the
preceding width bound before choosing any indices.
By \eqref{packsize}, $x,y$ start with logarithmic width
$O_{K,q}(1+\log\mathcal R_j)$, and each of the two initial
decompositions adds $O(\log m)$.
For the initial coefficient Lemma~\ref{normcutcancel} gives
\[
 D_{\rm int}D_f(b_h)\in\Z,\qquad
 \log(1+|D_{\rm int}D_f(b_h)|)\ll kB_\circ\log(2B_\circ).
\]
For $\rho<\theta$ put $i=|\theta-\rho|$. We have
\[
 \binom{\theta}{\rho}\le(D_0+1)^i,\qquad
 |\mathbf a^{\theta-\rho}|\le(B_\circ q)^i,\qquad
 \#\{\rho:\rho<\theta\}\le(D_0+1)^{a+1}.
\]
The first two factors contribute at most
$i\log((D_0+1)B_\circ q)$ to the logarithmic width.
Summation adds $O_q(\log^2m)$ and each decomposition
adds $O(\log^4m)$. Along a chain of strict inequalities
the sum of the $i$ is at most $|\mu|=f\le D_0$. Including
the two final decompositions, the widths are uniformly
\[
 O_{K,q,\xi}\big((D_0+1)\log^4m\big)
       =O_{K,q,\xi}(m^{1+\kappa}\log^5m)=o(m^{1+\xi})=o(m^4).
\]
The bound in \eqref{packsplit} is affine in $h$,
with a constant depending only on the lattice and norm.
It applies also when $h>\mathcal R_j$.

Let $\lambda=L'_{\rm init}$ for an initial decomposition
and $\lambda=L'$ for any subsequent one. The two triangles
$P_1,P_2$ added along a line with unit normal $u$ satisfy
\[
 \min(h_{P_1},h_{P_2})(P)
       =(2Z|u^\perp\cdot P|-\lambda|u\cdot P|)_+ .
\]
Since $d\mu=d\theta/2$, the integral on the unit circle is
\[
 2\int_0^{\arctan(2Z/\lambda)}
            (2Z\cos\theta-\lambda\sin\theta)\,d\theta
 =2\big(\sqrt{\lambda^2+4Z^2}-\lambda\big)
 \le 4Z^2/\lambda .
\]
Since $Z\le m^{6360}\le\lambda$ for large $m$, the radius
term in \eqref{packsplit} with parameter $3\log\lambda$ satisfies
\[
       \lambda^{-3}\operatorname{rad}(P_2)
       =\lambda^{-3}\sqrt{\lambda^2+4Z^2}\le3\lambda^{-2}.
\]
For the initial and subsequent interval lengths, respectively,
this gives
\[
 \begin{aligned}
 O\big((1+\log m)m^{12720-20000}+m^{-40000}\big)
         &=O(m^{-7000}),\\
 O\big((m^4+\log L') Z^2/L'+(L')^{-2}\big)
         &\le \exp(-\log^4m).
 \end{aligned}
\]

At degree $q$ put
\[
 B=\left\lceil\frac{32\log\mathcal R_j}{\log(1+\chi/64)}
                                           \right\rceil
  =O_q(\sqrt{\mathcal R_j}\log\mathcal R_j),\qquad
 \chi=\mathcal R_j^{-1/2}/q .
\]
At each coordinate \eqref{packpair} gives two lists of $B$
first factors. The two decompositions of one first factor
serve all $B$ second factors. Thus we have $4B$ initial
decompositions and $2B^2$ products per coordinate.
For each product,
\[
 1\le h\le t_\circ+1,\qquad k\le f\le D_0,\qquad
 \#\{\nu:c_\nu\ne0\}\le(k+1)^a .
\]
Each array in \eqref{highsubsetrec} uses one decomposition
per $\theta<\mu$ and two at $\mu$, giving
\[
       \prod_i(\mu_i+1)-1+2\le (D_0+1)^{a+1}+1 .
\]
The $b_h$ are functions of $x^+$ and the auxiliary tuples
give diagonals. The multipliers and signed sum use only
the integers already formed. Thus the number of subsequent
decompositions per coordinate is at most
\[
 2B^2(t_\circ+1)(D_0-k+1)(k+1)^a\big((D_0+1)^{a+1}+1\big)
 \le\exp\big(O_{K,q,\xi}(\log^2m)\big),
\]
since $a=O_q(\log m)$ and $\log(D_0+1)=O_q(\log m)$.
As $\mathcal R_j\le m^5$, the sum of the interval lengths
per coordinate is at most
\[
 O_q(m^{5/2-7000}\log m)
 +\exp\big(O_{K,q,\xi}(\log^2m)-\log^4m\big)\le m^{-200}
\]
for all sufficiently large $m$, uniformly in $j,n$.

At every embedding,
\[
 \begin{aligned}
 \log|\sigma(\beta_j/\gamma^{d_\nu})|
      &=cj-cd_\nu r_0+O_K(1+d_\nu),\\
 k\max_\sigma\log^+|\sigma T_{\rm pad}|
      &=O_{K,q}(k^2B_\circ\log(2B_\circ)/m)=o(m^{1+\xi}).
 \end{aligned}
\]
The denominator $D_{\rm int}\ge1$ only decreases the bound.
By Proposition~\ref{vthreecyc},
$\log^+|\sigma c_\nu|=O(k\log(2a))=o(m^{1+\xi})$.
Since $m\le d_\nu\le k$,
\[
 \log|\sigma u_\mu|\le cj-cmr_0+o(m^{1+\xi}).
\]
The widths of the retained summands are $o(m^{1+\xi})$,
the weights satisfy $\log|w_h|=O(\log m)$ and the logarithm
of the number of summands is $O_{K,q,\xi}(\log^2m)$.
Each permutation selects one entry. Thus \eqref{highadjust}
gives, coordinatewise,
\[
 |\sigma(z_j-\beta_j o_j)|
 \le\exp\big(cj-cmr_0+o(m^{1+\xi})\big)
 \le\exp(cj-cmr_0/2).
\]
The width assertion follows by \eqref{packsize} at degree $q$.

Let $\mathcal T$ denote the original tensor at degree $q$
of Section~\ref{packsec} and put $\bar o_j=o_j\bmod q$.
Adjoin the finite additive decomposition of $\bar o_j$
on $\tau_j F$ to $\mathcal T$ before the new operations.
Once the indices of $\mathcal T$ are fixed, $o_j$ is fixed.
Thus the decomposition variables are independent of
every new box, and the comparison following
\eqref{packsplit} applies in both orders.

Adjoin each auxiliary tuple after forming $x^+$ and
before its use in \eqref{highsubsetrec}. It gives an
independent diagonal even with the finite decomposition
present. By \eqref{highlow} the additional residue index
is a fixed bijection of the tuple. The contributions
to $H$ and $J$ are therefore
\[
     (\log Q)W(U),\qquad
     (\log Q)W(U\vee\{V_0D\}),
\]
respectively. Since $h_{U\vee\{V_0D\}}=\max(h_U,V_0s)$,
the differences sum to
\[
 \mathcal B_j=\sum_{\rm tuples}(\log Q)
                      \int(V_0s-h_U)_+\,d\mu .
\]
Each new box decomposes one integer $X_i$. Write $K_i'$
for its polytope before decomposition, $P_i,Q_i$ for the added triangles
and $L_i'$ for the integer side length. Let $K_x$ be the
original polytope for $x$, and $T_x,T_w$ the first retained
triangles of the two sectors. For $K_i'$ use
\[
 \begin{array}{c|cc}
   & \text{first boundary} &\text{second boundary}\\ \hline
 I_x & K_x & K_x\vee T_x\\
 I_w & \{O\} & T_w
 \end{array}
\]
at the boundaries. In \eqref{highsubsetrec} use
$K_i'=\{O\}$ for every $\theta<\mu$, including $\theta=0$.
Each added index at $V_0D$ records only its auxiliary tuple.
Thus the polytopes $K_i'$ are unchanged and every subsequent
box variable remains free. The lattice is $\Z$.
Section~\ref{packsec} places both increments in
\[
 [c_i,c_i+\varepsilon_i],\qquad
 c_i=(\log L_i')W(K_i'\vee P_i\vee Q_i),
\]
with $\varepsilon_i$ given by \eqref{packsplit} for the
same width and polytopes in both characteristics.
Set $\varepsilon_i=0$ for each diagonal.

For the second comparison write $\mathcal T_i$ for the tensor after
$i$ operations, including the extra residue indices.
Let $\mathcal T_i^+$ use the same operations after first adjoining
the decomposition of $\bar o_j$. Denote the value of the
corresponding zero-sum tensor of Section~\ref{finsec}
by $J_{\mathrm{zero}}$. Put
\[
                    d_i=J(\mathcal T_i^+)-J(\mathcal T_i)-J_{\mathrm{zero}} .
\]
For an original index $e$, let $\mathcal D(e)$ consist
of the tuples of finite summands with sum $\bar o_j(e)$,
and $\mathcal U_i(e)$ of the choices in the first $i$
operations. Interchanging the two orders gives
\[
 \mathcal D(e)\times\mathcal U_i(e)
       \longrightarrow \mathcal U_i(e)\times\mathcal D(e),
 \qquad (d,u)\longmapsto(u,d).
\]
This permutes the central indices. Elsewhere it simply
reorders the factors at that point, since the new operations
do not use $d$. The local maps are invertible, so $\mathcal T_i^+$
has the same value as $\mathcal T_i$ with the joint decomposition
adjoined last.

Each diagonal contributes $(\log Q)W(U\vee\{V_0D\})$ in
both orders. Since fixing $e,d$ leaves the next box
variable free, the same box interval applies to $\mathcal T_i^+$.
Consequently
\[
 \begin{aligned}
 |d_i-d_{i-1}|
 &=\big|(J(\mathcal T_i^+)-J(\mathcal T_{i-1}^+))-(J(\mathcal T_i)-J(\mathcal T_{i-1}))\big|
 \le\varepsilon_i,\\
 \sum_i\varepsilon_i&\le nm^{-200}.
 \end{aligned}
\]
In particular, if $i_*$ is the number of operations, then
\[
 d_0=R_{\mathcal T}(\bar o_j\,;\tau_j F),\qquad
 d_{i_*}=R_{T_j^*}(\bar o_j\,;\tau_j F).
\]
Both differences subtract the same $J_{\mathrm{zero}}$.
The two comparisons give
\[
 \begin{aligned}
 J(T_j^*)-H(T_j)
 &\ge J(\mathcal T)-H(\mathcal T)+\mathcal B_j-nm^{-200},\\
 R_{T_j^*}(\bar o_j\,;\tau_j F)
 &\ge R_{\mathcal T}(\bar o_j\,;\tau_j F)-nm^{-200}.
 \end{aligned}
\]
Applying Proposition~\ref{packreveal} and
Theorem~\ref{filtmain} to $\mathcal T$ gives the first two
inequalities of \eqref{lowgoals}, since
$\tau_j\mathcal R_j^{-1/2}=\mathcal R_j^{-1}$.

For the auxiliary functions take
\[
 \begin{aligned}
 h_i&=\log\big(B_\circ\exp(cr_0+C_K)
             +a(q-1)\max_\sigma|\sigma T_{\rm pad}|\big)
                                    =O_{K,q}(m^\xi),\\
 1/s_*&=800q(D_0+1)m^\xi,\qquad V_0\le m^{4240}.
 \end{aligned}
\]
Since $Z>2V_0$, only $I_x$ contributes to the angular
integral for a tuple at $x$. Count each first entry once.
By \eqref{packangle} and the fixed number $t_\circ+1$ of
integers in its representation,
\[
 \begin{aligned}
 \sum_{i\text{ at }j}\alpha_i
 &\le n(t_\circ+1)\sum_x\int_{\{s>0,\ r/s\in I_x\}}s\,d\mu
     <n(t_\circ+1),\\
 \sum_{i\text{ at }j}(1+h_i)\alpha_i/s_*
 &=O_{K,q,\xi}(nm^{1+2\xi+\kappa}\log m).
 \end{aligned}
\]
Summing over fewer than $N\le m^{1+2\xi}$ positions
and taking $\kappa=\xi/4$ gives the stated bound in
\eqref{upperbudget}. The number of first entries per
coordinate at $j$ is $2B=O_q(\sqrt{\mathcal R_j}\log\mathcal R_j)$.
Hence the total number of auxiliary functions satisfies
\[
   2n(t_\circ+1)\sum_{j_0\le j<N}B
       =O_{K,q,\xi}(nNm^{5/2}\log m)\le nm^4
\]
for large $m$, where $B$ is taken at position $j$.
Each function has a single interval, and $V_0,1/s_*$
are polynomially bounded in $m$.
\end{proof}

\section{Exact additive decomposition and successive carries}
\label{carrysec}

\sectionopening{In this section, we combine the digit constructions
of Section~\ref{highsec} in a single tensor and estimate its value
by successive additive decompositions.}

We follow the successive digit argument of \cite[\S14]{E}.
The exact difference at the unit endpoint $D_1=D$ includes
the entire integral carry. For the decomposition on $F$ we
use the ordered list $\mathcal K_D=([O,D_1],[O,D_2],[O,D_3])$.

\subsection{The integral graph tensor}\label{ss:the-integral-graph-tensor}

\sectionopening{In this subsection, we combine the independent
factors of Section~\ref{lowsec} with an exact identity in $\OO^n$.}
Take $m$ as in \eqref{upperorder} and $L^\circ,L$ as in
\eqref{lowtile}. Fix the pair $H,J$ throughout. At each $X$
construct the independent factors $T_j$ of
Propositions~\ref{lowdigit} and~\ref{highdigit} with one
common $n$ as in \eqref{lowschedule}. Put
\[
 \operatorname{Dig}_t=\left\{\sum_{l=0}^{t-1}\beta_l u_l:
                           u_l\in\{0,\ldots,q-1\}\right\}.
\]
For two distinct digit tuples,
\[
 \operatorname{ord}_{\mathfrak q}
   \Big(\sum_{l<t}\beta_l(u_l-u_l')\Big)
           =\min\{l:u_l\ne u_l'\},
\]
since a nonzero digit difference is a unit at $\mathfrak q$.
Thus reduction gives a bijection
$\operatorname{Dig}_t\to G_t=\OO/\mathfrak q^t$, both sets of size $q^t$.
At every embedding the bound of Section~\ref{lowsec} gives
\[
 \max_{u\in\operatorname{Dig}_t}|\sigma u|
 \le(q-1)e^{C_K}\sum_{l<t}e^{cl}
 \le \frac{(q-1)e^{C_K}}{e^c-1}e^{ct},\qquad c=b/d.
\]

Let $y\in\operatorname{Dig}_{m+A}^n$ vary freely, with all digits
determined at each vertex of $K_y$. Write
\[
 y=\sum_{l<m+A}\beta_l y_l,\qquad
 Y_0=\sum_{l<m}\beta_l y_l,\qquad
 Y_1=(y_l)_{m\le l<m+A}.
\]
For independent $U_2,U_3\in\operatorname{Dig}_N^n$ at $O$, set
\begin{equation}\label{carryexact}
 U_1=y-\sum_{j=m}^{N-1}z_j-U_2-U_3\in\OO^n .
\end{equation}
Adjoin the index $U_i$ at $D_i$ for $1\le i\le3$ and
retain the full tuple at $O$. This defines $T$.
Use the auxiliary functions and residues of the factors
and take $V=1/100$ for $y$ in the construction of $T^+$
in Section~\ref{uppersec}. The indices for $U_1$ and $y$
in $T^+$ retain their integral values.

The logarithmic width of $y$ is at most
$c(m+A)+O(1)=mb/d+o(\log m)$. By the two propositions
the left side of \eqref{upperbudget} satisfies
\[
 \sum_i(1+h_i)\alpha_i/s_i
 \ll nm^{2+3\xi}+nm^{2+4\xi+\xi/4}\log m=o(nm^{2+50\xi}).
\]
In particular the required bound holds for large $m$.
The same constructions give the remaining size and tiling
conditions.

For any local data in \eqref{uppertest} pull the functions of
each factor back to the full index set by projection.
Their defining polytopes and identities persist, so
$\tau([z_j],P)=m$ for $s=1$ by \eqref{lowgoals}.
If $h_{K_y}(P)>3/4$, the support inequality gives
$\tau([y],P)=m$. Otherwise, on $s=1$,
\[
 D_1\cdot P=1,\qquad
 \min(D_2\cdot P,D_3\cdot P)\ge2-h_{K_y}(P)\ge5/4 .
\]
In this case each $[U_i]$ has order $m$. Conjugating and reducing
\eqref{carryexact} gives
$[y]=\sum_j[z_j]+\sum_{i=1}^3[U_i]$.
The sum rule proves \eqref{uppertest}, including the boundary.

\subsection{The bound for the exact difference}\label{ss:the-bound-for-the-exact-difference}

\sectionopening{In this subsection, we use the copying inequality
of Section~\ref{refsec} to bound $H(T)$ from the widths of its indices.}
Choose constants $C_L,C_H$ independent of $n,X,j$ in
the two width estimates. Applying the triangle inequality
coordinatewise and putting $r=N-j$ in the higher range gives
\[
 \begin{aligned}
 e^{-cN}|\sigma U_1|
 &\ll 1+e^{-c(N-m-A)}+N e^{-cN/2+C_L m\log m}\\
 &\qquad+\sum_{r=1}^\infty e^{-cr}(b_*+r)^{4C_H}=O(1),
 \end{aligned}
\]
since $N/(m\log m)\to\infty$ and $c>0$ is fixed.
The inverse embedding matrix bounds each integral basis
coordinate by $O(e^{cN})$. Thus each coordinate of $U_1$
takes $O(e^{dcN})=O(q^N)$ values. Put
\[
 S_D=\sum_{i=1}^3 |D_i|,\qquad P_y=n(m+A)bW(K_y).
\]
The independent diagonal for $y$ contributes $P_y$.
Here and below we use tensor additivity of $H,J$ from
Lemma~\ref{simultower}, also for factors on different sets of
points.
Adjoining $U_2,U_3$ at $O$ preserves the value by local
restriction in both directions, fixing one pair for the
reverse restriction. By \eqref{refcopy}, copying $U_i$ to
$D_i$ increases the value by at most
$|D_i|\log|\operatorname{im} U_i|$. Since $|D_1|=1$ and
$|\operatorname{im}U_2|=|\operatorname{im}U_3|=q^{nN}$,
we obtain
\begin{equation}\label{carrycost}
       H(T)\le\sum_j H(T_j)+P_y+nNbS_D+O(n).
\end{equation}

\subsection{Reduction and successive digit decompositions}\label{ss:reduction-and-successive-digit-decompositions}

\sectionopening{In this subsection, we apply the replacement
identity of Section~\ref{finsec} after reducing the integral indices.}
Put
\[
 \Delta_V=\int(Vs-h_{K_y})_+\,d\mu,\qquad
 I_0=\int\min(F,h_{K_y})\,d\mu .
\]
For $s>0$ and $2\le r/s\le3$ we have $h_{K_y}=0$.
Consequently $\Delta_V\ge V\Delta$.

In $T^+$ reduce the three summand indices to $G_N^n$ and
keep only $Y_1$ at $VD$. These are local maps on basis
vectors. The indices at $O$ remain distinct in characteristic
$q$. For fixed $y$ and fixed indices of the $T_j^*$, the
resulting triples run once through
\[
 \left\{(u_1,u_2,u_3)\in(G_N^n)^3:
                         \sum_i u_i=y-\sum_j z_j\right\},
\]
since $U_2,U_3$ reduce bijectively and determine $u_1$.
This is the finite additive decomposition on $F$ over the
product of the $T_j^*$ and the diagonals for $y$. The
diagonals have value
\[
 nmbW(K_y)+nAbW(K_y\vee\{VD\})=P_y+nAb\Delta_V .
\]

By the last line of \eqref{lowgoals}, after reduction
$\sum_j(z_j-\beta_j o_j)$ is determined on $F$ in every
preserving extension. Equation~\eqref{finreplace} therefore
preserves the value when we replace the sum by
\begin{equation}\label{carrychanged}
             y-\sum_j\beta_j o_j\pmod{\mathfrak q^N}.
\end{equation}

Reduction of the integral summands precedes replacement
because \eqref{lowgoals} gives determination in $G_N^n$.

To realize the new decomposition, adjoin an independent
factor at each position. Starting with the diagonals for
$y$, decompose $Y_0$ in $G_m^n$ on the three segments
defining $F$. Call the result $A_m$. With $-Y_0$ on $K_y$,
the four summands run through all zero-sum quadruples,
independently of $Y_1$. By the baseline formula of
Section~\ref{finsec},
\[
 \begin{aligned}
 J(A_m)&=nAb\big(W(K_y)+\Delta_V\big)
         +nmb\big(S_D+W(K_y)-I_0\big)\\
       &=P_y+nAb\Delta_V+nmb(S_D-I_0).
 \end{aligned}
\]

For $m\le j<N$ write $V_i^{(<j)}\in\operatorname{Dig}_j^n$ for
the three truncations through position $j-1$. Put
\begin{equation}\label{carryprocess}
 \begin{aligned}
 C_j&=\frac{y-\sum_{m\le l<j}\beta_l o_l
                        -\sum_i V_i^{(<j)}}{\beta_j}\in\OO^n,\\
 A_{j+1}&=(A_j\otimes T_j^*)[\bar C_j-\bar o_j\,;\mathcal K_D].
 \end{aligned}
\end{equation}
The brackets denote a joint additive decomposition in
$\F_q^n$ and the bars reduction modulo $\mathfrak q$.
The initial decomposition gives
$\sum_i V_i^{(<m)}\equiv Y_0\equiv y\pmod{\mathfrak q^m}$,
so $C_m$ is integral and includes the full carry from
the first $m$ digits. For the three next digit vectors
$u_{i,j}\in\{0,\ldots,q-1\}^n$ we have
\[
 \begin{aligned}
 V_i^{(<j+1)}&=V_i^{(<j)}+\beta_j u_{i,j},\\
 C_{j+1}&=\frac{C_j-o_j-\sum_i u_{i,j}}{\beta_{j+1}/\beta_j}.
 \end{aligned}
\]
Since $(\beta_{j+1}/\beta_j)=\mathfrak q$,
\[
 C_{j+1}\in\OO^n
 \quad\Longleftrightarrow\quad
 \sum_i\bar u_{i,j}=\bar C_j-\bar o_j\quad\text{in }\F_q^n .
\]
There are $q^{2n}$ choices at each step. Since
\[
 \beta_N C_N=y-\sum_{m\le j<N}\beta_j o_j-\sum_i V_i^{(<N)},
\]
the sole condition at the last step, $C_N\in\OO^n$, is
\eqref{carrychanged}. Conversely, reducing any such triple
successively modulo $\mathfrak q^j$ recovers each step.
The resulting bijections act on the three summands
separately and on the central index. Hence $J(T^+)\ge J(A_N)$.

\subsection{Comparison of the bounds}\label{ss:comparison-of-the-bounds}

\sectionopening{In this subsection, we sum the increments from
the decomposition in Section~\ref{finsec} and compare with
the upper bound for the integral tensor.}

\begin{lemma}[Lower bound from the successive carries]\label{carrygainlemma}
For the graph tensor \eqref{carryexact}, with the independent
factors of Propositions~\ref{lowdigit} and~\ref{highdigit}
and the schedule \eqref{lowschedule}, we have
\begin{equation}\label{carrygain}
 \frac{J(T^+)-H(T)-\sum_j\mathcal B_j}{n}
 \ge Ab\Delta_V-mb I_0-O(1)
      -\sum_{j=m}^{N-1}(b_j+\epsilon_j/\tau_j+\tau_j b I_F).
\end{equation}
The sum on the right is $O(1)$, and that side is at least
$(b\Delta/100)\lfloor\sqrt{\log m}\rfloor-O(1)$,
uniformly in $m,n$ and the pairs in \eqref{lowtile}.
\end{lemma}
\begin{proof}
In \eqref{carryprocess}, $C_j$ is determined on $A_j$
before adjoining $T_j^*$. Apply Lemma~\ref{finpast} with
$u=\bar C_j$, $x=\bar o_j$, $\tau=\tau_j$ to obtain
\[
 \begin{aligned}
 R_{A_j\otimes T_j^*}(\bar C_j-\bar o_j\,;F)
 &\ge \tau_j^{-1}R_{T_j^*}(\bar o_j;\tau_jF)-n\tau_j b I_F\\
 &\ge n(bI_F-\epsilon_j/\tau_j-\tau_j b I_F).
 \end{aligned}
\]
Adding the baseline $nb(S_D-I_F)$ gives
\[
 J(A_{j+1})-J(A_j)-J(T_j^*)
       \ge n(bS_D-\epsilon_j/\tau_j-\tau_j b I_F).
\]
Sum from $j=m$ to $N-1$ and use the first line of
\eqref{lowgoals} and $J(T^+)\ge J(A_N)$. This gives
\[
 \begin{aligned}
 J(T^+)&\ge P_y+nAb\Delta_V-nmbI_0+nNbS_D\\
 &\quad+\sum_j\big(H(T_j)+\mathcal B_j
           -n(b_j+\epsilon_j/\tau_j+\tau_j b I_F)\big).
 \end{aligned}
\]
Subtracting \eqref{carrycost} cancels $P_y$ and $nNbS_D$
exactly, giving \eqref{carrygain}. In particular the
remaining contribution of the exact difference is $O(n)$, by
$|\operatorname{im}U_1|\le (C q^N)^n$ with $C$ independent
of $m,n$.
For $m\le j<j_0$ we have $\tau_j=m^{-50}$ and
$b_j,\epsilon_j\ll m^{-100}$. For $j_0\le j<N$ put
$r=N-j$, so $\tau_j=(b_*+r)^{-2}$ and
\[
 b_j+\epsilon_j/\tau_j+\tau_j b I_F
       \ll (b_*+r)^{-2}+m^{-200}\big(1+(b_*+r)^2\big).
\]
Thus the sum is bounded by a constant times
\[
 Nm^{-50}+\sum_{r=1}^{\infty}(b_*+r)^{-2}
               +Nm^{-200}\big(1+(b_*+N)^2\big)=O(1).
\]
By \eqref{lowangle}, $mb I_0\le2bm^{-9}=o(1)$.
Finally $\Delta_V\ge V\Delta=\Delta/100$. Neither
\eqref{carrycost} nor \eqref{carrygain} involves $L^\circ$
or $L$. The estimates use only the fixed field data and
$b_*$ once the thresholds in \eqref{lowschedule} hold.
\end{proof}

\subsection{Verification by finite polyhedral calculations}
\label{finiteapplication}

\sectionopening{In this subsection, we verify the local hypothesis
of Section~\ref{uppersec} by the finite calculation of
Section~\ref{directcells}.}

\begin{lemma}[Finite calculation for the integral indices]\label{carrypoly}
Under the hypotheses of Lemma~\ref{carrygainlemma} fix a
choice of $p,v,w,l$ as in \eqref{uppertest}. For the exact
index set of $T$, the two initial bounds of
Section~\ref{directcells} in normalized coordinates give,
for each coordinate $y^{(h)}$ of $y$,
\[
 \mathcal D_m([y^{(h)}])\subseteq B,\qquad B\cap\{s=1\}=\varnothing
\]
by a finite calculation on the ordinary plane. Under the
strip and depth hypotheses of Corollary~\ref{vthreeplane},
Theorem~\ref{directstrip} then gives \eqref{atomdec} on the
whole strip, with order $m$.
\end{lemma}
\begin{proof}
\emph{Calculation in normalized coordinates.}
Use the inverse Frobenius before reduction, as in
Section~\ref{lowsec}. Write $P$ for the normalized variable.
For this first assertion take as initial bounds
\[
 \begin{aligned}
 \mathcal D_m(f)&\subseteq\{P:h_U(P)\le3/4\},\\
 \mathcal D_1(h_w(x_i))&\subseteq
 \R^2\setminus\{P:ls(P)\in\operatorname{int}S_i,\
                                  v_i s(P)>3/4\},
 \end{aligned}
\]
with the notation of Corollary~\ref{vthreeplane}.
Only the bounding sets must be polyhedral. Their verification
may use sectors, balls and strict inequalities.

For each expression $x$ use bounds
$\mathcal D_i(x)\subseteq B_i(x)$ at every $1\le i\le m$.
Intersect the bound at each level with all higher ones,
so $B_i(x)\subseteq B_{i+1}(x)\subseteq B_m(x)$ for $i<m$.
For a product take
\[
 B_i(xy)=\bigcup_{\substack{a_1,a_2\ge0\\ a_1+a_2<i}}
     \big(B_{a_1+1}(x)+B_{a_2+1}(y)\big).
\]
For the chosen nested bounds define
\[
 b_x(P)=\max\bigl(\{0\}\cup
      \{r:1\le r\le m,\ P\notin B_r(x)\}\bigr).
\]
For $1\le r\le m$ we have
$b_x(P)\ge r$ precisely when $P\notin B_r(x)$.
This number records only what the chosen sets prove. Enlarging
a set may lose an exclusion, whereas intersecting with a second
valid bound preserves it. In particular, each witness to
$P\in B_i(xy)$ satisfies
\begin{equation}\label{finitewitness}
 \begin{aligned}
 P&=P_1+P_2,\qquad
 P_1\in B_{a_1+1}(x),\quad P_2\in B_{a_2+1}(y),\\
 b_x(P_1)+b_y(P_2)&\le a_1+a_2<i .
 \end{aligned}
\end{equation}
Both points belong to the corresponding level-$m$ bounds.
Thus we need only consider such pairs when excluding $P$.
For example, if $b_x\ge r$ and $b_y\ge1$ everywhere, the
product has $b_{xy}\ge\min(m,r+1)$ everywhere. With $b_y\ge0$
we still retain $b_{xy}\ge r$ for $0\le r\le m$.

\emph{Induction for the lower positions.}
For each main component $z$ of degree $i$ put
\[
 C_z=\{P:h_z(P)\le3/4\},\qquad
 T_z=\{P:|s(P)/i-1/m|\le3(12m-d_z)\chi\}.
\]
Write $B_r^z=B_r([Z_z])$ coordinatewise. We construct bounds
satisfying simultaneously
\begin{equation}\label{finitebandinvariant}
 B_m^z\subseteq C_z,\qquad B_i^z\cap T_z=\varnothing .
\end{equation}
At every level intersect the calculated bound with $C_z$
using the vertex data of $z$. Hence it suffices to exclude
$P\in C_z\cap T_z$ at level $i$. For an immediate predecessor
$x$ of degree $e$, the inequality $d_x\le d_z-1$ gives
\[
 \left|\frac{s(P_x)}e-\frac{s(P)}i\right|\le3\chi
 \quad\Longrightarrow\quad
 \left|\frac{s(P_x)}e-\frac1m\right|
 \le3(12m-d_z+1)\chi\le3(12m-d_x)\chi .
\]
Thus $P_x\in T_x$ and the induction hypothesis gives
$b_{[Z_x]}(P_x)\ge e$.

Initially $i=1$ and $Z=A_0+\alpha Y$. The estimates following
\eqref{lowband} give, throughout $T_z$,
\[
 \operatorname{dist}(ls,\R\setminus(L/m))\ge\tfrac12m^{-17},
 \qquad 10ms\ge5>3/4 .
\]
The level-one initial bound in the normalized coordinates
therefore misses $T_z$. For a signed sum take the union of
the bounds of its summands at each level and intersect with
$C_z$. Each predecessor has degree $i$ and we take $P_x=P$,
so every level-$i$ set in the union misses $T_z$.

For a decomposition $u=\sum_{z'}z'$ use the identity for the
corresponding $Z$-coordinates obtained by subtracting the other
summands. With $B_r^u$ the bound before decomposition take
\[
 B_r^z=C_z\cap\left(B_r^u\cup\bigcup_{z'\ne z}C_{z'}\right).
\]
On $C_z\cap T_z$ we have $h_z(P)<1$ and
$\mathcal R_j^{-1/4}\le s(P)\le2$. The separation estimates
following Lemma~\ref{packrestrict} give
$h_{z'}(P)\ge\mathcal R_j^2>3/4$ for all other summands.
For a degree-preserving decomposition of a preceding main
component we also have $P\in T_u$, so $P\notin B_i^u$.
For selection from a product we verify this last exclusion
directly below.

For a permutation take the union of the product bounds for
the indicator times the corresponding input coordinate.
In a witness for any one term write $P=P_1+P_x$ with $P_1$
assigned to the indicator. Its vertex bound gives
\[
 \mathcal R_j^{1200}|s(P_1)|\le h_S(P_1)\le3/4,
 \qquad
 |s(P_x)/i-s(P)/i|\le3/(4\mathcal R_j^{1200})<3\chi .
\]
The input has degree $i$, so its contribution alone is at
least $i$ in \eqref{finitewitness}, a contradiction.

Finally suppose $z$ is selected from $u=xy$ with degrees
$1,i-1$. Since $Z_u=Z_xZ_y$, a witness for $P\in B_i^u$
has $P=P_x+P_y$ with $P_x\in C_x$ and $P_y\in C_y$.
For $P\in C_z\cap T_z$ the hypotheses of
Lemma~\ref{packrestrict} hold as in the proof of \eqref{lowband}.
Writing $s_x=s(P_x)$ and $s_y=s(P_y)$ gives
\[
 |s_x-s/i|\le65s\chi/64\le130\chi/64<3\chi,
 \qquad
 |s_y/(i-1)-s/i|=|s_x-s/i|/(i-1)<3\chi .
\]
Thus $P_x\in T_x$ and $P_y\in T_y$, whence
\[
 i=1+(i-1)\le b_{[Z_x]}(P_x)+b_{[Z_y]}(P_y)
          \le a_1+a_2<i .
\]
This excludes the product and completes the selection step.
At degree $m$, $T_{\rm out}$ contains $s=1$. Multiplication
by the residue scalar of $\beta_j/\alpha^m$ preserves the
exclusion by the scalar rule. This proves the required
level-$m$ assertion for each lower position.

For the higher positions write $w$ for the selected
product component as in Section~\ref{highsec}. Use one pair
$J_t,1-J_t$ for each cut $F_t=0$ throughout the calculation.
The common finite arrangement in the proof of
Theorem~\ref{directstrip} allows all these cuts together.
The translation in \eqref{hightranslate} uses polynomial
identities on the original index set. The inverse of
$1+\nabla_{\mathbf c}\mathcal J$ in \eqref{highoperator}
is a finite sum. Since $S_L$ preserves homogeneous degrees
and the maps are linear over the residue field $k$,
\[
 (\nabla_{\mathbf c}\mathcal J)^i S_L
       =S_L(\nabla_{L\mathbf c}\mathcal J)^i,\qquad
       \mathcal K_{\mathbf c} S_L=\mathcal K_{L\mathbf c}.
\]
For the three intervals in Section~\ref{highsec} write
$L^{(1)}_\pm,L^{(2)}_\pm$ for the maps at $s=v/4,2$,
respectively, with $v$ the degree increment there. Use
\[
 L^{(1)}_-+L^{(2)}_-L^{(1)}_+
              +L^{(2)}_+L^{(1)}_+=\operatorname{id}.
\]
Thus \eqref{highsign} and \eqref{highpair} follow by the
ring identities and these linear operations. The initial
vertex bounds give \eqref{highletter} on $B_m$ for all
translation entries. For weighted sums take unions at
each level, retaining both closed sides at equality.

For a term with a lower entry, use the elimination of
Section~\ref{highsec}. At $t=|\lambda|>0$, take for
$1\le i\le m$
\[
 \begin{aligned}
 \mathcal V_\lambda
   &=J_t\mathcal G_\lambda+(1-J_t)\mathcal A_\lambda,\\
 B_i(\mathcal V_\lambda)
   &=\big(B_i(\mathcal G_\lambda)\cap\{F_t\le0\}\big)\\
   &\quad{}\cup\big(B_i(\mathcal A_\lambda)\cap\{F_t\ge0\}\big).
 \end{aligned}
\]
Here $B_i(\mathcal A_\lambda)$ is the union of the product
bounds for $\mathbf e^{\nu'}\mathcal N_{\lambda,\nu'}$.
For $r'=|\nu'|\ge1$ each eliminated entry contributes
at most $v/3$ to $F_{t+r'}$, and the coefficient contributes
at most zero. Thus on the second set
\[
                 r'v\ell=F_{t+r'}-F_t\le r'v/3 .
\]
For $B_i(\mathcal G_\lambda)$ take the product bounds
from $-\nabla_0\mathcal V$. In a decrease from $t+h$
to $t$, the higher coefficient uses a level at most $m$
and the $h$ entries add at most $h\eta$ to $\ell$.
Descending from the empty sums at $D_0$ gives
$\ell\le1/3+(D_0-t)\eta$ on every $B_i(\mathcal V_\lambda)$.
At zero put $B_i(\mathcal X_0)=B_i(\mathcal G_0)\cup
B_i(\mathcal A_0)$ by \eqref{highpair}. Then
\[
 B_i(\mathcal X_0)\cap\{F_0\ge0\}
       \subseteq\{\ell\le1/3+(D_0+1)\eta\}
       \subseteq\{\ell<0.89\},
\]
which excludes $E_w\subseteq\{F_0\ge0,\ \ell>0.89\}$.

An upper piece forces $s>1.1$. The partition of labels in
\eqref{labelleddecrease} applies here as well, since it uses
only the polynomial identity and the common linear maps.
If all $m$ distinguished entries are middle pieces, each has empty level-one
bound by \eqref{highinterior} and the two cuts. Multiplying
by them successively gives an empty last bound, since
the intervening half-plane maps only shrink the bounds.
The first term on the right of \eqref{highsign} starts
with $\ell\le2L_{\rm geom,j}^{-8}$ after the cut on $y$,
so its last bound misses $E_w$ by \eqref{highscale}.

To compare the integral and formal coefficients put
$\mathcal Y=\mathcal X-\widehat{\mathcal X}$ and
$\mathcal Z=\mathcal N-\mathcal J\widehat{\mathcal X}$.
Use $\mathcal Y=-\nabla_{\mathbf a}\mathcal Z$ and, for
$t=|\lambda|>0$, take
\[
 \begin{aligned}
 B_i(\mathcal Z_\lambda)
    &=\big(B_i(\mathcal Y_\lambda)\cap\{F_t\le0\}\big)\\
    &\quad{}\cup B_i((1-J_t)\mathcal N_\lambda)
        \cup B_i(J_t(\mathcal X_\lambda-\mathcal N_\lambda)).
 \end{aligned}
\]
The last two bounds lie in $|P|\le1/Z$ by intersection
with the opposite closed sides of the cut. At $D_0$ the
bounds for $\mathcal Y_\lambda$ are empty. A decrease by
$h$ adds at most $h\eta$ to $\ell$ on the bounds for
$\mathcal Z$ at degree $t+h$. Thus descending induction
gives $\ell\le(D_0-t+1)\eta$ at every level for
$\mathcal Y_\lambda$ and, when $t>0$, for $\mathcal Z_\lambda$.
In particular $B_m(\mathcal Y_0)$ misses $E_w$.
The complementary terms $E_{h,1},E_{h,2}$ are excluded
there by their vertex bounds. For $w-\sum_h w_h b_h y$
the complementary summands of $xy-w$ are excluded in
the same way, and the bound for $(x-x^+)y$ satisfies
$F_0\le2CL_{\rm geom,j}^{-10}<0.9/(4q)$. Substitution in
\eqref{highsign} and \eqref{highadjust} now excludes $E_w$
from the last bound for $[z_w]$. The retained vertex bounds
exclude the rest of $0.9\le s\le1.1$.

Write $B^{(j)}=B_m([z_j])$ for the last bound after
permutation and reduction. For $j<j_0$ the final band in
\eqref{lowband} already contains $s=1$ after permutation.
For $j\ge j_0$ the permutation indicators shift $s$ by at most
$3/(4\mathcal R_j^{1200})<0.1$. Since the preceding bound
misses $0.9\le s\le1.1$, in either case
$B^{(j)}\cap\{s=1\}=\varnothing$. The support inequality for $K_y$
and \eqref{carryexact} give, coordinatewise,
\[
 \mathcal D_m([y])\subseteq
 \{h_{K_y}\le3/4\}\cap
 \left(\bigcup_j B^{(j)}\ \cup\,
       \bigcup_{i=1}^3\{P:D_i\cdot P\le3/4\}\right).
\]
For $s=1$ and $h_{K_y}(P)\le3/4$ we have $D_1\cdot P=1$
and $D_2\cdot P,D_3\cdot P\ge5/4$, so the intersection misses
this line. The arrays in \eqref{highsubsetrec}, the
expansions through degree $D_0$ and the lists of cuts
are all finite at fixed data.
This proves the first assertion.

\emph{Passage to the strip.}
Now assume the strip and depth hypotheses of
Corollary~\ref{vthreeplane}, with $I=[a_1,a_2]$ and
$0<G\le3a_1/4$. Fix $\sigma\in I$ and write $P=\sigma Q'$. For a function
given at the vertices of $U$ the initial bound at every
level in the $Q'$ coordinates follows from
\[
 h_U(\sigma Q')\le G\le3\sigma/4
       \quad\Longrightarrow\quad h_U(Q')\le3/4.
\]
For the order-one bound use the depth hypothesis on
$ls(Q')\in\operatorname{int}S_i,\ v_i s(Q')>3/4$. There
\[
          L_i(p\sigma Q')\ge p\sigma v_i s(Q')>pG .
\]
These give the two initial bounds of Section~\ref{directcells}.
Dilation by $\sigma$ transfers the regions and the cutting
hyperplanes to the original coordinates and preserves
Minkowski sums.
In particular $\sigma(B_1+B_2)=\sigma B_1+\sigma B_2$,
and $\sigma B$ misses $s=\sigma$ since $B$ misses $s=1$.
Thus for every $\sigma\in I$ the calculation has the same
order $m$. By Theorem~\ref{directstrip} it gives
\eqref{atomdec} on the entire strip in each application of
Proposition~\ref{matchfacets}. This replaces the local
implication \eqref{uppertest} in Corollary~\ref{atomstrip}.
Only the ordinary plane is used in this calculation.
The assertion including infinite vertical directions follows
separately from \eqref{lowgoals} and \eqref{carryexact}.
\end{proof}

\subsection{The estimate at a variable digit order}\label{ss:the-estimate-at-a-variable-digit-order}

\sectionopening{In this subsection, we state the estimate from
the preceding construction in the form used in
Sections~\ref{bridgepositive} and~\ref{mixmeasure}.}

\begin{proposition}[Digit estimate at a variable order]\label{carryfree}
Fix $K,q,\mathfrak q,d,b,\delta,\xi$ as in
Section~\ref{ss:weights}, with $q\ge1000$.
At each $X$ take any power $m$ of $q$ in
\eqref{upperorder}. Use the pair $H,J$ of
Lemma~\ref{simultower} and the field and generators of
Section~\ref{lowsec} at this order. Let $L^\circ,L$
be finite unions of closed intervals satisfying
\eqref{lowtile}, with a fixed implied constant in the
component bound. Put $A=\lfloor\sqrt{\log m}\rfloor$.

For all sufficiently large $X$ there exist graph tensors
$T,T^+$ on a common number $n$ of coordinates with the
residue and exact indices of Section~\ref{uppersec} and
$V=1/100$. They satisfy the size, tiling and local polynomial
conditions of that section, including \eqref{upperbudget}
and the normalized finite criterion of Corollary~\ref{vthreeplane}.
They also satisfy \eqref{uppertest}. With $\mathcal B=\sum_j\mathcal B_j$
and $U_{\rm low}$ as in \eqref{upperold},
\begin{equation}\label{carryfreesummary}
 \begin{aligned}
 H_*&\le (m+A)b/d+O_{K,q}(1),\\
 U_{\rm low}&\le n m^{2+60\xi},\\
 J(T^+)-H(T)-\mathcal B
     &\ge n\big((b\Delta/100)A-O(1)\big).
 \end{aligned}
\end{equation}
The constants and threshold for $X$ are uniform in the
allowed digit orders and interval pairs. The common $n$
may depend on the data at $X$. The estimate uses $L^\circ,L$
only through \eqref{lowtile} and precedes the choice of
dilation centers and their intervals.
\end{proposition}

\begin{proof}
Uniformly in the allowed orders, $m\to\infty$ as
$X\to\infty$ and
\[
 p\ge Xm^{-5\xi}\quad\Longrightarrow\quad
 \frac{p}{m}\ge Xm^{-1-5\xi}
 \ge X^{1-(1/2-\delta/2)(1+5\xi)}\longrightarrow\infty .
\]
Hence every prime in \eqref{uppertest} exceeds $m$.
Use the field of Section~\ref{lowsec} throughout this
construction. It has $m^4\le Q<m^8$ and is unramified
over $K$ at these odd primes.

At the lower positions, Proposition~\ref{lowdigit} uses
the separation in \eqref{lowtile} for each $l\in L^\circ$. Thus
\[
 |mls-l|\le36m^{1+\xi}m^{-50}<m^{-16}
    \quad\Longrightarrow\quad ls\in\operatorname{int}(L/m).
\]
The covering and logarithmic length for $L/m$ follow
by dilation from those for $L$.
At the higher positions \eqref{highinterior} uses
$l\in L^\circ\subseteq[m^{-\xi},m^\xi]$ and $m^4\le Q<m^8$.
For $N=\lfloor m^{1+2\xi}\rfloor$, $r_0=\lfloor m^\xi\rfloor$
and each fixed $C\ge0$, the coefficient and width estimates use
\[
 \begin{aligned}
 \frac{m^{1+\xi}\log m}{N}
     &\ll m^{-\xi}\log m=o(1),\\
 \frac{m^{1+\xi/4}(\log m)^C}{mr_0}
     &\ll m^{-3\xi/4}(\log m)^C=o(1).
 \end{aligned}
\]
Here $C=5$ suffices. These estimates are uniform in
\eqref{upperorder}.
All remaining degree, support and denominator estimates in
Propositions~\ref{lowdigit} and~\ref{highdigit} depend on
$m$ and the fixed field data.

At fixed $X,m$ choose one $n$ above all thresholds in
\eqref{lowschedule}. Only finitely many geometries enter,
none depending on $L^\circ,L$. The estimates after division
by $n$ are independent of its choice. By \eqref{lowtile}
and the two propositions, the number of auxiliary functions
divided by $n$, the component counts, $v_i$ and $1/s_i$
are polynomially bounded in $m$. Thus we may take $C_0=2$
in Section~\ref{uppersec} for large $m$. Adding the two
angular estimates gives \eqref{upperbudget}.
Hence \eqref{upperold} gives the bound on $U_{\rm low}$
uniformly in all additional elementary
systems. The exact identity \eqref{carryexact} and the
orders in \eqref{lowgoals} imply \eqref{uppertest}, with
the finite alternative supplied by Lemma~\ref{carrypoly}.

The bound on $\operatorname{Dig}_{m+A}$ gives the first estimate
of \eqref{carryfreesummary}, with coefficient $c=b/d$
exactly. The auxiliary lists at distinct positions are
disjoint, so their contributions sum to $\mathcal B$.
Lemma~\ref{carrygainlemma} and $\Delta_V\ge\Delta/100$ give
\[
 J(T^+)-H(T)-\mathcal B\ge n(Ab\Delta_V-O(1))
                   \ge n\big((b\Delta/100)A-O(1)\big).
\]
\end{proof}

\Needspace{9\baselineskip}
\part{Covolumes, prime sums and zeros}\label{part:analytic}

\section{The tensor bound for the normalized logarithmic index}\label{bridge}

\sectionopening{In this section, \eqref{carrygain} and the
two interpolation estimates of Section~\ref{uppersec} yield a
coefficient array of large total degree. We use
\eqref{matchlocal} and the product formula on this one array
to bound a weighted sum of local orders. The cardinalities
in Section~\ref{sec:lattice} then give an upper bound for
the normalized logarithmic index. Separately, we use the
individual orders to construct an integral image.}

Take $K,q,\mathfrak q,d,\delta,\xi,b,m$ as in
Section~\ref{sec:notation}, with $q\ge1000$. Fix
$h\in G$ and $\theta=h^{-1}$. At the original multiplicity
$m$ assume \eqref{lowtile} for finite unions $L^\circ,L$
of closed intervals, with $|L^\circ|_{\log}\ge b-m^{-3}$.
Let $\mathcal H\subseteq[m^{-\xi},m^\xi]$ have closed
interval components satisfying
\[
  \#\pi_0(\mathcal H)\asymp\log m,\qquad
  |I|_{\log}\ge\ell_0>0\quad(I\in\pi_0(\mathcal H)).
\]
The constants in these conditions are fixed. We assume
no estimate of the form \eqref{upperprime}.

For the lattice $\Lambda_s\subseteq L_0$ of
Section~\ref{sec:lattice}, keep $R=\operatorname{rank}_{\OO}L_0
=q^{3m}$ throughout and put
\[
 \mu_s=\frac{\log[L_0:\Lambda_s]}{dR},\qquad
 M=q^{\lfloor(1/2-\delta/2)\log X/b\rfloor},\quad
 u=M/m,\qquad A_*=\lfloor\sqrt{\log M}\rfloor .
\]
The two powers of $q$ satisfy
\[
 q^{-1}X^{1/2-\delta}\le m\le M\le X^{1/2-\delta/2},
 \qquad u^{-1}\le qX^{-\delta/2},\qquad
 \log M\asymp\log m\asymp\log X .
\]
For large $X$, $u$ is a power of $q$ with
$0\le\log_q u=O(\log X)<3m$, so $u\mid R$.

\begin{theorem}[The normalized logarithmic index]\label{bridgebound}
Outside a set of $O(\sqrt{\log X})$ components of $\mathcal H$,
each component contains a dilation $s$ satisfying
\begin{equation}\label{bridgescalar}
 \mu_s\le t_m+O\big(X^{-\delta/2}\sqrt{\log X}\big).
\end{equation}
The exceptional components may be chosen simultaneously
for all $\theta\in G$. The dilation may depend on $\theta$.
The implied constants may depend on $K,q,\delta,\ell_0$
and the fixed constants in the interval hypotheses.
\end{theorem}

Sections~\ref{bridgepositive}--\ref{bridgemean} prove
Theorem~\ref{bridgebound} under the separation condition
$m^{-16}$. In Section~\ref{bridgeroute},
Corollary~\ref{bridgeimage} gives the integral image
with a prescribed congruence.

For the prime sums, Section~\ref{mixmeasure} uses
Lemmas~\ref{bridgeideal}--\ref{bridgecomparison} directly.
There we obtain the local orders with separation $M^{-16}$
at order $M$. The comparison with the index at order $m$
uses only the ranges of $s_i,L^\circ$ in
Section~\ref{ss:weights}.

\subsection{A lower bound for the total degree}
\label{bridgepositive}

\sectionopening{In this subsection, we apply the estimate
for successive carries in Section~\ref{carrysec} at
multiplicity $M$. Upper bounds for the last two groups
of intervals give a lower bound for the total degree
in the first group.}

\paragraph{The two multiplicities.}
Use $M$ as the free digit parameter of \eqref{upperorder}
in Sections~\ref{uppersec} and~\ref{lowsec}--\ref{carrysec},
with $\xi=\delta/1000$. Keep the lattice, its rank,
$\mathcal H$ and $L^\circ,L$ at order $m$. Use
\eqref{lowschedule} at $M$ for each digit and choose
$M_{\rm mesh}$ in \eqref{uppercore} separately after
fixing $X,M$.

At order $M$ the original sets satisfy
\[
 \begin{gathered}
 L^\circ\subset L\subset [m^{-\xi},m^\xi]
       \subseteq[M^{-\xi},M^\xi],\qquad
 \operatorname{dist}(L^\circ,\R\setminus L)\ge m^{-16}\ge M^{-16},\\
 |L|_{\log}=b,\qquad \bigcup_{a\in\Z}q^a L=(0,\infty),\qquad
 \#\pi_0(L)+\#\pi_0(L^\circ)\ll_q m^2\le M^2,\\
 0\le M(b-|L^\circ|_{\log})\le Mm^{-3}
             \ll_q X^{-1+5\delta/2}=o(1).
 \end{gathered}
\]
Thus \eqref{lowtile} and the length condition
\eqref{upperlength} of Lemma~\ref{upperlater} hold at $M$.
We also have
\[
 XM^{-5\xi}>M,\qquad
 \frac{M^{2+61\xi}}X
       \le X^{-\delta+(1/2-\delta/2)61\xi}=o(1).
\]

Apply Proposition~\ref{carryfree} with
$N=\lfloor M^{1+2\xi}\rfloor$ and $A=A_*$. The graph tensor
over the corresponding $F_e$ satisfies the finite criterion
of Corollary~\ref{vthreeplane} at order $M$ as well as
\eqref{uppertest}, and the auxiliary functions satisfy the size
and covering conditions, including \eqref{uppertile}.
With $\mathcal B=\sum_j\mathcal B_j$, equations
\eqref{carryexact}, \eqref{upperold} and \eqref{carrygain},
as collected in \eqref{carryfreesummary}, give
\begin{equation}\label{bridgegraph}
 \begin{aligned}
 H_*&\le (M+A_*)b/d+O_{K,q}(1),\\
 U_{\rm low}&\le nM^{2+60\xi},\\
 J(T^+)-H(T)-\mathcal B
    &\ge n\big((b\Delta/100)A_*-O(1)\big).
 \end{aligned}
\end{equation}
Here $U_{\rm low}$ bounds the auxiliary contribution on
every corrected homogeneous component. The construction
through \eqref{bridgegraph} uses only the interval conditions
at $M$ and is independent of $\mathcal H$.

\paragraph{The three groups of centers.}
In Lemma~\ref{uppercentral} fix the parameters of
\eqref{uppercore} with $r_0<\ell_0/4$ in the first group.
Let $\rho_1,\rho_2,\rho_3$ be the
logarithmic radii of the central intervals. With $X$ and
these radii fixed, take $M_{\rm mesh}$ as in
Section~\ref{uppersec}. Put
\[
 C_1=8b/\rho_1,\qquad B_1=\lceil C_1 A_*\rceil
       \ll\sqrt{\log m}=o(\#\pi_0(\mathcal H)).
\]
Choose any $B_1$ distinct components of $\mathcal H$.
We prove \eqref{bridgescalar} in at least one of them,
uniformly in the choice.

Let $S_1>\cdots>S_{B_1}$ be the geometric midpoints of
the chosen components scaled by $X^{-1}$. Then
\[
 \log(S_l/S_{l+1})\ge\ell_0\quad(1\le l<B_1),\qquad
 [S_le^{-r_0},S_le^{r_0}]\subseteq X^{-1}\mathcal H .
\]
Each interval stays in its own component. The central intervals
are disjoint and lie below $M^{-\xi}$, since
$e^{\rho_1}m^\xi/X<M^{-\xi}$ for large $X$.

At each $S_l$ take all $n$ elementary systems of depth $1/2$.
For each originally active affine piece $i$ choose $s_{*,i}$
as in Section~\ref{uppersec}. Write $s_i=Xs_{*,i}\in\mathcal H$
for the dilation and put $P_\pm=Xm^{\pm2\xi}$. Then
\[
 p s_{*,i}\in L^\circ
 \quad\Longleftrightarrow\quad s_i p/X\in L^\circ
 \quad\Longrightarrow\quad P_-\le p\le P_+ .
\]
We have $P_-\ge XM^{-2\xi}>XM^{-5\xi}$. For large $X$
every prime in $[P_-,P_+]$ is unramified in $K$, hence
also in $F_e$ since the cyclotomic conductor is a power
of two. Thus $\{p:ps_{*,i}\in L^\circ\}=\mathcal P_{s_i}$.
At each $w\mid v$ with $\Frob_v=\theta$ the assignment has
multiplicity $M$ on the same primes that define the lattice
at order $m$.

To apply Lemma~\ref{upperlater}, observe that
\[
 \frac{B_1\rho_1}{4d}\ge\frac{2b A_*}{d}
                \ge1+H_*-Mb/d,\qquad
 \frac{B_1\rho_1}{\log\log M}\longrightarrow\infty ,
\]
since $H_*\le Mb/d+bA_*/d+O(1)$ by \eqref{bridgegraph}.
The lemma supplies two more groups with
\[
 B_2=\lceil(\log M)^2\rceil,\qquad B_3=O_{K,q,\rho_3}(M).
\]
Every $z_j=h(y_j)$ has a representation at depth at least
$Vs$ on a common interval satisfying \eqref{upperratio}.
For groups two and three take the prime limits in $K$
at fixed $X$ after choosing the preceding intervals.

Put $R_g=B_{g-1}\rho_{g-1}/(4d)>0$ for $g=2,3$.
For the respective increments $B_t^{(g)}$,
Lemma~\ref{upperlater} and Corollary~\ref{simulprefix} give
\[
 \frac1n\sum_{g=2,3}\limsup_{t\to\infty} B_t^{(g)}
 \ll \frac{1+B_2 e^{-R_2/2}}{R_2}
 +\frac{1+B_3 e^{-R_3/2}}{R_3}=o(1)
\]
since $R_2\gg A_*$ and $R_3\gg(\log M)^2$.

Subtract the corresponding reference terms from each
increment. Denote the auxiliary increment by $L_t^{\rm low}$
and the further increment from the first $l$ centers of
group one by $B_{t,l}$, $0\le l\le B_1$, with $B_{t,0}=0$.
Here $p_t,p_t^+$ denote the normalized suprema before
subtraction of the sum $D_t$ of all reference terms. By
Lemmas~\ref{upperexactbound} and~\ref{upperresbound},
\[
 \begin{aligned}
 p_t-D_t&=H(T)+L_t^{\rm low}+B_{t,B_1}+B_t^{(2)}+B_t^{(3)},\\
 \limsup_t(p_t^+-p_t)&\le2Vn/M^2,\\
 J(T^+)&\le p_t^+-D_t+
           \frac1t\sum_i(N_i^{\rm val}-1)v_i\max S_i .
 \end{aligned}
\]
In the last sum $i$ runs over auxiliary functions and
$N_i^{\rm val}$ counts the values after reduction. All factors
in the sum are fixed before $t\to\infty$. At fixed $X$ put
\[
 E_{\rm low}(X)=
       \bigl(\limsup_{t\to\infty} L_t^{\rm low}-\mathcal B\bigr)_+ .
\]
It follows that
\[
 \begin{aligned}
 \liminf_{t\to\infty} B_{t,B_1}
  &\ge J(T^+)-H(T)-\mathcal B-E_{\rm low}(X)\\
  &\qquad{}-2Vn/M^2-\sum_{g=2,3}\limsup_{t\to\infty}B_t^{(g)} .
 \end{aligned}
\]
For uniformity over the first group put $D_M=(\log M)^{C_0}$.
By Section~\ref{uppersec},
$E_{\rm low}(X)/n\ll\exp(3D_M-(\log M)^{C_0+2})$.
After the limit in $t$, the total error divided by $n$ is bounded by a constant times
\[
 \exp\big(3D_M-(\log M)^{C_0+2}\big)
       +\frac{2V}{M^2}
       +\sum_{g=2,3}\frac{1+B_g e^{-R_g/2}}{R_g}
 =o(1)\quad(X\to\infty).
\]
Thus $\liminf_t B_{t,B_1}\ge J(T^+)-H(T)-\mathcal B-o(n)\gg nA_*$.
For the last two groups the constants depend on the fixed
radii. Lemma~\ref{upperlater} allows arbitrarily small centers,
so the thresholds for choosing them may depend on the
preceding intervals.

\paragraph{Selection of a homogeneous component.}
Put $c_\Delta=b\Delta/100$. For all sufficiently large $X$,
\eqref{bridgegraph} gives, for every choice of $B_1$ components,
\[
 \frac{c_\Delta n A_*}2\le\liminf_t B_{t,B_1}
 \le\sum_{l=1}^{B_1}\limsup_t(B_{t,l}-B_{t,l-1}).
\]
The sum is finite at fixed $X$. Since $B_1\le(C_1+1)A_*$,
some $1\le l\le B_1$ satisfies
\[
 \limsup_{t\to\infty}\frac{B_{t,l}-B_{t,l-1}}n
 \ge\frac{c_\Delta A_*}{2B_1}
 \ge\frac{c_\Delta}{2(C_1+1)} .
\]
In Theorem~\ref{simulmain} let $D$ consist of the new
elementary systems at $S_1,\ldots,S_l$, and let $L_{\rm last}$
denote those at $S_l$. Take $P=3S_l$. Use the assignments
of Section~\ref{uppersec} at order $M$ for all originally
active pieces. The earlier list consists of the systems
for the auxiliary functions, with the degree bounds and
tolerance $\tau$ of Lemma~\ref{upperauxiliary},
\eqref{upperold}. Take the places over
$P_-\le p\le P_+$, adding a zero assignment at one place
if necessary.

With the points $s_i$ fixed, take the tolerance
$\eta=\eta_{\rm loc}$ of Theorem~\ref{simulmain}
independently of the auxiliary nets. Put
\[
 \epsilon_X=m/P_+^2,\qquad
 0<\eta_{\rm loc}<u\epsilon_X(\log2)/2,\qquad
 a=\frac{c_\Delta}{4(C_1+1)} .
\]
Here $a$ is independent of the chosen components. For
$\kappa_0=an/(12S_l)$ and $\gamma=an/4$,
\[
 \limsup_t G_t(L_{\rm last})
 =\limsup_t(B_{t,l}-B_{t,l-1})
 \ge 2an>P\kappa_0+\gamma=an/2 .
\]
Hence $G_t(L_{\rm last})>P\kappa_0+\gamma$ for arbitrarily
large $t$. In Theorem~\ref{simulmain} first fix a sufficiently
small $c_{\rm loc}>0$, then take such $t$ sufficiently large.
The corrected homogeneous component $T_t$ on $N_t$ copies
satisfies
\begin{equation}\label{bridgek}
 \kappa=\frac{k_t}{tN_t}=\sum_{j\in D}k_j
   >\kappa_0\gg n/S_l,\qquad
 D_*=\sum_{j\in D}D_j\le
               4n\sum_{a'=1}^l S_{a'}^{-1}\ll n/S_l.
\end{equation}
Indeed, $S_l/S_{a'}\le e^{-(l-a')\ell_0}$ for $a'\le l$.
The quantities $\kappa,D_*$ and the weights $\omega_i$ in
\eqref{simuldom} may depend on $t$. The list of originally
active pieces is fixed before $t\to\infty$.

\subsection{The fractional ideal of the coefficient line}
\label{bridgedual}

\sectionopening{In this subsection, we use the simultaneous
inequalities of Section~\ref{simulsec} to define a fractional
ideal and bound the norm of its inverse. The local orders of
the inverse ideal control the weighted prime contributions.}

Fix the pair $(H,J)$ of Lemma~\ref{simultower} and a level
$F=F_e=K(\zeta_{2^e})$. Put $g=[F:K]$.
For a nonzero integral placed array $T_0$ over $F$ and
$\lambda>0$ define
\[
 \mathcal L(T_0,\lambda)=\left\{a\in F:
 \begin{array}{ll}
 a\in\mathcal O_{F,w}&(w\mid q),\\
 P_w(aT_0)\le H(T_0)&(w\nmid q\text{ finite, all }P_w)
 \end{array}\right\}.
\]

At each finite $w$, let $P_w$ range over the nonempty
set of functionals satisfying the finite-place conditions
and the upper bound for $H,\lambda$ in Lemma~\ref{simultower}.
For $w\mid p$, $p\ne q$, let $e_w$ be the ramification
index over $\Q$. Put
\[
 \Delta_w=\frac{H(T_0)-\sup_{P_w}P_w(T_0)}{\lambda}\ge0,\qquad
 l_w=\left\lfloor\frac{e_w\Delta_w}{\log p}\right\rfloor ,
\]
where the inequality follows from integrality. Set $l_w=0$
for $w\mid q$. For $a\ne0$ and $w\mid p\ne q$, the scalar
identity with $|p|_w=p^{-1}$ gives
\[
 \sup_{P_w}P_w(aT_0)\le H(T_0)
 \iff -\frac{\operatorname{ord}_w a}{e_w}\log p\le\Delta_w
 \iff \operatorname{ord}_w a\ge-l_w .
\]

\begin{lemma}[The coefficient ideal]\label{bridgeideal}
For every such $T_0,\lambda$ and every finite set $S$ of
finite places away from $q$ we have
\begin{equation}\label{bridgeheight}
 \frac1{dg}\sum_{w\in S}l_w\log\N w
 \ \le\ \sum_{w\in S}n_{w,F}\Delta_w
 \ \le\ \sum_{w\mid\infty}n_{w,F}\log F_w(T_0).
\end{equation}
Only finitely many $l_w$ are nonzero, and
\[
       \mathcal L(T_0,\lambda)=\prod_w w^{-l_w},\qquad
       I(T_0,\lambda)=\mathcal L(T_0,\lambda)^{-1}
                         =\prod_w w^{l_w}\subseteq\mathcal O_F .
\]
\end{lemma}
\begin{proof}
For $w\mid p$ we have $n_{w,F}=e_w\log\N w/(dg\log p)$.
This gives the first inequality by the definition of $l_w$.
The simultaneous choice in \eqref{simulach} satisfies all
the individual rules. Replacing each $P_w(T_0)$ by its
supremum can only decrease $H(T_0)-P_w(T_0)$. Division
by $\lambda$ gives the second inequality. Each positive
$l_w$ contributes at least $\log 2$ to the unnormalized
sum, so the bound independent of $S$ gives finite support.
The scalar identity above gives the ideal formulas.
\end{proof}

The local conditions defining the coefficient line use all
finite places away from $q$, independently of the dilation.
The ideal generated by the entries need not give this norm.

In the next two lemmas we require only
\[
 L^\circ\subseteq[m^{-\xi},m^\xi],\qquad
 s_i\in[m^{-\xi},m^\xi],\qquad
 P_\pm=Xm^{\pm2\xi},\qquad \epsilon_X=m/P_+^2
\]
for the set and the nonempty finite list of dilations.
For $P_-\le p\le P_+$, $v\mid p$, let $\mathcal E_v(s_i)$
be the set in Section~\ref{sec:lattice} at dilation $s_i$.
Take $\mathcal E_v(s_i)=\varnothing$ for
$p\notin\mathcal P_{s_i}$ and put
\[
 b_{iv}=m d_p\one_{\{p\in\mathcal P_{s_i},\ \Frob_v=\theta\}},
 \qquad
 a_{iv}=\frac{|\mathcal E_v(s_i)|}{R}.
\]

\begin{lemma}[Norm and local orders]\label{bridgeorders}
At fixed sufficiently large $X$, let $T_t$ be a nonzero
integral corrected component on $N_t$ copies as in
Lemma~\ref{simulnorm}. Suppose that, for a fixed family $D$
of new systems and a fixed $\kappa_0>0$,
\[
 k_t=tN_t\kappa,\qquad
 \kappa=\sum_{j\in D}k_j>\kappa_0,\qquad
 D_*=\sum_{j\in D}D_j,\qquad h_j\le H_*\quad(j\in D).
\]
Write $U_{\rm low}$ for the sum of the $U_j$ in
\eqref{simularch} over the earlier systems. Index the dilations
by the originally active pieces of $D$. Suppose that the
nonnegative weights $\omega_i$ satisfy \eqref{simuldom}
simultaneously for all $w\mid v\mid p$ in the range
$P_-\le p\le P_+$, where
\[
 c=c_{\rm loc}>0,\qquad
 \sigma_i(w)=u b_{iv}\log p,\qquad
 \eta=\eta_{\rm loc}\in(0,u\epsilon_X(\log 2)/2).
\]
Fix the systems, points, $c_{\rm loc}$ and $\eta_{\rm loc}$
before $t\to\infty$. Then $I_t=I(T_t,c_{\rm loc}/t)$ satisfies
\begin{equation}\label{bridgeupper}
 \frac{\log\N_F I_t}{dg k_t}
 \le H_*+\log(eD_*/\kappa)+U_{\rm low}/\kappa+o_t(1).
\end{equation}
For all sufficiently large such $t$, there are nonnegative
integers $r_{it}$ with $\sum_i r_{it}=k_t$ such that
simultaneously for all these $v\mid p$,
\begin{equation}\label{bridgelocal}
 \frac{\operatorname{ord}_v\N_{F/K}I_t}{gu k_t}
 \ge\sum_i\omega_i b_{iv}-\epsilon_X,\qquad
 \sum_i|r_{it}/k_t-\omega_i|\le\epsilon_X .
\end{equation}
Under \eqref{bridgegraph} and \eqref{bridgek}, with
$S_l\le M^\xi/X$, the upper bound in \eqref{bridgeupper}
is at most $Mb/d+O(A_*)$ for sufficiently large such $t$.
\end{lemma}
\begin{proof}
Apply \eqref{bridgeheight} of Lemma~\ref{bridgeideal}
with $S=\operatorname{supp}I_t$.
Since $\sum_{w\mid\infty}n_{w,F}=1$, \eqref{simularch} gives
\[
 \begin{aligned}
 \frac{\log\N_F I_t}{dg k_t}
 &\le\frac{1}{tN_t\kappa}
       \sum_{w\mid\infty}n_{w,F}\log F_w(T_t)\\
 &\le H_*+
 \sum_{\substack{j\in D\\ k_j>0}}
       \frac{k_j}{\kappa}\log\frac{eD_j}{k_j}
 +\frac{U_{\rm low}}{\kappa}
 +O\left(\frac{\log(2+t)}{t\kappa_0}\right).
 \end{aligned}
\]
Here $\sum_{j\in D}k_jh_j/\kappa\le H_*$. By concavity of
$\log$, the logarithmic sum is at most $\log(eD_*/\kappa)$.
This proves \eqref{bridgeupper} with coefficient one on
$H_*$. The constant in the last error may depend on the
fixed data at $X$.

The primes in the prescribed range are unramified in $F$.
For each $w\mid v\mid p$ we have $e_w=1$ and
$\Delta_w=k_t y_w(T_t)$ at $\lambda=c_{\rm loc}/t$.
Thus \eqref{simuldom} gives
\[
 \begin{aligned}
 \frac{\operatorname{ord}_w I_t}{u k_t}
   &=\frac1{u k_t}\left\lfloor\frac{\Delta_w}{\log p}\right\rfloor\\
   &\ge\frac{y_w(T_t)}{u\log p}-\frac1{u k_t}\\
   &\ge\sum_i\omega_i b_{iv}
               -\frac{\eta_{\rm loc}}{u\log p}-\frac1{u k_t}.
 \end{aligned}
\]
Here $\eta_{\rm loc}/(u\log p)<\epsilon_X/2$ and
$1/(uk_t)\to0$ since $k_t>t\kappa_0$.
With $f(w/v)$ the relative residue degree,
\[
 \operatorname{ord}_v\N_{F/K}I_t
   =\sum_{w\mid v} f(w/v)\operatorname{ord}_w I_t,\qquad
 \sum_{w\mid v} f(w/v)=g .
\]
This gives the first inequality of \eqref{bridgelocal}.
By \eqref{simuldom}, $\sum_i\omega_i=1$. Round $k_t\omega_i$
down and distribute the remainder by adding one at distinct
indices. The same integers work at every place, since
\[
 \sum_i r_{it}=k_t,\qquad
 \sum_i\left|\frac{r_{it}}{k_t}-\omega_i\right|
 \le\frac{\sum_{j\in D}|\mathcal I_j|}{k_t}
    \longrightarrow0\quad(t\to\infty,\ X\text{ fixed}).
\]

Finally, \eqref{bridgegraph} and \eqref{bridgek} give
\[
 \frac{D_*}{\kappa}\ll 1,\qquad
 \frac{U_{\rm low}}{\kappa}\ll S_l M^{2+60\xi}
 \le \frac{M^{2+61\xi}}X=o(1).
\]
With $H_*\le (M+A_*)b/d+O_{K,q}(1)$, this gives the last
assertion.
\end{proof}

\subsection{From the local orders to the logarithmic index}\label{bridgemean}

\sectionopening{In this subsection, we compare the local orders
in Section~\ref{bridgedual} with the cardinalities
$|\mathcal E_v(s_i)|$ in Section~\ref{sec:lattice}. Summation
gives a weighted mean of the normalized logarithmic indices.}

\begin{lemma}[From local orders to the logarithmic index]
\label{bridgecomparison}
Take $X$ sufficiently large and $L^\circ,s_i,P_\pm,\epsilon_X,
a_{iv},b_{iv}$ as in Section~\ref{bridgedual}. Let $I_t$
be a nonzero integral ideal of $F$, and let $k_t$ be a
positive integer. Suppose that
\[
 \omega_i\ge0,\quad \sum_i\omega_i=1,\quad
 r_{it}\in\Z_{\ge0},\quad \sum_i r_{it}=k_t,\quad
 \frac{\log\N_F I_t}{dg k_t}\le\mathcal C_t
\]
and that \eqref{bridgelocal} holds for all $v\mid p$ with
$P_-\le p\le P_+$. Then at every such place
\begin{equation}\label{bridgeplace}
 \sum_i\frac{r_{it}}{k_t}a_{iv}
 \le \frac{\operatorname{ord}_v\N_{F/K}I_t}{gu k_t}
                                            +4m/p^2 .
\end{equation}
For all dilations and all $\theta$ take the same integer
\[
 U_X=\prod_{P_-\le p\le P_+}p^{\lceil4Rm/p^2\rceil},
 \qquad \frac{\log U_X}R\ll X^{-1/2}.
\]
Consequently
\begin{equation}\label{walkmean}
 \begin{aligned}
 \min_i\mu_{s_i}
 &\le\sum_i\frac{r_{it}}{k_t}\mu_{s_i}
 \le\frac{\log\N_F I_t}{dgu k_t}+\frac{\log U_X}{R}\\
 &\le\frac{\mathcal C_t}{u}+O(X^{-1/2}).
 \end{aligned}
\end{equation}
\end{lemma}
\begin{proof}
The ranges of $s_i,L^\circ$ imply that only primes in
$[P_-,P_+]$ contribute. There $m<p\le q^{m/d}$ for large $X$.
By Lemma~\ref{labels} and Proposition~\ref{inc},
\[
 a_{iv}=\one_{p\in\mathcal P_{s_i}}\,
        m d_p R_p(\Frob_v,\theta)+O_{K,q}(p q^{-m/d}) .
\]
The error from replacing the three coordinates by uniform
residues is at most $m/p^2$ for large $X$. If $\Frob_v=\theta$
then $R_p(\Frob_v,\theta)=1$. Otherwise $d\ge2$ and
\[
 m d_p R_p(\Frob_v,\theta)\le m d_p p^{-d/2}\le m/p^2 .
\]
Thus $a_{iv}\le b_{iv}+2m/p^2$. Since $0\le b_{iv}\le1$,
\eqref{bridgelocal} gives
\[
 \begin{aligned}
 \sum_i\frac{r_{it}}{k_t}a_{iv}
 &\le\sum_i\omega_i b_{iv}+\epsilon_X+2m/p^2\\
 &\le\frac{\operatorname{ord}_v\N_{F/K}I_t}{gu k_t}
                        +2\epsilon_X+2m/p^2 .
 \end{aligned}
\]
Since $\epsilon_X=m/P_+^2\le m/p^2$, this gives
\eqref{bridgeplace}. Summation over integers bounds the
contribution of $U_X$ by
\[
 4m\sum_{P_-\le p\le P_+}\frac{\log p}{p^2}
 \le \frac{\log U_X}{R}
 \ll\left(\frac m{P_-}+\frac{P_+}{R}\right)\log X
 \ll X^{-1/2}.
\]
The coordinate ideals are products of distinct primes. Hence
\[
 \mu_{s_i}=\sum_{P_-\le p\le P_+}\log p
                         \sum_{v\mid p}n_{v,K}a_{iv}.
\]
Summing \eqref{bridgeplace} with these weights gives
\eqref{walkmean}. Indeed, $n_{v,K}\log p=(\log\N v)/d$
at these unramified primes, $\sum_{v\mid p}n_{v,K}=1$, and
the omitted terms in $\log\N_K(\N_{F/K}I_t)=\log\N_F I_t$
are nonnegative.
\end{proof}

\begin{proof}[Conclusion of Theorem~\ref{bridgebound}]
For the component of Section~\ref{bridgepositive},
the assignments at order $M$ give
$\sigma_i(w)=u b_{iv}\log p$ since $M=um$.
Lemma~\ref{bridgeorders} with \eqref{bridgegraph} and
\eqref{bridgek} gives \eqref{bridgelocal} and
$\log\N_F I_t/(dg k_t)\le Mb/d+O(A_*)$.
By Lemma~\ref{bridgecomparison}, \eqref{walkmean}, and
$u=M/m$ we obtain
\[
 \begin{aligned}
 \min_i\mu_{s_i}
 &\le \frac1u\big(Mb/d+O(A_*)\big)+O(X^{-1/2})\\
 &\le t_m+O\big(X^{-\delta/2}\sqrt{\log X}\big).
 \end{aligned}
\]
All the $s_i$ lie in the chosen components. Since any $B_1$
components contain one satisfying \eqref{bridgescalar}, the
number of exceptions is at most $B_1-1$ for each $\theta$,
and at most $d(B_1-1)=O(\sqrt{\log X})$ in their union over
$\theta\in G$.
\end{proof}

\subsection{An integral map into the original lattice}\label{bridgeroute}

\sectionopening{In this subsection, we construct a full-rank
image in the lattice of Section~\ref{sec:lattice} with a
prescribed congruence. We also obtain such an image directly
from the local orders of the coefficient array in
Section~\ref{bridgemean}.}

For $B\in\operatorname{GL}_R(K)$, the absolute real determinant
in Minkowski space is $\prod_\sigma|\det\sigma(B)|$, as
each complex pair contributes $|\det\sigma(B)|^2$.
Use the same measure on both lattices. If
$B L_0\subseteq\Lambda_s$, the product formula
\cite[Theorem~7.15]{MilneANT} gives
\[
 \begin{aligned}
 \prod_{\sigma:K\hookrightarrow\mathbb C}|\det\sigma(B)|
 &=\N((\det B))=[L_0:B L_0]\\
 &=[L_0:\Lambda_s]\,[\Lambda_s:B L_0].
 \end{aligned}
\]

\begin{lemma}\label{bridgefree}
Let $\mathfrak n\ne0$ be an integral ideal and
$\mathcal L\subseteq\OO^r$, $r\ge1$, a full-rank submodule
with $\mathcal L_v=\mathcal O_{K_v}^r$ for all $v\mid\mathfrak n$.
There is a nonsingular $B\in M_r(\OO)$ such that
\[
 B\OO^r\subseteq\mathcal L,\qquad B\equiv I_r\bmod\mathfrak n,
 \qquad [\mathcal L:B\OO^r]\ll_K\N\mathfrak n .
\]
For every proper $\mathfrak n$ the reduction map
$\operatorname{SL}_r(\OO)\to\operatorname{SL}_r(\OO/\mathfrak n)$
is surjective.
\end{lemma}
\begin{proof}
In the standard coordinates put $\mathfrak a=\bigwedge^r
\mathcal L\subseteq\OO$. The Steinitz decomposition
\cite[Lemmas~5, 8 and Theorems~6, 10]{Conrad} gives
\[
            \mathcal L\simeq\OO^{r-1}\oplus\mathfrak a .
\]
Indeed, coordinate projections split over their images
since ideals are projective. By principal rescalings we
may arrange that two summands are coprime integral ideals
$\mathfrak b,\mathfrak c$. The split sum map
\[
 \mathfrak b\oplus\mathfrak c\longrightarrow\OO,\qquad
 (x,y)\longmapsto x+y
\]
has kernel $\{(x,-x):x\in\mathfrak b\cap\mathfrak c\}
\simeq\mathfrak b\mathfrak c$. Iteration gives the decomposition.

The local hypothesis gives $\mathfrak a+\mathfrak n=\OO$.
Choose $z_0\in\mathfrak a$ with $z_0\equiv1\bmod\mathfrak n$.
Write $\mathfrak a\mathfrak n=t\mathfrak b$ with $t\in K^\times$
and $\mathfrak b$ in a fixed finite set of integral ideal
class representatives \cite[Corollary~14.22]{Suth}. Reduce
$z_0/t$ modulo $\mathfrak b$ to a bounded fundamental
parallelepiped in Minkowski space. If the result is zero,
use a fixed nonzero element of $\mathfrak b$ instead.
For the resulting $y$, put $z=ty$. Then
\[
 \begin{aligned}
 0\ne z&\in z_0+\mathfrak a\mathfrak n,\\
 |\N_{K/\Q}z|&\ll_K|\N_{K/\Q}t|
       =\frac{\N\mathfrak a\,\N\mathfrak n}{\N\mathfrak b}
       \le\N\mathfrak a\,\N\mathfrak n .
 \end{aligned}
\]
Let $\mathcal L'\subseteq\mathcal L$ correspond to
$\OO^{r-1}\oplus(z)$. It is free and satisfies
\[
 [\mathcal L:\mathcal L']
   =\frac{|\N_{K/\Q}z|}{\N\mathfrak a}\ll_K\N\mathfrak n,
 \qquad
 \bigwedge^r\mathcal L'
   =(z)\mathfrak a^{-1}\bigwedge^r\mathcal L=(z).
\]
Multiplying one basis vector by a unit gives a basis matrix
$B_0$ with $\det B_0=z$. For $\mathfrak n=\OO$ take $B=B_0$.

Suppose $\mathfrak n$ is proper. Then
$\overline B_0\in\operatorname{SL}_r(\OO/\mathfrak n)$.
For $r=1$ this reduction is already one. For $r\ge2$
use the decomposition of $\OO/\mathfrak n$ into a finite
product of local rings. Work in each factor separately.
A unimodular column has a unit entry, so elementary
elimination reduces a matrix of determinant one to the
identity. Indeed, for a unit $a$,
\[
 W_2(a):=
 \begin{pmatrix}1&a\\0&1\end{pmatrix}
 \begin{pmatrix}1&0\\-a^{-1}&1\end{pmatrix}
 \begin{pmatrix}1&a\\0&1\end{pmatrix}
 =\begin{pmatrix}0&a\\-a^{-1}&0\end{pmatrix}.
\]
Thus $W_2(1)$ and $W_2(a)W_2(-1)=\operatorname{diag}(a,a^{-1})$
supply the signed interchanges and unit scalings.
The Chinese remainder theorem \cite[Theorem~1.14]{MilneANT}
lifts each elementary coefficient with zero in the other
local factors. This proves surjectivity. Take
$V_0\in\operatorname{SL}_r(\OO)$ lifting $\overline B_0^{-1}$.
Then $B=B_0V_0\equiv I_r\bmod\mathfrak n$ and
$B\OO^r=\mathcal L'$.
\end{proof}

\begin{corollary}[An integral image with prescribed congruence]\label{bridgeimage}
For every dilation $s$ supplied by Theorem~\ref{bridgebound}
there is a full-rank matrix $B\in M_R(\OO)$ satisfying
\begin{equation}\label{bridgematrix}
 \begin{gathered}
 B L_0\subseteq\Lambda_s,\qquad B\equiv I_R\bmod q^m\OO,\\
 \mu_s\ \le\
 \frac1{dR}\sum_{\sigma:K\hookrightarrow\mathbb C}
                   \log|\det\sigma(B)|
 \ \le\ t_m+O\big(X^{-\delta/2}\sqrt{\log X}\big).
 \end{gathered}
\end{equation}
Thus each component of $\mathcal H$, with
$O(\sqrt{\log X})$ exceptions common to all $\theta\in G$,
contains such a dilation. Both $s$ and $B$ may depend on
$\theta$. The inclusion and determinant comparison hold
over $K$ at the original multiplicity $m$.
\end{corollary}
\begin{proof}
Since $\Lambda_s$ is unchanged above $q$, apply
Lemma~\ref{bridgefree} with $\mathfrak n=q^m\OO$.
The determinant identity and $\N\mathfrak n=q^{dm}$ give
\[
 0\le\frac{\log|\N_{K/\Q}\det B|}{dR}-\mu_s
    =\frac{\log[\Lambda_s:B L_0]}{dR}
    \le\frac{dm\log q+O_K(1)}{dR}\ll_{K,q}\frac mR .
\]
This proves \eqref{bridgematrix}, since the error in
\eqref{bridgescalar} absorbs $m/R$.
\end{proof}

\paragraph{An image constructed from the local orders.}
The preceding proof applies Lemma~\ref{bridgefree} directly
to $\Lambda_s$. For any $B_1$ chosen components, we can
also distribute the local orders in \eqref{bridgeplace}
among the original coordinates before the summation
in \eqref{walkmean}.
This gives a direct sum of ideals with specified local
exponents, at a dilation that need not minimize $\mu_{s_i}$.

With $T_t,I_t,r_{it}$ as in \eqref{bridgelocal}, put
\[
 \begin{gathered}
 r=Rg k_t,\qquad
 \mathfrak D_t=(\N_{F/K}I_t)^{R/u}(U_X)^{g k_t},\\
 \mathcal T_t=\bigoplus_i\Lambda_{s_i}^{\oplus g r_{it}}
                     \subseteq\OO^r .
 \end{gathered}
\]
For each finite $v$ let $E'_v$ consist of the coordinates
of $\mathcal T_t$ required to vanish modulo $v$.
The elementary divisor exponents are all zero or one.
For $v\mid p$, $P_-\le p\le P_+$, \eqref{bridgeplace} gives
\[
 \begin{aligned}
 |E'_v|=Rg\sum_i r_{it}a_{iv}
 &\le (R/u)\operatorname{ord}_v\N_{F/K}I_t
                            +4Rg k_t m/p^2\\
 &\le \operatorname{ord}_v\mathfrak D_t .
 \end{aligned}
\]
Elsewhere $E'_v=\varnothing$. In particular $\mathcal T_t$
is unchanged above $q$.

Write $\operatorname{ord}_v\mathfrak D_t=h'_v r+r'_v$,
$0\le r'_v<r$, and set
\[
 \mathcal S_t=\bigoplus_{j=1}^{r}
       \prod_v v^{h'_v+\one_{j\le r'_v}} .
\]
Locally, after removing $v^{h'_v}$, this is the inverse
image of the subspace defined by $x_j=0$ for $j\le r'_v$
in the residue field.

At every $v\mid\mathfrak D_t$ choose a signed permutation
matrix $U_v$ of determinant one. Write $J_v$ for the image
of $\{1,\ldots,r'_v\}$ under its permutation. We require
\[
 \begin{cases}
 E'_v\subseteq J_v,&h'_v=0,\ E'_v\ne\varnothing,\\
 U_v=I_r,&h'_v>0\ \text{or}\ E'_v=\varnothing .
 \end{cases}
\]
The first choice is possible since $|E'_v|\le r'_v$ when
$h'_v=0$. Use the entire support of $\mathfrak D_t$.
As $l_w=0$ for $w\mid q$ and $P_->q$, the moduli below
are pairwise coprime. Apply Lemma~\ref{bridgefree} with
\[
       \mathfrak n=q^m\OO\prod_{v\mid\mathfrak D_t}v
\]
to lift all the reductions to one $U\in\operatorname{SL}_r(\OO)$
with
\[
 U\equiv I_r\bmod q^m\OO,\qquad
 U\equiv U_v\bmod v\quad(v\mid\mathfrak D_t).
\]
Restore the common local factor $v^{h'_v}$ after permuting
the residual subspace. If $h'_v>0$, every coordinate is
already divisible by $v$. Outside the support the local
image is full. Localization therefore gives
\[
 U\mathcal S_t
 =\bigoplus_{j=1}^r\prod_{v\mid\mathfrak D_t}
             v^{h'_v+\one_{j\in J_v}}
 \subseteq\mathcal T_t .
\]

Regroup these ideals in the target coordinates into
$g k_t$ blocks of rank $R$. Their logarithmic indices
add, so no determinant inequality for projections is
needed. Choose a block $\mathcal L\subseteq\Lambda_{s_i}$
with logarithmic index at most the mean. Since $\det U=1$,
for sufficiently large $t$ we have
\begin{align*}
 \frac{\log[L_0:\mathcal L]}{dR}
 &\le\frac{\log[\OO^r:U\mathcal S_t]}{dr}
    =\frac{\log\N_K\mathfrak D_t}{dr}\\
 &=\frac1u\frac{\log\N_F I_t}{dg k_t}
       +\frac{\log U_X}{R}
 \le t_m+O\big(X^{-\delta/2}\sqrt{\log X}\big)
\end{align*}
by the last assertion of Lemma~\ref{bridgeorders} and the
bound for $U_X$ in Lemma~\ref{bridgecomparison}.
The module $\mathcal L$ is unchanged
above $q$. Apply Lemma~\ref{bridgefree} with
$\mathfrak n=q^m\OO$ to obtain
\[
 B L_0\subseteq\mathcal L\subseteq\Lambda_{s_i}\subseteq L_0,
 \qquad B\equiv I_R\bmod q^m\OO .
\]
With the same metric, the inclusion gives the lower bound
in \eqref{bridgematrix}. The upper bound follows since
$\log[\mathcal L:B L_0]/(dR)=O(m/R)$ is absorbed by the
error term. Every choice of $B_1$ components contains such
a dilation. Taking the union over $\theta\in G$ gives
Corollary~\ref{bridgeimage} outside at most
$d(B_1-1)=O(\sqrt{\log X})$ components.

This construction uses the orders of a single ideal.
It gives neither a representation of the auxiliary tensor
functions as coordinate projections nor a uniform bound
for the length of each column.

\subsection{The exact minimum at a prescribed modulus}\label{bridgeray}

\sectionopening{In this subsection, we compute the minimum
absolute norm of the determinant for the lattice of
Section~\ref{sec:lattice} from the least ideal norm in a ray
class. At the fixed prime modulus $\mathfrak q$ we also bound
the entries of a minimizing matrix.}

Fix $s$ and put $\mathfrak a=\prod_e\mathfrak a_e$.
Let $\mathfrak n$ be a nonzero proper ideal supported above
$q$. In the ray class group of finite modulus $\mathfrak n$,
with no conditions at infinity, put
\[
 D_{\mathfrak n}(c)
 =\min\{\N\mathfrak b:0\ne\mathfrak b\subseteq\OO,\quad
        \mathfrak b+\mathfrak n=\OO,\quad [\mathfrak b]=c\},
\]
where $\mathfrak b$ runs over integral ideals.

\begin{proposition}\label{bridgeopt}
For each original lattice,
\[
 \min_{\substack{A L_0\subseteq\Lambda_s\\
                  A\equiv I_R\bmod\mathfrak n}}
 \frac{\log|\N_{K/\Q}\det A|}{dR}
 = \mu_s+\frac{\log D_{\mathfrak n}([\mathfrak a]^{-1})}{dR}.
\]
For $\mathfrak n=q^m\OO$ the second term is $O_{K,q}(m/R)$.
For $\mathfrak n=\mathfrak q$ some minimizing matrix satisfies
\[
 \begin{gathered}
 \max_e\#\{j:A_{ej}\ne0\}+\max_j\#\{e:A_{ej}\ne0\}\ll_{K,q}1,\\
 |\sigma(A_{ej})|\ll_{K,q} e^{Z(e)}
      \qquad(\sigma:K\hookrightarrow\mathbb C).
 \end{gathered}
\]
\end{proposition}

\begin{proof}
For every admissible $A$, the inclusion and congruence give
\[
 (\det A)\subseteq\mathfrak a,\qquad
 \det A\equiv1\bmod\mathfrak n .
\]
Thus $\det A\ne0$ and $\mathfrak b=(\det A)\mathfrak a^{-1}$
is integral, prime to $\mathfrak n$, of class
$[\mathfrak a]^{-1}$. Since $\N\mathfrak a=[L_0:\Lambda_s]$,
\[
 \frac{\log|\N_{K/\Q}\det A|}{dR}
   =\mu_s+\frac{\log\N\mathfrak b}{dR}
   \ge\mu_s+\frac{\log D_{\mathfrak n}([\mathfrak a]^{-1})}{dR}.
\]

Conversely, take a minimizing $\mathfrak b$ and multiply
one coordinate ideal by $\mathfrak b$. The product becomes
$\mathfrak a\mathfrak b=(z)$ with $z\equiv1\bmod\mathfrak n$.
By the splitting in Lemma~\ref{bridgefree}, the direct sum
is free. Multiply one basis vector by a unit to obtain
determinant $z$, then lift the inverse reduction as in the
lemma. This attains equality. The lemma applied directly to
$\Lambda_s$ gives the estimate for $q^m\OO$.

Now fix $\mathfrak n=\mathfrak q$. In each class $c$ take
a representative $\mathfrak b_c$ of least norm. Write
\[
 c_e=[\mathfrak a_e],\qquad
 \mathfrak a_e=\gamma_e\mathfrak b_{c_e},\qquad
 \gamma_e\equiv1\bmod\mathfrak q\quad\text{locally}.
\]
The units congruent to one form a subgroup of finite index.
By the unit theorem \cite[Proposition~15.11]{Suth}, we may
multiply $\gamma_e$ by such a unit so that, at every embedding,
\[
 |\sigma\gamma_e|\asymp_{K,q}|\N_{K/\Q}\gamma_e|^{1/d}
 =\left(\frac{\N\mathfrak a_e}{\N\mathfrak b_{c_e}}\right)^{1/d}
 \asymp_{K,q} e^{Z(e)} .
\]

The ordinary class group and the residue unit group are
finite \cite[Corollaries~14.22 and 21.9]{Suth}, so the ray
class group has finite order $h_0$. Whenever at least $h_0$
indices remain, order the first $h_0$ of them as
$e_1,\ldots,e_{h_0}$. Among the $h_0+1$ products
$\prod_{j=1}^{a}c_{e_j}$, $0\le a\le h_0$, two agree. Thus
\[
       \prod_{i<j\le l} c_{e_j}=1
       \qquad\text{for some }0\le i<l\le h_0 .
\]
Remove this block and repeat. In the final block of size
less than $h_0$, if nonempty, multiply one representative
by $\mathfrak b_{[\mathfrak a]^{-1}}$. If the block is empty,
$[\mathfrak a]=1$ and this ideal is $\OO$.

Each block now has trivial product class. By the preceding
argument its direct sum admits a basis reducing to the
identity. There are only finitely many block types, so fix
one basis matrix for each. Combine them in the original
coordinates into a matrix $A_0$. Then
\[
 A=\operatorname{diag}(\gamma_e)A_0\equiv I_R\bmod\mathfrak q,
 \qquad
 (\det A)=\mathfrak a\mathfrak b_{[\mathfrak a]^{-1}} .
\]
The coordinate ideals give $A L_0\subseteq\Lambda_s$.
This matrix attains the minimum. The block sizes are at
most $h_0$, and $|\sigma(A_{ej})|
=|\sigma\gamma_e|\,|\sigma((A_0)_{ej})|\ll_{K,q}e^{Z(e)}$
by the finite choice of bases.
\end{proof}

\section{The exceptional set and the factorial average}\label{sec:averaging}

\sectionopening{In this section, we combine the ideal estimate of
Section~\ref{bridgedual} with a factorial identity to bound the
smoothed prime sum for each Frobenius element at every sufficiently
large scale. The Mellin transform then gives the assertion about
zeros.}

\subsection{The measure of the exceptional dilations}\label{mixmeasure}

\sectionopening{In this subsection, we prove a local comparison
on intervals of decreasing length. Lemmas~\ref{bridgeorders}
and~\ref{bridgecomparison} of
Sections~\ref{bridgedual}--\ref{bridgemean}
give the prime sum bound without
a fixed lower bound on the lengths in
Section~\ref{bridgepositive}. A determinant bound follows
as a separate consequence.}

Up to Section~\ref{mixmellin} we use only the preceding tensor
and lattice estimates and the prime number theorem for fixed
Frobenius classes \cite[(1.1)]{LO}. We use no bounds
on individual zeros of zeta functions.

In the notation of Section~\ref{bridge}, put $Y=\log X$,
$I_Y=[-\xi\log m,\xi\log m]$. Retain the lattice multiplicity $m$
and the digit order $M$, so that
\[
 u=M/m,\qquad A_*=\lfloor\sqrt{\log M}\rfloor,\qquad
 P_\pm=Xm^{\pm2\xi}.
\]
For a set $E$ in logarithmic coordinates define
\[
 P_\theta(E,x)=\sum_{\log p-x\in E}W_p(\theta)d_p\log p,
 \qquad D_\theta(x)=P_\theta([0,b),x)-b/d,
\]
with $W_p(\theta)$ as in \eqref{prime}. Throughout we omit $q$
and the primes ramified in $K$. The correspondence with dilations is
\[
 \log p-Y-r\in E
 \quad\Longleftrightarrow\quad sp/X\in\exp E,\qquad s=e^{-r}.
\]
For closed $E\subset I_Y$ put
\[
 L=\exp E,\qquad
 L^-=\{x\in L:\operatorname{dist}(x,\R\setminus L)\ge M^{-16}\}.
\]
Fix $C_2>8\cdot10^6 b$ and put
\[
 w=M^{-8},\qquad B_1=\lceil C_2 A_*/w\rceil,\qquad
 \rho_1=w/10^6 .
\]

\begin{proposition}[Local comparison on intervals of length $w$]
\label{mixcell}
Let $E\subset I_Y$ be a union of at most $4M^2$ closed intervals
with $|E|=b$ and $E+b\Z=\R$. Fix $\theta\in G$. Choose any $B_1$
closed intervals of length $w$ in $I_Y$ with disjoint interiors.
To each midpoint $r$ associate the center $S=e^{-r}/X$, and let
$S_{\min},S_{\max}$ be the extreme centers.

Take $H,J$ as in Lemma~\ref{simultower} and $F=F_e$ with
$\log Q=O_q(\log M)$. At digit order $M$ assume the size, tiling
and local polynomial conditions of Section~\ref{uppersec}, including \eqref{upperbudget}, on the
graph tensor and functions, with
\[
 L^\circ=L^-,\qquad h=\theta^{-1},\qquad
 H_*\le (M+A_*)b/d+O_{K,q}(1).
\]
We impose no condition on the prime sum. Start with the elementary
systems for the auxiliary functions. Let $D$ consist of the systems
for all $n$ conjugate functions at each of the chosen centers,
with depth $1/2$, slope parameter $C=100/w$ and central radius
$\rho_1$. For a sufficiently fine mesh the normalized increment
of this first family satisfies
\begin{equation}\label{mixfirst}
 \liminf_{t\to\infty} G_t(D)
      \ge J(T^+)-H(T)-\mathcal B-o(n).
\end{equation}

Suppose further that $J(T^+)-H(T)-\mathcal B\ge2a_{\rm min}nA_*$
for a fixed $a_{\rm min}>0$. Fix $X$ sufficiently large. For each affine
piece $i$ of $D$ active at the prescribed intercepts one can choose
$s_i=Xs_{*,i}$ with $-\log s_i$ in the corresponding interval.
With these points fixed, for every sufficiently small
$c_{\rm loc}>0$ and then every sufficiently large $t$ there
exist a corrected homogeneous component $T_t$ on
$N_t$ copies, weights $\omega_i$ and integers $r_{it}$ satisfying
\[
 \begin{gathered}
 \kappa=\frac{k_t}{tN_t}\gg\frac{nA_*}{S_{\max}},
 \qquad D_*=\sum_{j\in D}D_j\le\frac{4nB_1}{S_{\min}},\\
 \omega_i\ge0,\qquad \sum_i\omega_i=1,\qquad
 r_{it}\ge0,\qquad \sum_i r_{it}=k_t .
 \end{gathered}
\]
With $g=[F:K]$, the ideal $I_t=I(T_t,c_{\rm loc}/t)$ satisfies
\begin{equation}\label{mixlocalideal}
 \frac{\log\N_F I_t}{dg k_t}\le Mb/d+O(Y)
\end{equation}
and \eqref{bridgelocal} simultaneously for all $v\mid p$ with
$P_-\le p\le P_+$, taking $L^\circ=L^-$ and $\epsilon_X=m/P_+^2$.

Fix the constants in the hypotheses, including the size
exponent $C_0$ and, for the second assertion, $a_{\rm min}$.
The threshold for $X$ and the bounds in the conclusions,
including $o(n)/n$ in \eqref{mixfirst}, are uniform in $E$,
the locations of the $B_1$ intervals and the admissible tensors.
The estimates used uniformly in $X$ are \eqref{upperold} of
Lemma~\ref{upperauxiliary}, the main terms of \eqref{simularch}
with $h_j\le H_*$ and $D_j\le4/S$ for a new system at $S$,
and Lemma~\ref{upperlater} with fixed later radii.
Apply the local comparisons at fixed $X$. The mesh, later
centers, thresholds for $c_{\rm loc},t$ and the constant in
the error tending to zero with $t$ in \eqref{simularch}
may depend on the finite data at $X$.
\end{proposition}

\begin{proof}
The digit order satisfies \eqref{upperorder} since
$X^{1/2-\delta}/q\le M\le X^{1/2-\delta/2}$. By the hypotheses on $E$,
\[
 \begin{gathered}
 L^-\subset L\subset[m^{-\xi},m^\xi]\subset[M^{-\xi},M^\xi],\\
 |L|_{\log}=b,\qquad \bigcup_{a\in\Z}q^aL=(0,\infty).
 \end{gathered}
\]
Trimming a component of $L$ removes length at most $2M^{-16}$,
even if the whole component disappears. It leaves at most
one component of $L^-$. Since $1/x\le m^\xi$ on $L$,
\[
 \#\pi_0(L)+\#\pi_0(L^-)\le8M^2,\qquad
 0\le b-|L^-|_{\log}\le8M^2 M^{-16}m^\xi=o(M^{-1}).
\]
This proves \eqref{lowtile} and \eqref{upperlength} at order $M$.
For the auxiliary systems Lemma~\ref{upperauxiliary} gives
\eqref{simulcap} and, uniformly in the additional systems,
\[
 \limsup_{t\to\infty}L_t^{\rm low}\le\mathcal B+o(n),\qquad
 U_{\rm low}\le nM^{2+60\xi}
\]
for the normalized increment and the contribution in
\eqref{upperold}, respectively.

\paragraph{The first family.}
Write $x=s/S$ and use the piecewise affine interpolant
$Q_{\rm mesh}$ of Section~\ref{uppersec}. Put
\[
 f,g=S\big(x/2\pm C(x-1)+Q_{\rm mesh}(x)\big),
 \qquad W=\min(f,g).
\]
The slopes of $Q_{\rm mesh}$ have magnitude at most two.
Thus $f$ increases strictly, $g$ decreases strictly and
$f(0)<0<g(0)$, with a unique maximal affine piece of $g$ at zero.
Moreover,
\[
 \begin{gathered}
 f<\min(0,g)\quad(s\le S/2),\qquad \sup W=W(S)=S/2,\\
 s/2-CS|x-1|\le W(s)\le s/2-(C-2)S|x-1|.
 \end{gathered}
\]
For $s>0$ we have
\[
 \begin{aligned}
 |\log x|\ge w/8&\quad\Longrightarrow\quad
 |x-1|/x\ge1-e^{-w/8}\ge w/16,\\
 |\log x|\le\rho_1&\quad\Longrightarrow\quad
 C|x-1|/x\le C(e^{\rho_1}-1)<1/400 .
 \end{aligned}
\]
Since $(C-2)w/16>1$ and $0<\rho_1<w/32$, the hypotheses of
Lemma~\ref{uppercentral} hold with support radius $w/8$
and central radius $\rho_1$.
Thus \eqref{uppercore} holds for these radii. Distinct centers
have logarithmic separation at least $w>2\rho_1$. Their central
intervals are disjoint and lie below $M^{-\xi}$, since
$e^{\rho_1}S_{\max}\le e^{\rho_1}m^\xi/X<M^{-\xi}$.

Let $\rho$ be the logarithmic radius of the nets for the
auxiliary functions. For the two subsequent depths now fix
a common admissible central radius $r_1>0$ as in
Section~\ref{uppersec}. At fixed $X$ choose
\[
 2/M_{\rm mesh}<\tfrac1{10}\min(\rho,\rho_1,r_1,0.01).
\]
The active set of any affine piece lies in one mesh interval
with $1/2<x<2$, so its logarithmic diameter is at most
$2/M_{\rm mesh}$. For every originally active piece $i$ choose
an active point $s_{*,i}$ and a closed interval $I_i$ containing
its active set in the interior, with
\[
 |\log(\sigma/s_{*,i})|<
       \min(\rho,\rho_1/2,r_1/2,0.01)\qquad(\sigma\in I_i).
\]
Then $|-\log(Xs_{*,i})-r|<w/8$ at the corresponding midpoint
$r$. Make these choices before perturbing the intercepts. Since
the $nB_1$ systems have finitely many pieces at fixed $X$, the
strict inequalities persist on a small ball. The active sets
remain in the prescribed interiors and the originally inactive
pieces remain inactive, as in Proposition~\ref{matchfacets}.

For $p s_{*,i}\in L^-$,
\[
 M<XM^{-5\xi}< XM^{-2\xi}\le P_-\le p\le P_+ .
\]
All such primes are unramified in $F$ for large $X$, since the
cyclotomic extension is unramified at odd primes. For
$\mathfrak w\mid v\mid p$ assign multiplicity $M$ if
$ps_{*,i}\in L^-$ and $\Frob_v=\theta$, and zero otherwise.
In the former case $p$ generates the maximal ideal of
$R_{\mathfrak w}=\mathcal O_{F,\mathfrak w}
=F\cap\mathcal O_{F_{\mathfrak w}}$.
For the inverse Frobenius $h_{\mathfrak w}$ we have
\[
 h_{\mathfrak w}|_K=h,\qquad h_{\mathfrak w}(y_j)=z_j,\qquad
 h_{\mathfrak w}(x_\ell)^p\equiv x_\ell\pmod{pR_{\mathfrak w}} .
\]

Put $l=ps_{*,i}$. If $l s(P)\in\operatorname{int}S_\ell$,
then for every $\sigma\in I_i$,
\[
 \left|\log\frac{p\sigma s(P)}{l s(P)}\right|
     =|\log(\sigma/s_{*,i})|<\rho .
\]
Thus $p\sigma s(P)$ lies in the logarithmic $\rho$-neighborhood
of $S_\ell$. The auxiliary representation and the new elementary
system give
\[
 L_\ell(p\sigma P)\ge p\sigma v_\ell s(P),\qquad
 W(\sigma)<0.55\sigma<2s_{*,i}/3<3\sigma/4 .
\]
For the constructed functions use Corollary~\ref{vthreeplane}
with the bounds of Lemma~\ref{carrypoly}. For data given only
by \eqref{uppertest} use Corollary~\ref{atomstrip}. With
$G=2s_{*,i}/3$ the auxiliary functions alone verify the
hypothesis of Proposition~\ref{matchfacets} throughout $I_i$.
This fixes the assignments for the entire first family before
we apply Theorem~\ref{simulmain}.

\paragraph{The other two families and the interpolation estimates.}
The hypotheses of Lemma~\ref{upperlater} hold for the first
family since, for all sufficiently large $X$,
\[
 \begin{aligned}
 H_*-Mb/d&\le bA_*/d+O(1)=o(\log M),\\
 R_2:=\frac{B_1\rho_1}{4d}
 &>\frac{2bA_*}{d}\ge1+H_*-Mb/d,\\
 B_1\rho_1/\log\log M&\longrightarrow\infty .
 \end{aligned}
\]
At depths $1/5$ and $1/16$ use $B_2=\lceil(\log M)^2\rceil$
and $B_3=O(M)$ centers, respectively, with $\rho_2=\rho_3=r_1$.

Fix the preceding families before choosing family $a=2,3$.
The concentric halves of the preceding central intervals form
a disjoint union below $M^{-\xi}$ of total logarithmic length
$B_{a-1}\rho_{a-1}$. For each new active point $s_*$ and its strip
$I$, the mesh permits $|\log(\sigma/s_*)|<\rho_{a-1}/2$ on $I$.
Thus for a preceding center $S$,
\[
 |\log(ps_*/S)|\le\rho_{a-1}/2
 \quad\Longrightarrow\quad
 |\log(p\sigma/S)|<\rho_{a-1}\quad(\sigma\in I).
\]
For $p$ split in $K$ we have $z_j^p\equiv z_j\bmod p$ at every
place above $p$, since the conjugate functions are $K$-valued.
For the preceding and current depths $a',a''$, the width of $I$
allows a choice
\[
              1.1a''\max I<G'<0.8a'\min I .
\]
The preceding representation at $pP$ then has depth greater
than $0.8a'p\min I>pG'$ throughout the strip.
Lemma~\ref{vthreesplit} gives multiplicity one over these
split primes. This assignment is disjoint from the one of
multiplicity $M$ for $ps_*\in L^-$.

At fixed $X$, $L^-$ and the union of the concentric halves are
finite unions of intervals. As $s_*\downarrow0$, the
prime theorem \cite[(1.1)]{LO} for the classes $[\theta]$ and
$\{1\}$ of $K/\Q$ and partial summation as in
Section~\ref{uppersec} give the respective limits
\[
 \frac{M|L^-|_{\log}}d,\qquad
 \frac{B_{a-1}\rho_{a-1}}d .
\]
Hence for all sufficiently small centers and every active piece,
\[
 \Gamma_i\ge Mb/d-1+\frac{B_{a-1}\rho_{a-1}}{2d}
          \ge H_*+R_a,\qquad
 R_a=\frac{B_{a-1}\rho_{a-1}}{4d}.
\]
Here $R_3\gg(\log M)^2$. Since the bound $U$ for the earlier
family is finite at fixed data, we can also require
$p>XM^{-5\xi}$ for every selected prime and
$S_{\rm start}U\le n$ for the first new center.

Write $B_t^{(2)},B_t^{(3)}$ for the normalized increments
of the later families. Their respective logarithmic spacings
$3r_1,r_1$ are fixed. Corollary~\ref{simulprefix} of
Lemma~\ref{simulomit} gives
\[
 \limsup_{t\to\infty}\frac{B_t^{(2)}+B_t^{(3)}}n
 \ll\sum_{a=2,3}\frac{1+B_a e^{-R_a/2}}{R_a}=o(1).
\]
The implied constant is independent of $\rho_1$.
Each $y_j$, and hence each $z_j=h(y_j)$, takes at most $M_*$ values,
with $\log M_*=O_{K,q}(M)$. With the first center of the last
family sufficiently small, take
\[
 B_3=1+\lceil r_1^{-1}\log(M_*M^2)\rceil,\qquad
 e^{-(B_3-1)r_1}\le1/(M_*M^2).
\]
This gives the covering at depth at least $Vs$ and
\eqref{upperratio} at digit order $M$.

By hypothesis the auxiliary functions satisfy \eqref{uppertile}
and the residue field conditions. With $p_t,p_t^+,D_t$ as in
Section~\ref{uppersec}, the decomposition of the normalized
increment and Lemmas~\ref{upperexactbound} and~\ref{upperresbound}
give
\[
 \begin{aligned}
 p_t-D_t&=H(T)+L_t^{\rm low}+G_t(D)+B_t^{(2)}+B_t^{(3)},\\
 \limsup_{t\to\infty}(p_t^+-p_t)&\le 2Vn/M^2,\\
 J(T^+)&\le p_t^+-D_t+
    \frac1t\sum_\ell (N_\ell^{\rm val}-1)v_\ell\max S_\ell .
 \end{aligned}
\]
The last sum is fixed as $t\to\infty$. Taking upper limits
for the auxiliary and later increments gives \eqref{mixfirst}.
Indeed, as in Section~\ref{bridgepositive}, the error divided
by $n$ is bounded by a constant times
\[
 \exp\big(3(\log M)^{C_0}-(\log M)^{C_0+2}\big)
 +\frac{2V}{M^2}+\sum_{a=2,3}\frac{1+B_a e^{-R_a/2}}{R_a}
 =o(1).
\]
The convergence as $X\to\infty$ is uniform since $R_2\gg A_*$,
$R_3\gg(\log M)^2$ and the later radii are fixed. We used the
prime asymptotic only to choose the later centers after fixing
$E$ and the preceding groups, so no uniform rate is required.

\paragraph{One homogeneous component.}
Return to the auxiliary systems followed by the first family
alone. Its increment is $G_t(D)$. Under the additional lower bound,
$\liminf_tG_t(D)\ge a_{\rm min}nA_*$
for all sufficiently large $X$. In Theorem~\ref{simulmain} take
both the new family and the subset to be omitted equal to $D$.
Choose
\[
 \begin{gathered}
 P=3S_{\max},\qquad
 \kappa_0=\frac{a_{\rm min}nA_*}{12S_{\max}},\qquad
 \gamma=\frac{a_{\rm min}nA_*}{4},\\
 0<\eta_{\rm loc}<\frac{u\epsilon_X\log 2}{2}.
 \end{gathered}
\]
The strict maximum bound at each center ensures the bound $P$
on a small ball, and
\[
 P\kappa_0+\gamma=a_{\rm min}nA_*/2<\liminf_tG_t(D).
\]
Take all places above primes in $[P_-,P_+]$, adjoining a place
with zero assignments if this set is empty. Take the tolerance
$\eta=\eta_{\rm loc}$ in Theorem~\ref{simulmain} independently
of the auxiliary nets.

Fix the degree bounds and $\tau$ of Lemma~\ref{upperauxiliary}.
At fixed $X$ choose $c_{\rm loc}>0$ sufficiently small and
then $t$ sufficiently large. Theorem~\ref{simulmain} and
Lemma~\ref{simulnorm} give one corrected component with
$\kappa>\kappa_0$. For each system $j\in D$ at $S$, the cutoff
$s_{0j}=S/2$ is independent of the slope $C=100M^8$. Thus
\[
 \begin{gathered}
 D_j\le2/s_{0j}=4/S,\qquad
 D_*\le4nB_1/S_{\min},\\
 \frac{D_*}{\kappa}\ll\frac{B_1S_{\max}}{A_*S_{\min}}
      \ll M^8m^{2\xi}.
 \end{gathered}
\]
Here $S_{\max}/S_{\min}\le m^{2\xi}$, and omitting all of $D$
in \eqref{walkdelete} requires no summation over its centers.
Also
\[
 \frac{U_{\rm low}}{\kappa}
 \ll\frac{M^{2+60\xi}S_{\max}}{A_*}
 \le\frac{M^{2+61\xi}}{XA_*}=o(1),
\]
since $-\delta+(1/2-\delta/2)61\xi<0$.

For each $\mathfrak w\mid v\mid p$ in the prescribed range,
the assignment at order $M=um$ gives
$\sigma_i(\mathfrak w)=u b_{iv}\log p$ with $L^\circ=L^-$.
The weights from \eqref{simuldom} sum to one, and $h_j\le H_*$
for $j\in D$. Lemma~\ref{bridgeorders}, which applies
\eqref{bridgeheight} to this common component, gives
\eqref{bridgelocal} with the same integers at every place and,
by \eqref{bridgeupper},
\[
 \begin{aligned}
 \frac{\log\N_F I_t}{dg k_t}
 &\le H_*+\log(eD_*/\kappa)+U_{\rm low}/\kappa+o_t(1)\\
 &\le (M+A_*)b/d+O(1)+O(\log M)+o_t(1).
 \end{aligned}
\]
The error $o_t(1)$ tends to zero at the fixed data since
$\kappa>\kappa_0>0$. Taking $t$ sufficiently large and using
$A_*=O(\sqrt Y)$ gives \eqref{mixlocalideal}.
\end{proof}

\subsection{A direct estimate with one multiplicity}\label{vthreeone}

The estimate for primes can be read from the component before
forming its coefficient ideal. We prove it on a range defined
by the digit order alone. In this subsection set
\[
 \begin{gathered}
 M=q^{\lfloor(1/2-\delta/2)Y/b\rfloor},\quad
 I'_Y=[-\xi\log M,\xi\log M],\quad P'_\pm=XM^{\pm2\xi},\\
 X=e^Y,\qquad A_*=\lfloor\sqrt{\log M}\rfloor,\qquad
 w=M^{-8},\quad B_1=\lceil C_2 A_*/w\rceil .
 \end{gathered}
\]
In \eqref{prime} write $S_s(L^-,\theta)$ for the sum with
$sp/X\in L^-$, now allowing $s\in[M^{-\xi},M^\xi]$.
The lattice multiplicity will only be needed again in the
following subsection.

\begin{proposition}[Direct local comparison]\label{vthreedirect}
Suppose $E\subset I'_Y$ is a union of at most $4M^2$ closed
intervals with $|E|=b$ and $E+b\Z=\R$. Put $L=\exp E$ and
trim $L$ by $M^{-16}$ as in Section~\ref{mixmeasure}.
For every $\theta\in G$ and every $B_1$ closed intervals of
length $w$ in $I'_Y$ with disjoint interiors there is a
finite nonempty list of $s_i$ with $-\log s_i$ in their
union and weights $\omega_i\ge0$ such that
\[
 \sum_i\omega_i=1,\qquad
 \min_i S_{s_i}(L^-,\theta)
 \le\sum_i\omega_i S_{s_i}(L^-,\theta)
 \le b/d+O(Y/M).
\]
Consequently, simultaneously for all $\theta$, outside a
set of $r\in I'_Y$ of measure $O(\sqrt Y)$,
\[
                    P_\theta(E,Y+r)\le b/d+O(Y/M).
\]
All bounds are uniform in $E$ and in the intervals for
sufficiently large $Y$ and fixed $K,q,\delta,C_2$.
\end{proposition}
\begin{proof}
\proofstep{Scale and covering}
We verify the extension of the first-family construction to
$I'_Y$, since Proposition~\ref{mixcell} as stated has a
smaller range. We have
\[
 \begin{aligned}
 q^{-1}X^{1/2-\delta/2}&\le M\le X^{1/2-\delta/2},\\
 M^{1+5\xi}/X&\le X^{(1/2-\delta/2)(1+5\xi)-1}=o(1),\\
 P'_+/M^3&\le q^3 X^{1-(1/2-\delta/2)(3-2\xi)}=o(1),\\
 M^{2+61\xi}/X&\le X^{-\delta+(1/2-\delta/2)61\xi}
                         \le X^{-0.969\delta}.
 \end{aligned}
\]
Thus $M<XM^{-5\xi}<P'_-<P'_+<M^3$. The cover by the
$q$-dilates of $L$ follows by exponentiation. Each removed
part has ordinary length at most $2M^{-16}$ per component
and $1/x\le M^\xi$ on $L$. Hence
\[
 \#\pi_0(L)+\#\pi_0(L^-)\le8M^2,\qquad
 0\le b-|L^-|_{\log}\le8M^{-14+\xi}.
\]
In particular both $M(b-|L^-|_{\log})$ and
$P'_+(b-|L^-|_{\log})$ are $o(1)$. We have \eqref{lowtile}
and \eqref{upperlength} at order $M$.

\proofstep{Choice of the component}
Use Proposition~\ref{carryfree} with the free parameter
equal to $M$. In the proof of Proposition~\ref{mixcell} use
$S=e^{-r}/X$ at the selected midpoints. Now
\[
 M^{-\xi}/X\le S_{\min}\le S_{\max}\le M^\xi/X,\qquad
 e^{\rho_1}S_{\max}<M^{-\xi},\qquad
 S_{\max}/S_{\min}\le M^{2\xi}.
\]
The first-family mesh is in the coordinate $s/S$ and the
bound on the logarithmic displacement is still $w/8$.
Thus the same active points $s_{*,i}$ in these rescaled
coordinates give $s_i=Xs_{*,i}$ inside the selected
logarithmic intervals in the sense that $-\log s_i$ belongs
to the corresponding interval. The test $ps_{*,i}\in L^-$
implies $P'_-\le p\le P'_+$, including at the endpoints.
The condition $e^{\rho_1}S_{\max}<M^{-\xi}$ separates
the preceding central intervals from $L^-$. Distinct first
centers have logarithmic separation at least $w>2\rho_1$.
For the second family the available surplus is
\[
 R_2=\frac{B_1\rho_1}{4d}\ge\frac{C_2 A_*}{4\cdot10^6 d}
   >2bA_*/d\ge1+H_*-Mb/d
\]
for large $Y$. Moreover $A_*/\log\log M\to\infty$.
Take the later centers at fixed $X$ as in the proof of
Proposition~\ref{mixcell}. The preceding halves have total
logarithmic length $B_{a-1}\rho_{a-1}$ for $a=2,3$.
The multiplicity-one calculation uses Lemma~\ref{vthreesplit}.
Thus $B_2=\lceil(\log M)^2\rceil$, $R_3\gg(\log M)^2$ and
$B_3=O(M)$ give
\[
 \frac{B_2 e^{-R_2/2}}{R_2}
 \ll\frac{(\log M)^2}{\sqrt{\log M}}e^{-c_1\sqrt{\log M}},
 \qquad
 \frac{B_3 e^{-R_3/2}}{R_3}\ll M e^{-c_2(\log M)^2}
\]
for fixed $c_1,c_2>0$. Both tend to zero. Subtracting the
two later increments and the auxiliary increment exactly as
in \eqref{mixfirst} therefore gives
\[
 \liminf_t G_t(D)\ge J(T^+)-H(T)-\mathcal B-o(n).
\]
This part of the argument uses no coefficient ideal.
By \eqref{carryfreesummary}, for
$a_{\rm min}=b\Delta/400$ and large $Y$,
\[
 \liminf_t G_t(D)\ge a_{\rm min}n A_* .
\]
Here $n$ is chosen above the finitely many thresholds for
the construction at this $X$. Take $P=3S_{\max}$,
$\kappa_0=a_{\rm min}nA_*/(12S_{\max})$ and
$\gamma=a_{\rm min}nA_*/4$. Then
$P\kappa_0+\gamma=a_{\rm min}nA_*/2$.

Let $\mathcal S$ be all places of $F$ over the indicated
prime range, adding one place with zero assignments if
necessary. Take
\[
 \eta=\left(1+\sum_{\mathfrak w\in\mathcal S}
                              n_{\mathfrak w,F}\right)^{-1}.
\]
At a nondummy place $\mathfrak w\mid v\mid p$ put, on the
originally active pieces,
\[
 \sigma_i(\mathfrak w)
   =M d_p\log p\,
       \one_{\{s_i p/X\in L^-,\,\Frob_v=\theta\}}.
\]
The multiplicities are $0$ or $M<p$ and vanish on inactive
pieces. The normalized finite strip criterion and the
strict mesh inequalities verify the local assumptions as
in Proposition~\ref{mixcell}. The choice of $\eta$ is fixed
before $c_{\rm loc}$ and $t$. Theorem~\ref{simulmain} with
the deleted list equal to $D$ gives a corrected $A$ with
$\kappa>\kappa_0$ and weights of total mass
$\sum_{j\in D}k_j/\kappa=1$.

\proofstep{Summation before rounding}
The local degree formula gives
\[
 \sum_{\mathfrak w\mid v} n_{\mathfrak w,F}
 =\frac{[K_v:\Q_p]}{[F:\Q]}
                   \sum_{\mathfrak w\mid v}[F_{\mathfrak w}:K_v]
 =n_{v,K}.
\]
Hence the sum of $n_{\mathfrak w,F}\sigma_i(\mathfrak w)$ is
exactly $M S_{s_i}(L^-,\theta)$. The loss from the tolerance
is $<1$. By \eqref{simuldom}, \eqref{walkheight} and
\eqref{simularch}, in that order,
\[
 \begin{aligned}
 M\sum_i\omega_i S_{s_i}(L^-,\theta)-1
 &\le\sum_{\mathfrak w\in\mathcal S}n_{\mathfrak w,F}y_{\mathfrak w}(A)\\
 &\le\frac{1}{\kappa tN}\sum_{v\mid\infty}n_{v,F}\log F_v(A)\\
 &\le\frac{U_{\rm low}}{\kappa}
   +\sum_{\substack{j\in D\\k_j>0}}\frac{k_j}{\kappa}
           \left(h_j+\log\frac{eD_j}{k_j}\right)+o_t(1).
 \end{aligned}
\]
Here $N$ is the number of copies in $A$. For $k_j>0$ we have
$D_j\ge k_j$. By concavity of $\log$ the logarithmic
contribution is at most
\[
 \log\left(\sum_{k_j>0,\ j\in D}\frac{k_j}{\kappa}
                   \frac{eD_j}{k_j}\right)
 \le\log(eD_*/\kappa),\qquad D_*=\sum_{j\in D}D_j .
\]
The cutoff $S/2$ gives $D_*\le4nB_1/S_{\min}$. Thus
\[
 \begin{aligned}
 D_*/\kappa&\ll B_1 M^{2\xi}/A_*\ll M^{8+2\xi},\\
 U_{\rm low}/\kappa&\ll M^{2+61\xi}/(XA_*)=o(1).
 \end{aligned}
\]
Since $\kappa>\kappa_0$ at fixed $X$, choose $t$ large
enough that the remaining error is at most one. The bound
$h_j\le H_*\le(M+A_*)b/d+O(1)$ proves the first assertion
after division by $M$. We need only one such $t$, and take
no limit of the weights.

\proofstep{Passage to all but a small set}
Omit the two end pieces of a grid of width $w$ and the
closed cells meeting a point $\log p-Y-z$ with $z$ an
endpoint of $\log L^-$ and $p$ in the indicated range.
There are $O(M^5)$ points, each meeting at most two cells.
The omitted length is $O((1+M^5)w)=o(1)$. On every retained
cell each membership condition is constant. If $B_1$ cells
violated the asserted bound for the trimmed sum, applying
the first assertion to their closures would contradict the
minimum bound. Thus for each $\theta$ at most $B_1w=O(\sqrt Y)$
length is lost. Take the union over the fixed finite group.
The change from $\log L^-$ back to $E$ costs at most
$P'_+(b-|L^-|_{\log})=o(1)$ in measure by translation and
reflection for each prime. This proves the proposition.
\end{proof}

\subsection{The exceptional set for the lattice index}\label{vthreelattice}
Return to $I_Y$, $P_\pm$, $m$ and $M$ of
Section~\ref{mixmeasure}. We give the lattice deduction of
both estimates. It will also retain the integral data needed
for Corollary~\ref{miximage}.

\begin{proposition}\label{mixexception}
There exist $Y_0,C_{\rm exc}>0$ such that for every $Y\ge Y_0$
and every union $E\subset I_Y$ of at most $4M^2$ closed
intervals with $|E|=b$ and $E+b\Z=\R$, the following holds.
Take $L^\circ=\exp E$. Outside a set of $r\in I_Y$ of measure
at most $C_{\rm exc}\sqrt Y$, we have simultaneously for all
$\theta\in G$
\begin{equation}\label{mixscalar}
 \mu_{e^{-r}}\le t_m+O(mY/M),\qquad
 P_\theta(E,Y+r)\le b/d+O(Y/M).
\end{equation}
The implied constants are independent of $E$.
\end{proposition}

\begin{proof}
First take $L^\circ=L^-$ in both the local conditions and
the lattice. Only $P_-\le p\le P_+$ can contribute, and
$P_+=Xm^{2\xi}<m^3\le M^3$ for large $X$ by
Section~\ref{ss:fields-and-intervals}. Since $r\mapsto\log p-Y-r$
preserves length, the exceptional set for this replacement has
measure at most
\[
 \begin{aligned}
 \sum_{P_-\le p\le P_+}
 |\{r\in I_Y:\log p-Y-r\in E\setminus\log L^-\}|
 &\le P_+(b-|L^-|_{\log})\\
 &\ll M^3M^{-14+\xi}=o(1).
 \end{aligned}
\]

Partition $I_Y$ into intervals of length $w$ apart from the
end intervals. Omit the latter and every interval whose closure
meets
\[
 \{\log p-Y-z:P_-\le p\le P_+,\ z\in\partial(\log L^-)\}.
\]
There are $O(M^3M^2)=O(M^5)$ such points, each in at most two
closures. The omitted length is $O((1+M^5)w)=o(1)$. On each
remaining interval the defining ideals for $L^-$ are constant.

Fix $\theta$ and take the closures of any $B_1$ remaining
intervals. There are enough since $B_1w=O(\sqrt Y)$ and
$|I_Y|\asymp Y$. The verification of \eqref{lowtile} for $L^-$
in Proposition~\ref{mixcell} permits the use of
Proposition~\ref{carryfree} at digit order $M$. Thus
\eqref{bridgegraph} follows from \eqref{carryfreesummary}, with
\[
 \begin{aligned}
 H_*&\le(M+A_*)b/d+O_{K,q}(1),\\
 J(T^+)-H(T)-\mathcal B
 &\ge n\big((b\Delta/100)A_*-O(1)\big)\gg nA_* .
 \end{aligned}
\]
The dimension $n$ may be chosen after $X$. The bounds on
$H_*$ and $(J(T^+)-H(T)-\mathcal B)/n$ are uniform in the
admissible sets. Proposition~\ref{mixcell} therefore applies
with $a_{\rm min}=b\Delta/400$ for all sufficiently large $Y$,
uniformly in $E$ and the selected intervals.

The resulting $-\log s_i$ belong to the selected intervals.
With $L^\circ=L^-$ we have
$s_i\in[m^{-\xi},m^\xi]$ and $L^\circ\subseteq[m^{-\xi},m^\xi]$.
By Proposition~\ref{mixcell}, \eqref{bridgelocal} holds for
all $v\mid p$ in the prescribed range, and \eqref{mixlocalideal}
bounds the norm. Thus Lemma~\ref{bridgecomparison} applies at
order $m$ in the ranges of Section~\ref{ss:weights},
without a separation condition at that order.
Its local bound \eqref{bridgeplace} and mean
\eqref{walkmean} give
\[
 \begin{aligned}
 \min_i\mu_{s_i}
 &\le\sum_i\frac{r_{it}}{k_t}\mu_{s_i}
 \le\frac{\log\N_F I_t}{dgu k_t}+\frac{\log U_X}{R}\\
 &\le \frac1u\big(Mb/d+O(Y)\big)+O(X^{-1/2})
  = t_m+O(mY/M).
 \end{aligned}
\]
This calculation uses only local orders and scalar indices.
By constancy of the lattice, the bound holds on one whole
interval of every $B_1$ chosen. Hence fewer than $B_1$ intervals
fail for this $\theta$, of total length at most $B_1w=O(\sqrt Y)$.

Take the union over $\theta\in G$ and include both the omitted
intervals and the exceptional set for replacing $L$ by $L^-$.
The total measure is at most $|G|B_1w+o(1)=O(\sqrt Y)$.
Outside this union the first inequality of \eqref{mixscalar}
holds for $L^\circ=\exp E$. For this set and
$s\in[m^{-\xi},m^\xi]$, Theorem~\ref{index}, \eqref{cov},
gives uniformly
\[
 |\mu_s-mS_s(\theta)|\ll X^{-1/2}.
\]
Since $t_m=mb/d$, division by $m$ yields
\[
 P_\theta(E,Y+r)=S_{e^{-r}}(\theta)
 \le b/d+O(Y/M)+O(X^{-1/2}/m)=b/d+O(Y/M).
\]
\end{proof}

\begin{corollary}\label{miximage}
Under the hypotheses of Proposition~\ref{mixexception}, for
each $r$ outside the same exceptional set and each $\theta\in G$
there exists $B=B(r,\theta)\in M_R(\OO)$ such that
\begin{equation}\label{mixmatrix}
 \begin{gathered}
 B L_0\subseteq\Lambda_{e^{-r}},\qquad B\equiv I_R\bmod q^m\OO,\\
 \frac{\log|\N_{K/\Q}\det B|}{dR}\le t_m+O(mY/M).
 \end{gathered}
\end{equation}
\end{corollary}
\begin{proof}
At every $v\mid q$ the lattice agrees with $L_0$.
Apply Lemma~\ref{bridgefree} of Section~\ref{bridgeroute} to
$\Lambda_{e^{-r}}$ with $\mathfrak n=q^m\OO$. The determinant
bound in \eqref{mixmatrix} follows from \eqref{mixscalar} since
\[
 \frac{\log|\N_{K/\Q}\det B|}{dR}
 \le\mu_{e^{-r}}+O_{K,q}(m/R)\le t_m+O(mY/M).
\]
\end{proof}

\subsection{Averages with arbitrary positive weights}\label{mixlaw}

\sectionopening{In this subsection, we average the prime
sums of Section~\ref{mixmeasure} with respect to any
probability measure supported in the prescribed interval.
The bound for the exceptional measure is uniform in
the choice of weights.}

Put $W=Y^{2/3}$. For a probability measure $\nu$ or its density
we use the convention $(\nu*f)(x)=\int f(x-v)\,d\nu(v)$.

\begin{lemma}\label{mixaverage}
There are constants $Y_0,C_3,C_5>0$ such that for every $Y\ge Y_0$
and every probability measure $\nu$ supported in $[-30W,30W]$,
outside a set of $r\in[-W,W]$ of measure at most $C_5\sqrt Y$
we have
\begin{equation}\label{mixupper}
 (\nu*D_\theta)(Y+r)\le C_3 Y/M
                    \qquad(\theta\in G).
\end{equation}
The exceptional set may depend on $\nu,Y$. All three constants
are independent of $\nu$.
\end{lemma}
\begin{proof}
\proofstep{Finite distributions}
We first prove the assertion for a probability measure of
finite support with constant $C'_3$ on the right. The size
of its support and the masses of its atoms will play no role.
We adapt the independent lifting of \cite[\S3.4]{E} to $\nu$.
Partition $[0,b)$ into $M^2$ equal half-open intervals $J$.
Choose the $v_J$ independently with distribution $\nu$ and put
\[
 E_0=\bigcup_J\big((J+b\Z)\cap[-v_J,b-v_J)\big).
\]
Each $x\in J$ has a unique lift in $[-v_J,b-v_J)$, and each
$J$ contributes at most two half-open intervals. Hence $E_0$
has at most $2M^2$ components, $|\overline{E_0}|=b$ and
$\overline{E_0}+b\Z=\R$.
Since $30W+b<\xi\log m$ for large $Y$, $\overline{E_0}$
satisfies the hypotheses of Proposition~\ref{mixexception}.
Alternatively, for a deduction with only the digit order $M$,
use Proposition~\ref{vthreedirect} instead. Indeed
\[
 \frac{30W+b}{\xi\log M}
 \le\frac{30Y^{2/3}+b}{\xi((1/2-\delta/2)Y-b)}=o(1),
\]
so $\overline{E_0}\subset I'_Y$ and $[-W,W]\subset I'_Y$.
Only the scalar estimate for the closed set is used below.
The constants in the two estimates can be replaced by their
respective maxima.

Fix $|r|\le W$ and $\theta\in G$. Each prime determines $J$ by
$\log p-Y-r\bmod b\in J$. For that $J$,
\[
 \log p-Y-r\in E_0
 \quad\Longleftrightarrow\quad
 \log p-(Y+r-v_J)\in[0,b).
\]
Consequently
\[
 \E P_\theta(E_0,Y+r)
 =\int P_\theta([0,b),Y+r-v)\,d\nu(v)
 =b/d+(\nu*D_\theta)(Y+r).
\]
Let $X_J$ be the contribution from $J$. Each of its at most two
intervals has relative width $O_q(M^{-2})$ at a scale
$P\ge\exp(Y-31W)>M^2$. Counting integers bounds the contribution
of each interval by $O_q((1+P/M^2)Y/P)$. Thus $0\le X_J\ll Y/M^2$.
On each translated interval of logarithmic length $b$,
$\sum_{p\le z}\log p\ll z$ \cite[Lemma~16.7]{Suth}
bounds the prime sum by $O_q(1)$. Thus $\sum_J\E X_J\ll_q1$.
By independence,
\[
 \Var P_\theta(E_0,Y+r)
 =\sum_J\Var X_J\le\sum_J\E X_J^2
 \ll (Y/M^2)\sum_J\E X_J\ll Y/M^2 .
\]
Write $P_{\theta,r}=P_\theta(E_0,Y+r)$. The sums are Borel in
$r$ and the shifts, with finitely many relevant primes.
The shifts range over a finite product of finite sets.
For each choice the exceptional set is Borel. Interchange the
finite weighted sum with the integral in $r$ and apply
Chebyshev's inequality and the union bound over $G$ to get
\[
 \begin{aligned}
 \E\big|\{r\in[-W,W]:
       \max_{\theta\in G}|P_{\theta,r}-\E P_{\theta,r}|>Y/M\}\big|
 &\ll W\frac{Y/M^2}{(Y/M)^2}\\
 &\ll W/Y .
 \end{aligned}
\]
Only the support restriction on $\nu$ enters these estimates.
Fix shifts for which the exceptional measure is $O(W/Y)$.
Since $P_{\theta,r}\le P_\theta(\overline{E_0},Y+r)$,
either proposition gives \eqref{mixupper} outside a
set of measure at most $C_{\rm exc}\sqrt Y+O(W/Y)$.
The threshold for $Y$ is uniform over all resulting closed
sets, and $W/Y=Y^{-1/3}$.

\proofstep{Arbitrary distributions, including atoms}
Use a positive integer $N_0$ for the number of atoms,
counting repetitions. Let $F_\nu(u)=\nu((-\infty,u])$ and put
\[
 v_j=\inf\{u:F_\nu(u)\ge(j-1/2)/N_0\},\qquad
 \nu_{N_0}=N_0^{-1}\sum_{j=1}^{N_0}\delta_{v_j}\qquad(1\le j\le N_0).
\]
All $v_j$ lie in $[-30W,30W]$. By right continuity,
$v_j\le u$ if and only if $(j-1/2)/N_0\le F_\nu(u)$.
Counting grid points and taking left limits gives
\[
 |F_{\nu_{N_0}}(u)-F_\nu(u)|\le1/N_0,\qquad
 |\nu_{N_0}([a,b'))-\nu([a,b'))|\le2/N_0 .
\]
The latter inequality uses $F_\nu(b'-)-F_\nu(a-)$ and so
also holds when either endpoint carries mass. For fixed $r$
the condition on a prime in the convolution is precisely
\[
              v\in[Y+r-\log p,Y+r+b-\log p).
\]
For $|r|\le W$ the relevant $\log p$ therefore lie between
$Y-31W$ and $Y+31W+b$. The total weight on this interval is
$O_q(W)$, since on each unit interval $[u,u+1]$ we have
\[
 \sum_{e^u\le p\le e^{u+1}}W_p(\theta)d_p\log p
 \le e^{-u}\sum_{p\le e^{u+1}}\log p\ll1.
\]
Consequently, uniformly in $r,\theta,\nu$,
\[
 \left|((\nu-\nu_{N_0})*D_\theta)(Y+r)\right|\le C_q W/N_0.
\]
The constant term cancels because the two measures have
mass one. Choose $N_0\ge C_q WM/Y$ at fixed $Y$ and apply the
finite assertion once with $\nu_{N_0}$. This gives the result
with $C_3=C'_3+1$ and the same $C_5$. In particular no limit
of exceptional sets is involved.

\end{proof}

\subsection{A factorial identity for the sum over the Galois group}
\label{mixfactorial}

\sectionopening{In this subsection, we sum the discrepancies
of Section~\ref{mixmeasure} over the Galois group.
We evaluate a weighted average of this sum using the
logarithm of a quotient of factorials.}

For $a>0$ put $U_a(x)=\one_{[-a,a]}(x)/(2a)$. Then
$\phi(x)=(U_{1/2}*U_{1/2})(x)=(1-|x|)_+$ is a Lipschitz
probability density. Define
\[
 k(v)=\frac{\one_{v\ge0}e^{-v}}{\log 2}
       \big(\lfloor e^v\rfloor-2\lfloor e^v/2\rfloor\big),
 \qquad D_{\rm sum}=\sum_{\theta\in G}D_\theta .
\]

\begin{lemma}\label{mixmean}
The function $k$ is a probability density, and
\[
 |(k*D_{\rm sum})(x)|\ll(1+x)^2e^{-x/2}\qquad(x\ge1).
\]
\end{lemma}
\begin{proof}
Since $\lfloor e^v\rfloor-2\lfloor e^v/2\rfloor$
is the parity of $\lfloor e^v\rfloor$, we have $k\ge0$ and
\[
 \int_\R k(v)\,dv
 =\frac1{\log2}\sum_{j\ge0}
    \left(\frac1{2j+1}-\frac1{2j+2}\right)=1 .
\]
Let $\mathcal A=\sum_{n\ge2}\Lambda(n)n^{-1}\delta_{\log n}$
be the von Mangoldt measure. For $v\ge1$,
\[
 \begin{aligned}
 \sum_{n\le v}\Lambda(n)\lfloor v/n\rfloor
 &=\sum_{j\le v}\sum_{n\mid j}\Lambda(n)
 =\log(\lfloor v\rfloor!)\\
 &=v\log v-v+O(\log(2v)),
 \end{aligned}
\]
the last estimate by integral comparison. Taking $v=z$ and
$v=z/2$ with $z=e^x$ gives, for $x\ge1$,
\[
 \begin{aligned}
 (k*\mathcal A)(x)
 &=\frac1{z\log2}\sum_{n\le z}\Lambda(n)
   \big(\lfloor z/n\rfloor-2\lfloor z/(2n)\rfloor\big)\\
 &=\frac{\log(\lfloor z\rfloor!)-2\log(\lfloor z/2\rfloor!)}
        {z\log2}
 =1+O((1+x)e^{-x}).
 \end{aligned}
\]

Put $\mathcal A_0=\sum_{p\ {\rm retained}}d_p\log p\,\delta_{\log p}$.
Since $d_p=p^{-1}-p^{-2}$ and $0\le k(v)\le e^{-v}/\log2$
for $v\ge0$,
\[
 \begin{aligned}
 \big|(k*(\mathcal A-\mathcal A_0))(x)\big|
 &\le\frac1{z\log2}\left(
   \sum_{\substack{p^j\le z\\j\ge2}}\log p+
   \sum_{p\le z}\frac{\log p}{p}+O_{K,q}(1)\right)\\
 &\ll(1+x)^2e^{-x/2}.
 \end{aligned}
\]
Indeed, in the first sum $j\le x/\log2$ and $p\le\sqrt z$.
For each retained prime $\sum_\theta W_p(\theta)=1$.
Thus $D_{\rm sum}=\one_{(-b,0]}*\mathcal A_0-b$, and
integration over $[x,x+b)$ gives
\[
 (k*D_{\rm sum})(x)=\int_x^{x+b}\big((k*\mathcal A_0)(u)-1\big)\,du
 \ll(1+x)^2e^{-x/2}.
\]
\end{proof}

\subsection{A two-sided estimate at every scale}\label{mixlocal}

\sectionopening{In this subsection, we perturb an averaging
density constructed from the kernel of
Section~\ref{mixfactorial}. The uniform bound for the
exceptional measure in Section~\ref{mixlaw} then gives
a two-sided estimate for each Frobenius element.}

\begin{theorem}\label{mixtwo}
Put $\alpha=1/2-\delta$. For every $\theta\in G$,
\begin{equation}\label{mixsmooth}
 f_\theta(Y):=(\phi*D_\theta)(Y)=O(e^{-\alpha Y}).
\end{equation}
\end{theorem}
\begin{proof}
The functions $f_\theta$ are bounded on compact sets and constant
sufficiently far to the left. Hence for every finite $Y$,
\[
 Z(Y)=\sup_{\theta\in G,\ x\le Y} e^{\alpha x}|f_\theta(x)|<\infty .
\]
Truncate the parity kernel and form the probability density
\[
 k_0=k\one_{[0,20W]},\qquad
 \lambda_0=\frac{U_{4W}*\phi*k_0}{\int k_0}.
\]
For large $Y$ its support lies in
$[-4W-1,24W+1]\subset[-30W,30W]$. If $|v|\le2W$,
$|u|\le1$ and $0\le z\le W$, then $|v-u-z|\le4W$. Thus
\[
 \lambda_0(v)\ge\frac1{8W}\int_0^W k(z)\,dz
             \ge\frac1{16W}\qquad(|v|\le2W).
\]

For $|r|\le W$ apply Lemma~\ref{mixmean} to the full kernel
and subtract the tail. Put
\[
 E_Y=Y^2e^{-(Y-5W-1)/2}+Z(Y)e^{-\alpha Y-7W}.
\]
Then
\begin{equation}\label{mixtail}
 \begin{aligned}
 |(\lambda_0*D_{\rm sum})(Y+r)|
 &\ll Y^2e^{-(Y-5W-1)/2}
    +Z(Y)e^{-\alpha Y+5\alpha W}
                      \int_{20W}^\infty e^{-(1-\alpha)v}\,dv\\
 &\ll E_Y .
 \end{aligned}
\end{equation}
Indeed all convolutions converge absolutely by boundedness on
left half-lines. In the omitted tail convolve first with $\phi$.
The arguments of $f_\theta$ are then at most $Y+5W-20W<Y$,
and $5\alpha-20(1-\alpha)=25\alpha-20<-7$.

Put $\epsilon_Y=C_3Y/M$. Apply \eqref{mixupper} with $\lambda_0$.
Outside a set of $r\in[-W,W]$ of length $O(\sqrt Y)$, we have
for all $\theta$ at once
\[
 (\lambda_0*D_\theta)(Y+r)
 \ge(\lambda_0*D_{\rm sum})(Y+r)-(d-1)\epsilon_Y .
\]
By \eqref{mixtail}, this gives
\begin{equation}\label{mixbase}
 (\lambda_0*D_\theta)(Y+r)\ge -C_4(E_Y+\epsilon_Y).
\end{equation}

We use a finite probability space also for the perturbation.
Let $J_*=\lceil Y\rceil$, $W_0=\lfloor W\rfloor$, and put
\[
 \mathcal I=\{(j,k):0\le j\le J_*,\ k\in\Z,\
 J_{jk}=2^{-j}[k,k+1)\subset[-2W_0,2W_0)\},
\]
where $j$ is integral. At level $j$ there are $4W_0 2^j$
intervals. Take the uniform law on $\{-1,1\}^{\mathcal I}$,
with coordinate signs $\varepsilon_{jk}$ common to all $r$.
Set
\[
 g(v)=\frac1{256W}\sum_{(j,k)\in\mathcal I}
          2^{-j/4}\varepsilon_{jk}\one_{J_{jk}}(v).
\]
At most one interval at each level contains $v$. The lower
bound for $\lambda_0$ on the support of $g$ and the length
$4W_0\le4W$ give
\[
 |g(v)|\le\frac1{256W}\sum_{j\ge0}2^{-j/4}\le\frac1{32W},
 \quad \lambda_0+g\ge0,\quad
 \tfrac12\le\int_\R(\lambda_0+g)\le2 .
\]
Thus Lemma~\ref{mixaverage} applies to the density
$\lambda=(\lambda_0+g)/\int_\R(\lambda_0+g)$ for every choice
of signs.

Fix $\theta$ and put $X_r=(g*D_\theta)(Y+r)$,
$\sigma_r^2=\E X_r^2$. There is a fixed $C_D$ with
$\|D_\theta\|_\infty\le C_D$ for every $\theta$. Indeed
$0\le W_p(\theta)\le1$ and $d_p\le1/p$ give
\[
 0\le P_\theta([0,b),x)\le e^{-x}\sum_{p\le qe^x}\log p\ll q
\]
for every real $x$, with zero sum below the first prime.
Put $\mathcal R_Y=3C_D2^{-J_*}$. For all $|r|\le W$ we claim
\begin{equation}\label{mixvariance}
                 |f_\theta(Y)|\le C W\sigma_r+\mathcal R_Y .
\end{equation}
Write $\psi_j$ for the step function equal on $J_{jk}$
to $\phi(2^{-j}k-r)$ and zero outside the tree, and take
$\psi_{-1}=0$. For $W\ge4$, $[r-1,r+2]$ lies inside the
closed endpoints of the tree. All these functions vanish
off this interval. Since $\phi$ is $1$-Lipschitz,
\[
 \|\phi(\,\cdot-r)-\psi_{J_*}\|_\infty\le 2^{-J_*},\qquad
 \psi_{J_*}=\sum_{j=0}^{J_*}(\psi_j-\psi_{j-1})
           =\sum_{(j,k)\in\mathcal I}c_{jk}(r)\one_{J_{jk}} .
\]
The support statement follows since a nonzero left endpoint
value requires $r-1<2^{-j}k<r+1$ and the interval length is
at most one. The possible equality at an outer endpoint of
the tree affects neither the bound nor the integral.
At positive levels the left endpoints of a child and its
parent differ by $0$ or $2^{-j}$. At level zero use
$\|\phi\|_\infty=1$. Thus
\[
 |c_{jk}(r)|\le2^{-j},\quad
 \#\{k:c_{jk}(r)\ne0\}\le 3\cdot2^j+2,\quad
 \sum_{j,k}2^{j/2}|c_{jk}(r)|^2\ll\sum_{j\ge0}2^{-j/2}.
\]
For $a_{jk}=\int_{J_{jk}}D_\theta(Y+r-v)\,dv$,
the substitution $v-r=u$ and the length-three support give
\[
 \left|f_\theta(Y)-\sum_{j,k}c_{jk}(r)a_{jk}\right|
 \le\int_\R|\phi(v-r)-\psi_{J_*}(v)|\,C_D\,dv\le\mathcal R_Y.
\]
With $b_{jk}=2^{-j/4}a_{jk}/(256W)$ independence gives
$\sigma_r^2=\sum b_{jk}^2$. Cauchy--Schwarz now gives
\[
 \left|\sum_{j,k}c_{jk}(r)a_{jk}\right|
 \le\left(\sum 2^{j/2}|c_{jk}(r)|^2\right)^{1/2}
    \left(\sum 2^{-j/2}|a_{jk}|^2\right)^{1/2}
 \ll 256W\sigma_r .
\]
This proves \eqref{mixvariance}. In the fourth moment only
even multiplicities survive. With any ordering of $\mathcal I$,
\[
 \E X_r^4=\sum_i b_i^4+6\sum_{i<i'}b_i^2b_{i'}^2
         =3\sigma_r^4-2\sum_i b_i^4\le3\sigma_r^4 .
\]
If $\sigma_r>0$, Cauchy--Schwarz yields
\[
 \tfrac34\sigma_r^2
 \le \E\big(X_r^2\one_{\{X_r^2\ge\sigma_r^2/4\}}\big)
 \le \sqrt3\,\sigma_r^2\Prob\{|X_r|\ge\sigma_r/2\}^{1/2}.
\]
By symmetry $\Prob\{X_r\ge\sigma_r/2\}\ge3/32$.

Suppose $|f_\theta(Y)|>\mathcal R_Y+
2C(C_4+2)W(E_Y+\epsilon_Y)$, using $C$ in \eqref{mixvariance}.
At each $r$ satisfying
\eqref{mixbase}, the density $\lambda$ violates \eqref{mixupper}
with probability at least $3/32$. Indeed, by \eqref{mixvariance}
we have $\sigma_r/2>(C_4+2)(E_Y+\epsilon_Y)$, so
\[
 X_r\ge\sigma_r/2
 \quad\Longrightarrow\quad
 (\lambda*D_\theta)(Y+r)
 \ge\frac{X_r-C_4(E_Y+\epsilon_Y)}{\int_\R(\lambda_0+g)}
 >\epsilon_Y .
\]
For fixed $Y$ let
$A=\{r\in[-W,W]:(\lambda*D_\theta)(Y+r)>\epsilon_Y\}$.
For each sign vector this is a Borel set. Averaging its
indicator over the same finite sign space for every $r$ gives
\[
 \E|A|=\int_{-W}^W\Prob\{r\in A\}\,dr
 \ge\tfrac3{32}\big(2W-O(\sqrt Y)\big)\gg W .
\]
For every choice of signs Lemma~\ref{mixaverage} gives
$|A|\le C_5\sqrt Y=o(W)$, a contradiction. By the definition
of $M$ in Section~\ref{bridge},
\[
 M\ge q^{-1}e^{(1/2-\delta/2)Y},\qquad
 e^{\alpha Y}\epsilon_Y
     =C_3Y e^{\alpha Y}/M\le qC_3Y e^{-\delta Y/2}.
\]
The truncation error satisfies
\[
 e^{\alpha Y}\mathcal R_Y
 \le3C_D\exp\big(-(\log2-1/2+\delta)Y\big)=o(1).
\]
Since $W=Y^{2/3}=o(Y)$, for all $Y\ge Y_0$ we obtain
\[
 \begin{aligned}
 e^{\alpha Y}|f_\theta(Y)|
 &\le C W\big(Y^2 e^{-\delta Y+(5W+1)/2}
         +Y e^{-\delta Y/2}+e^{-7W} Z(Y)\big)
                       +e^{\alpha Y}\mathcal R_Y\\
 &\le 1+\tfrac12 Z(Y).
 \end{aligned}
\]
Taking the supremum on $[Y_0,Y]$ and using monotonicity gives
\[
 Z(Y)\le\max\{Z(Y_0),1+\tfrac12 Z(Y)\}
 \quad\Longrightarrow\quad Z(Y)\le\max\{Z(Y_0),2\}.
\]
This proves \eqref{mixsmooth}.
\end{proof}

\subsection{Mellin continuation for every subfield}\label{mixmellin}

\sectionopening{In this subsection, we sum the estimates
of Section~\ref{mixlocal} over a subgroup of the Galois
group. This isolates the degree-one primes of the fixed
field and yields a holomorphic continuation of the
transform of their smoothed discrepancy.}

\begin{corollary}[Theorem~\ref{target}]\label{mixdedekind}
Every zero $\rho$ of a Dedekind zeta function with
$0<\Re\rho<1$ satisfies $\Re\rho=1/2$.
\end{corollary}
\begin{proof}
Let $B$ be a number field, $K$ its normal closure,
$H_B=\operatorname{Gal}(K/B)$ and $n_B=[B:\Q]$. Choose $q\ge1000$
splitting completely in the normal closure over $\Q$ of the
Hilbert class field of $K$. Such primes exist by
\cite[(1.1)]{LO}, and every prime of $K$ above $q$ is principal
by \cite[Proposition~7.6.3 and Corollary~7.6.4]{Sharifi}.

For each retained $p$ write $a_B(p)$ for the number of degree-one
primes of $B$ above $p$. If $v\mid\mathfrak p\mid p$ in $K/B/\Q$,
inertia is trivial and the decomposition group is
$D_v=\langle\Frob_v\rangle$. Hence
\[
 f(\mathfrak p/p)=[D_v:D_v\cap H_B],\qquad
 f(\mathfrak p/p)=1\quad\Longleftrightarrow\quad \Frob_v\in H_B .
\]
Above each such $\mathfrak p$ the local degrees in $K$ sum to
$[K:B]=d/n_B$. Consequently
\[
 \sum_{\theta\in H_B}W_p(\theta)
 =\frac1d\sum_{\substack{v\mid p\\\Frob_v\in H_B}}[K_v:\Q_p]
 =\frac{a_B(p)}{n_B} .
\]

Put $g_b=\phi*\one_{(-b,0]}$ and define for $x\in\R$
\[
 F_B(x)=\sum_{p\ {\rm retained}} a_B(p)d_p\log p\,g_b(x-\log p)
                          -b\one_{[0,\infty)}(x).
\]
Since $n_B|H_B|=d$ and $\int_\R\phi=1$, Theorem~\ref{mixtwo}
gives
\[
 F_B(x)=n_B\sum_{\theta\in H_B}f_\theta(x)
       =O_\delta(e^{-(1/2-\delta)x})\qquad(x\ge0).
\]
For $x$ sufficiently far to the left, $F_B(x)=0$ since
$\operatorname{supp}g_b\subseteq[-b-1,1]$.
With $K,q$ fixed, $F_B$ is independent of $\delta$, and we may
take $\delta>0$ arbitrarily small. Thus
$\mathcal F_B(z)=\int_\R F_B(x)e^{-zx}\,dx$ is holomorphic on
$\Re z>-1/2$.

For $\Re z>0$ the two factors of $g_b$ have transforms
\[
 \int_{-b}^0 e^{-zx}\,dx=\frac{e^{bz}-1}{z},
 \qquad \int_\R\phi(x)e^{-zx}\,dx
       =\left(\frac{\sinh(z/2)}{z/2}\right)^2.
\]
Absolute convergence and the Euler product give
\begin{equation}\label{mixcontinuation}
 \mathcal F_B(z)+\frac b z
 =\frac{e^{bz}-1}{z}
       \left(\frac{\sinh(z/2)}{z/2}\right)^2
       \left(-\frac{\zeta'_B}{\zeta_B}(1+z)+E_B(z)\right).
\end{equation}
The error $E_B$ is holomorphic on $\Re z>-1/2$. Indeed the
$p^{-2}$ correction converges absolutely there, and the excluded
primes contribute finitely many regular local terms. For $j\ge2$
the coefficient of $p^{-js}$ in $-\zeta'_B(s)/\zeta_B(s)$ is
\[
 (\log p)\sum_{\substack{\mathfrak p\mid p\\
                         f(\mathfrak p/p)\mid j}}
 f(\mathfrak p/p)\le n_B\log p .
\]
Thus the remaining series converges normally on compact subsets
of $\Re z>-1/2$, since $\sum_p(\log p)p^{-2(1+\Re z)}$ does.

\proofstep{A holomorphic identity}
Write $\Omega=\{z:\Re z>-1/2\}$. To keep the subgroup $H_B$
distinct from the regularized zeta function, put
\[
 \begin{aligned}
 Z_B(z)&=z\zeta_B(1+z),&
 Z_B(0)&=\operatorname*{Res}_{s=1}\zeta_B(s),\\
 K_b(z)&=\frac{e^{bz}-1}{z}
                \left(\frac{\sinh(z/2)}{z/2}\right)^2,&
 K_b(0)&=b .
 \end{aligned}
\]
The formulas in the first column are for $z\ne0$. The
simple pole theorem gives $Z_B(0)\ne0$, and the power series
of the two factors give $K_b(z)=b+O(z)$ at zero.
Both functions are holomorphic on $\Omega$. For $\Re z>0$,
multiply \eqref{mixcontinuation} by $zZ_B(z)$. Since
\[
 -z^2\zeta_B'(1+z)=Z_B(z)-zZ_B'(z),
\]
we obtain
\[
 (z\mathcal F_B(z)+b)Z_B(z)
 =K_b(z)\big(Z_B(z)-zZ_B'(z)+zE_B(z)Z_B(z)\big).
\]
Thus throughout $\Omega$ the identity theorem gives
\begin{equation}\label{vthreehol}
 zK_b(z)Z_B'(z)=Z_B(z)
      \big(K_b(z)-b+zK_b(z)E_B(z)-z\mathcal F_B(z)\big).
\end{equation}
Both sides vanish at zero. The factor $z$ multiplying $Z_B$
in the clearing operation removes the remaining term $b/z$.
No division by $Z_B$ on the extended domain is involved.

If $\zeta_B(\rho)=0$ and $1/2<\Re\rho<1$, put $z_0=\rho-1$.
The equalities $e^{bz_0}=1$ and $\sinh(z_0/2)=0$ are each
impossible since $\Re z_0<0$. Thus $z_0K_b(z_0)\ne0$.
As $Z_B(0)\ne0$, write $Z_B(z)=(z-z_0)^h U(z)$ locally
with $1\le h<\infty$ and $U(z_0)\ne0$. The coefficient of
$(z-z_0)^{h-1}$ on the left of \eqref{vthreehol} is
$h z_0 K_b(z_0)U(z_0)\ne0$, while the right side is divisible
by $(z-z_0)^h$. This excludes every such zero, including a
multiple zero.

\proofstep{Equivalent meromorphic argument}

By meromorphic continuation, \eqref{mixcontinuation} holds on
$\Omega$. For $-1/2<\Re z<0$ neither transform factor
vanishes. A zero $\rho$ with $1/2<\Re\rho<1$ would give a pole
at $z=\rho-1$, where the left side is holomorphic. The functional
equation excludes zeros with $0<\Re\rho<1/2$, since the gamma
factors are regular and nonzero in the open strip
\cite[\S5.2]{DLMF}.

For Hecke's continuation and functional equation
\cite{HeckeZeta} over an arbitrary number field $B$, see
\cite[Remark~19.13]{Suth} and the proof of
\cite[Corollary~29.10.3(a)]{Voight}.
\end{proof}

\subsection{Finite-order Hecke characters}\label{heckefinite}

\sectionopening{In this subsection, we deduce the finite-order
Hecke assertion from Section~\ref{mixmellin}. Following
the abelian factorization used in \cite[Corollary~1.2]{E},
we include the Euler factors at ramified primes.}

\begin{corollary}\label{heckeresult}
For every number field $B$ and every finite-order Hecke character
$\chi$ of $B$,
\[
 L(\rho,\chi)=0,\quad 0<\Re\rho<1
 \quad\Longrightarrow\quad \Re\rho=1/2 .
\]
This holds also for imprimitive $L$-functions.
\end{corollary}

\begin{proof}
Regard $\chi$ as a continuous character of the
id\`ele class group $C_B$, including its components
at infinity. Since $\ker\chi$ is open of finite index, global
reciprocity and the existence theorem \cite[Chapter~VI]{Neukirch},
\cite[Theorems~28.4, 28.6 and 28.7]{Suth} give a finite abelian
extension $F/B$ with
\[
 G=\operatorname{Gal}(F/B)\simeq C_B/\ker\chi .
\]
We use arithmetic Frobenius. Each $\psi\in\widehat G$ pulls back
to a Hecke character with primitive $L$-function $L_B(s,\psi)$,
and $\chi$ is among these characters.

At a finite prime $\mathfrak p$ of $B$ let $I$ be the inertia
group, $g\in G/I$ the Frobenius and $f$ its order. Put
$T=(\N\mathfrak p)^{-s}$. By local reciprocity and compatibility
with global reciprocity, the local units map onto $I$ and a
uniformizer maps to $g$ modulo inertia
\cite[Lecture~27, Theorem~27.2 and
pp.~6--7, and Lecture~28, pp.~2--3]{Suth}.

Restriction from $\widehat{G/I}$ to the character group of
$\langle g\rangle$ is surjective. Thus for every $\zeta^f=1$,
\[
 \#\{\psi\in\widehat G:\psi|_I=1,\ \psi(g)=\zeta\}
 =\frac{|G|}{|I|f}
 =\#\{\mathfrak P\text{ of }F:\mathfrak P\mid\mathfrak p\}.
\]
The characters nontrivial on $I$ have local factor one. Hence
\[
 \prod_{\substack{\psi\in\widehat G\\ \psi|_I=1}}
       (1-\psi(g)T)^{-1}
   =(1-T^f)^{-|G|/(|I|f)}
   =\prod_{\mathfrak P\mid\mathfrak p}
       (1-(\N\mathfrak P)^{-s})^{-1}.
\]
Multiplying for $\Re s>1$ and continuing meromorphically gives
\[
 \zeta_F(s)=\prod_{\psi\in\widehat G}L_B(s,\psi).
\]
By Hecke's theorem \cite{HeckeL}, \cite[Chapter~VII]{Neukirch},
all nontrivial factors are holomorphic in the open strip.
For the completed functions see also
\cite[\S4.7, Definition~5.20 and Theorem~5.22(b)]{Poonen}.
At complex places a finite-order character is trivial. At real
places it is trivial or the sign character. Its gamma factors
are therefore regular and nonzero for $0<\Re s<1$.

The trivial factor $\zeta_B$ is holomorphic there as well, so
no pole can cancel a zero of $L(s,\chi)$. By Theorem~\ref{target}
applied to $F$, in the open strip we have
\[
 L(\rho,\chi)=0\quad\Longrightarrow\quad
 \zeta_F(\rho)=0\quad\Longrightarrow\quad\Re\rho=1/2 .
\]
Omitting an unramified Euler factor multiplies the primitive
function by $1-\chi(\mathfrak p)(\N\mathfrak p)^{-s}$.
Every zero of this multiplier satisfies
$(\N\mathfrak p)^{-\Re s}=1$, hence $\Re s=0$.
\end{proof}

\Needspace{28\baselineskip}
\subsection{All unitary Hecke characters over the rationals}
\label{sec:unitaryQ}

\begin{corollary}\label{allunitaryQ}
For every continuous unitary Hecke character $\chi$ of $\Q$,
\[
 L_\Q(\rho,\chi)=0,\quad 0<\Re\rho<1
 \quad\Longrightarrow\quad \Re\rho=\tfrac12 .
\]
\end{corollary}

\begin{proof}
Every id\`ele class over $\Q$ has a unique representative
$(x,u)$ with $x>0$ and $u\in\widehat{\Z}^{\,\times}$.
Indeed multiplication by a rational number cancels all finite
valuations, and positivity fixes the remaining sign. The quotient map restricts to a continuous
open bijection on this open subgroup of $\mathbb A_\Q^\times$.
Thus, as topological groups \cite[Example~5.13]{Poonen},
\[
 C_\Q=\Q^\times\backslash\mathbb A_\Q^\times
      \simeq\R_{>0}\times\widehat{\Z}^{\,\times},
 \qquad |(x,u)|_\Q=x .
\]
The restriction of $\chi$ to $\R_{>0}$ is $x\mapsto x^{it}$
for some $t\in\R$. Its restriction to $\widehat{\Z}^{\,\times}$
has finite image. In fact the inverse image of an arc about
$1$ containing no nontrivial subgroup contains an open subgroup,
which lies in the kernel and has finite index by compactness.
Hence
\[
 \chi=\chi_0|\cdot|_\Q^{it},\qquad \chi_0\text{ of finite order}.
\]
At a prime $p$ we have $\chi_p=\chi_{0,p}|\cdot|_p^{it}$.
The two characters agree on $\Z_p^\times$, and $|p|_p=p^{-1}$.
Thus the finite Euler factors satisfy
\[
 L_p(s,\chi_p)=
 \begin{cases}
 (1-\chi_{0,p}(p)p^{-(s+it)})^{-1},
                 &\chi_{0,p}\ \text{unramified},\\
 1,              &\chi_{0,p}\ \text{ramified}
 \end{cases}
 =L_p(s+it,\chi_{0,p}).
\]
Multiplication for $\Re s>1$ gives
$L_\Q(s,\chi)=L_\Q(s+it,\chi_0)$, with the right side supplying
meromorphic continuation. The identity persists if the same
finite set of Euler factors is omitted on both sides.
Apply Corollary~\ref{heckeresult} to $\rho+it$, whose real
part equals $\Re\rho$.
\end{proof}

\Needspace{8\baselineskip}
\phantomsection

\begin{samepage}
\bigskip
\noindent Department of Mathematics, Purdue University, West Lafayette, IN, 47907, USA

\smallskip
\noindent\href{mailto:liu2053@purdue.edu}{\texttt{liu2053@purdue.edu}}
\end{samepage}

\addcontentsline{toc}{references}{References}
\begin{thebibliography}{99}
\bibitem{AlpogeLean} L.~Alp\"oge, with Claude,
\href{https://github.com/homeowmorphism/riemann-hypothesis-original}{\emph{Lean formalization of the Riemann hypothesis and Dirichlet GRH}},
original release, November 2026.
\href{https://alpo.ge/remark.pdf}{Announcement}.

\bibitem{DLMF} R.~A. Askey and R.~Roy,
\href{https://dlmf.nist.gov/5}{\emph{Gamma function}},
Chapter~5 of the \emph{NIST Digital Library of Mathematical Functions},
National Institute of Standards and Technology, version~1.2.8,
15 September 2026, \href{https://dlmf.nist.gov/5.2.i}{\S5.2(i)}
and \href{https://dlmf.nist.gov/5.11.E1}{(5.11.1)}.

\bibitem{Axiom} Axiom Math,
\emph{Report: The Extended Riemann Hypothesis for Dedekind zeta
functions of totally real fields}, 2026,
\href{https://hexagonmath.org/2611.01389v1}{Hexagon 2611.01389v1},
\href{https://hexagonmath.org/pdf/2611.01389v1\#page=3}{Corollary~1.2
and Theorem~1.4, p.~3}.

\bibitem{Bini} D.~Bini,
\href{https://doi.org/10.1007/BF02575865}{\emph{Relations between exact and approximate bilinear algorithms. Applications}},
Calcolo \textbf{17} (1980), 87--97.

\bibitem{Bombieri} E. Bombieri, \href{https://www.numdam.org/article/SB_1972-1973__15__234_0.pdf}{\emph{Counting points on curves over finite fields}},
S\'eminaire Bourbaki, 1972/73, Exp.~430, \textbf{15} (1974), 234--241.

\bibitem{BryantTupper} D.~Bryant and P.~F.~Tupper,
\href{https://doi.org/10.46298/dmtcs.2080}{\emph{Diversities and the geometry of hypergraphs}},
Discrete Math. Theor. Comput. Sci. \textbf{16} (2014), no.~2, 1--20.

\bibitem{BV} D.~Bug\'ar and P.~Vrana,
\href{https://doi.org/10.1007/s00023-024-01486-3}{\emph{Interpolating between R\'enyi entanglement entropies for arbitrary bipartitions via operator geometric means}},
Ann. Henri Poincar\'e \textbf{26} (2025), 2779--2826.
\href{https://arxiv.org/pdf/2208.14438\#page=23}{Corollary~3.24}.

\bibitem{Conrad} K.~Conrad,
\href{https://kconrad.math.uconn.edu/blurbs/gradnumthy/relativeintandidealclasses.pdf}{\emph{Ideal classes and relative integers}},
University of Connecticut, expository notes, pp.~2--4,
Lemmas~5, 8 and Theorems~6, 10.

\bibitem{Dedekind} R. Dedekind, Supplement~XI to P. G. L. Dirichlet,
\emph{Vorlesungen \"uber Zahlentheorie}, 3rd ed., ed. R. Dedekind,
Vieweg, Braunschweig, 1879.

\bibitem{DKSS} Z.~Dvir, S.~Kopparty, S.~Saraf and M.~Sudan,
\emph{Extensions to the method of multiplicities, with applications to Kakeya sets and mergers},
SIAM J. Comput. \textbf{42} (2013), 2305--2328,
\href{https://arxiv.org/abs/0901.2529}{arXiv:0901.2529}.

\bibitem{Dwork} B.~Dwork, \href{https://doi.org/10.1007/978-3-642-87942-5_5}{\emph{On the rationality of zeta functions and $L$-series}}, in T.~A.~Springer (ed.), \emph{Proceedings of a Conference on Local Fields} (Driebergen, 1966), Springer, Berlin, 1967, 40--55.

\bibitem{EGK} K.~Ebrahimi-Fard, L.~Guo and D.~Kreimer,
\emph{Spitzer's identity and the algebraic Birkhoff decomposition in pQFT},
J. Phys. A \textbf{37} (2004), 11037--11052,
\href{https://arxiv.org/abs/hep-th/0407082}{arXiv:hep-th/0407082}.

\bibitem{HeckeZeta} E. Hecke, \emph{Ueber die Zetafunktion beliebiger algebraischer Zahlk\"orper},
Nachr. Ges. Wiss. G\"ottingen, Math.-Phys. Kl. (1917), 77--89.

\bibitem{HeckeL} E.~Hecke,
\emph{\"Uber die $L$-Funktionen und den Dirichletschen Primzahlsatz
f\"ur einen beliebigen Zahlk\"orper},
Nachr. Ges. Wiss. G\"ottingen, Math.-Phys. Kl. (1917), 299--318.

\bibitem{Hermite} Ch.~Hermite,
\href{https://history-of-approximation-theory.com/fpapers/her1.pdf}{\emph{Sur la formule d'interpolation de Lagrange}},
J. Reine Angew. Math. \textbf{84} (1878), 70--79.

\bibitem{LO} J.~C. Lagarias and A.~M. Odlyzko,
\emph{Effective versions of the Chebotarev density theorem},
in A.~Fr\"ohlich (ed.), \emph{Algebraic Number Fields:
$L$-Functions and Galois Properties}, Academic Press,
London, 1977, 409--464.

\bibitem{LiuDir} B.~Liu,
\emph{On a complete written proof of the Generalized Riemann Hypothesis for Dirichlet $L$-Functions},
Version~2, 1 December 2026. \href{https://arxiv.org/abs/2611.38136v2}{arXiv:2611.38136v2}.
\href{https://hexagonmath.org/2611.01218v1}{Hexagon 2611.01218v1}.

\bibitem{LiuRH} B.~Liu,
\emph{On a complete written proof of the Riemann Hypothesis},
Version~1, 27 November 2026. \href{https://arxiv.org/abs/2611.38136v1}{arXiv:2611.38136v1}.
\href{https://hexagonmath.org/2611.01134v1}{Hexagon 2611.01134v1}.

\bibitem{CM} B.~Liu,
\emph{On the Extended Riemann Hypothesis for Totally Real and CM Fields},
2026. \href{https://arxiv.org/abs/2612.00545v2}{arXiv:2612.00545v2}.
Earlier version at \href{https://hexagonmath.org/2611.01371v3}{Hexagon 2611.01371v3}.

\bibitem{Lu} H.~L\"u,
\emph{Polynomial separation of a shared tensor leg and matrix
multiplication in arbitrary characteristic}, 2026,
\href{https://arxiv.org/abs/2610.18914v1}{arXiv:2610.18914v1}.

\bibitem{MilneANT} J.~S. Milne,
\href{https://www.jmilne.org/math/CourseNotes/ANT.pdf}{\emph{Algebraic Number Theory}},
version 3.08, Theorems~1.14, 7.13 and 7.15.

\bibitem{Neukirch} J.~Neukirch, \emph{Algebraic Number Theory},
translated by N.~Schappacher, Grundlehren Math. Wiss. \textbf{322},
Springer, Berlin, 1999.

\bibitem{ACH} OpenAI, \emph{Adelic comparison for tensors and
Hodge filtrations}, OpenAI Math Release preprint, December 11, 2026 edition
(title page dated December 9, 2026),
Theorem A.1.
\href{https://github.com/openai/math/blob/0a7d702ba75db81ba09de7600adeefcd637588c1/preprints/Adelic-comparison-for-tensors-and-Hodge-filtrations-December-11-2026/paper.pdf}{Preprint}.

\bibitem{TensorGeom} OpenAI, \emph{Arithmetic tensor geometry},
OpenAI Math Release preprint, December 11, 2026 edition
(title page dated December 9, 2026),
\S\S3--4, 16.1 and Appendices A--B.
\href{https://github.com/openai/math/blob/0a7d702ba75db81ba09de7600adeefcd637588c1/preprints/Arithmetic-tensor-geometry-December-11-2026/paper.pdf}{Preprint}.

\bibitem{HC} OpenAI,
\href{https://github.com/openai/math/blob/main/preprints/Circuit-lower-bounds-for-Hamiltonian-cycle-and-the-permanent-November-24-2026/paper.pdf}{\emph{Circuit lower bounds for Hamiltonian cycle and the permanent}},
OpenAI Math Release, November 24, 2026 edition.

\bibitem{Euclidean} OpenAI,
\href{https://github.com/openai/math/blob/0a7d702ba75db81ba09de7600adeefcd637588c1/preprints/Euclidean-geometry-in-the-asymptotic-spectrum-of-tensors-November-24-2026/paper.pdf}{\emph{Euclidean geometry in the asymptotic spectrum of tensors}},
OpenAI Math Release preprint, November 24, 2026 edition,
Theorem~1.1, Lemmas~2.2--2.3, \S2.3, Proposition~3.3,
Corollary~3.4, Theorem~4.3, Proposition~5.2 and Theorem~5.3.

\bibitem{E} OpenAI, \emph{The extended Riemann hypothesis for
Dedekind zeta functions}, OpenAI Math Release preprint, December 11, 2026 edition.
\href{https://github.com/openai/math/blob/0a7d702ba75db81ba09de7600adeefcd637588c1/preprints/The-extended-Riemann-hypothesis-for-Dedekind-zeta-functions-December-11-2026/paper.pdf}{Preprint}.

\bibitem{Poonen} B.~Poonen,
\href{https://math.mit.edu/~poonen/786/notes.pdf}{\emph{Tate's thesis}},
MIT 18.786, Spring 2015, \S4.7, Example~5.13, Definition~5.20
and Theorem~5.22(b).

\bibitem{Riemann} B. Riemann, \href{https://www.claymath.org/collections/riemanns-1859-manuscript/}{\emph{Ueber die Anzahl der Primzahlen unter einer gegebenen Gr\"osse}}, Monatsber. K\"onigl. Preuss. Akad. Wiss. Berlin (1859), 671--680.

\bibitem{Scott} N.~Scott,
\href{https://github.com/NuckyDucky/Extended-Riemann-Hypothesis/blob/37bcd54b05291b68e07879d00e7c21b52974f798/docs/preprints/2026-12-13/ERH_Preprint_Audited.pdf}{\emph{Super Zeta, Prime-Cylinder Comparison, and the Extended Riemann Hypothesis}},
preprint, December 13, 2026.

\bibitem{SernauLean} L.~Sernau, with collaborators at Anthropic and Claude,
\href{https://github.com/lsernau/grh-lean/tree/72fead102f663d5c7a407964a13dc0cf9d977207}{\emph{GRH for Dirichlet $L$-functions, in Lean 4}},
2026. \href{https://github.com/lsernau/grh-lean/blob/72fead102f663d5c7a407964a13dc0cf9d977207/grh/src/New/Reduction/MainInequality.lean}{Main inequality}.

\bibitem{Sharifi} R.~Sharifi,
\emph{Algebraic Number Theory}, lecture notes, University of
California, Los Angeles,
\href{https://www.math.ucla.edu/~sharifi/notes/algnum-ch07.html}{Chapter~7,
Global class field theory via ideals}, \S7.6, The Hilbert class field,
Proposition~7.6.3 and Corollary~7.6.4.

\bibitem{Stepanov} S. A. Stepanov, \emph{On the number of points of a hyperelliptic curve
over a finite prime field}, Math. USSR-Izv. \textbf{3} (1969), 1103--1114.

\bibitem{Strassen} V.~Strassen,
\href{https://doi.org/10.1515/crll.1988.384.102}{\emph{The asymptotic spectrum of tensors}},
J. Reine Angew. Math. \textbf{384} (1988), 102--152.

\bibitem{Suth} A.~V. Sutherland,
\href{https://math.mit.edu/classes/18.785/2021fa/}{\emph{Number Theory I}},
MIT 18.785, Fall 2021, Lectures
\href{https://math.mit.edu/classes/18.785/2021fa/LectureNotes7.pdf}{7},
\href{https://math.mit.edu/classes/18.785/2021fa/LectureNotes9.pdf}{9},
\href{https://math.mit.edu/classes/18.785/2021fa/LectureNotes10.pdf}{10},
\href{https://math.mit.edu/classes/18.785/2021fa/LectureNotes11.pdf}{11},
\href{https://math.mit.edu/classes/18.785/2021fa/LectureNotes14.pdf}{14},
\href{https://math.mit.edu/classes/18.785/2021fa/LectureNotes15.pdf}{15},
\href{https://math.mit.edu/classes/18.785/2021fa/LectureNotes16.pdf}{16},
\href{https://math.mit.edu/classes/18.785/2021fa/LectureNotes19.pdf}{19},
\href{https://math.mit.edu/classes/18.785/2021fa/LectureNotes21.pdf}{21},
\href{https://math.mit.edu/classes/18.785/2021fa/LectureNotes27.pdf}{27},
and \href{https://math.mit.edu/classes/18.785/2021fa/LectureNotes28.pdf}{28}.

\bibitem{Chebotarev} N. Tschebotareff, \emph{Die Bestimmung der Dichtigkeit einer Menge von
Primzahlen, welche zu einer gegebenen Substitutionsklasse geh\"oren},
Math. Ann. \textbf{95} (1926), 191--228.

\bibitem{Voight} J.~Voight,
\href{https://doi.org/10.1007/978-3-030-56694-4}{\emph{Quaternion Algebras}},
Graduate Texts in Mathematics \textbf{288}, Springer, Cham, 2021,
\href{https://jvoight.github.io/quat-book.pdf\#page=456}{(26.8.4)}
and \href{https://jvoight.github.io/quat-book.pdf\#page=536}{Corollary~29.10.3(a)}.

\bibitem{WZ} A.~Wigderson and J.~Zuiddam,
\href{https://doi.org/10.1090/bull/1880}{\emph{Asymptotic spectra: theory, applications, and extensions}},
Bull. Amer. Math. Soc. \textbf{63} (2026), 199--331.
Numbering follows the
\href{https://www.math.ias.edu/~avi/PUBLICATIONS/Wigderson_Zuiddam_Final_2025.pdf}{authors' version},
pp.~19--20, 32 and 39.

\bibitem{Zhou} H.~Zhou,
\href{https://arxiv.org/abs/2611.38525v3}{\emph{Asymptotic spectral
geometry and the complexity of tensors}}, preprint, 2026.

\end{thebibliography}
\end{document}